\documentclass[11pt,letterpaper]{article}
\usepackage{textcomp}
\DeclareFontFamily{TS1}{cmr}{}
\DeclareFontShape{TS1}{cmr}{m}{n}{<->ssub*lmr/m/n}{}
\usepackage{amsmath,amssymb,amsthm,mathtools,microtype,indentfirst}
\usepackage[hmargin=0.92in,vmargin=0.84in]{geometry}
\usepackage{enumitem,booktabs,needspace,tikz,multicol}
\usetikzlibrary{arrows.meta,positioning,calc,fit,shapes.geometric}
\definecolor{linkBlue}{HTML}{0000FF}
\usepackage[colorlinks=true,allcolors=linkBlue,linktoc=all,bookmarksnumbered=true]{hyperref}
\hypersetup{pdflang={en-US},bookmarksdepth=3,pdftitle={A Proof of Chv\'atal's Toughness Conjecture and Cycles of Consecutive Lengths},
pdfauthor={Guantao Chen, Frederic Folz and Songling Shan}}
\newtheoremstyle{paperplain}
  {6pt plus 2pt minus 2pt}{6pt plus 2pt minus 2pt}
  {\itshape}{}{\bfseries}{.}{.5em}{}
\theoremstyle{paperplain}
\newtheorem{theorem}{Theorem}[section]
\newtheorem{lemma}[theorem]{Lemma}

\newtheorem{localclaim}{Claim}[section]

\AddToHook{env/localclaim/before}{\Needspace{7\baselineskip}}

\AddToHook{env/subclaim/before}{\Needspace{7\baselineskip}}
\newtheorem{conjecture}[theorem]{Conjecture}
\theoremstyle{remark}
\newtheorem*{remark}{Remark}
\setlist[enumerate]{beginpenalty=10000}
\AddToHook{env/theorem/before}{\Needspace{6\baselineskip}}
\AddToHook{env/lemma/before}{\Needspace{6\baselineskip}}
\setlist[enumerate,1]{label=(\arabic*),topsep=4pt,itemsep=2pt,parsep=0pt,partopsep=0pt}
\AtBeginDocument{%
  \setlength{\abovedisplayskip}{6pt plus 2pt minus 2pt}%
  \setlength{\belowdisplayskip}{6pt plus 2pt minus 2pt}%
  \setlength{\abovedisplayshortskip}{2pt plus 1pt}%
  \setlength{\belowdisplayshortskip}{4pt plus 1pt minus 1pt}%
}
\numberwithin{equation}{section}
\title{A Proof of Chv\'atal's Toughness Conjecture\\ and Cycles of Consecutive Lengths}
\author{Guantao Chen\thanks{\raggedright Department of Mathematics and Statistics, Georgia State
University, Atlanta, GA 30303, USA. Email: \href{mailto:gchen@gsu.edu}{\texttt{gchen@gsu.edu}}.}\quad
Frederic Folz\thanks{Altifina Discovery Lab, 66802 \"Uberherrn, Germany.
Email: \href{mailto:research@altifina.com}{\texttt{research@altifina.com}}.}\quad
Songling Shan\thanks{\raggedright Department of Mathematics and Statistics, Auburn University,
Auburn, AL 36849, USA. Email: \href{mailto:szs0398@auburn.edu}{\texttt{szs0398@auburn.edu}}.
Partially supported by NSF grant DMS-2451895.}}
\date{December 16, 2026}
\definecolor{ofInk}{RGB}{35,39,43}
\definecolor{ofRed}{RGB}{177,48,58}
\definecolor{ofBlue}{RGB}{43,91,151}
\definecolor{ofRegionFill}{RGB}{244,247,250}
\definecolor{ofRegionBorder}{RGB}{151,165,179}
\definecolor{defColor}{HTML}{A92C48}
\newcommand{\defn}[1]{{\color{defColor}\bfseries\boldmath#1}}
\newcommand{\defq}[1]{{\color{defColor}\boldsymbol{#1}}}
\tikzset{
  of diagram/.style={x=1cm,y=1cm,font=\small,
    line cap=round,line join=round,
    every node/.style={text=ofInk,inner sep=2pt,outer sep=0pt}},
  of vertex/.style={circle,draw=none,fill=ofInk,
    inner sep=0pt,minimum size=3.6pt,outer sep=0pt,label distance=2pt},
  of edge/.style={draw=ofInk,line width=.8pt},
  of red/.style={of edge,draw=ofRed,line width=.9pt},
  of blue/.style={of edge,draw=ofBlue,line width=.9pt,
    dash pattern=on 3.6pt off 1.8pt},
  of gray/.style={draw=ofRegionBorder,line width=.8pt},
  of gap/.style={preaction={draw=white,line width=3.4pt,solid}},
  of region/.style={draw=ofRegionBorder,fill=ofRegionFill,
    line width=.55pt,rounded corners=3pt},
  of panel/.style={font=\small,inner sep=0pt},
  of arrow/.style={of edge,line width=.65pt,
    -{Stealth[length=4.5pt,width=4pt]}}
}

\tikzset{
  of label/.style={font=\footnotesize,inner sep=1pt,text=ofInk},
  of cover/.style={of edge,draw=ofBlue,line width=.9pt},
  of dashcover/.style={of cover,dash pattern=on 3pt off 2pt},
  of matchedge/.style={of edge,draw=ofBlue,line width=1.4pt},
  of access/.style={of edge,draw=ofRed,line width=.9pt},
  of treeedge/.style={of edge,draw=ofRed,line width=.45pt},
  of strand/.style={of edge,line width=.9pt},
  of joinpath/.style={of edge,line width=1.2pt},
  of deleted/.style={draw=ofInk,line width=.6pt,dash pattern=on .8pt off 1.6pt},
  of exitpath/.style={draw=ofRegionBorder,line width=.8pt},
  of choice/.style={draw=ofRegionBorder,line width=.7pt,dash pattern=on 2.4pt off 1.6pt},
  of module/.style={draw=ofRegionBorder,line width=.55pt,
    dash pattern=on 3pt off 2pt,rounded corners=6pt},
  of switchbox/.style={draw=ofRed,fill=ofRed!8,line width=.55pt,rounded corners=2pt},
  of small/.style={circle,draw=none,fill=ofInk,inner sep=0pt,minimum size=2.8pt},
  of root/.style={circle,draw=none,fill=ofRed,inner sep=0pt,minimum size=5pt},
  of leaf/.style={circle,draw=none,fill=ofRed,inner sep=0pt,minimum size=2.6pt},
  of end/.style={circle,draw=none,fill=ofBlue,inner sep=0pt,minimum size=5pt},
  of contact/.style={circle,draw=ofRed,line width=.8pt,fill=white,
    inner sep=0pt,minimum size=6pt},
  of kept/.style={circle,draw=ofRed,line width=.7pt,fill=none,
    inner sep=0pt,minimum size=7.5pt},
}

\tikzset{
  of open/.style={circle,draw=ofInk,fill=white,line width=.7pt,
    inner sep=0pt,minimum size=5.5pt,outer sep=0pt},
  of math/.style={font=\normalsize,inner sep=1.5pt,text=ofInk},
  of arc/.style={of arrow,shorten <=2pt,shorten >=2.5pt},
  of redarc/.style={of arc,draw=ofRed,line width=.9pt},
  of bluearc/.style={of arc,draw=ofBlue,line width=.9pt,
    dash pattern=on 3.6pt off 1.8pt},
  of more/.style={of choice,draw=ofInk!62},
}

\makeatletter
\renewcommand{\@maketitle}{%
  \begin{center}
    {\LARGE\@title\par}\vspace{.65em}
    {\normalsize\@author\par}\vspace{.5em}
    {\normalsize\@date\par}
  \end{center}\vspace{.3em}}
\makeatother
\begin{document}

\maketitle
\begin{abstract}
Toughness measures how a graph falls apart when vertices are deleted.
For a graph $G$, let $c(G)$ be the number of components of $G$.
For a real number $t\ge0$, a graph $G$
is $t$-tough if $|S|\ge t\,c(G-S)$ for every vertex set $S$ whose deletion
leaves at least two components. Every Hamiltonian graph is $1$-tough.
As a converse, Chv\'atal conjectured in 1973 that there is a
constant $t_0$ such that every $t_0$-tough graph on at least three
vertices is Hamiltonian.
We prove Chv\'atal's conjecture. In fact, every $10^{29}$-tough
graph on at least three vertices is Hamilton-connected.

Bondy's metaconjecture states that almost every nontrivial condition
implying Hamiltonicity also implies pancyclicity, apart from a simple
family of exceptional graphs. Brandt
showed that graphs of arbitrarily large toughness need not even be weakly
pancyclic. Brandt, Faudree and Goddard pointed out that a
positive answer to Chv\'atal's conjecture would make toughness a striking
exception to Bondy's metaconjecture. If we allow the toughness to depend
on a parameter $\varepsilon$, it does give a partial form of
pancyclicity. For every $0<\varepsilon\le1$, every
$(10^{64}/\varepsilon)$-tough graph on $n\ge3$ vertices has cycles of
every length from $\max\{3,\lceil\varepsilon n\rceil\}$ to $n$ through any
prescribed edge. For cycles through a prescribed edge, the order
$1/\varepsilon$ of the toughness is best possible up to a constant
factor. Even without a prescribed edge, the toughness must depend on
$\varepsilon$: for every fixed $t$ there is an
$\varepsilon>0$ such that there exist Hamiltonian $t$-tough graphs of
arbitrarily large order $n$ with a cycle of length $\varepsilon n$ but
no cycle of length $\ell$ for $\varepsilon n<\ell\le2\varepsilon n$.
\end{abstract}


\begingroup
\pdfbookmark[1]{Contents}{papercontents}
\section*{\normalsize Contents}
\makeatletter
\renewcommand{\l@section}[2]{\addvspace{.28em}\@dottedtocline{1}{0em}{1.7em}{#1}{#2}}
\renewcommand{\l@subsection}[2]{{\small\@dottedtocline{2}{1.85em}{2.4em}{#1}{#2}}}
\@starttoc{toc}
\makeatother
\endgroup
\clearpage

\section{Introduction}\label{sec:intro}

Chv\'atal~\cite{chvatal} introduced toughness in 1973 to measure how a
graph falls apart when vertices are deleted.
For a graph $G$, let $\defq{c(G)}$ be the number of components of $G$,
with $c(G)=0$ when $G$ has no vertices. Let $t\ge0$ be real. A
graph $G$ is \defn{$t$-tough} if $|S|\ge t\,c(G-S)$ for every
$S\subseteq V(G)$ with $c(G-S)\ge2$.
The \defn{toughness} of a noncomplete graph $G$ is the
minimum of $|S|/c(G-S)$ over all such sets $S$. A complete graph has no
such set and has infinite toughness. A graph is \defn{Hamiltonian} if it
contains a cycle through all its vertices, called a
\defn{Hamilton cycle}. A \defn{Hamilton path} of $G$ is a path
containing all vertices of $G$. A graph $G$ is \defn{Hamilton-connected}
if any two distinct vertices of $G$ are joined by a Hamilton path.

Toughness gives a necessary condition for a Hamilton cycle. Deleting $s\ge1$
vertices from a cycle leaves at most $s$ paths. Consequently, if $G$
has a Hamilton cycle, then $c(G-S)\le |S|$ for every nonempty
$S\subseteq V(G)$. In particular, $G$ is $1$-tough.

A noncomplete $t$-tough graph is $\lceil2t\rceil$-connected, since
deleting a vertex cut leaves at least two components. Large connectivity alone does not guarantee a Hamilton cycle. For each
positive integer $k$, the graph $K_{k,k+1}$ is $k$-connected, but
deleting its smaller part leaves $k+1$ isolated vertices. Thus it is
not $1$-tough and has no Hamilton cycle. Chv\'atal proposed the
following sufficient condition.

\begin{conjecture}[Chv\'atal~\cite{chvatal}]\label{conj:chvatal}
There is a constant $t_0$ such that every $t_0$-tough graph on at least
three vertices is Hamiltonian.
\end{conjecture}

Chv\'atal~\cite{chvatal} also constructed graphs of toughness $3/2$ with no
Hamilton cycle. The conjecture that every $2$-tough graph is Hamiltonian,
usually attributed to Chv\'atal, was refuted by Bauer, Broersma and
Veldman~\cite{BBV}. For every $0<\varepsilon<9/4$, they
constructed $(9/4-\varepsilon)$-tough graphs with no Hamilton path.
Thus any constant in Conjecture~\ref{conj:chvatal} is at least $9/4$.
Lesniak and Schmeichel~\cite{LS} recently showed that, for every
$\varepsilon>0$, there are $2$-tough graphs of arbitrarily large order $n$
whose longest cycle has fewer than $(1/2+\varepsilon)n$ vertices.

Conjecture~\ref{conj:chvatal} holds for planar graphs~\cite{TuttePlanar},
claw-free graphs~\cite{KV}, cocomparability graphs~\cite{DKS} and
chordal graphs~\cite{BHT,CJKL,CT,KK,Keil,KLM}.
For partial results on graphs in which a given linear forest is forbidden
as an induced subgraph, see~\cite{BPP,FL,GS,Jung,LT,LWZ,OS2,OSk,Sankak,Shan2K2,Shan23,Shan41,ST,ShiShan,XLZ}.
Other partial results impose a lower bound on the minimum
degree~\cite{BBHV} or on the degree sum of each pair of nonadjacent
vertices~\cite{SSOre,ShanOre}. We refer to the survey of Bauer, Broersma
and Schmeichel~\cite{BBsurvey} for results up to 2006.

For dense almost regular graphs, Shan~\cite[Theorem~1.3]{Shan} proved that for every $\alpha>0$ there are
$\varepsilon>0$ and a positive integer $n_0$ such that every $4$-tough graph $G$ on
$n\ge n_0$ vertices with $\delta(G)\ge\alpha n$ and
$\Delta(G)-\delta(G)\le\varepsilon n$ is Hamiltonian.

Without any degree condition, toughness also gives lower bounds on the length of a longest cycle. Segal and Verstra\"ete~\cite[Theorem~1.4]{SV} proved that for
every fixed $t>14$ there are constants $c_t>0$ and $\delta_t>0$ such that
every $t$-tough graph on $n\ge3$ vertices has a cycle of length at least
$c_tn^{\delta_t}$, where one may take $\delta_t=9/176$ for $t\ge15$.
Christoph, Hunter and Sudakov~\cite[Theorem~1.7]{CHS} proved that a
$t$-tough graph on $n$ vertices has a cycle of length $(1-o(1))n$ if
$t/\log^3n\to\infty$ as $n\to\infty$.

\Needspace{6\baselineskip}
We prove the following strengthening of Conjecture~\ref{conj:chvatal}.

\begin{theorem}\label{thm:main}
Every $10^{29}$-tough graph on at least three vertices is Hamilton-connected.
\end{theorem}

The proof of Theorem~\ref{thm:main} constructs a Hamilton cycle
through any prescribed edge of a $10^{29}$-tough graph $G$ on $n\ge3$
vertices. For noncomplete $G$,
the construction uses disjoint subgraphs called switches and paths
joining their terminals. Given these paths and both pairs of paths
inside each switch, we can construct the Hamilton cycle in $O(n)$ time.
However, an exhaustive search for these objects takes $n^{O(n)}$ time
(see Subsection~\ref{subsec:joining}).

It is natural to ask which other cycle lengths are forced by
toughness. A graph is \defn{pancyclic} if it contains cycles of
all lengths from three to its order, and is \defn{weakly pancyclic}
if it contains cycles of all lengths from its girth to its
circumference. Bondy~\cite{Bondy} suggested that almost every
nontrivial sufficient condition for Hamiltonicity also implies
pancyclicity, apart from a simple family of exceptional graphs.
Brandt (see~\cite[Corollary~2.8]{BFG}) showed that
graphs of arbitrarily large toughness need not be weakly pancyclic.
In the paragraph immediately following Corollary~2.8, Brandt,
Faudree and Goddard pointed
out that a positive answer to Chv\'atal's conjecture would make
toughness a striking exception to Bondy's metaconjecture.

We show that if the toughness may depend on a parameter $\varepsilon$
with $0<\varepsilon\le1$, then in a graph on $n$ vertices it forces paths
on $\ell$ vertices and cycles of length $\ell$ for every $\ell$ from
$\max\{3,\lceil\varepsilon n\rceil\}$ to $n$.

\begin{theorem}\label{thm:lengths}
Let $0<\varepsilon\le1$, and let $G$ be a $(10^{64}/\varepsilon)$-tough graph on
$n\ge3$ vertices. Then for every integer $\ell$ with
$\max\{3,\lceil\varepsilon n\rceil\}\le\ell\le n$, any two distinct
vertices of $G$ are joined by a path on $\ell$ vertices. In particular,
every edge of $G$ lies on a cycle of length $\ell$.
\end{theorem}

Theorem~\ref{thm:lengths} is best possible in the sense that the
toughness must depend on $\varepsilon$, the coefficient of $n$ in the
lower end of the interval of cycle lengths: for every fixed $t$ there is
an $\varepsilon>0$ such that there exist Hamiltonian $t$-tough graphs of
arbitrarily large order $n$ with a cycle of length $\varepsilon n$ but no
cycle of length $\ell$ for $\varepsilon n<\ell\le2\varepsilon n$. For
cycles through a prescribed edge, the order $1/\varepsilon$ of the
toughness is best possible up to a constant factor. We give both
constructions in Theorem~\ref{thm:sharp} in Section~\ref{sec:cycles}.
Thus toughness is indeed a striking exception to Bondy's metaconjecture.
Toughness $10^{29}$ forces a Hamilton cycle, but for every fixed $t$ some
Hamiltonian $t$-tough graphs miss all cycle lengths in an interval of
length linear in their order.

\subsection{Proof outline}\label{subsec:outline}

Let $z_1,z_2$ be distinct vertices of a $10^{29}$-tough graph $G$
on at least three vertices. If $z_1z_2\notin E(G)$, we add $z_1z_2$
and still call the resulting graph $G$. It suffices to find a Hamilton
cycle through $e=z_1z_2$. We may assume that $G$ is noncomplete.

We first construct a \defn{$2$-factor} of $G$, that is, a collection
of disjoint cycles covering $V(G)$, with $e$ on one of them.
We then join the cycles one at a time without deleting $e$.

\begin{figure}[!ht]
\centering
\begin{tikzpicture}[of diagram]
  \foreach \sx/\lab in {0/{(a) Two cycles},6.0/{(b) One cycle}}{
    \begin{scope}[xshift=\sx cm]
      \draw[of region] (-1.49,-.69) rectangle (1.49,.69);
      \coordinate (a) at (-.76,.42); \coordinate (b) at (.76,.42);
      \coordinate (c) at (.76,-.42); \coordinate (d) at (-.76,-.42);
      \draw[of edge] (a) .. controls (-.76,1.14) and (.76,1.14) .. (b)
        node[pos=.5,above=2.4pt,of panel] {$P$};
      \draw[of edge] (d) .. controls (-.76,-1.14) and (.76,-1.14) .. (c)
        node[pos=.5,below=2.4pt,of panel] {$P'$};
      \foreach \y in {.90,-.90}{
        \node[of small] at (-.366,\y) {};
        \node[of small] at (.366,\y) {};}
      \node[of panel] at (0,-1.78) {\lab};
    \end{scope}}
  \draw[of red,line width=1.25pt] (-.76,.42)--(.76,.42) (-.76,-.42)--(.76,-.42);
  \draw[of blue,line width=1.25pt] (5.24,.42)--(5.24,-.42) (6.76,.42)--(6.76,-.42);
  \foreach \sx in {0,6.0}{
    \node[of vertex,label=left:$x_1$] at (\sx-.76,.42) {};
    \node[of vertex,label=right:$x_2$] at (\sx+.76,.42) {};
    \node[of vertex,label=right:$x_3$] at (\sx+.76,-.42) {};
    \node[of vertex,label=left:$x_4$] at (\sx-.76,-.42) {};}
  \draw[of arrow] (2.1,0)--(3.9,0);
\end{tikzpicture}
\caption{A switch on the $4$-cycle $x_1x_2x_3x_4x_1$. In (a) the solid red
edges $x_1x_2$ and $x_3x_4$ close $P$ and $P'$ separately. In (b) the
dashed blue edges $x_1x_4$ and $x_2x_3$ join them into one cycle.}\label{fig:switch}
\end{figure}
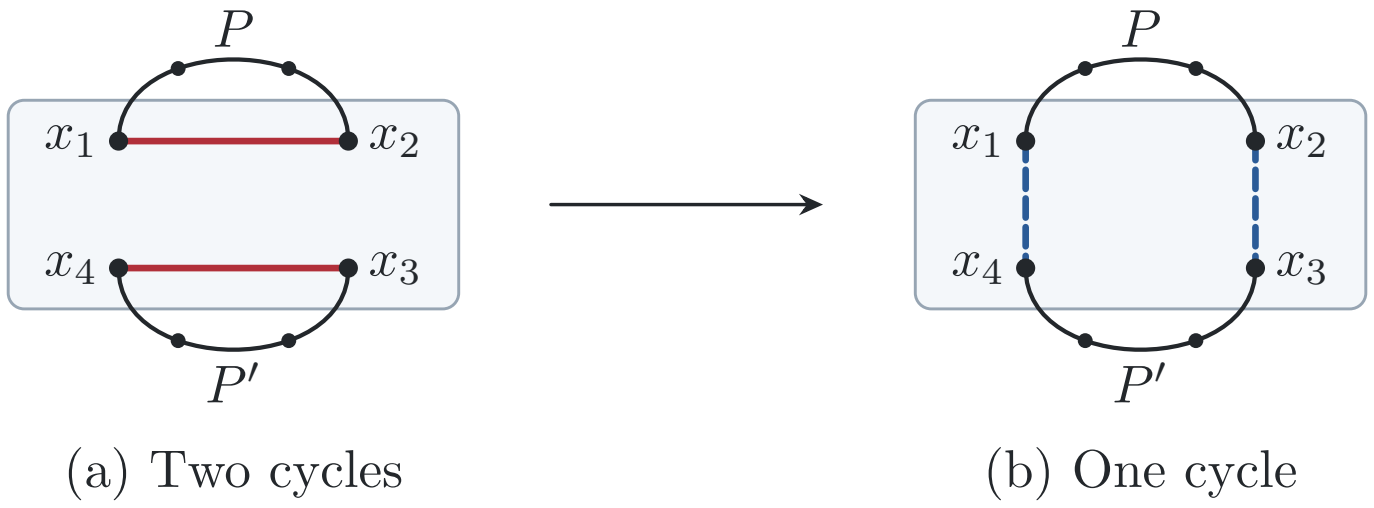

For this purpose we use disjoint subgraphs called switches. A switch
has four terminals $x_1,x_2,x_3,x_4$. Two disjoint paths can cover
its vertices in either of two ways. One pair joins $x_1$ to $x_2$
and $x_3$ to $x_4$, and the other joins $x_1$ to $x_4$ and $x_2$ to
$x_3$. We call each pair a state. If the two paths
of one pair lie on different cycles, replacing this pair by the other
joins the two cycles (Figure~\ref{fig:switch}).

The paths $P$ and $P'$ in Figure~\ref{fig:switch} stay fixed. In
general, we want disjoint paths pairing all the terminals, with $e$
on one path. Their interiors must partition the vertices outside
the switches. Removing the terminals thus gives a path cover of
the graph outside the switches.

The difficulty is that the paths in both states
can be long. Their union contains a cycle, so each pair covers at
least as many vertices as a shortest cycle of $G$. If we first
cover $G$ by disjoint paths, one switch may meet many of them.
If we choose the switches first, how can we extend the ends of a
path cover of the remaining vertices to the terminals?

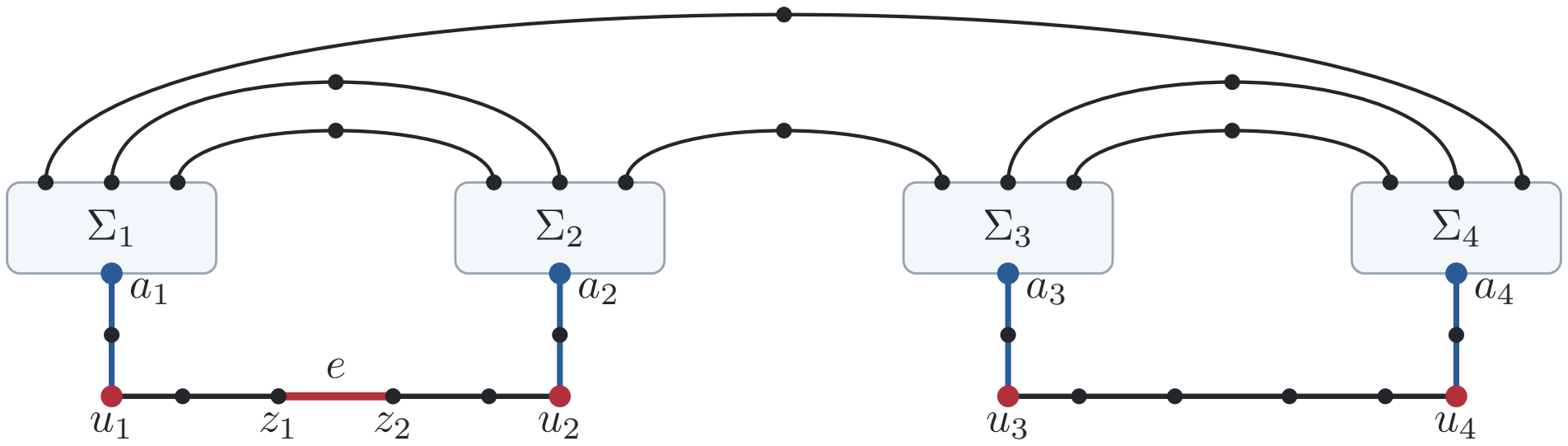
\begin{figure}[!ht]
\centering
\begin{tikzpicture}[of diagram,y=.88cm]
  \foreach \x/\i in {0/1,3.6/2,7.2/3,10.8/4}{
    \draw[of region] (\x-.84,0) rectangle (\x+.84,.83);
    \node[of panel] at (\x,.415) {$\Sigma_{\i}$};
    \foreach \d in {-.53,0,.53}\node[of vertex] at (\x+\d,.83) {};
    \draw[of cover,line width=1.35pt] (\x,0)--(\x,-1.12);
    \node[of end] at (\x,0) {};
    \node[of vertex] at (\x,-.56) {};
    \node[of panel,anchor=west] at (\x+.14,-.165) {$a_{\i}$};
    \node[of panel,anchor=north] at (\x,-1.27) {$u_{\i}$};}
  \draw[of edge] (-.53,.83) .. controls (-.53,2.87) and (11.33,2.87) .. (11.33,.83)
    node[pos=.5,of vertex] {};
  \foreach \x in {0,7.2}{
    \draw[of edge] (\x,.83) .. controls (\x,2.05) and (\x+3.6,2.05) .. (\x+3.6,.83) node[pos=.5,of vertex] {};}
  \foreach \x in {0,3.6,7.2}{
    \draw[of edge] (\x+.53,.83) .. controls (\x+.53,1.46) and (\x+3.07,1.46) .. (\x+3.07,.83)
       node[pos=.5,of vertex] {};}
  \foreach \x in {0,7.2}{
    \draw[of joinpath] (\x,-1.12)--(\x+3.6,-1.12);
    \foreach \d in {.57,1.34,2.26,3.03}\node[of vertex] at (\x+\d,-1.12) {};
    \foreach \d in {0,3.6}\node[of root] at (\x+\d,-1.12) {};}
  \draw[of red,line width=1.85pt] (1.34,-1.12)--(2.26,-1.12);
  \foreach \x/\i in {1.34/1,2.26/2}{
    \node[of vertex] at (\x,-1.12) {};
    \node[of panel,anchor=north] at (\x,-1.27) {$z_{\i}$};}
  \node[of panel] at (1.80,-.865) {$e$};
\end{tikzpicture}
\caption{The six upper paths connect four switches. We fix the
paths from $a_i$ to $u_i$ before pairing the roots. Here $u_1$ is
paired with $u_2$ and $u_3$ with $u_4$.}\label{fig:whole}
\end{figure}

We decide in advance which vertices the paths must contain. We call
them \emph{roots}. For each root $u_i$ we find a switch $\Sigma_i$ and a
path from $u_i$ to a terminal $a_i$ of $\Sigma_i$. We use the other three
terminals of each switch to connect all the switches by disjoint
paths (Figure~\ref{fig:whole}, top).

It remains to cover the unused vertices by disjoint paths pairing
the roots, one path containing $e$. We need not prescribe which
roots are paired, since the switches are already connected. In
Figure~\ref{fig:whole} we go from $a_1$ to $u_1$, through $e$ to
$u_2$, and then to $a_2$.

\Needspace{6\baselineskip}
\smallskip\noindent\textbf{Step 1. Choosing the roots and constructing their trees.}
We set aside some disjoint paths, called strands, and an even number of additional
vertices outside them, all avoiding $z_1$ and $z_2$. We take both ends
of each path and each additional vertex as roots. For example, in
Figure~\ref{fig:whole} we may take $u_1,u_2$ as the additional
vertices and $u_3,u_4$ as the ends of a path set aside. Such a path
already joins two roots, but later we may also delete one of its
edges and extend a new path to one of these roots.

For each $u_i$ we build a tree in $G$ rooted at $u_i$.
We join $u_i$ to several of its neighbors and repeat this at the
new vertices if we need more leaves. We use matchings to choose these neighbors, avoiding the
vertices set aside and using no vertex twice. Thus the trees are
disjoint.

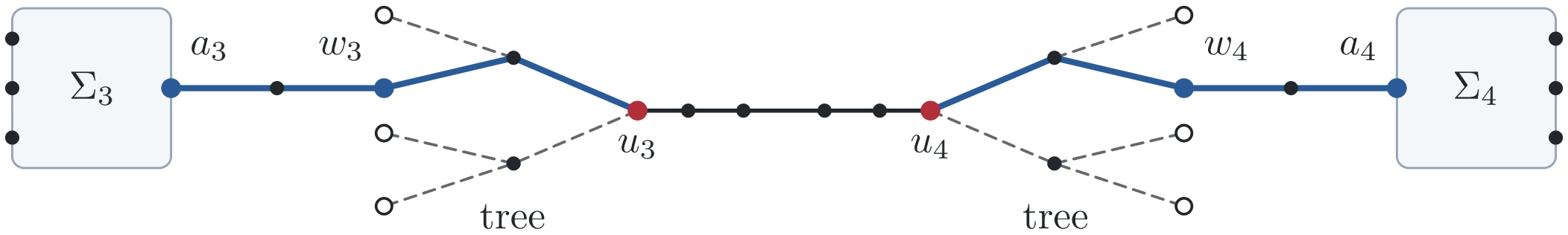
\begin{figure}[!ht]
\centering
\begin{tikzpicture}[of diagram]
  \draw[of strand,line width=1.05pt] (-1.30,0)--(1.30,0);
  \foreach \x in {-.85,-.36,.36,.85} \node[of vertex] at (\x,0) {};

  \foreach \side/\rname in {-1/3,1/4}{
    \begin{scope}[xscale=\side]
      \draw[of region] (5.44,-.51) rectangle (6.85,.91);
      \node[of panel] at (6.14,.20) {$\Sigma_{\rname}$};
      \foreach \y in {-.24,.20,.64} \node[of vertex] at (6.85,\y) {};
      \draw[of edge,draw=ofInk!70,line width=.7pt,dash pattern=on 3pt off 2pt]
        (1.30,0)--(2.40,-.47)--(3.55,-.85)
        (2.40,-.47)--(3.55,-.20) (2.40,.47)--(3.55,.85);
      \node[of vertex] at (2.40,-.47) {};
      \foreach \y in {-.85,-.20,.85} \node[of open,minimum size=4pt] at (3.55,\y) {};
      \draw[of cover,line width=1.55pt] (1.30,0)--(2.40,.47)--(3.55,.20)--(5.44,.20);
      \node[of root] at (1.30,0) {};
      \node[of vertex] at (2.40,.47) {};
      \node[of end] at (3.55,.20) {};
      \node[of vertex] at (4.50,.20) {};
      \node[of end] at (5.44,.20) {};
      \node[of panel] at (1.30,-.32) {$u_{\rname}$};
      \node[of panel] at (2.41,-.94) {tree};
      \node[of panel] at (3.93,.55) {$w_{\rname}$};
      \node[of panel] at (5.10,.55) {$a_{\rname}$};
    \end{scope}}
\end{tikzpicture}
\caption{The path set aside between $u_3$ and $u_4$ in
Figure~\ref{fig:whole}. From $u_i$ we follow the thick path $P_i$
through the leaf $w_i$ to the terminal $a_i$ of $\Sigma_i$. The dashed
branches are unused.}\label{fig:rootpaths}
\end{figure}

\smallskip\noindent\textbf{Step 2. Constructing and connecting the switches.}
From $u_i$
we follow the path in its tree to a chosen leaf $w_i$ and extend it
to a terminal $a_i$ of a switch $\Sigma_i$ (Figure~\ref{fig:rootpaths}).
This path $P_i$ meets $\Sigma_i$ only at $a_i$. We need only one leaf of each tree.
The larger the switches may be, the more leaves we provide so that
we can choose the subgraphs $P_i\cup \Sigma_i$ pairwise disjoint.

How do we find a switch if there is no $4$-cycle? We find a longer
even cycle and start with its two sets of alternate edges. We add
the same disjoint paths to both sets, joining ends two at a time,
until the two resulting pairs of paths cover the same vertices and
pair the four remaining ends differently.

Each switch has three terminals left. We pair all these terminals by
disjoint paths so that we can go from any switch to any other
(Figure~\ref{fig:whole}, top).

\smallskip\noindent\textbf{Step 3. Covering the remaining vertices by paths.}
We have kept $z_1$ and $z_2$ free for this step. Our aim is to find
a path cover containing $e$ whose ends we can extend to distinct
roots. For this purpose we have reserved sets of vertices from
which we can reach the roots. Starting with $e$, we first cover
the remaining vertices outside these sets by disjoint paths ending
in the sets. Within the sets we extend the paths and add new ones
to cover all their vertices. We can move the ends by exchanging
edges so that the extensions to the roots can be made simultaneously.

\smallskip\noindent\textbf{Step 4. Pairing the roots and joining the cycles.}
In Figure~\ref{fig:whole}, we can complete the path containing $e$
by joining its ends directly to $u_1$ and $u_2$. In general, an
end $v$ may instead have a neighbor $x$ on a path set aside in
Step~1. Deleting an edge $xy$ of this path gives two paths, one from
$x$ to a root and one from $y$ to a root. Adding $vx$ extends the path
ending at $v$ to a root. How do we use the path ending at $y$?

Before adding $vx$, we keep $x$ fixed and move the end at $y$ by
exchanging edges among the paths set aside. The two ends stay on
different paths, each ending at a root. This gives us two choices
of an additional vertex to which we can join the moving end.
We must also arrange that the changes for different ends do not
interfere. For this reason, in Step~3 we separate the ends so
that even the paths we might change for one end are disjoint
from those we might change for another. Using toughness, we find
a matching that selects one of the two choices for each such end
and pairs the unused additional vertices.
Adding the edges $vx$ now gives disjoint paths pairing the roots.

We extend these paths to the terminals and choose one
state in each switch. Each terminal now has one
edge inside its switch and one outside. Every other vertex also has
degree two, so we have a $2$-factor. If no switch meets two cycles,
then switches joined by a path lie on the same cycle. By Step~2 all switches then lie on one cycle, and
every cycle meets a switch. Hence whenever more than one cycle
remains, we can join two of them as in Figure~\ref{fig:switch}.
The path containing $e$ stays fixed, so the resulting Hamilton
cycle contains $e$.

\subsection{Notation}\label{subsec:notation}

We now introduce the notation used throughout the paper. All graphs are
finite and simple, except for the auxiliary multigraphs introduced
explicitly, which are loopless.

Let $G$ be a simple graph, and write $\defq{e(G)}=|E(G)|$. For $v\in V(G)$, let
$\defq{N_G(v)}$ be the set of neighbors of $v$ and $\defq{d_G(v)}=|N_G(v)|$,
and let $\defq{\delta(G)}$ and $\defq{\Delta(G)}$ be the minimum and maximum
degrees of $G$. For $S\subseteq V(G)$ and $v\in V(G)$, let
$\defq{N_G(S)}=\bigcup_{x\in S}N_G(x)$ and
$\defq{N_G(v,S)}=N_G(v)\cap S$. The set $N_G(S)$ may meet $S$.
Let $\defq{G[S]}$ be the subgraph induced by $S$. For any set $S$ of
vertices, not necessarily contained in $V(G)$, set
$\defq{G-S}=G[V(G)\setminus S]$. For any set $F$ of edges, write
$\defq{G-F}$ for the graph obtained from $G$ by deleting the edges
of $F\cap E(G)$. Let
$\defq{\alpha(G)}$ be the largest size of an independent set of $G$. We
omit the subscript $G$ when the graph is clear. The \defn{length} of a
path is its number of edges. The \defn{distance} between two vertices
is the length of a shortest path joining them, and is infinite when
there is no such path. The \defn{ball} of radius $r$ about
$v$ consists of all vertices at distance at most $r$ from $v$.

We shall sometimes count up to $\ell$ vertices in each component.
For a positive integer $\ell$ write
\[
  \defq{c_\ell(G)}=\sum_{H}\min\{|V(H)|,\ell\},
\]
where $H$ runs over the components of $G$.
Thus $c_1(G)=c(G)$. Equivalently, $c_\ell(G)$ is the largest
order of a set of vertices meeting each component of $G$ in at most
$\ell$ vertices. Adding edges cannot increase this number.

We often choose \defn{arcs}, that is, edges with a specified tail and head.
When we use arcs in degree counts, distances or balls, we ignore their
directions and keep their multiplicities. In an auxiliary multigraph
the degree counts edges with multiplicities, while a neighborhood
is a set of distinct vertices.

Disjoint paths or subgraphs are vertex-disjoint unless otherwise stated.
A \defn{path cover} of $G$ is a collection of disjoint paths covering
$V(G)$. A \defn{linear forest} is a graph whose components are paths.
For a nontrivial path $P$ with ends $u,v$, write
$\defq{\partial P}=\{u,v\}$ and $\defq{P^\circ}=V(P)\setminus\partial P$.
A tree is \defn{subcubic} if its maximum degree is at most three.
Let $k\ge1$ be an integer. A \defn{$k$-factor} of $G$ is a spanning
$k$-regular subgraph of $G$.

For an integer $q\ge0$, write $\defq{[q]}=\{i\in\mathbb Z:1\le i\le q\}$. In particular, $[0]=\emptyset$. All logarithms are natural unless
a base is indicated.

We use Hall's theorem~\cite[Theorem~1]{Hall1935} throughout the paper.
It states that a bipartite graph with
parts $A$ and $B$ has a matching covering $A$ if and only if every
$S\subseteq A$ has at least $|S|$ neighbors. We use two consequences for a positive integer $a$.
If $|N(S)|\ge a|S|$ for every $S\subseteq A$, replacing each vertex
of $A$ by $a$ copies gives each vertex of $A$ a set of $a$ neighbors,
all these sets being disjoint. If $a|N(S)|\ge |S|$ for every
$S\subseteq A$, replacing each vertex of $B$ by $a$ copies gives each
vertex of $A$ one neighbor, each vertex of $B$ being chosen at most
$a$ times.

\subsection{Organization of the remainder of the paper}\label{subsec:organization}

Section~\ref{sec:mainproof} proves Theorem~\ref{thm:main}
in the four steps of Subsection~\ref{subsec:outline}, using auxiliary
theorems that we prove in
Sections~\ref{sec:common}--\ref{sec:collector}. Section~\ref{sec:prelim}
collects the preliminary results. In Section~\ref{sec:common} we prepare
the sets used in the construction and prove the path cover and rotation
lemmas common to Steps~1 and~3.

Sections~\ref{sec:strands}--\ref{sec:collector} give the details of
Steps~1--4, respectively. One choice links the first and last steps.
We choose the additional roots before we know the ends of the path
cover. Theorem~\ref{thm:collector} gives the roots and their trees in
Step~1 and a matching for the new ends on the strands in Step~4. We prove it
in Section~\ref{sec:collector}, using the tree construction of
Subsection~\ref{subsec:col-trees}.
In Section~\ref{sec:cycles} we prove Theorem~\ref{thm:lengths}
and Theorem~\ref{thm:sharp}, which shows its sharpness by two
constructions concerning the lower end of the interval.

\section{Proof of Theorem~\ref{thm:main} in four steps}\label{sec:mainproof}

We prove Theorem~\ref{thm:main} along the four steps of
Subsection~\ref{subsec:outline}. In Subsection~\ref{subsec:constants} we
fix the parameters and state Theorem~\ref{thm:modules}, which specifies the
parts of $G$ in which we carry out the construction.
Subsections~\ref{subsec:state-strands}--\ref{subsec:step4} carry out
Steps~1--4. We state each auxiliary theorem just before we apply it and
prove it in a later section. Apart from Theorem~\ref{thm:supply}, which
uses the objects of Theorem~\ref{thm:modules}, the notation in each
statement is local to that statement.

\subsection{Parameters and the structure of the graph}\label{subsec:constants}\label{subsec:state-modules}

We first fix the parameters of the proof. Set
\begin{equation}\label{eq:parameters}
\begin{aligned}
 t_0&=10^{29}, & f&=10^{18}, & f_0&=10^{11}, & t&=10^8,\\
 k&=10^4, & \beta&=1/25, & \beta_R&=1/(25k), & \gamma&=10^{-10},\\
\Lambda&=1.5\cdot10^{21}.
\end{aligned}
\end{equation}
A factor of degree $f_0$ supplies, in particular, the edges that attach
the exits of the switches to the trees joining them. Factors of degree
$f$ in the modules supply the degree conditions for the path covers and
the matching. The constant $t$ controls the
number of choices in a rotation, and $\beta$ and $\beta_R$ give
lower bounds on the proportions of neighbors available for rotations
and for matching, respectively. We use $k$ in matching the new ends.
The constant $\gamma$
bounds the density of small sets, and $\Lambda$ is the number of leaves
we need on each tree at level one.

For the constructions above level one we use
\begin{equation}\label{eq:scales}
 s\in\mathbb N,\qquad s\ge10^{100000},\qquad m=s^{400}.
\end{equation}
In particular $m\ge10^{40000000}$ and $\log_t m=400\log_t s$.

\smallskip\noindent\emph{Levels, modules and cores.}
Next we specify where to find switches and where to prepare paths.
Each vertex receives a level. At each level except the top one, we find
switches in subgraphs called patches, and each vertex of that level
outside the patches has a list of neighbors at lower levels. Vertices of
the top level lie in no patch and have no list. Hence from every vertex with a list there is
a path to a vertex of a patch in which each vertex after the first belongs to the
list of its predecessor. Why do we need levels? A switch in a larger
patch may need more vertices. On the other hand, once the patches of
order at most $h$ have been chosen, every subgraph of maximum degree at
most $f$ and order at most $h$ in the remaining graph has few edges.
This sparsity lets us grow trees with many leaves from the roots. Thus
the same order bound limits the number of vertices of a switch at one
level and gives the sparsity at the next. At level one we give
each root many neighbors of its own, and at higher levels we grow trees
of increasing depth from the roots. The bound on the order of a patch
determines how many leaves we need. The paths are prepared in disjoint
tough subgraphs called modules. Each module consists of a reserve, used
for the matching in Step~4, and a core, which we cover by paths.
Table~\ref{tab:sets} gives the role of each set in the next theorem.

\begin{theorem}[Modules and cores]\label{thm:modules}
Use the parameters in~\eqref{eq:parameters}.
Let $G$ be a $t_0$-tough graph on $n\ge2t_0$ vertices and let
$e=z_1z_2\in E(G)$. Define $b$ and the order bounds by
\begin{equation}\label{eq:thresholds}
 b=\gamma f=10^8,\quad h_i=10^{560000000\cdot100^{i-1}}\quad(i\ge1),\quad
 m_i=h_{i-1}^{1/14},\quad s_i=m_i^{1/400}\quad(i\ge2),
\end{equation}
and let $i_0$ be the least positive integer with $h_{i_0}\ge n$. Then $G$ has an
$f_0$-factor $F_0$, an assignment to each vertex of an integer in
$[i_0+1]$, called its \defn{level}, and pairwise disjoint sets
\[
 S_0,\ S_1,\ S_2,\ R,\ W',\ Z,\ A,\ W,\ A_f,\ B_f,\ C_f,\ L_0\subseteq V(G),
\]
with the following properties.
\begin{enumerate}
\item For $i\in[i_0]$, each vertex $v$ of level $i$ lies in a
\defn{patch} $G'$ of level $i$ or has a \defn{list} $L(v)$.
A patch of level $i$ is a chosen subgraph $G'\subseteq G$ whose vertices
all have level $i$, with $|V(G')|\le h_i$ and
\[
 2\cdot10^6\le d_{G'}(x)\le 5\cdot10^7
 \quad(x\in V(G')).
\]
A list of $v$ is a chosen set $L(v)\subseteq N_G(v)$ of $b$ vertices
of levels less than $i$.
Vertices of level $i_0+1$ lie in no patch and have no list.
Distinct patches are disjoint, and every
vertex lies in at most $10^{13}$ lists. At least $0.08b$ vertices of
each list lie in $S_2$. For each vertex $x$ of a patch $G'$ of level
$i$ we have $|N_{G'}(x,S_1)|\ge0.4\,d_{G'}(x)$ if $i=1$ and
$|N_{G'}(x,S_1)|\ge0.075\,d_{G'}(x)$ if $i\ge2$.
\item There is a nonempty family of disjoint nonempty sets $D\subseteq V(G)\setminus
S_0$, called \defn{modules}. For each module $D$ there is an $i\in[i_0]$,
called the level of $D$, such that all vertices of $D$ have level $i$. We call $R_D=D\cap R$ the \defn{reserve} of $D$.
If $i=1$, then $R_D$ has positive even order, $G[R_D]$ is $2$-tough,
every independent set $I$ of $G[D]$ satisfies
$|N_G(I)\cap R_D|\ge4|I|$, and
\begin{equation}\label{eq:first-hall}
 |N_G(X)\cap D\cap W'|\ge \Lambda|X|\qquad(X\subseteq R_D).
\end{equation}
If $i\ge2$, then $G[D]$ has an $f$-factor $F_D$ in which every
vertex has at least $\beta f$ neighbors in $W'$. Moreover,
\begin{equation}\label{eq:universalsparse}
 e(F')\le\gamma f|V(F')|
\end{equation}
for every subgraph $F'$ of $G[D]$ with $\Delta(F')\le f$ and
$|V(F')|\le m_i^{14}$. In $F_D$ every vertex
has between $\beta_R f$ and $f/k$ neighbors in $R_D$ and between
$0.05591f$ and $0.05631f$ neighbors in $Z$.
For every $S\subseteq R_D$ we have
$c_{100s_i}(G[R_D]-S)\le100s_i+10^{-5}|S|$. Every independent
set $I$ of $G[R_D]$ satisfies $|N_{G[R_D]}(I)|\ge 40f|I|$.
\item In each module $D$ the set $V=D\setminus R$ is nonempty.
We call $V$ the \defn{core} of $D$. Suppose that the level of $D$ is
at least two. Then in $F_D[V]$ every vertex has at least
$\beta f$ neighbors in each of $A,W,A_f,B_f$, at most $f/20$
neighbors in $B_f$ and at least $f/10$ neighbors in $C_f$.
Also every independent set $I$ of $G[V]$ satisfies
\[
 |N_G(I)\cap A\cap V|\ge t|I|\qquad\text{and}\qquad
 |N_G(I)\cap A_f\cap V|\ge t|I|.
\]
\item The graph $G[S_0]$ contains $15$ disjoint subcubic trees
$T'_1,\ldots,T'_{15}$. For every $j\in[15]$ there is a set
$U_j$ of vertices of degree at most two in $T'_j$ such that
$|N_{F_0}(v,U_j)|\ge1.8\cdot10^{-6}f_0$ for every $v\in V(G)$.
\item Let $S_0^*=S_0\setminus\bigcup_{j=1}^{15}V(T'_j)$. Then
$z_1,z_2\in S_0^*$. For every $Y$ with
$L_0\cup S_0^*\subseteq Y\subseteq V(G)$, the graph $G[Y]$ contains
disjoint nontrivial paths whose internal vertices are exactly the
vertices of $Y$ that lie in no core. One of these paths contains $e$.
Every end of these paths lies in $L_0$ and in a core, and every module
contains an even number of these ends.
\end{enumerate}
\end{theorem}

Within each module we shall cover the vertices of its core by paths.
Part~\textup{(5)} gives paths covering the vertices outside the cores. We need
it for every $Y$ as stated there, since we do not yet know which
vertices the switches and the paths leading to them will use. Keeping
$z_1,z_2$ outside the modules and off the trees in~\textup{(4)} allows
us to include $e$ in one of the paths in~\textup{(5)}. For $i\ge2$ we
have $m_i^{14}=h_{i-1}$, so the sparsity in~\textup{(2)} holds on
sets as large as the patches of the preceding level. At level one only
the bound $h_1$ on the order of a patch is used.

\noindent\phantomsection\label{subsec:assembly}\emph{Proof of Theorem~\ref{thm:main}.}
Let $G$ be a $t_0$-tough graph on at least three vertices, where
$t_0=10^{29}$. Let $z_1$ and $z_2$ be any two distinct vertices of $G$.
If $z_1$ and $z_2$ are nonadjacent, we add the edge $z_1z_2$ and
still call the resulting graph $G$. Since adding an edge cannot
increase the number of components left by deleting any set of
vertices, $G$ is still $t_0$-tough. It suffices to find a Hamilton
cycle of $G$ through $e=z_1z_2$.

If $G$ is complete, take the vertices in any cyclic order in which
$z_1$ and $z_2$ are consecutive. Thus suppose that $G$ is noncomplete.
Deleting all vertices except two nonadjacent ones leaves two components,
so $|V(G)|-2\ge2t_0$.
Apply Theorem~\ref{thm:modules} to $G$ and $e$ and use its notation.
By~\textup{(5)}, both ends of $e$ lie in $S_0^*$. We shall apply
\textup{(5)} in Step~3, once we know which vertices still need to be
covered.

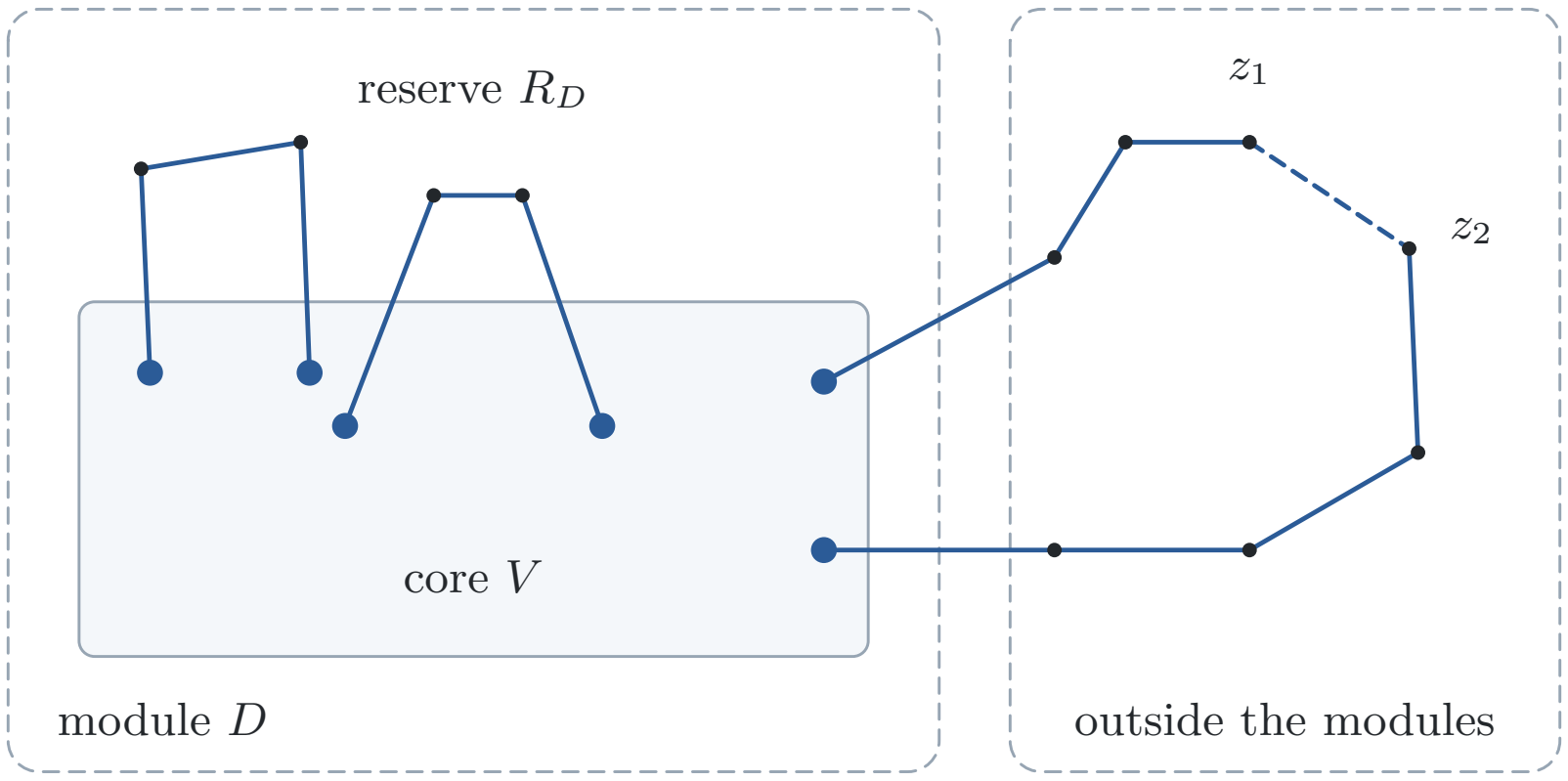
\begin{figure}[!htb]
\centering
\begin{tikzpicture}[of diagram,x=0.3mm,y=-0.3mm]
  \draw[of module] (20,30) rectangle (230,202);
  \draw[of module] (246,30) rectangle (370,202);
  \draw[of region] (36,96) rectangle (214,176);
  \node[of label] at (125,158) {core $V$};
  \node[of label] at (125,48) {reserve $R_D$};
  \node[of label,anchor=west] at (30,190) {module $D$};
  \node[of label] at (308,190) {outside the modules};
  \draw[of cover] (96,124)--(116,72)--(136,72)--(154,124);
  \draw[of cover] (52,112)--(50,66)--(86,60)--(88,112);
  \draw[of cover] (204,114)--(256,86)--(272,60)--(300,60);
  \draw[of dashcover] (300,60)--(336,84);
  \draw[of cover] (336,84)--(338,130)--(300,152)--(256,152)--(204,152);
  \foreach \p in {(116,72),(136,72),(50,66),(86,60),(256,86),(272,60),
                  (300,60),(336,84),(338,130),(300,152),(256,152)}
    \node[of small] at \p {};
  \foreach \p in {(96,124),(154,124),(52,112),(88,112),(204,114),(204,152)}
    \node[of end] at \p {};
  \node[of label] at (300,44) {$z_1$};
  \node[of label,anchor=west] at (344,80) {$z_2$};
\end{tikzpicture}
\caption{Part~\textup{(5)} of Theorem~\ref{thm:modules} for one module $D$
(left dashed box). The blue paths cover the vertices outside the cores.
In this example their ends (large dots) all lie in $V$. In general $D$ contains
an even number of them. One path contains the prescribed edge
$e=z_1z_2$ (dashed), whose ends lie in $S_0^*$, outside all modules.}
\label{fig:prepared}
\end{figure}

Figure~\ref{fig:prepared} illustrates part~\textup{(5)} for one module.

\begin{table}[!htb]
\centering
\begin{tabular}{@{}ll@{}}
\toprule
Sets & Use\\
\midrule
$A,W$ & strands and their trees above level one (Theorem~\ref{thm:strands})\\
$R,Z,W'$ & additional roots and their trees (Theorem~\ref{thm:collector})\\
$S_1,S_2$ & switches and the paths from the roots to them (Theorem~\ref{thm:supply})\\
$S_0$ & paths joining the switches (Theorem~\ref{thm:exittrees}) and paths
 for parity in \textup{(5)}\\
$A_f,B_f,C_f$ & final cover above level one, with ends in $C_f$ (Theorem~\ref{thm:spaced})\\
$L_0$ & ends and some internal vertices of the paths in \textup{(5)}\\
\bottomrule
\end{tabular}
\caption{The disjoint sets of Theorem~\ref{thm:modules} and their uses.}
\label{tab:sets}
\end{table}

\Needspace{12\baselineskip}
\subsection{Step 1. Choosing the roots and constructing their trees}\label{subsec:state-strands}

In each module we choose the roots and grow disjoint trees from them.
In Step~2 we shall use just one path from each root to a leaf of its tree.

Let $D$ be a module of level $i$. First suppose $i=1$. Set
$Q_D=R_D$. By~\eqref{eq:first-hall} and Hall's theorem we
can give every vertex of $Q_D$ a star in $G[D]$
with $\Lambda$ leaves in $W'$, all these stars being disjoint.
The centers of these stars are the only roots in $D$.

Above level one we choose two kinds of roots. We set aside disjoint
paths in each core and take their ends as roots. We also choose a set
of additional roots in the module. We first explain how we can delete
an edge of a path set aside and still extend paths to both its
original ends.

\smallskip\noindent\emph{Strands.}
Let $V$ be a core above level one. Choose $U\subseteq V$ and a
spanning linear forest $L$ of $G[U]$ with no isolated vertices.
We call the components of $L$ the \defn{strands}.
For the family $\mathcal S$ of strands we have
\[
 U=\mathop{\dot\bigcup}_{P\in\mathcal S}V(P),\qquad
 E(L)=\mathop{\dot\bigcup}_{P\in\mathcal S}E(P),\qquad
 e(P)\ge1\quad(P\in\mathcal S).
\]
For each $u$ with $d_L(u)=1$ we shall find a tree
$T_u$ rooted at $u$ with $V(T_u)\cap U=\{u\}$. One path of $T_u$ from
$u$ to a leaf will be extended to a switch. A strand always means an original component
of $L$.

\smallskip\noindent\emph{Keeping track of the ends.}
Deleting an edge of a strand and moving the resulting ends by rotations
changes the paths, so we label the end incidences and record the
position of each label.
At a vertex $u$ of a linear forest $\mathcal F$ we distinguish
$2-d_{\mathcal F}(u)$ \defn{end incidences}. Give each incidence a
distinct label, called its \defn{name}. If $\mathcal N$ is the set
of names, their \defn{positions} are given by a map
$\operatorname{pos}\colon\mathcal N\to V(\mathcal F)$ satisfying
\[
 |\{\eta\in\mathcal N:\operatorname{pos}(\eta)=u\}|
       =2-d_{\mathcal F}(u)\qquad(u\in V(\mathcal F)).
\]
Each path carries exactly two names. They have the same position
precisely when the path is trivial.

\smallskip\noindent\emph{Moving one end.}
We extend P\'osa's rotation~\cite[p.~360]{Posa} to a linear forest.
Let $\mathcal F$ be a linear forest in $G$, let
$\operatorname{pos}(\eta)=v$, and
choose $u\in N_G(v)$ and $uw\in E(\mathcal F)$.
A \defn{rotation} of $\eta$ with \defn{pivot} $u$ replaces
$\mathcal F$ and the position of $\eta$ by
\[
 \mathcal F'=\mathcal F-uw+vu,\qquad
 \operatorname{pos}'(\eta)=w.
\]
We require $vu\notin E(\mathcal F-uw)$ and $\mathcal F'$ to be a
linear forest. Every other name keeps its position. Indeed, the
degree of $u$ is unchanged, and for $v\ne w$ the degree of $v$
increases by one and that of $w$ decreases by one. We allow $w=v$,
in which case nothing changes. If $u$ lies on the path of $v$ and
$w\ne v$, then $uw$ must be the edge at $u$ toward $v$ to avoid
creating a cycle. This is the usual P\'osa rotation. We also
allow $u$ to lie on a different path.

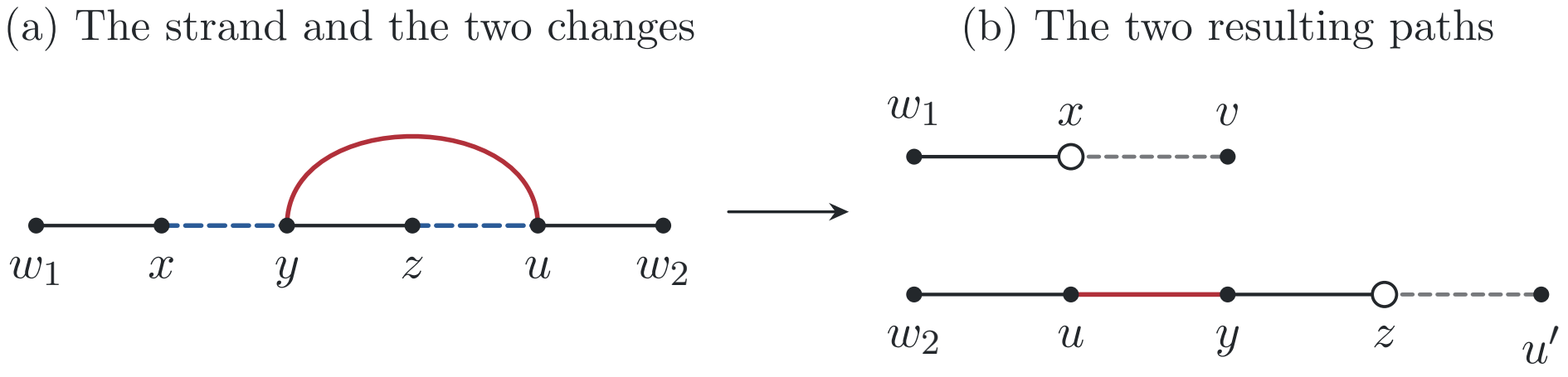
\begin{figure}[!htbp]
\centering
\begin{tikzpicture}[of diagram]
  \node[of panel] at (2.5,1.57) {(a) The strand and the two changes};
  \node[of panel] at (9.5,1.57) {(b) The two resulting paths};
  \draw[of edge] (0,0)--(1,0) (2,0)--(3,0) (4,0)--(5,0);
  \draw[of blue,line width=1.05pt] (1,0)--(2,0) (3,0)--(4,0);
  \draw[of red,line width=1.05pt] (2,0) .. controls (2,.95) and (4,.95) .. (4,0);
  \foreach \i/\lab in {0/w_1,1/x,2/y,3/z,4/u,5/w_2}{
    \node[of math,below] at (\i,-.20) {$\lab$};
    \node[of vertex] at (\i,0) {};}
  \draw[of arrow] (5.52,.11)--(6.48,.11);
  \draw[of edge] (7,.55)--(8.25,.55)
    (7,-.55)--(8.25,-.55) (9.5,-.55)--(10.75,-.55);
  \draw[of red,line width=1.05pt] (8.25,-.55)--(9.5,-.55);
  \draw[of more,line width=.9pt] (8.25,.55)--(9.5,.55) (10.75,-.55)--(12,-.55);
  \foreach \i/\lab in {7/w_1,8.25/x,9.5/v}{
    \node[of math,above] at (\i,.75) {$\lab$};
    \node[of vertex] at (\i,.55) {};}
  \foreach \i/\lab in {7/w_2,8.25/u,9.5/y,10.75/z,12/u'}{
    \node[of math,below] at (\i,-.75) {$\lab$};
    \node[of vertex] at (\i,-.55) {};}
  \node[of open] at (8.25,.55) {};
  \node[of open] at (10.75,-.55) {};
\end{tikzpicture}
\caption{An activation on $w_1xyzuw_2$. Delete $xy$, then replace $uz$
by $yu$. We delete the dashed blue edges, add the solid red edge and
keep the black edges. The new ends of $w_1x$ and $w_2uyz$ are $x$ and $z$
(open circles). We add $vx$ and $zu'$ (dashed gray) later.}\label{fig:activation}
\end{figure}

\smallskip\noindent\emph{Creating two new ends.}
An end $v$ of the final cover will be joined to a strand at a specified
neighbor $x=x(v)$. To free an incidence at $x$ we delete a strand edge
at $x$. This creates a second new end, which we move by rotations. If its
final position is $z$, we use $vx$ at $x$ and a matching edge at $z$
(Figure~\ref{fig:activation}).

The names on $L$ are the \defn{old names}. For $x\in U$, an
\defn{activation at $x$} starts by deleting an edge $xy\in E(L)$.
In $L-xy$ we give the two additional end incidences \defn{new names}
$\eta$ and $\eta'$ at $x$ and $y$, respectively. For instance,
if $d_L(x)=1$, the isolated vertex $x$ now carries both its old
name and $\eta$. We then perform
a sequence of rotations of $\eta'$ alone in $G[U]$. Thus if
$\mathcal F_0=L-xy$ and $\mathcal F_i$ is the forest after $i$
rotations, then
\[
 \operatorname{pos}_i(\eta)=x,\qquad
 \operatorname{pos}_i(\eta')=y_i,\qquad y_0=y.
\]
The activations we construct keep $x$ and $y_i$ on different paths
of $\mathcal F_i$. Thus each new name lies on a path whose other
name is old. We call the components of the forest on $U$ after the
chosen activations the \defn{strand paths}. A strand path can be
trivial or contain vertices of several original strands.

A strand $P\in\mathcal S$ is \defn{touched} if
$V(P)$ contains an end of some edge deleted or added during the
activation, even if the change is later undone.

\Needspace{17\baselineskip}
\begin{theorem}[Strands]\label{thm:strands}
Use~\eqref{eq:parameters} and~\eqref{eq:scales}.
Let $G$ be a graph, let $V\subseteq V(G)$, and let $F_V$ be a
spanning subgraph of $G[V]$ with $\Delta(F_V)\le f$ and
$e(F_V[X])\le\gamma f|X|$ for every $X\subseteq V$ with
$|X|\le m^{14}$. Let $A,W\subseteq V$ be disjoint sets such that $|N_{F_V}(v,A)|\ge\beta f$
and $|N_{F_V}(v,W)|\ge\beta f$ for every $v\in V$,
and every independent set $I$ of $G[V]$ satisfies $|N_G(I)\cap A|\ge t|I|$.
Let $C_f\subseteq V\setminus(A\cup W)$. Then the following hold.
\begin{enumerate}
\item There are a set $U$ with $A\subseteq U\subseteq A\cup W$ and a
spanning linear forest $L$ of $G[U]$ such that each component $P$ of
$L$ is a strand with $1\le e(P)\le s$.
For each $u\in U$ with $d_L(u)=1$, there is a tree $T_u\subseteq F_V$
rooted at $u$ with at least $s^{0.0014}$ leaves and
$V(T_u)\setminus\{u\}\subseteq W\setminus U$. These trees are disjoint.
\item We can choose $x(v)\in N_{F_V}(v,A)$ for every $v\in C_f$ so that
every vertex of $A$ equals $x(v)$ for at most $26t$ vertices $v\in C_f$.
For every $x\in A$ there are a set $Y(x)\subseteq U\setminus\{x\}$ with
$|Y(x)|\ge s^{1.55}$ and, for each $z\in Y(x)$,
an activation at $x$ with new names at $x$ and $z$.
\item Each activation in \textup{(2)} touches at most $4j+2$ strands, where
$j=\lceil2\log_t s\rceil$.
For every $u\in U$, there are at most $s^{5/2}$ vertices $x$ for
which some activation at $x$ given in \textup{(2)} changes an edge
incident with $u$.
In particular, $u\in Y(x)$ for at most $s^{5/2}$ vertices $x$.
\end{enumerate}
Moreover, any family of the activations in \textup{(2)} with pairwise
disjoint sets of touched strands can be performed simultaneously. The result is a spanning linear forest of
$G[U]$ in which all old names keep their positions and each activation
creates exactly two new names. The positions of all new names are distinct.
Every new name lies on a path whose other name is old, possibly at the same
position, and the remaining old names are paired along the remaining paths.
\end{theorem}

\smallskip\noindent\emph{Trees at the ends of strands.} Suppose that $i\ge2$ and let $V$ be the core of $D$. Apply
Theorem~\ref{thm:strands} with $s_i$ and $m_i$ in place of $s$ and $m$ to $G[V]$, with $F_D[V]$
in place of $F_V$, with the sets $A\cap V$ and $W\cap V$, and with
$C_f\cap V$ in place of $C_f$. The degree and independent-set hypotheses hold by
Theorem~\ref{thm:modules}(3). The sparsity hypothesis holds by
\eqref{eq:universalsparse} applied to the subgraphs $F_D[X]$ with $X\subseteq V$, since $F_D$ has
maximum degree at most $f$. This gives the strands of $V$, the trees at
their ends, the vertices $x(v)$ and the sets $Y(x)$ with their
activations. Denote the set of vertices on the strands
of $V$ by $U_V$.

\smallskip\noindent\phantomsection\label{subsec:state-collector}\emph{The additional roots.}
The \defn{contacts} in $D$ are the vertices in
$C_D=C_f\cap V$. Only some contacts will be ends of
the final cover. For each such end $v$ we need the edge $vx(v)$ and
an edge from some $z(v)\in Y(x(v))$ to a vertex of a fixed set $Q$.
We must choose $Q$ before we know which contacts will be ends.

The set $Q$ of additional roots will lie in $(R\cup Z)\cap D$, and each
vertex of $Q$ will have its own path to a switch. We describe the
choice of $Q$ in Section~\ref{sec:collector}.

\begin{theorem}[Matching the new ends]\label{thm:collector}
Use~\eqref{eq:parameters} and~\eqref{eq:scales}.
Let $G$ be a graph, let $\emptyset\ne D\subseteq V(G)$, and let $F_D$ be an $f$-factor of
$G[D]$. Let $R,W',Z,C_f\subseteq D$ be disjoint sets.
Let $V=D\setminus R$ and let $A,W$ be disjoint subsets of
$V\setminus(W'\cup Z\cup C_f)$. Suppose we are given strands, trees,
neighbors $x(v)$, sets $Y(x)$ and activations satisfying the conclusions of
Theorem~\ref{thm:strands} for the set $V$, the subgraph $F_D[V]$ in place
of $F_V$ and the sets $A,W,C_f$, including the
assertion on simultaneous activations.
Suppose further that the following hold.
\begin{enumerate}[label=\textup{(\alph*)}]
\item In $F_D$ every vertex has at least $\beta f$ neighbors in $W'$,
between $\beta_R f$ and $f/k$ neighbors in $R$, and between
$0.05591f$ and $0.05631f$ neighbors in $Z$.
\item $e(F')\le\gamma f|V(F')|$ for every subgraph $F'$ of $G[D]$ with
$\Delta(F')\le f$ and $|V(F')|\le s^{100}$.
\item For every $S\subseteq R$ we have
$c_{100s}(G[R]-S)\le100s+10^{-5}|S|$. Every independent set $I$
of $G[R]$ satisfies $|N_{G[R]}(I)|\ge 40f|I|$.
\end{enumerate}
Then the following hold.
\begin{enumerate}
\item There are a nonempty set $Q\subseteq R\cup Z$ of even size and disjoint trees
in $G[D]$, one rooted at each vertex of $Q$, each with at least
$s^{0.0014}$ leaves and with all its vertices other than the root in $W'$.
\item There is a symmetric relation $\sim$ on $C_f$, called the
\defn{conflict relation}, such that $v\sim v$ and
$|\{w\in C_f:w\sim v\}|\le s^4$ for every $v\in C_f$.
Let $X\subseteq C_f$ have even order and satisfy $v\not\sim w$
for distinct $v,w\in X$. Then we can choose $z(v)\in Y(x(v))$
for every $v\in X$ and perform the corresponding activations
simultaneously. The $2|X|$ positions $x(v),z(v)$ are all distinct,
and the other name on the path of each new name is old.
Moreover, $G[Q\cup\{z(v):v\in X\}]$ has a perfect matching $M$
such that for each $v\in X$ there is a vertex $u\in Q$ with
$z(v)u\in M$.
\end{enumerate}
\end{theorem}

Next apply Theorem~\ref{thm:collector}, with $s_i$ and $m_i$ in place of $s$ and $m$, to $D$ and $F_D$, with $R_D$,
$W'\cap D$, $Z\cap D$ and $C_D$ in place of $R$, $W'$, $Z$ and $C_f$, and
with $A\cap V,W\cap V$ and the outputs just obtained. The sets $A$, $W$ and $C_f$ are disjoint
from $R\cup W'\cup Z$. Hypotheses (a) and (c) hold by
Theorem~\ref{thm:modules}(2). Hypothesis (b) holds by
\eqref{eq:universalsparse}, since $s_i^{100}=m_i^{1/4}\le m_i^{14}$. This gives
a set $Q_D$ of even size with its trees and a conflict relation on
$C_D$. No strand has been changed yet. We use the relation in Step~3 to choose
the ends of the cover. Only in Step~4, when we know these ends, do we
use the matching in Theorem~\ref{thm:collector}\textup{(2)}.

\smallskip\noindent\emph{All roots and their trees.}
The \defn{roots} are the ends of the strands in all cores and the
vertices of the sets $Q_D$ in all modules $D$. The trees at the roots are disjoint. Indeed,
the trees at the ends of
the strands in a core $V$ have all their nonroot vertices in
$(W\cap V)\setminus U_V$, and different cores are disjoint. Each tree at a
vertex of $Q_D$ has all its nonroot vertices in $W'\cap D$, and $W'$ is
disjoint from $W$. Moreover, the ends of the strands lie in $A\cup W$ and
$Q_D\subseteq R\cup Z$, so no root is a nonroot vertex of another tree.
All these trees lie in $A\cup W\cup R\cup Z\cup W'$ and therefore avoid
$S_0\cup S_1\cup S_2$. The vertices of each tree lie in one module and hence
have the same level $i\le i_0$. Each tree has at least $\Lambda$ leaves
at level one. For $i\ge2$ the number of leaves is at least
$s_i^{0.0014}\ge 10^{120\cdot100^{i-2}}$.
All leaves at level one lie in $W'$.

The number of roots is even, since each strand has two distinct ends
and every $Q_D$ has even order. There is at least one module. At
level one each $Q_D$ is nonempty. At every higher level each module
has a nonempty core, which meets $A$ by Theorem~\ref{thm:modules}(3), and
hence contains a strand. Thus the number
of roots is positive.

\subsection{Step 2. Constructing and connecting the switches}\label{subsec:state-switches}

We shall join each root to one terminal of its own switch by a path.
We then pair the other three terminals of every switch by paths
that together connect all the switches.

\smallskip\noindent\emph{The two states.}
A \defn{switch} in $G$ is a quadruple $(\Sigma,X(\Sigma),F_1,F_2)$, where
$\Sigma$ is a subgraph of $G$ and $X(\Sigma)=\{x_1,x_2,x_3,x_4\}$ is a set of
four distinct vertices of $\Sigma$ called \defn{terminals}. For $h\in\{1,2\}$,
the \defn{state} $F_h=P_h\cup P'_h$ consists of two
disjoint nontrivial paths in $\Sigma$ such that
\[
 V(P_h)\mathbin{\dot\cup} V(P'_h)=V(\Sigma),\qquad
 \partial P_h\mathbin{\dot\cup}\partial P'_h=X(\Sigma).
\]
The two pairings $M_h=\{\partial P_h,\partial P'_h\}$ must satisfy
$M_1\ne M_2$. We may therefore number the terminals so that
\[
 M_1=\big\{\{x_1,x_2\},\{x_3,x_4\}\big\},\qquad
 M_2=\big\{\{x_1,x_4\},\{x_2,x_3\}\big\}.
\]
Thus $M_h$ records only the ends of the paths in $F_h$. The ends of
a path need not be adjacent, and $F_1,F_2$ may share edges.
We refer to the switch as $\Sigma$.
For example, if $\Sigma=x_1x_2x_3x_4x_1$ is a $4$-cycle, we can take
$E(F_1)=\{x_1x_2,x_3x_4\}$ and $E(F_2)=\{x_1x_4,x_2x_3\}$
(Figure~\ref{fig:switch}).

\smallskip\noindent\emph{The tree on the switches.}
Let $\Sigma_1,\ldots,\Sigma_r$ be disjoint switches in $G$, where $r\ge1$.
Write $X=\bigcup_{i=1}^r X(\Sigma_i)$ and
$B=\bigcup_{i=1}^r V(\Sigma_i)$. Consider a family $\mathcal P$ of
disjoint nontrivial paths in $G$ such that $\partial P\subseteq X$
and $P^\circ\cap B=\emptyset$ for every $P\in\mathcal P$.
Define a multigraph $J(\mathcal P)$ on $[r]$ as follows. For distinct
$i,j\in[r]$ and each path $P\in\mathcal P$ with one end in $X(\Sigma_i)$
and the other in $X(\Sigma_j)$, add an edge $e_P$ between $i$ and $j$.
Thus the edges of $J(\mathcal P)$ between $i$ and $j$ are
\[
 \{e_P:P\in\mathcal P,\ |\partial P\cap X(\Sigma_i)|=|\partial P\cap X(\Sigma_j)|=1\}.
\]
Different paths between the same two switches give parallel
edges. A path
with both ends in the same switch gives no edge.

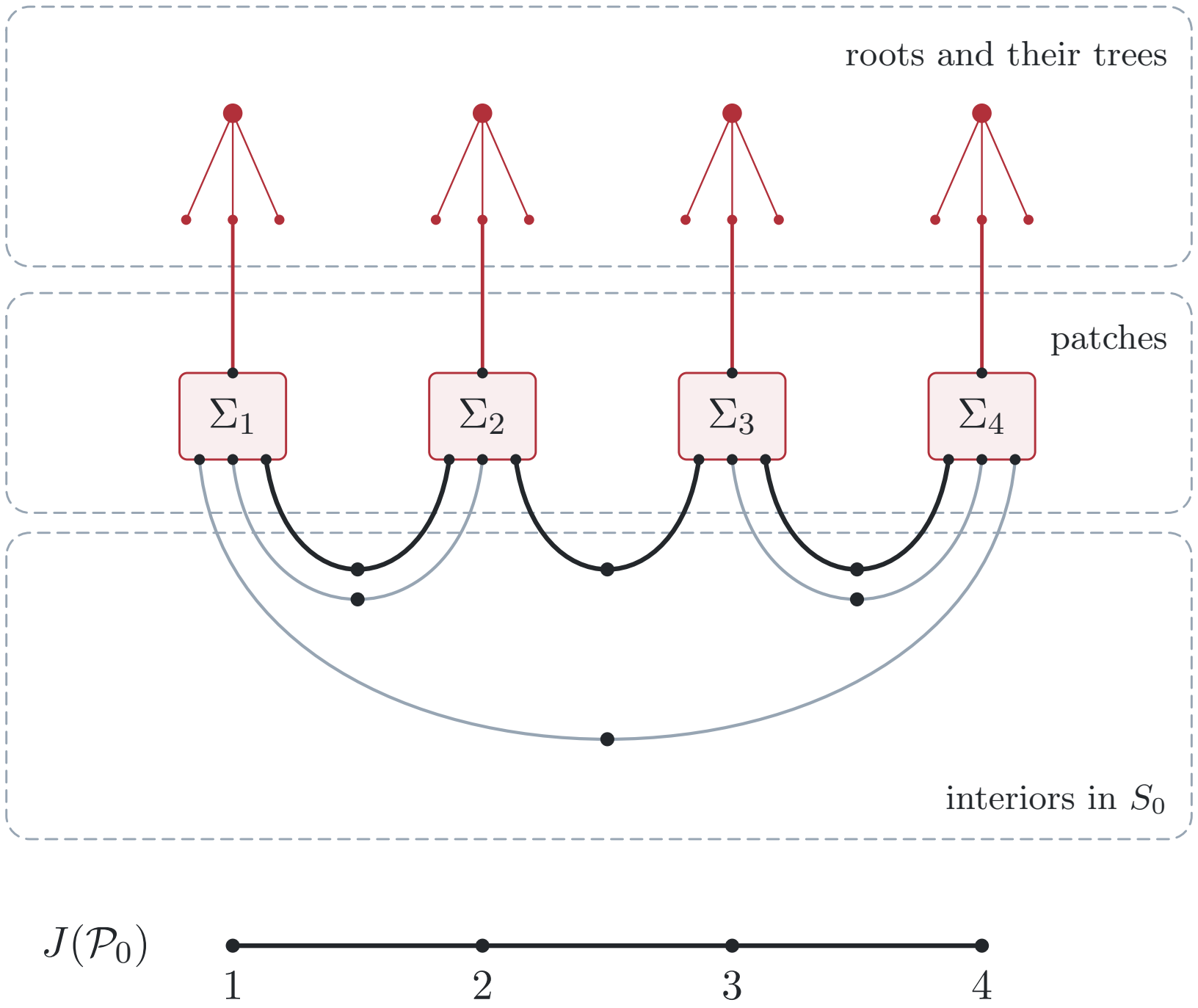
\begin{figure}[!htbp]
\centering
\begin{tikzpicture}[of diagram,x=0.3mm,y=-0.3mm]
  \draw[of module] (12,14) rectangle (368,92);
  \draw[of module] (12,100) rectangle (368,166);
  \draw[of module] (12,172) rectangle (368,264);
  \node[of label,anchor=east] at (362,28) {roots and their trees};
  \node[of label,anchor=east] at (362,114) {patches};
  \node[of label,anchor=east] at (362,252) {interiors in $S_0$};
  \draw[of exitpath] (70,150) .. controls (80,262) and (305,262) .. (315,150);
  \draw[of exitpath] (80,150) .. controls (86,206) and (149,206) .. (155,150);
  \draw[of exitpath] (230,150) .. controls (236,206) and (299,206) .. (305,150);
  \draw[of joinpath] (90,150) .. controls (96,194) and (139,194) .. (145,150);
  \draw[of joinpath] (165,150) .. controls (171,194) and (214,194) .. (220,150);
  \draw[of joinpath] (240,150) .. controls (246,194) and (289,194) .. (295,150);
  \foreach \c/\i in {80/1,155/2,230/3,305/4}{
    \foreach \dx in {-14,0,14}{
      \draw[of treeedge] (\c,46)--(\c+\dx,78);
      \node[of leaf] at (\c+\dx,78) {};}
    \draw[of access] (\c,78)--(\c,124);
    \draw[of switchbox] (\c-16,124) rectangle (\c+16,150);
    \node[of math] at (\c,137) {$\Sigma_{\i}$};
    \node[of root] at (\c,46) {};
    \foreach \dx/\dy in {0/124,-10/150,0/150,10/150}
      \node[of small] at (\c+\dx,\dy) {};}
  \foreach \x in {117.5,192.5,267.5} \node[of vertex] at (\x,183) {};
  \foreach \x/\y in {117.5/192,267.5/192,192.5/234} \node[of vertex] at (\x,\y) {};
  \node[of math,anchor=east] at (57,296) {$J(\mathcal P_0)$};
  \draw[of joinpath] (80,296)--(155,296)--(230,296)--(305,296);
  \foreach \c/\i in {80/1,155/2,230/3,305/4}{
    \node[of vertex] at (\c,296) {};
    \node[of math,below] at (\c,302) {$\i$};}
\end{tikzpicture}
\caption{Four switches $\Sigma_1,\ldots,\Sigma_4$. Each red access uses one branch
of a rooted tree and ends at the top terminal of its switch. The
six paths in $\mathcal P$ pair the twelve exits. The three black
paths form $\mathcal P_0$ and give the tree with edges $12,23,34$
shown below. The gray paths give a second copy of each of $12,34$
and the edge $14$ in $J(\mathcal P)$. All six paths are used. The dot on
each path marks an internal vertex in $S_0$.}\label{fig:exits}
\end{figure}

A subfamily $\mathcal P_0\subseteq\mathcal P$ with $|\mathcal P_0|=r-1$
such that $J(\mathcal P_0)$ is a tree on $[r]$ exists if and only if
$J(\mathcal P)$ is connected. Indeed, if $J(\mathcal P)$ is connected,
take one path for each edge of a spanning tree of $J(\mathcal P)$.
Conversely, $J(\mathcal P_0)$ is a spanning subgraph of $J(\mathcal P)$. For example, in Figure~\ref{fig:exits} the tree
has edges $12,23,34$. The paths giving $12$ and $23$ end at
different terminals of $\Sigma_2$ and are disjoint in $G$.

\smallskip\noindent\emph{Reaching a switch.}
An \defn{access} from $v\in V(G)$ to a switch $\Sigma$ is a path $P$ in
$G$ from $v$ to a terminal $a\in X(\Sigma)$ with
$V(P)\cap V(\Sigma)=\{a\}$. If $v=a$, then $P$ is trivial.
The three vertices of $X(\Sigma)\setminus\{a\}$ are the \defn{exits}
of $\Sigma$ relative to this access.

We need one switch for each tree rooted at an original strand end
or at a vertex of some $Q_D$. For a tree $T$ with root $u$, the access
starts with the path in $T$ from $u$ to a leaf $w$ and
continues from $w$ to the switch. Only the edges on the chosen path in $T$ belong
to this access.

\begin{theorem}[Switches]\label{thm:supply}
Use the graph, factor, levels, patches, lists, sets and trees
$T'_j$ of Theorem~\ref{thm:modules}. Let $\mathcal T$ be a family
of disjoint rooted trees in $G$ avoiding $S_0\cup S_1\cup S_2$ such
that all vertices of each tree have the same level $i\le i_0$, called
the level of the tree. Suppose that each tree of level one has at least $\Lambda$
leaves and each tree of level $i\ge2$ has at least
$10^{120\cdot100^{i-2}}$ leaves.
Then for each $T\in\mathcal T$ there are a switch $\Sigma_T$ in $G[S_1]$
and an access $P_T$ from the root of $T$ to $\Sigma_T$ that consists of
the path in $T$ from its root to a leaf $w$ followed by a path from $w$
whose other vertices lie in $S_1\cup S_2$.
The subgraphs $P_T\cup \Sigma_T$, $T\in\mathcal T$, are pairwise disjoint.
Moreover, for each exit $x$ and each $j\in[15]$ there is an edge
$xu_j(x)\in E(F_0)$ with $u_j(x)\in U_j$ such that the trees $T_j$
obtained from $T'_j$ by adding these edges, $j\in[15]$, are subcubic,
contain every exit as a leaf, and pairwise meet exactly in the set of
exits.
\end{theorem}

Apply Theorem~\ref{thm:supply} to the family of the trees at the roots.

Number the roots $u_1,\ldots,u_r$. For each $i\in[r]$ we obtain
a switch $\Sigma_i$ and an access from $u_i$ to a terminal $a_i$ of $\Sigma_i$.
The switches together with their accesses are disjoint.
Adding the edges $xu_j(x)$ to $T'_1,\ldots,T'_{15}$ gives the trees
$T_1,\ldots,T_{15}$.

We now use these trees to pair the exits.
We need the paths realizing the pairs to give a connected multigraph
on the switches.

\begin{theorem}[Paths between exits]\label{thm:exittrees}
Let $\Sigma_1,\ldots,\Sigma_r$ be disjoint switches in $G$, where $r$ is
positive and even. For each $i\in[r]$ designate three terminals
of $\Sigma_i$ as exits, and let $X'$ be the set of all $3r$ exits.
Let $S_0\subseteq V(G)\setminus\bigcup_{i=1}^r V(\Sigma_i)$. Suppose
that $T_1,\ldots,T_{15}$ are subcubic trees in $G$, each containing
every vertex of $X'$ as a leaf, and that the sets
$V(T_j)\setminus X'$, $j\in[15]$, are pairwise disjoint subsets of
$S_0$. Then there is a family $\mathcal P$ of disjoint nontrivial
paths in $\bigcup_{j=1}^{15}T_j$, called \defn{exit paths}, such that
\[
 \mathop{\dot\bigcup}_{P\in\mathcal P}\partial P=X',\qquad
 \emptyset\ne P^\circ\subseteq S_0\quad(P\in\mathcal P),
 \qquad J(\mathcal P)\text{ is connected}.
\]
\end{theorem}

The number $r$ of roots is positive and even by Step~1. The trees $T_1,\ldots,T_{15}$ are
subcubic, contain every exit as a leaf and meet only in the exits.
Apart from the exits, each $T_j$ consists of the vertices of $T'_j$,
which lie in $S_0$, and $S_0$ is disjoint from the switches in $G[S_1]$.
Hence Theorem~\ref{thm:exittrees} gives a family $\mathcal P$ of exit paths
with $J(\mathcal P)$ connected. These paths use exactly the terminals
in $\bigcup_{i=1}^r(X(\Sigma_i)\setminus\{a_i\})$.

The number $15$ of trees comes from the proof of
Theorem~\ref{thm:exittrees} in Subsection~\ref{subsec:pairing}. Three
trees are used in three rounds of pairing, one joins a cluster of fewer
than eight switches to another cluster, ten connect the clusters, and
one pairs the remaining exits. We use the same set $S_1$ for all
switches. An access from a tree of high level may end at a switch of a
much lower level.
For this reason we choose the accesses and switches of all levels
together. Figure~\ref{fig:exits} illustrates
Theorems~\ref{thm:supply} and~\ref{thm:exittrees}.

\subsection{Step 3. Covering the remaining vertices by paths}\label{subsec:state-spaced}

In this step we cover all vertices not used in Steps~1 and~2 by disjoint
paths, one of them containing $e$. Their ends will lie in the cores, where
Step~4 joins them to the roots.

Let $S$ be the set of vertices of $G$ that lie on no strand, in no set
$Q_D$, on no switch, on no access and on no exit path. The strands lie in
$A\cup W$ and the sets $Q_D$ lie in $R\cup Z$. The switches and accesses lie
in the trees at the roots and in $S_1\cup S_2$, and the exit paths lie in
$S_0$ on the trees $T'_1,\ldots,T'_{15}$, apart from the exits, which lie
on switches. Hence $S$ contains $A_f\cup B_f\cup C_f\cup L_0\cup S_0^*$,
where $S_0^*$ is as in Theorem~\ref{thm:modules}(5).
Theorem~\ref{thm:modules}(5) therefore gives disjoint nontrivial paths in
$G[S]$ whose internal vertices are exactly the vertices of $S$ in no core,
whose ends lie in $L_0$ and in cores, and which have an even number of ends
in each module. One of these paths contains $e$.

We extend these paths one module at a time. Initially
$\mathcal F$ consists of the paths just obtained. Throughout we keep
the following invariant. In each untreated
module the only vertices of the current linear forest $\mathcal F$
in its core are the original ends, each of degree one. In each treated
module all vertices of $S$ in its core are covered. Recall from
Subsection~\ref{subsec:state-strands} that an isolated vertex carries
two end incidences.

Let $D$ be the next module, of level $i$, and let $Y$ be the set of
vertices of $S$ in its core. If $i=1$, add the uncovered vertices
of $Y$ as isolated vertices. As long as two ends in $Y$ on different
paths are adjacent in $G$, join their paths by this edge. Each join
reduces the number of paths. At termination, any two ends in $Y$ on
different paths are nonadjacent. This remains true later, since
later steps preserve the ends in $Y$ and can only join their paths.

\smallskip\noindent\emph{Modules above level one.}
We now extend the paths in Theorem~\ref{thm:modules}(5) to cover the
remaining vertices in the core of a module. We want the ends in the
core to lie in $C_f$, at positions that are pairwise unrelated under the
conflict relation $\sim$ of Theorem~\ref{thm:collector}. To apply the
next theorem we shall replace each path ending in the core by an edge
or by an edge to a new vertex of degree one.

\begin{theorem}[Cover with unrelated ends]\label{thm:spaced}
Use~\eqref{eq:parameters} and~\eqref{eq:scales}.
Let $G$ be a graph, and let $A_f,B_f,C_f\subseteq V(G)$ be
pairwise disjoint. Suppose that the following hold.
\begin{enumerate}[label=\textup{(\alph*)}]
\item Every independent set $I$ of $G$ satisfies $|N_G(I)\cap A_f|\ge t|I|$.
\item $G$ has a spanning subgraph $F$ with $\Delta(F)\le f$ in which every
vertex has at least $\beta f$ neighbors in each of $A_f$ and $B_f$, at
most $f/20$ neighbors in $B_f$ and at least $f/10$ neighbors in $C_f$.
Furthermore,
\begin{equation}\label{eq:rot-sparse}
 e(F[Y])\le\gamma f|Y|\qquad\text{for every }Y\subseteq V(G)\text{ with }|Y|\le m^{14} .
\end{equation}
\end{enumerate}
Let $M$ be a set of disjoint pairs of vertices of
$V(G)\setminus(A_f\cup B_f\cup C_f)$, not necessarily adjacent in $G$, and
let $X$ be a set of vertices of $V(G)\setminus(A_f\cup B_f\cup C_f)$ lying
in no pair of $M$. Let $G^+$ be obtained from $G$ by adding the pairs of
$M$ as edges, where they are not already edges, and by joining each vertex
of $X$ to a new vertex of degree one, called a \defn{pendant vertex}. Let a
symmetric relation on $C_f$ be given in which every vertex is related to
itself and to at most $m^{0.01}$ vertices in total. Then $G^+$ has a
spanning linear forest containing the pairs of $M$ and the edges at the
pendant vertices. In this forest every end incidence other than those at
the pendant vertices has its position in $C_f$, and no two such end
incidences have related positions. In particular, the forest has no
trivial path.
\end{theorem}

Now suppose that $i\ge2$. For the core $V$ of
$D$ we have $Y=S\cap V$. We apply Theorem~\ref{thm:spaced}, with $s_i$ and $m_i$ in place of $s$ and $m$, to
$G[Y]$, with $F_D[Y]$ in place of $F$ and with $A_f\cap Y$, $B_f\cap Y$,
$C_f\cap Y$ in place of $A_f,B_f,C_f$. We verify the hypotheses.
\begin{itemize}
\item[(a)] An independent set $I$ in $G[Y]$ is independent in $G[V]$.
By Theorem~\ref{thm:modules}(3) it has at least $t|I|$ neighbors in
$A_f\cap V$. All these neighbors are in $Y$ since $A_f\subseteq S$.
\item[(b)] We have $\Delta(F_D[Y])\le f$. All neighbors of $v\in Y$ in $F_D[V]$ that lie in
$A_f\cup B_f\cup C_f$ are in $S$, so the degree bounds
in Theorem~\ref{thm:modules}(3) hold in $F_D[Y]$.
For $Y'\subseteq Y$ with $|Y'|\le m_i^{14}$,
\eqref{eq:universalsparse} applied to $F_D[Y']$ gives $e(F_D[Y'])\le\gamma f|Y'|$.
\end{itemize}
Since $C_f\subseteq S$, the set $C_f\cap Y$ equals $C_D$. We use the
conflict relation of Step~1 on $C_D$. Every contact conflicts with at
most $s_i^4=m_i^{0.01}$ contacts, itself included.

Let $M$ consist of the pairs of ends of the paths of $\mathcal F$ with
both ends in $Y$, and let $X$ be the set of ends in $Y$ of the paths of
$\mathcal F$ with exactly one end in $Y$. By the invariant,
the ends of $\mathcal F$ in $Y$ are distinct vertices of $L_0$, which is
disjoint from $A_f\cup B_f\cup C_f$, and each of them is an end of exactly
one path. Thus $M$ and $X$ satisfy the hypotheses of
Theorem~\ref{thm:spaced}, which gives a spanning linear forest of the
graph obtained from $G[Y]$ by adding the pairs of $M$ as edges and a
pendant vertex at each vertex of $X$.

Replace each edge given by a pair of $M$ by the path of $\mathcal F$ it represents, and
each edge to a pendant vertex by the path of $\mathcal F$ with that end,
deleting the pendant vertex. Keep the paths of $\mathcal F$ that avoid $Y$.
The restored paths have their interiors outside $Y$, these interiors are
disjoint, and the other end of a path represented by a pendant vertex lies
on no other restored path. Hence the result is again a linear forest in
$G[S]$, and we call it $\mathcal F$. All former edges of $\mathcal F$ have been restored. Each additional
edge has both ends in $V$. The ends of $\mathcal F$ in $V$
are now pairwise nonconflicting contacts in $C_f$, and the cores of the
other modules are unchanged, so the invariant is preserved.

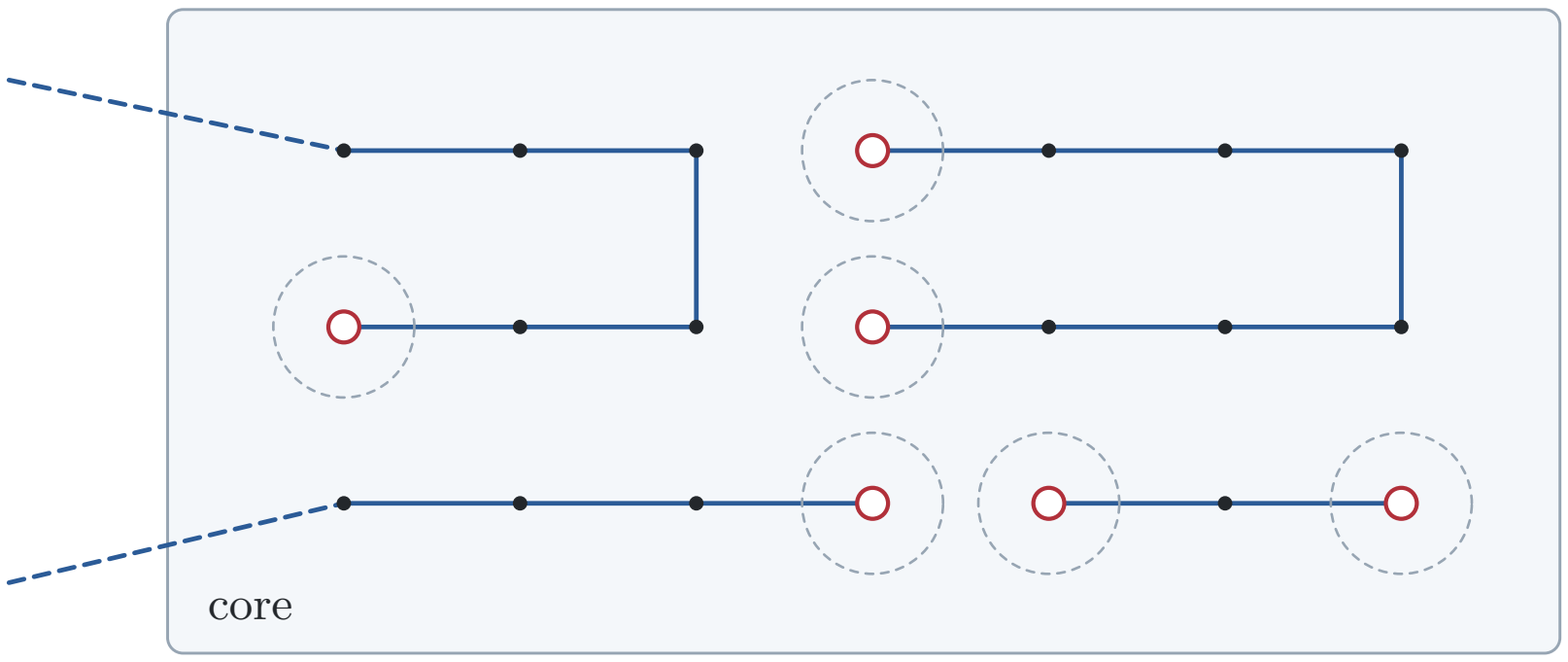
\begin{figure}[!htbp]
\centering
\begin{tikzpicture}[of diagram,x=0.3mm,y=-0.3mm]
  \draw[of region] (44,30) rectangle (360,176);
  \node[of label,anchor=west] at (52,166) {core};
  \draw[of dashcover] (8,46)--(84,62) (8,160)--(84,142);
  \draw[of cover] (84,62)--(124,62)--(164,62)--(164,102)--(124,102)--(84,102);
  \draw[of cover] (84,142)--(124,142)--(164,142)--(204,142);
  \draw[of cover] (204,62)--(244,62)--(284,62)--(324,62)--(324,102)
    --(284,102)--(244,102)--(204,102);
  \draw[of cover] (244,142)--(284,142)--(324,142);
  \foreach \p in {(84,62),(124,62),(164,62),(164,102),(124,102),(84,142),
                  (124,142),(164,142),(244,62),(284,62),(324,62),(324,102),
                  (284,102),(244,102),(284,142)}
    \node[of small] at \p {};
  \foreach \p in {(84,102),(204,62),(204,102),(204,142),(244,142),(324,142)}{
    \draw[draw=ofRegionBorder,line width=.5pt,dash pattern=on 1.5pt off 1.5pt]
      \p circle[radius=4.8mm];
    \node[of contact] at \p {};}
\end{tikzpicture}
\caption{Theorem~\ref{thm:spaced} in one core (shaded). The new paths
(blue) extend the prescribed paths (dashed) and cover the remaining
vertices of the core. The ends in this core lie in $C_f$ (open dots).
The dashed circles indicate that no two of these ends are related.}\label{fig:spaced}
\end{figure}

Figure~\ref{fig:spaced} illustrates Theorem~\ref{thm:spaced} in one core.

After all modules have been treated, $\mathcal F$ spans $G[S]$ and
still contains $e$. Indeed, at level one we only join paths,
and at higher levels we restore every path represented by a pair of
$M$ or by an edge to a pendant vertex.
For each module $D$, let $Y$ again be the set of vertices of $S$ in
the core of $D$, and let $Y_D$ be the set of end incidences in $Y$.
We need $|Y_D|$ to be even to apply the matching results in
Step~4. Before we treat $D$, the degree sum over $Y$ equals the number
of original ends there, which is even by Theorem~\ref{thm:modules}(5).
Each new edge in $D$ increases this sum by two, and later steps leave
it unchanged. Hence $|Y_D|=\sum_{v\in Y}(2-d_{\mathcal F}(v))$ is even.
An isolated vertex contributes two to this sum.

\subsection{Step 4. Pairing the roots and joining the cycles}\label{subsec:step4}

We now extend the paths of $\mathcal F$ to pair the roots.
At level one the next lemma lets us choose one of two neighbors
for each end and match the unused roots to one another.

\begin{lemma}\label{lem:choicesmatch}
Let $H$ be a $2$-tough graph of even order. Let $H'$ be obtained from
$H$ by adding an even number of pairwise nonadjacent new vertices, each
joined to two vertices of $H$, such that distinct new vertices have
disjoint neighborhoods. Then $H'$ has a perfect matching.
\end{lemma}

Consider first a module $D$ of level one. We give each end incidence
in $Y_D$ two neighbors of its position in $Q_D$, all these neighbors
being distinct. To verify Hall's condition, take any $X\subseteq Y_D$.
Choose one end incidence in $X$ from each path represented in $X$.
Their positions form an independent set $I$ of $G[D]$ by Step~3.
Since a path has only two end incidences, $|I|\ge|X|/2$. Thus
\[
 |N_G(I)\cap Q_D|\ge4|I|\ge2|X|
\]
by Theorem~\ref{thm:modules}(2). This proves the required condition,
including when both end incidences of a trivial path belong to $X$.

Add to $G[Q_D]$ one new vertex for each end incidence, adjacent to its
two assigned neighbors. Since $G[Q_D]$ is $2$-tough and both
$|Q_D|$ and $|Y_D|$ are even, Lemma~\ref{lem:choicesmatch} gives a
perfect matching. Replace
each matched edge at a new vertex by the edge joining the
corresponding position to the matched neighbor. Call the resulting
set of edges $M_D$. Each end incidence in $Y_D$ is now joined by an edge
of $M_D$ to a distinct root in $Q_D$, and the remaining vertices of $Q_D$
are matched in pairs by $M_D$.
In particular, the two edges extending a trivial path have one
common end, the vertex of that path, and two distinct ends in $Q_D$.

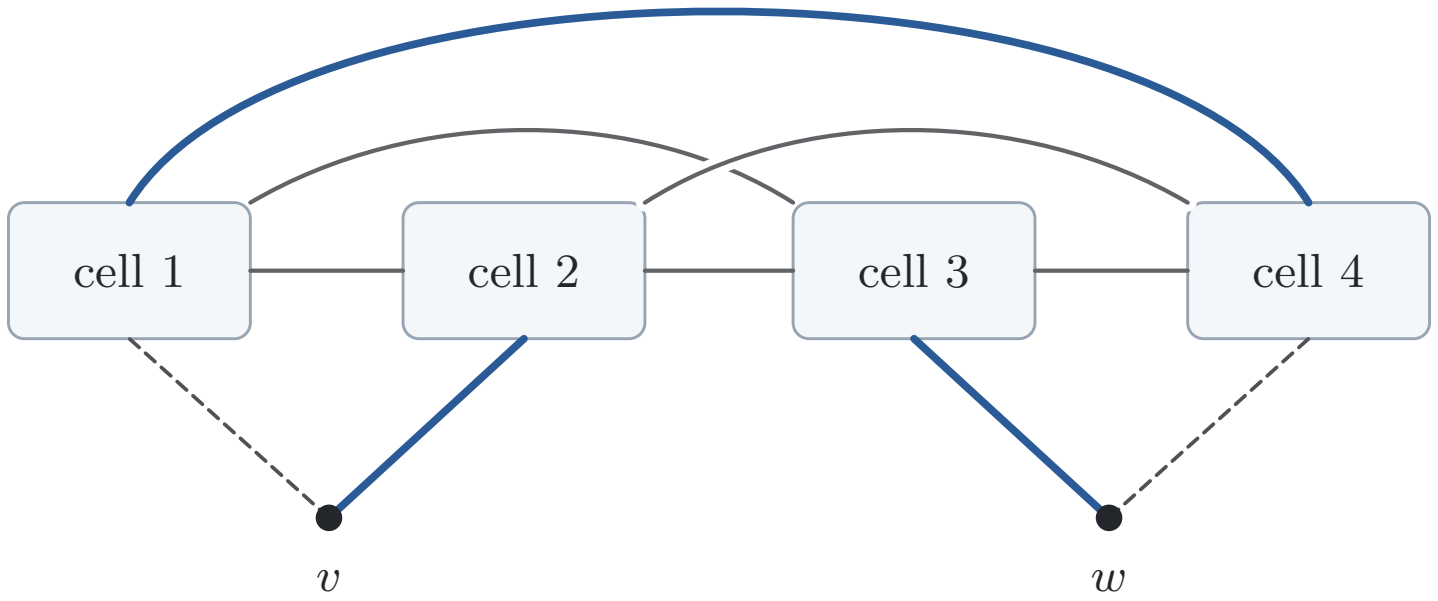
\begin{figure}[!htbp]
\centering
\begin{tikzpicture}[of diagram,x=0.3mm,y=-0.218mm]
  \foreach \x/\n in {60/1,147/2,233/3,320/4}
    \node[of region,draw=ofRegionBorder,minimum width=16mm,minimum height=9mm,
          inner sep=0pt,font=\footnotesize] (a\n) at (\x,73) {cell \n};
  \draw[of edge,draw=ofInk!72] (a1)--(a2)--(a3)--(a4);
  \draw[of edge,draw=ofInk!72] (a1.north east) .. controls (123,23) and (173,23) .. (a3.north west);
  \draw[of edge,draw=ofInk!72,of gap] (a2.north east) .. controls (207,23) and (257,23) .. (a4.north west);
  \draw[of matchedge,line width=1.45pt] (a1.north) .. controls (95,-25) and (285,-25) .. (a4.north);
  \draw[of choice,draw=ofInk!80] (104,148)--(a1.south) (276,148)--(a4.south);
  \draw[of matchedge,line width=1.45pt] (104,148)--(a2.south) (276,148)--(a3.south);
  \node[of vertex,minimum size=5pt] at (104,148) {};
  \node[of vertex,minimum size=5pt] at (276,148) {};
  \node[of label] at (104,167) {$v$};
  \node[of label] at (276,167) {$w$};
  \pgfresetboundingbox
  \path[use as bounding box] (16,-1) rectangle (364,179);
\end{tikzpicture}
\caption{A perfect matching as in Lemma~\ref{lem:choicesmatch}. The four labels
induce a complete graph. The thick blue edges match $v$ to cell~2,
$w$ to cell~3 and cell~1 to cell~4. The dashed edges show the unused
choices.}\label{fig:matching}
\end{figure}

Now let $D$ be a module of higher level. In
Section~\ref{sec:collector} we partition $R_D$ into sets called
cells and form a $2$-tough graph on their labels. For each contact $v$
we keep two possible positions $z$ on strands, each with a neighbor
$u(z)\in Q_D\cap R$, the two neighbors lying in different cells. Matching $v$
to the label of the cell containing $u(z)$ selects the position $z$
and the edge $zu(z)$ of $G$ (Figure~\ref{fig:matching}).

In such a module $D$ we identify $Y_D$ with its set of
positions. These positions are distinct, since by
Theorem~\ref{thm:spaced} no path of $\mathcal F$ is trivial in this
core, and by Step~3 they are pairwise nonconflicting contacts.
Thus the even set $Y_D$ satisfies the hypothesis on $X$ in
Theorem~\ref{thm:collector}(2). By that theorem we can activate the
strands at $x(v)$ for $v\in Y_D$ and obtain a perfect matching $M_D$ of
the graph induced by $Q_D\cup\{z(v):v\in Y_D\}$.

\begin{figure}[!htbp]
\centering
\begin{tikzpicture}[of diagram,x=0.3mm,y=-0.3mm]
  \foreach \c in {58,322}{
    \draw[of switchbox] (\c-28,24) rectangle (\c+28,50);
    \node[of label] at (\c,37) {switch};
    \draw[of access] (\c,50)--(\c,90);
    \draw[of strand] (\c,90)--(\c,150);
    \foreach \y in {110,130,150} \node[of small] at (\c,\y) {};
    \node[of root] at (\c,90) {};}
  \draw[of cover] (58,150)--(104,176)--(150,190)--(190,172)--(232,190)
    --(276,176)--(322,150);
  \foreach \p in {(150,190),(190,172),(232,190)} \node[of small] at \p {};
  \node[of end] at (104,176) {};
  \node[of end] at (276,176) {};
  \node[of label,anchor=east] at (48,90) {root};
  \node[of label,anchor=east] at (48,150) {$x(v)$};
  \node[of label,anchor=west] at (332,90) {root};
  \node[of label,anchor=west] at (332,150) {$x(w)$};
  \node[of label] at (104,195) {$v$};
  \node[of label] at (276,195) {$w$};
  \foreach \c in {58,322}{
    \draw[of switchbox] (\c-28,249) rectangle (\c+28,275);
    \node[of label] at (\c,262) {switch};}
  \draw[of access] (86,262)--(120,262) (256,262)--(294,262);
  \draw[of strand] (120,262)--(196,262);
  \draw[of dashcover] (196,262)--(256,262);
  \foreach \x in {148,172,196} \node[of small] at (\x,262) {};
  \node[of root] at (120,262) {};
  \node[of root] at (256,262) {};
  \node[of label] at (120,244) {root};
  \node[of label] at (196,244) {$z(v)$};
  \node[of label] at (256,244) {root in $Q_D$};
\end{tikzpicture}
\caption{Two components of $\mathcal L$ in Step~4, extended by the
accesses (red) at their ends to switch terminals. Top: a path of
$\mathcal F$ (blue) between contacts $v$ and $w$ continues through
$vx(v)$ and $wx(w)$ along strand paths (black) to old ends, which are
roots. Bottom: a strand path from an old end to a new end $z(v)$,
followed by its matching edge (dashed) to a vertex of $Q_D$, which is also
a root.}\label{fig:assembly}
\end{figure}
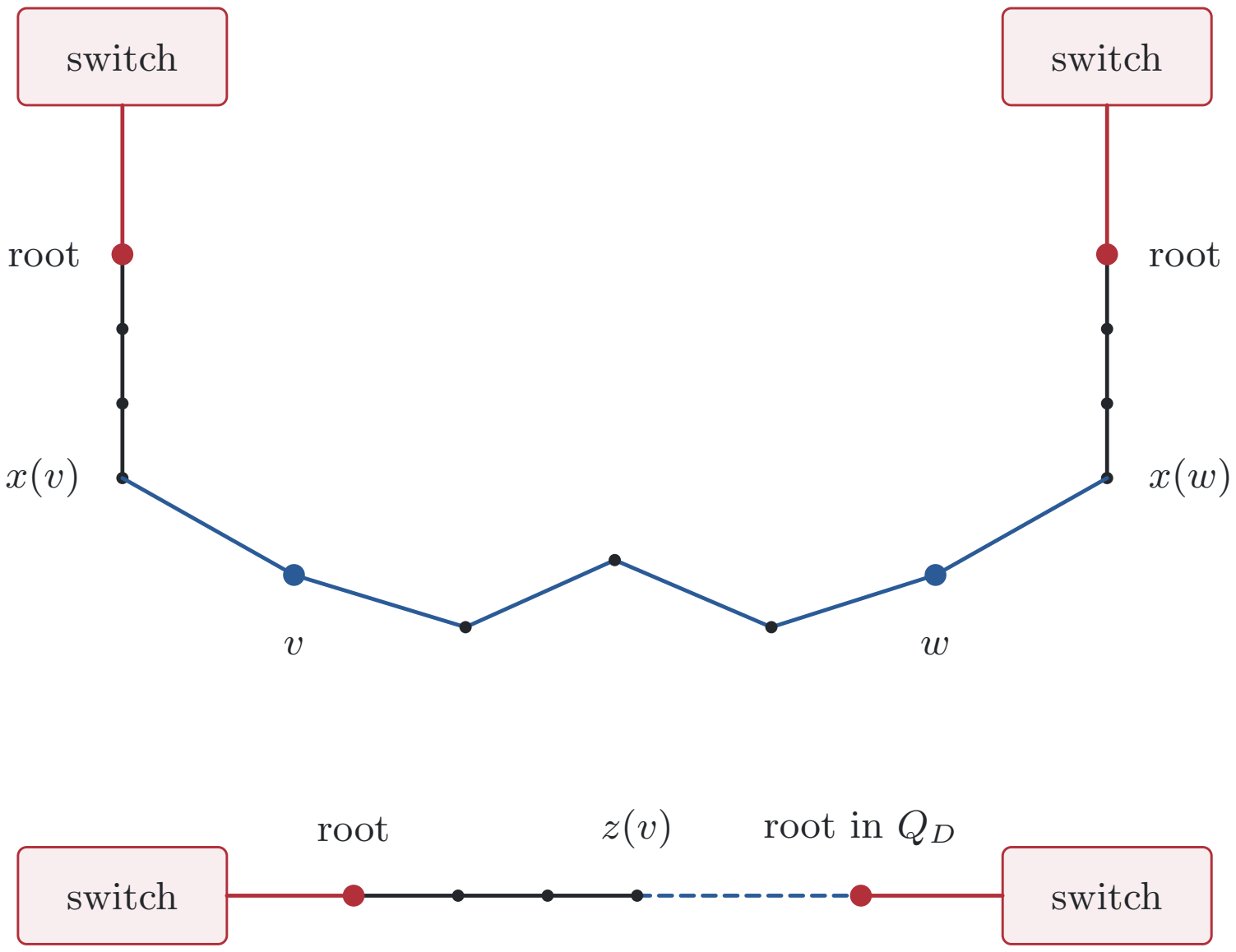

\smallskip\noindent\emph{Paths between roots.}
Let $\mathcal L$ be the union of $\mathcal F$, the strand paths after
these activations, the edges
$vx(v)$ for $v\in Y_D$ in modules $D$ above level one, and the
edge sets $M_D$ for all modules. Every component of $\mathcal L$ is a
path joining two roots (Figure~\ref{fig:assembly}). Indeed, consider an
end incidence of $\mathcal F$ at a vertex $v$ of a module $D$. If $D$ has
level one, an edge of $M_D$ joins $v$ to a root in $Q_D$. Otherwise the
edge $vx(v)$ joins $v$ to the strand path from $x(v)$ to an old end,
which is a root. The positions $x(v)$ and $z(v)$ are all distinct by
Theorem~\ref{thm:collector}(2), and at level one the edges of $M_D$ at
the end incidences have distinct ends in $Q_D$. Hence these edges and
strand paths are disjoint, except that the two end incidences of a
trivial path of $\mathcal F$ lie at the same vertex. For each $z(v)$, the edge of $M_D$ at $z(v)$ joins the strand path
from $z(v)$ to an old end to a root in $Q_D$. Here the strand path may be
the single vertex $z(v)$, carrying an old and a new name. The remaining
components are the strand paths joining two old ends and the edges of
the sets $M_D$ with both ends in $Q_D$. Thus every root is an end of
exactly one component of $\mathcal L$.

\smallskip\noindent\emph{Joining the cycles.}
The next lemma explains why the paths chosen in Step~2 suffice to
join the cycles, regardless of which roots we have paired. We use the
notation of Subsection~\ref{subsec:state-switches}.

\begin{lemma}\label{lem:joining}
Let $\Sigma_1,\ldots,\Sigma_r$ be disjoint switches in $G$, with $r\ge1$.
Write $X=\bigcup_{i=1}^r X(\Sigma_i)$ and $B=\bigcup_{i=1}^r V(\Sigma_i)$.
Let $\mathcal P$ be a family of disjoint paths in $G$, each with at
least one internal vertex. Suppose that $J(\mathcal P)$ is connected and
\[
 \mathop{\dot\bigcup}_{P\in\mathcal P}\partial P=X,\qquad
 \mathop{\dot\bigcup}_{P\in\mathcal P}P^\circ=V(G)\setminus B.
\]
Then we can choose one state in each switch so that
their union with the paths in $\mathcal P$ is a Hamilton cycle of $G$.
Given both states of each switch and the paths in
$\mathcal P$ as lists of vertices in order, we can find this cycle in
$O(|V(G)|)$ time.
\end{lemma}

Append to each path of $\mathcal L$ the accesses from its two ends.
Let $\mathcal P'$ consist of the resulting paths and all paths of
$\mathcal P$. We check the conditions of
Lemma~\ref{lem:joining} for $\mathcal P'$.
The accesses are disjoint by Theorem~\ref{thm:supply}. They avoid
$S$ by its definition and meet the strands and the sets $Q_D$ only
at their roots. Thus they meet $\mathcal L$ only there. Every vertex of $G$ outside the
switches lies in $S$, on a strand, in some $Q_D$, on an access or on an exit
path. Hence every such vertex is an internal vertex of exactly one of these
paths. Each switch has one terminal on the access from its root. Its
other three terminals are ends of the exit paths. Thus every terminal
is used exactly once. Every path in $\mathcal P'$ has an internal vertex,
namely a root, which lies outside $S_1$ and hence on no switch, or an
internal vertex of an exit path. In particular, every
edge of such a path has an end outside the switches and is not an edge of a
switch. Finally, $J(\mathcal P')$ contains the connected spanning
subgraph $J(\mathcal P)$.

The path of $\mathcal F$ containing $e$ has only been extended at its
ends. Hence $e$ lies on a path between terminals. By Lemma~\ref{lem:joining}, $G$ has a Hamilton cycle containing every
path in $\mathcal P'$ and hence containing $e$.
Deleting $e$ gives a Hamilton path of the original graph with ends
$z_1$ and $z_2$.\qed

\section{Preliminaries}\label{sec:prelim}

We collect the tools on factors, probability, spanning forests and
random edges of bounded degree that are used in several of
Sections~\ref{sec:common}--\ref{sec:collector}. The letters in
the statements and proofs of this section are local to them.

\subsection{Matchings and factors}\label{subsec:prelim-matchings}

We use two classical theorems on factors.

\begin{theorem}[Tutte~\cite{Tutte}]\label{thm:tutte}
A graph $G$ has a perfect matching if and only if, for every
$S\subseteq V(G)$, the number of components of $G-S$ of odd order is at
most $|S|$.
\end{theorem}

\begin{theorem}[Enomoto, Jackson, Katerinis and Saito~\cite{EJKS}]\label{thm:ejks}
Let $k$ be a positive integer, and let $G$ be a $k$-tough graph of order at
least $k+1$ such that $k|V(G)|$ is even. Then $G$ has a $k$-factor.
\end{theorem}

In particular, every $2$-tough graph of order at least three has a
$2$-factor. The toughness bound $2$ here is sharp. For every $0<\varepsilon<2$, the same
authors~\cite{EJKS} constructed a $(2-\varepsilon)$-tough graph of
order at least three with no $2$-factor. All factor degrees used below
are even, so the parity condition holds for every order.

The next lemma turns toughness into expansion of independent sets.

\begin{lemma}\label{lem:independent}
Let $t>0$, and let $G$ be a $t$-tough graph of order at least $t+1$. Then
$|N_G(I)|\ge t|I|$ for every independent set $I$ of $G$.
\end{lemma}

\begin{proof}
We may assume that $I\ne\emptyset$. If $|I|\ge2$, delete $N_G(I)$. Since $I$
is independent, $N_G(I)\cap I=\emptyset$, and every vertex of $I$ becomes an
isolated vertex. Thus $c(G-N_G(I))\ge|I|\ge2$, and toughness gives
$|N_G(I)|\ge t|I|$. Now let $I=\{v\}$. If $v$ is adjacent to all other
vertices, then $|N_G(v)|=|V(G)|-1\ge t$. Otherwise deleting $N_G(v)$
leaves $v$ isolated and at least one further vertex, so
$|N_G(v)|\ge2t\ge t$.
\end{proof}

\subsection{The local lemma and concentration}\label{subsec:prelim-prob}

Our applications of the local lemma involve events determined by
subsets of a common family of mutually independent random variables.
The probability of an event may depend on the number of variables
that determine it.

\begin{lemma}[Lov\'asz Local Lemma {\cite[Theorem~1.1]{MT}}]\label{lem:lll}
Let $\mathcal A$ be a finite family of events determined by mutually
independent random variables. For each event fix a finite set of
these variables that determines it. For distinct $A,A'\in\mathcal A$, write
$A\sim A'$ if the two events depend on a common variable. If there are real
numbers $\omega_A\in(0,1)$, $A\in\mathcal A$, such that
\[
 \Pr(A)\le \omega_A\prod_{A'\sim A}(1-\omega_{A'})\qquad(A\in\mathcal A),
\]
then with positive probability none of the events in $\mathcal A$ occurs.
In particular, if every event has probability at most $p$ and shares a
variable with at most $d$ other events, and $\mathrm e p(d+1)\le1$,
then with positive probability no event occurs.
\end{lemma}

We call $\omega_A$ the \defn{value} of $A$. Since $1-\eta\ge\mathrm e^{-2\eta}$ for
$0\le\eta\le1/2$, if all values are at most $1/2$, then
\begin{equation}\label{eq:lll-product}
 \prod_{A'\sim A}(1-\omega_{A'})\ge\exp\Bigl(-2\sum_{A'\sim A}\omega_{A'}\Bigr).
\end{equation}
In particular, if the values of the events depending on any one variable
sum to at most $\sigma\le1/2$, then the product for an event depending on
$r$ variables is at least $\mathrm e^{-2\sigma r}$.

We use the following Chernoff bounds~\cite[Theorems~2.1 and~2.8]{JLR}.
Let $X$ be a sum of independent indicator variables with $\mathbb EX>0$,
and let $0<\eta\le1$. Then
\begin{equation}\label{eq:chernoff}
 \Pr\big(X\ge(1+\eta)\mathbb EX\big)\le\exp(-\eta^2\mathbb EX/3),\qquad
 \Pr\big(X\le(1-\eta)\mathbb EX\big)\le\exp(-\eta^2\mathbb EX/2).
\end{equation}
Together they give $\Pr(|X-\mathbb EX|\ge\eta\,\mathbb EX)\le2\exp(-\eta^2\mathbb EX/3)$.
The first bound remains true with any $\mu\ge\mathbb EX$ in place of
$\mathbb EX$, and the second with any $0<\mu\le\mathbb EX$. Indeed,
increasing or decreasing the individual probabilities to give the
mean $\mu$ can only increase the probability in question. If $\mu$ exceeds
the number of indicators, the first probability is zero.
For sums of independent bounded random variables, we apply Markov's
inequality to the exponential of the sum. For a nonnegative random
variable $X$ and $a>0$, this inequality gives $\Pr(X\ge a)\le\mathbb EX/a$.
The estimate $\mathrm e^\eta\le1+(\mathrm e-1)\eta$ for $0\le\eta\le1$
follows from convexity.

\subsection{Spanning forests avoiding conflicts}\label{subsec:prelim-conflict}

We shall often need a spanning tree in each of several multigraphs
such that certain pairs of edges are not used together.
A \defn{conflict between edges} of a multigraph is a specified unordered pair of
distinct edges that we forbid a forest to contain together. When the
conflicts join edges of different multigraphs, we work in their
disjoint union.
The next lemma also follows from the topological approach of Aharoni
and Berger~\cite{AB} used by Kaiser, Montassier and Raspaud~\cite{KMR}. We give an elementary exchange proof.

One source of conflicts is a partition of $V(G)$ for a graph $G$.
Contract each part to a vertex, delete the edges inside the parts
and let two remaining edges conflict if they share an end in $G$. For this case Shan~\cite[Lemma~2.6]{Shan} proved, under a
toughness-type condition on $G$ and a lower bound on the sizes of the
parts, that the contracted multigraph contains a prescribed number of
edge-disjoint spanning trees whose edges together correspond to a
matching of $G$. Our applications also
need conflicts that do not come from shared ends.

\begin{lemma}\label{lem:conflict}
Let $L$ be a multigraph with a set of conflicts. Suppose that for
every integer $h\ge0$ and every choice of $h$ conflicts, deleting
the edges of these conflicts and
all edges in conflict with any of these edges increases the number of
components of $L$ by at most $h$. Then $L$ has a spanning forest with one
tree in each component of $L$ and with no two edges in conflict.
\end{lemma}

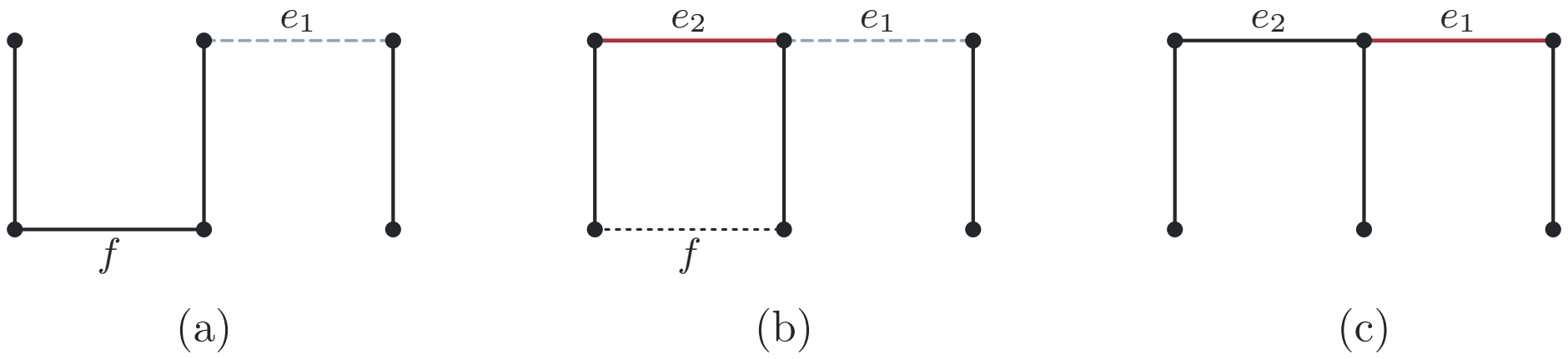
\begin{figure}[!htbp]
\centering
\begin{tikzpicture}[of diagram]
\foreach \dx/\lab in {0/a,4.6/b,9.2/c}
  \node[of panel] at (\dx+1.5,-.8) {(\lab)};
\draw[of edge] (0,1.5)--(0,0) (1.5,0)--(1.5,1.5) (3,1.5)--(3,0);
\draw[of edge] (0,0)--node[below=1pt,of label]{$f$}(1.5,0);
\draw[of choice] (1.5,1.5)--node[above=1pt,of label]{$e_1$}(3,1.5);
\begin{scope}[xshift=4.6cm]
\draw[of edge] (0,1.5)--(0,0) (1.5,0)--(1.5,1.5) (3,1.5)--(3,0);
\draw[of deleted] (0,0)--node[below=1pt,of label]{$f$}(1.5,0);
\draw[of choice] (1.5,1.5)--node[above=1pt,of label]{$e_1$}(3,1.5);
\draw[of red] (0,1.5)--node[above=1pt,of label]{$e_2$}(1.5,1.5);
\end{scope}
\begin{scope}[xshift=9.2cm]
\draw[of edge] (0,1.5)--(0,0) (1.5,0)--(1.5,1.5) (3,1.5)--(3,0);
\draw[of edge] (0,1.5)--node[above=1pt,of label]{$e_2$}(1.5,1.5);
\draw[of red] (1.5,1.5)--node[above=1pt,of label]{$e_1$}(3,1.5);
\end{scope}
\foreach \dx in {0,4.6,9.2}
  \foreach \x/\y in {0/1.5,0/0,1.5/0,1.5/1.5,3/1.5,3/0}
    \node[of vertex] at (\dx+\x,\y) {};
\end{tikzpicture}
\caption{The exchange in the proof of Lemma~\ref{lem:conflict}.
(a)~Suppose that the black edges form a largest free forest $F$. The gray
dashed edge $e_1$ joins two of its components but conflicts with $f$, so
$E_1=\{f\}$. (b)~The edge $e_2$ joins two components of $F-E_1$, where $f$
is dotted, and conflicts neither with $e_1$ nor with any edge of $F$. Hence it closes a cycle with $F$
through $f$. (c)~Replacing $f$ by $e_2$ gives a largest free forest in
which $e_1$ conflicts with no edge. Now $e_1$ joins two components and
can be added, contradicting the maximality of the forest.}\label{fig:conflict}
\end{figure}

\begin{proof}
Regard every forest as spanning by including isolated vertices, and
identify it with its edge set when counting or exchanging edges.
Call a forest of $L$ \defn{free} if no two of its edges conflict. Suppose to
the contrary that a largest free forest has fewer than $|V(L)|-c(L)$ edges.
We try to add an edge joining two of its components. If such an edge
conflicts with some edges of the forest, we look for an edge joining two
components of the forest obtained by removing these edges. A suitable list of such attempts
will allow us to make a single exchange.

Let $F$ be a largest free forest. For a list $e_1,\ldots,e_\ell$ of edges of
$L$, let $E_i$ be the set of edges of $F$ in conflict with $e_i$, set
$E_{\le i}=\bigcup_{j\le i}E_j$ and $E_{\le0}=\emptyset$. The list is \defn{valid} if
the following hold for every $i\in[\ell]$.
\begin{enumerate}[label=\textup{(\roman*)}]
\item The ends of $e_i$ lie in different components of $F-E_{\le i-1}$.
\item The edge $e_i$ neither belongs to nor conflicts with any edge of
$E_{\le i-1}\cup\{e_1,\ldots,e_{i-1}\}$.
\item The set $E_i$ is nonempty if $i<\ell$.
\end{enumerate}
By (ii), the sets $E_i$ are disjoint, since an edge of $E_j\cap E_i$ with
$j<i$ would be an edge of $E_{\le i-1}$ conflicting with $e_i$. No $e_i$
belongs to $F$, since by (i) it does not lie in $F-E_{\le i-1}$ and by
(ii) it does not lie in $E_{\le i-1}$. By (iii), the sets
$E_1,\ldots,E_{\ell-1}$ are nonempty disjoint subsets of $F$, so
$\ell\le|F|+1$. Among all largest free forests $F$ and all
valid lists, including the empty list, choose one minimizing the sequence
$(|E_1|,\ldots,|E_\ell|,\infty)$ lexicographically. This is possible since
there are finitely many choices. Because of the last entry $\infty$,
the sequence of a valid extension of a list is lexicographically smaller
than the sequence of the list itself.

Suppose first that every $E_i$ is nonempty, which includes the case
$\ell=0$. Consider the $|E_{\le\ell}|$ conflicts formed by each $e_i$ and each
edge of $E_i$. Deleting their edges and all edges in conflict with them
leaves at most $c(L)+|E_{\le\ell}|$ components by hypothesis. The edges of
$F-E_{\le\ell}$ are not deleted. Indeed, such an edge is not in any $E_i$,
so it does not conflict with any $e_i$, and it does not conflict with an
edge of $E_{\le\ell}$, since $F$ is free. The forest
$F-E_{\le\ell}$ has $|V(L)|-|F|+|E_{\le\ell}|>c(L)+|E_{\le\ell}|$ components.
Since the remaining multigraph contains this forest and has fewer
components, some remaining edge $e$ joins two components of
$F-E_{\le\ell}$. This edge neither
belongs to nor conflicts with any edge of $E_{\le\ell}\cup\{e_1,\ldots,e_\ell\}$,
since all such edges were deleted. Appending $e$ gives a valid list with a
lexicographically smaller sequence, a contradiction.

Consequently $E_\ell=\emptyset$ and $\ell\ge1$ (Figure~\ref{fig:conflict}).
Then $e_\ell$ conflicts with no edge of $F$. If its ends lay in different
components of $F$, adding $e_\ell$ to $F$ would give a larger free forest.
Hence $e_\ell$ closes a cycle with $F$. By
(i), this cycle contains an edge of $E_{\le\ell-1}$. Let $i<\ell$ be the least
index such that $E_i$ meets the cycle, and let $F'$ be obtained from $F$ by
replacing an edge of $E_i$ on the cycle by $e_\ell$. Then $F'$ is a
forest with $|F|$ edges, and it is free since $e_\ell$ conflicts with no
edge of $F$. Thus $F'$ is a largest free forest. Consider the list
$e_1,\ldots,e_i$ for $F'$. For $j\le i$, the cycle avoids $E_{\le j-1}$ by
the choice of $i$, so the exchange does not change the components of
$F-E_{\le j-1}$. Thus (i) still holds. By (ii) for $e_\ell$, the edge
$e_\ell$ conflicts with no $e_j$. Hence, for $F'$, the sets $E_j$ with
$j<i$ are unchanged and $E_i$ loses an edge, and (ii) and (iii) still
hold. The truncated list is valid, and its sequence is lexicographically
smaller, a contradiction.
\end{proof}

\subsection{Random edges of bounded degree}\label{subsec:prelim-arcs}

We need a graph with many edges at each vertex and few edges in
every small set. We make the choices at different vertices
independently. To check the second condition we need only consider
connected sets in the graph of all possible edges. This observation
allows the same calculation to be used for rotations and for the
matching between the ends.

\begin{lemma}\label{lem:trials}
Use~\eqref{eq:parameters}, let $n_0$ be a positive integer, and take $\Delta$, $b$
and $\varepsilon$ from one row of the following table.
\[
 \begin{array}{lccc}
 \toprule
   &\Delta & b & \varepsilon\\
 \midrule
 \text{Arcs in a bipartite multigraph}& f&1&0.25\\
 \text{Paths of length two}& f^2&f&0.015\\
 \bottomrule
 \end{array}
\]
Let $J$ be a random loopless multigraph determined by independent random
variables, and let finitely many events, called \defn{degree events},
be given. Suppose that the following hold.
\begin{enumerate}[label=\textup{(\alph*)}]
\item The simple graph of all possible edges of $J$ has maximum degree
at most $\Delta$.
\item Each degree event has probability at most $10^{-41}$ and is
determined by a fixed set of at most $f$ of the variables. Each variable
belongs to the fixed sets of at most $f$ degree events.
\item Each variable has a set of at most $b$ associated vertices, and for
every $Y\subseteq V(J)$ every variable that can affect $e(J[Y])$ has an
associated vertex in $Y$.
\item For $2\le|Y|\le n_0$, the number $e(J[Y])$ is a sum of independent
indicators of total mean at most $\varepsilon|Y|$ and is determined by at
most $f|Y|$ variables.
\end{enumerate}
Then with positive probability no degree event
occurs and $e(J[Y])\le18|Y|$ for every $Y\subseteq V(J)$ with $|Y|\le n_0$.
\end{lemma}

\begin{proof}
If $e(J[Y])>18|Y|$, then the vertex set $Y'$ of some component of the
subgraph of the graph of possible edges induced by $Y$ satisfies
$e(J[Y'])>18|Y'|$, since every edge of $J[Y]$ lies in one of these
components. Moreover $|Y'|\ge2$ since $J$ is loopless. It therefore
suffices to consider sets $Y$ of order $a$ with $2\le a\le n_0$ that
induce connected subgraphs of the graph of possible edges. For each such
$Y$,
\[
  \Pr\bigl(e(J[Y])>18a\bigr)\le(\mathrm e\varepsilon/18)^{18a}\le(10^5\Delta)^{-a}.
\]

Indeed, apply Markov's inequality to $(18/\varepsilon)^{e(J[Y])}$.
An indicator of mean $q$ contributes the factor
$1+(18/\varepsilon-1)q\le\exp((18/\varepsilon-1)q)$ to its expectation, so
by independence the expectation is at most
$\exp((18/\varepsilon-1)\varepsilon a)\le\mathrm e^{18a}$. Dividing by
$(18/\varepsilon)^{18a}$ gives the first bound. The second follows
since $18\log(18/(\mathrm e\varepsilon))$ exceeds $58$ in the first
row and $109$ in the second, while $\log(10^5\Delta)$ is less than $53$
and $95$, respectively.

Give each degree event the value $10^{-40}$, and the event
$e(J[Y])>18|Y|$ the value $(10^4\Delta)^{-a}$. In Lemma~\ref{lem:lll} we
use the fixed set of each degree event and, for the event on $Y$, the
variables that can affect $e(J[Y])$. These variables determine $e(J[Y])$
and belong to every set of variables that determines it, so there are at
most $fa$ of them by~\textup{(d)}. We bound the total value of the
events whose sets contain a given variable. At any fixed vertex there are at most
$(4\Delta)^{a-1}$ connected sets of order $a$ containing it. To see
this, traverse an ordered spanning tree from the vertex, recording
a string of $a-1$ forward and $a-1$ backward steps, and the neighbor
used at each forward step. A variable belongs to the fixed sets of at
most $f$ degree events, and by~(c) it belongs to the set used for the
event on $Y$ only if $Y$ contains one of its at most $b$ associated
vertices. Hence the values of the events whose sets contain one given
variable sum to at most
\[
 10^{-40}f+b\sum_{a\ge2}(4\Delta)^{a-1}(10^4\Delta)^{-a}
 <10^{-21}.
\]
By~\eqref{eq:lll-product} the product in
Lemma~\ref{lem:lll} is therefore at least $\exp(-0.002)$ for a degree
event and $\exp(-0.002a)$ for the event on $Y$. Since
$10^{-41}\le10^{-40}\exp(-0.002)$ and
$(10^5\Delta)^{-a}\le(10^4\Delta)^{-a}\exp(-0.002a)$,
Lemma~\ref{lem:lll} proves the assertion.
\end{proof}
We use separate copies for the two ends of an arc. This allows us to
control the number of arcs from one set to another even when the sets
overlap. The \defn{bipartite multigraph of the arcs} has a left copy of
each tail and a right copy of each head, with one edge for each arc.
Repeated arcs give parallel edges, and we count edges with multiplicity.

\begin{lemma}\label{lem:thin}
Use~\eqref{eq:parameters}. Let $F$ be a graph of maximum degree at
most $f$ such that $e(F[Y])\le\gamma f|Y|$ whenever $|Y|\le n_0$,
where the size bound $n_0$ is a positive integer. Let one or two disjoint
vertex sets, called \defn{targets}, be given such that every vertex has at
least $\beta f$ neighbors along $F$ in each target. Then we can
choose $t$ arcs of $F$ from each vertex into each target, allowing
repetitions, so that the multigraph $J$ of these arcs and their
bipartite multigraph $J'$ satisfy
\[
 \Delta^-(J)\le26t,\qquad
 e(J'[Y])\le18|Y|\quad (|Y|\le n_0),
\]
where $\Delta^-$ denotes maximum indegree.
\end{lemma}

\begin{proof}
For each vertex $v$ and target $T$, choose the heads of the $t$ arcs
from $v$ into $T$ independently and uniformly from $N_F(v,T)$. Since the
targets are disjoint, each ordered pair $(v,w)$ with $vw\in E(F)$ is
an arc with expected multiplicity at most $t/(\beta f)$. For sets of
tails $A$ and heads $B$, the number of ordered pairs $(v,w)\in A\times B$
with $vw\in E(F)$ is at most
\[
 e(F[A\cup B])+e(F[A\cap B])\le\gamma f(|A|+|B|)
 \qquad (|A|+|B|\le n_0),
\]
since an edge of $F$ gives two such ordered pairs only if both its ends
lie in $A\cap B$.
Thus on any $a\le n_0$ vertices of $J'$, consisting of the left copies
of a set $A$ of tails and the right copies of a set $B$ of heads, the
expected number of edges is at most
\[
 \gamma f a\cdot t/(\beta f)=0.25a.
\]
We apply the first row of Lemma~\ref{lem:trials} to $J'$, taking as
degree events that a vertex receives more than $26t$ arcs. Group the
choices at each tail into one variable and associate that variable with
the left copy of the tail. Then~(a) holds, since each tail has at most
$f$ possible heads and each head is a neighbor in $F$ of at most $f$
tails. For~(b), the indegree of a vertex $w$ is determined by the
variables of the at most $f$ neighbors of $w$ in $F$, and we fix these
variables for the degree event at $w$. Each variable then belongs to the
fixed sets of at most $f$ degree events, namely those at the neighbors
of its tail in $F$. Condition~(c) holds by the choice of
the associated vertices, and~(d) holds by the bound above, since the
choices of individual arcs within one variable are still independent.

The mean indegree of a vertex is at most $ft/(\beta f)=25t$.
By the upper Chernoff bound the probability that it receives
more than $26t$ arcs is at most
\[
 \exp\left(-\frac{t^2}{3\cdot25t}\right)<10^{-41}.
\]
Thus Lemma~\ref{lem:trials} gives the required arcs.
\end{proof}

\section{Common preparations for the four steps}\label{sec:common}

The four steps use many of the same vertices. When we reserve a
set for a matching, for example, we must leave enough neighbors
outside it for the path covers. In Subsection~\ref{sec:cuts}
we find sets of neighbors on which to test a random choice.
This gives every independent set many neighbors in the sample.
In Subsection~\ref{sec:tough} we add short paths to the sample
to bound the number of components left after deleting a set of vertices. By choosing the
paths together we can limit the number of vertices added to
each prescribed set.

In Subsection~\ref{subsec:prelim-extract} we find subgraphs whose
degrees differ by a factor of at most $25$, from which we shall choose the
patches. In Subsection~\ref{sec:modules} we use these results to prove
Theorem~\ref{thm:modules}. In Subsection~\ref{subsec:rotations} we prove
two lemmas on path covers and rotations, together with a local form of
Hall's theorem used in the second. We use them first to grow trees
at the ends of paths in Step~1 and again to separate the ends of the
cover in Step~3. As in Section~\ref{sec:prelim}, the letters in the
statement and proof of a lemma are local to it, except for the
parameters in~\eqref{eq:parameters} and the quantities fixed in the
text before the lemma.

\subsection{Testing the neighborhoods of independent sets}\label{sec:cuts}

Suppose that, for an integer $g\ge1$, every independent set $I$ of a
graph $G$ has at least $1.04g|I|$ neighbors. We want to sample
vertices of $G$ so that every independent set $I$ keeps at least a given
multiple of $g|I|$ neighbors in the sample. A vertex may lie in too many of these
neighborhoods for a direct use of Lemma~\ref{lem:lll}. We shall test
only certain sets of neighbors, called \defn{test sets}. The
\defn{incidence} at a vertex is the number of test sets containing
it, counting repetitions. We shall bound the incidence for test sets of
each size and find disjoint test sets of large total size in the
neighborhood of every independent set.

\subsubsection{Choosing edges for groups of cells}\label{subsec:groups}

In Step~4 we need a similar test after contracting sets of vertices
to single labels. There we sample vertices and keep an edge between
two labels if we select both ends of an edge joining their sets.
We can use one construction for both problems by taking singleton
sets in the first.

Partition the vertices of a graph $G$ into nonempty \defn{cells},
each with its own label. For a set $T$ of labels let $T'$ be the
union of its cells. We choose edges joining different cells and
meeting $T'$. The ends of these edges outside $T'$ are their
\defn{outside ends}. If an edge with both ends in $T'$ is kept in a
sample, then two labels of $T$ are adjacent, so $T$ is not contained in
an independent set of labels. We allow such edges to be repeated, and we
bound the number of chosen edges at each vertex.

\begin{lemma}\label{lem:groups}
Let $h,\lambda$ be positive integers. Let $G$ have a partition as
above with at most $h$ vertices in each cell. Suppose that
\begin{equation}\label{eq:outside-expansion}
 |N_G(Y)\setminus Y|\ge 1.04\lambda|Y|
\end{equation}
whenever $Y\subseteq V(G)$ induces no edge between different cells.
Set $\rho=10^4\lambda$, $\sigma=\rho h$ and $\theta=10^5\sigma^2$.
There is a family of nonempty sets of labels, called \defn{groups},
with the following properties.
\begin{enumerate}
\item Each group $T$ has a multiset $E_T$ of $\lambda|T'|$ edges
joining different cells and meeting $T'$. Each vertex of $T'$ is an
end of at most $\rho$ edges of $E_T$, counted with multiplicity, and
each vertex outside $T'$ is an end of at most one edge of $E_T$.
\item For each $r\ge1$, among groups of order $r$ each label belongs to at most
$\theta^{r-1}/r^5$ groups and each vertex occurs as an outside end in
at most $\rho \theta^{r-1}/r^5$ of their multisets.
\item Let $S_T$ be the set of labels of the outside ends in $E_T$.
Every set $I$ of labels contains disjoint groups of total order at
least $(49/50)|I|$ whose sets $S_T$ are pairwise disjoint.
\end{enumerate}
\end{lemma}

\begin{proof}
We first assign edges to any given family of groups of the same
order. We then use the intersections of the sets $S_T$ to decide
which larger groups to form.

\smallskip\noindent\emph{Assigning the edges.}
Fix a nonempty family of groups of order $r$, and let $\mu$ be the
largest number of groups of this family containing a given label. We
shall obtain (1) with every vertex used at most $\rho\mu$ times as an
outside end over this family. To this end, consider assignments of
multisets $E_T$ to the groups $T$ of the family with the following
properties.
\begin{enumerate}[label=\textup{(\alph*)}]
\item We have $|E_T|\le\lambda|T'|$, and every edge of $E_T$ joins
different cells and meets $T'$.
\item Each vertex of $T'$ is an end of at most $\rho$ edges of $E_T$, and
each vertex outside $T'$ is an end of at most one edge of $E_T$.
\item Each vertex is an outside end of at most $\rho\mu$ edges in all the
multisets of the family together.
\end{enumerate}
The empty assignment has these properties. Choose such an assignment
maximizing $\sum_T|E_T|$. We show that $|E_T|=\lambda|T'|$ for every group
$T$ of the family, which gives (1). Write $O_T$ for the set of outside
ends in $E_T$. A vertex of $T'$ is \defn{used up} for $T$ if it is an end
of $\rho$ edges of $E_T$.

Suppose that some group $T_0$ has fewer than $\lambda|T_0'|$ edges.
We look for a sequence of replacements that gives it one more.
Form a directed bipartite graph on the groups and the vertices of $G$.
Draw an arc $T\to y$ if $y\notin T'\cup O_T$ has a neighbor in $T'$
not used up for $T$, and an arc $y\to T$ if $y\in O_T$.
Let $\mathcal T$ and $W$ be the sets of groups and vertices reachable
from $T_0$ by directed paths, including $T_0$ in $\mathcal T$. We first
show the following two facts.
\begin{enumerate}[label=\textup{(\roman*)}]
\item Every vertex of $W$ is an outside end of exactly $\rho\mu$ edges in
all the multisets together.
\item For each $T\in\mathcal T$, the vertices of $T'$ not used up for $T$
induce no edge between different cells.
\end{enumerate}
Suppose otherwise. Take a shortest directed path from $T_0$ either to a
vertex of $W$ that is an outside end of fewer than $\rho\mu$ edges, or
to a group $T\in\mathcal T$ such that $T'$ contains two adjacent vertices
in different cells that are not used up for $T$
(Figure~\ref{fig:groups}). For each arc $T\to y$ of the path, add to $E_T$
an edge from $y$ to a vertex of $T'$ not used up for $T$. For each arc
$y\to T$ of the path, remove from $E_T$ the edge whose outside end is $y$.
If the path ends at a group $T$, add to $E_T$ an edge between two such
adjacent vertices of $T'$, even if it repeats an edge of $E_T$. This also
covers a path of length zero, ending at $T_0$.

We check (a)--(c) for the new multisets. Since the path is shortest,
the groups on it are distinct. Hence $E_{T_0}$ gains one edge, and every
other group on the path loses one edge and gains one edge, so the size of
its multiset is unchanged. Each added edge at a group $T$ joins different
cells and has its ends in $T'$ among the vertices not used up for $T$,
apart from its end $y$ outside $T'$, which was not in $O_T$. Thus (a)
and (b) still hold. Each intermediate vertex $y$ of the path stops being
an outside end for the group after it on the path and becomes one for the
group before it, so its number of uses is unchanged. If the path ends at
a vertex of $G$, this vertex was an outside end fewer than $\rho\mu$
times and gains one such use. Thus (c) still holds, and the total
number of assigned edges increases by one, a contradiction. This proves
(i) and (ii).

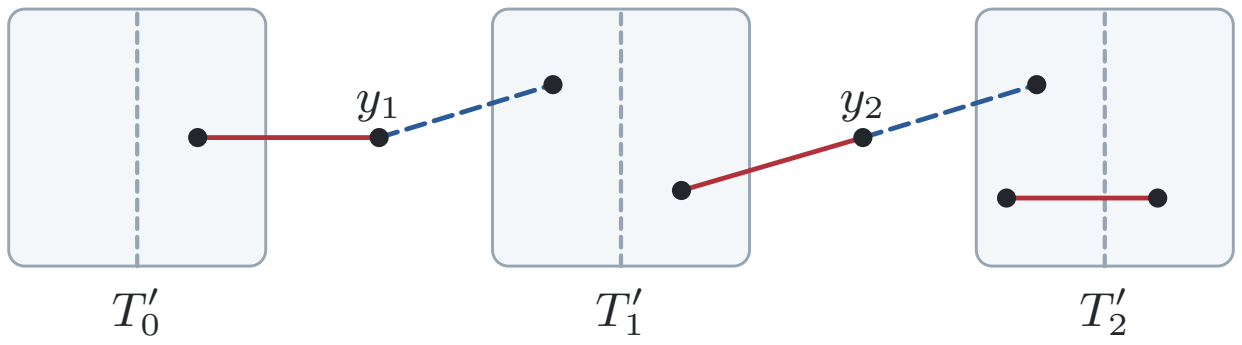
\begin{figure}[!htbp]
\centering
\begin{tikzpicture}[of diagram]
\foreach \x/\lab in {0/0,3.2/1,6.4/2}{
  \draw[of region] (\x,0) rectangle (\x+1.7,1.7);
  \draw[of gray,dash pattern=on 2pt off 1.5pt] (\x+.85,0)--(\x+.85,1.7);
  \node[of label] at (\x+.85,-.3) {$T_{\lab}'$};}
\coordinate (a0) at (1.25,.85);
\coordinate (b1) at (3.6,1.2); \coordinate (b2) at (4.45,.5);
\coordinate (c1) at (6.8,1.2); \coordinate (c2) at (6.6,.45);
\coordinate (c3) at (7.6,.45);
\coordinate (y1) at (2.45,.85); \coordinate (y2) at (5.65,.85);
\draw[of blue] (y1)--(b1);
\draw[of blue] (y2)--(c1);
\draw[of red] (y1)--(a0);
\draw[of red] (y2)--(b2);
\draw[of red] (c2)--(c3);
\foreach \p in {a0,b1,b2,c1,c2,c3,y1,y2} \node[of vertex] at (\p) {};
\node[of label,above=2pt] at (y1) {$y_1$};
\node[of label,above=2pt] at (y2) {$y_2$};
\end{tikzpicture}
\caption{The replacements along a shortest directed path
$T_0\to y_1\to T_1\to y_2\to T_2$ in the proof of
Lemma~\ref{lem:groups}. The boxes are the sets $T_0',T_1',T_2'$, each split into
cells. The dashed blue edges are removed from $E_{T_1}$ and $E_{T_2}$,
and the solid red edges are added to $E_{T_0}$, $E_{T_1}$ and $E_{T_2}$.
The last red edge joins two adjacent vertices of $T_2'$ in different
cells that are not used up for $T_2$.}\label{fig:groups}
\end{figure}

We now use (i), (ii) and~\eqref{eq:outside-expansion} to obtain a
contradiction. We first build a set $Z\supseteq W$ of order at most
$121|W|$ that contains at least a fiftieth of each set $T'$ with
$T\in\mathcal T$. This bounds $\sum_{T\in\mathcal T}|T'|$ in terms of
$|W|$, and we then count the outside ends in $W$ in two ways.
Start with $Z=W$. While some
$T\in\mathcal T$ has $|T'\cap Z|<|T'|/50$, take the set $Y_T$
of vertices of $T'\setminus Z$ not used up for $T$ and then adjoin
$T'\cup O_T$ to $Z$. At most $2\lambda|T'|/\rho$ vertices are used up for $T$, so
\[
 |Y_T|\ge (1-1/50-2\lambda/\rho)|T'|\ge0.979|T'|.
\]
Every neighbor $y$ of $Y_T$ outside $T'\cup O_T$ lies in $W$, since
$T\to y$ is an arc and $T$ is reachable. Thus $Z$ now contains $Y_T$ and
all its neighbors. Each set $Y_T$ is taken outside the current $Z$, so
the sets taken are disjoint and no edge joins two of them. By (ii), each
of them induces no edge between different cells, and hence neither does
their union $Y$.

Below, $\sum_T|T'|$ denotes the sum of $|T'|$ over the groups $T$
processed in these steps. Apart from $Y_T$,
each step adds only outside ends or used-up vertices, at most
$(1+2/\rho)\lambda|T'|$ vertices in all. We have
$|Y|\ge0.979\sum_T|T'|$ and $N_G(Y)\setminus Y\subseteq Z\setminus Y$.
Hence~\eqref{eq:outside-expansion} gives
\[
 1.04\cdot0.979\lambda\sum_T|T'|
 \le |N_G(Y)\setminus Y|\le |W|+1.001\lambda\sum_T|T'|.
\]
It follows that $\lambda\sum_T|T'|\le60|W|$ and
$|Z|\le |W|+(1+\lambda)\sum_T|T'|\le121|W|$.
By (i), the vertices of $W$ are outside ends of $\rho\mu|W|$ edges in
all. Every group using an outside end in $W$ is reachable, by the arcs
from $W$, and $T_0$ still has fewer than $\lambda|T_0'|$ edges. This
gives the first inequality below. At termination
$|T'|\le50|T'\cap Z|$ for each reachable group. Each vertex of $Z$
is in at most $\mu$ such sets $T'$, so
\[
 \rho\mu |W|<\sum_{T\in\mathcal T}\lambda|T'|
 \le 50\lambda\mu |Z|\le6050\lambda\mu |W|.
\]
This contradicts $\rho=10^4\lambda$, even when $W$ is empty.

\smallskip\noindent\emph{Choosing the groups.}
Start with all singletons and proceed in order of increasing
cardinality, assigning the edges as above at each nonempty stage.
If the sets $S_T$ of two groups meet, we shall replace these groups by
their union and use the edges assigned to it. If unions with a single
additional label were always allowed, a label could lie in too many
groups for~\textup{(2)}. We therefore form the union of a group of order
$a$ with $m$ groups of a common order $b$ only if $mb^3\ge a/100$.

The groups of order one are the singletons. For $r>1$, the groups of
order $r$ are all sets of labels $T_0\cup T_1\cup\cdots\cup T_m$, where
$T_0,\ldots,T_m$ are disjoint groups of smaller orders, $T_0$ (the
\defn{base}) has order $a$, the $m\ge1$ other groups have a common order
$b\le a$,
\[
 r=a+mb,\qquad mb^3\ge a/100,
\]
and $S_{T_0}\cap S_{T_k}\ne\emptyset$ for every $k\in[m]$. A set of labels
arising in several such ways is one group.

To prove (3), start with the partition of $I$ into singletons. As long
as possible, replace a part $T$ of order $a$ and $m\ge1$ other parts of a
common order $b\le a$ with $mb^3\ge a/100$, whose sets $S$ all meet $S_T$,
by their union. The union is a group, and each replacement reduces the
number of parts, so the process terminates. At termination, for each
part $T$ of order $a$ and each $b\le a$, fewer than $a/(100b^3)$ other
parts of order $b$ have sets $S$ meeting $S_T$, since otherwise we could
combine $\lceil a/(100b^3)\rceil$ of them with $T$. For every pair of
parts whose sets $S$ meet, discard the part of smaller order, or either
one if their orders are equal. The total order of the parts discarded
in pairs in which $T$ is the part of larger or equal order is at most
\[
 \sum_{b\ge1} b\cdot\frac{a}{100b^3}<\frac{a}{50}.
\]
Summing over the parts $T$, the discarded parts have total order at most
$|I|/50$. The remaining parts are disjoint groups contained in $I$
whose sets $S_T$ are pairwise disjoint, which proves (3).

\smallskip\noindent\emph{Counting the groups.}
Let $n_r$ be the largest number of groups of order $r$ containing
one label, or zero if there are no such groups.
At this order $|S_T|\le\lambda hr\le\sigma r$. Each label belongs
to at most $h\rho n_r=\sigma n_r$ such sets $S_T$, since each of the
at most $h$ vertices of its cell is an outside end in at most $\rho n_r$
of the multisets $E_T$.

We prove $n_r\le \theta^{r-1}/r^5$ by induction on $r$, starting with $n_1\le1$.
For $r>1$ fix a label and a triple $a,b,m$ as above, and count the
unions of this form containing the label. If the base contains the
label, there are at most $n_a$ choices for the base. Each other group
$T_k$ is then determined by a label in $S_{T_0}$, with at most $\sigma a$
choices, and a group of order $b$ whose set $S$ contains this label, with
at most $\sigma n_b$ choices. This gives at most $\sigma^2a n_b$ choices
for each other group. Otherwise choose the group of order $b$ containing
the label first, with at most $n_b$ choices. In the same way this leaves
at most $\sigma^2 b n_a$ choices for the base, and then at most
$\sigma^2an_b$ choices for each of the other $m-1$ groups. Counting the remaining choices without regard to order,
we obtain at most
\[
 n_a\frac{(\sigma^2 a n_b)^m}{m!}
 +n_b(\sigma^2 b n_a)\frac{(\sigma^2 a n_b)^{m-1}}{(m-1)!}
 =\frac ra n_a n_b^m\frac{(\sigma^2 a)^m}{m!}
\]
unions. Divide by $\theta^{r-1}/r^5$. Since
$r-1=(a-1)+m(b-1)+m$, induction and $m!\ge(m/\mathrm e)^m$
bound the ratio by
\[
 \left(\frac ra\right)^6
 \left(\frac{\mathrm e\sigma^2 a}{\theta mb^5}\right)^m
 \le 2^{6m}\left(\frac{300\sigma^2}{\theta b^2}\right)^m
 \le \left(\frac1{5b^2}\right)^m,
\]
where $r/a\le1+m\le2^m$ and $a/m\le100b^3$.
For each $b,m$ the base order is determined by $a=r-mb$.
Summing over $b,m\ge1$ gives less than $2\sum_{m\ge1}5^{-m}=1/2$.
This proves the induction. The bound on outside ends in (2)
now follows from the assignment at order $r$.
\end{proof}

\subsubsection{Test sets for independent sets}\label{subsec:lists}

With singleton cells, Lemma~\ref{lem:groups} gives test sets for the
neighborhoods of independent sets.

\begin{lemma}\label{lem:lists}
Let $g\ge1$ be an integer, and let $G$ be a graph with
$|N_G(I)|\ge1.04g|I|$ for every independent set $I$ of $G$. Then there is a
family of test sets, of sizes $gj$ with $j\ge1$, with the following
properties.
\begin{enumerate}
\item Every vertex lies in at most $10^4g(10^{13}g^2)^{j-1}$ test sets of size $gj$.
\item For every independent set $I$ of $G$, there are pairwise disjoint
test sets contained in $N_G(I)$ of total size at least $(49/50)g|I|$.
\end{enumerate}
\end{lemma}

\begin{proof}
Take singleton cells in Lemma~\ref{lem:groups}, labeling each by
its vertex, with $h=1$ and $\lambda=g$.
Condition~\eqref{eq:outside-expansion} is precisely
the hypothesis on independent sets. Keep one test set $S_T$ for each
independent group $T$. Since $T$ is independent, every edge in $E_T$
has exactly one end outside $T$, and by Lemma~\ref{lem:groups}(1)
these outside ends are distinct. Thus $S_T$ consists of $g|T|$ neighbors
of $T$. Since
$\theta=10^{13}g^2$, the bound on the outside ends in
Lemma~\ref{lem:groups}(2) gives the claimed incidence.
For an independent set $I$, the groups inside $I$ supplied by
Lemma~\ref{lem:groups}(3) are independent. Their disjoint test sets
in $N_G(I)$ have total size at least $(49/50)g|I|$.
\end{proof}
\subsubsection{A rule for sampling}\label{subsec:sample-rule}

We call the test sets in Lemma~\ref{lem:lists} \defn{expansion sets}
with parameter $g$. If a set contains a fraction at least $x$ of
each expansion set, then it contains at least $0.98xg|I|$ neighbors of
every independent set $I$. Indeed, we can add the counts on the disjoint
expansion sets given by the lemma.

We shall color vertices independently, possibly leaving some
uncolored. Each requirement is a test on the number of vertices
of a test set receiving a color or one of several colors. We sometimes
use two colors of a sample in this way, as when we want many neighbors
in a reserve and many in its complement. We often have other test sets
in addition to the expansion sets. The following rule lets us check
only the means, even when the expansion sets are very large.

\begin{lemma}\label{lem:sample-rule}
Suppose that the vertices of a graph are colored independently at
random, each receiving at most one color. Consider tests, each
requiring that the number of vertices of a given set receiving one of
some given colors differs from its mean $\mu$ by at most $\varepsilon\mu$,
where $0<\varepsilon\le1$ may depend on the test. Suppose that the tests are
of the following two kinds.
\begin{enumerate}[label=\textup{(\alph*)}]
\item Tests on expansion sets with parameter $g\le10^{29}$, with one
family of expansion sets in each of several disjoint graphs and at most
ten tests on each expansion set.
\item Tests on other sets of order at most $10^{29}$, with at most
$10^{26}$ of them involving any one vertex.
\end{enumerate}
If
\[
 \varepsilon^2\mu\ge
 \begin{cases}
  800j&\text{for a test on an expansion set of order }gj,\\
  400&\text{for any other test},
 \end{cases}
\]
then with positive probability all tests are passed. For a test of the
upper bound alone we may take for $\mu$ any upper bound on the mean,
and for a test of the lower bound alone any positive lower bound on the
mean.
\end{lemma}

\begin{proof}
A failure has probability at most $2\exp(-\varepsilon^2\mu/3)$ by
\eqref{eq:chernoff} and the remark following it, also for a
one-sided test with a bound on the mean.

Use values $\exp(-250j)$ on the expansion sets and $\exp(-130)$
on the other sets. By Lemma~\ref{lem:lists} each vertex belongs
to at most $10^{33}(10^{71})^{j-1}\le\exp(165j)$ expansion sets
of order $gj$, each tested at most ten times, and in at most $10^{26}$
other test sets. Hence the sum of the values of the tests involving any
one variable is at most
\[
 10\sum_{j\ge1}\exp(-85j)+10^{26}\exp(-130)<10^{-30}.
\]
An expansion test involves at most $10^{29}j$ variables. Thus the
product in~\eqref{eq:lll-product} is at least $\exp(-0.2j)$ for
this test and at least $\exp(-0.2)$ for any other test. Since
\[
 2\exp(-800j/3)\le\exp(-250.2j),\qquad
 2\exp(-400/3)\le\exp(-130.2),
\]
Lemma~\ref{lem:lll} proves the assertion.
\end{proof}
\subsection{Joining parts of a sample by short paths}\label{sec:tough}

Suppose that every independent set has many neighbors in a sample
$W$. How can we bound the number of components left after deleting a
set of vertices? We first find disjoint sets in $W$, called
\defn{pieces}, for which we already have such a bound. We assign the remaining
vertices of $W$ to these pieces. Each piece together with the
vertices assigned to it forms a \defn{node}. We then join the
nodes by several trees, using short paths for their edges.
We shall need the same partition into nodes for all the trees.

\subsubsection{Choosing the pieces}

We use the following simple observation several times. We choose
disjoint pieces of order at least $m$ satisfying~\eqref{eq:splitcost}
below, and we want a large independent set among the remaining vertices.
We give each set a weight $\phi$ depending only on its order. If
deleting $S$ from $G[Y]$ leaves components of larger total weight than
$Y$, then the union of independent sets of these components is an
independent set of $G[Y]$.

\begin{lemma}\label{lem:splitcost}
Let $W$ be a vertex set in a graph $G$, $m$ a positive integer
and $\phi$ a positive function on the positive integers.
Suppose that every nonempty $X\subseteq W$
of order less than $m$ satisfies
\[
           \alpha(G[X])\ge\phi(|X|).
\]
Let $\mathcal X$ be a maximal family of disjoint sets $X\subseteq W$ of order
at least $m$ satisfying
\begin{equation}\label{eq:splitcost}
 \sum_{H}\phi(|V(H)|)
          \le\phi(|X|)\qquad(S\subseteq X),
\end{equation}
where $H$ runs over the components of $G[X]-S$.
Then $\alpha(G[Y])\ge\phi(|Y|)$ for every nonempty set $Y$
of vertices of $W$ outside the members of $\mathcal X$.
\end{lemma}

\begin{proof}
Suppose $Y$ is a smallest counterexample. Then $|Y|\ge m$, since sets
of order less than $m$ satisfy the bound by hypothesis. As $Y$ is
disjoint from the members of $\mathcal X$, the maximality of $\mathcal X$
shows that some $S\subseteq Y$ violates~\eqref{eq:splitcost}, with
$Y$ in place of $X$. Each component $H$ of $G[Y]-S$ has smaller order
than $Y$, since otherwise $S=\emptyset$, $H=G[Y]$ and equality holds
in~\eqref{eq:splitcost}. By the minimality of $Y$, each component $H$
satisfies $\alpha(H)\ge\phi(|V(H)|)$. The union of independent sets of
the components is independent. Thus
\[
 \alpha(G[Y])\ge\sum_H\alpha(H)
             \ge\sum_H\phi(|V(H)|)>\phi(|Y|),
\]
a contradiction.
\end{proof}

Condition~\eqref{eq:splitcost} is unchanged when $\phi$ is multiplied
by a positive constant. For example, let $\phi(b)$ be a positive
multiple of $b+a$, where $a>0$. If $G[X]-S$ has $r$ components, then
$\sum_H(|V(H)|+a)-(|X|+a)=a(r-1)-|S|$.
Thus~\eqref{eq:splitcost} says exactly that $r\le1+|S|/a$.
For a multiple of $b+2a$ it gives $|S|\ge 2a(r-1)\ge ar$ for $r\ge2$,
so each member of $\mathcal X$ induces an $a$-tough graph.

\subsubsection{Paths to the pieces}\label{subsec:trees-paths}

A path joining two nodes need not meet either piece. We prepare
a path in $W$ from every possible end to its piece, before we
know which ends will be used. The point of the next lemma is
that every vertex of $W$ lies on at most two of the resulting walks
between pieces, over all the trees together.

\begin{lemma}\label{lem:route}
Let $W$ be a nonempty vertex set of a graph $G$, and let the
pieces be disjoint nonempty subsets of $W$. Write $B$ for the
vertices of $W$ in no piece. Suppose that
\begin{equation}\label{eq:children}
 |N_G(X)\cap W|\ge3|X|\qquad(X\subseteq B).
\end{equation}
There is a partition of $W$ into nodes, each containing exactly
one piece, with the following property.

Let $G'$ be obtained from $G$ by adding any edges, possibly none.
Suppose that we have $j\ge1$ trees, each spanning the nodes.
Each tree edge is represented by a path in $G'$ with ends in
the two nodes and interior outside $W$. All these paths over all
trees are disjoint. Let $U\subseteq V(G)$ contain $W$ and the vertices of all
the paths. For $S\subseteq U$, set
\[
 d=\sum_X\max\{0,c(G'[X]-S)-1\},
\]
where $X$ runs over the pieces. Then at most $1+d+2|S|/j$
components of $G'[U]-S$ meet the pieces.
\end{lemma}

\begin{proof}
From every vertex of $W$ we construct a path to a piece along arcs to
children, and we let each node consist of a piece and the starting
vertices of the paths ending in it. Each vertex then lies on few of the
walks joining pieces, and this bounds the number of components.

Apply Hall's theorem with three copies of each vertex of $B$ on
one side and $W$ on the other. By~\eqref{eq:children}, we can
assign three neighbors in $W$ to each vertex of $B$ as children,
with no child assigned twice. Direct the edges toward the children.
Since every vertex has indegree at most one, the directed cycles
are disjoint. Delete an arc of each directed cycle, including
cycles of length two. Each vertex of $B$ lies on at most one of these
cycles, so it keeps at least two of its three outgoing arcs. Retain
two outgoing arcs at each vertex of $B$.

Start one path at every vertex of $W$, stopping each path as soon
as it reaches a piece. In particular a path starting in a piece
has length zero. Process the vertices in a topological order of
the remaining directed graph. At a vertex $v\in B$, extend the path
starting at $v$ along one outgoing arc, and the path arriving at $v$,
if there is one, along the other. Indeed, at most one path can
arrive, since at most one arc enters $v$ and, by induction along the
order, no arc has carried two paths. At a vertex of a piece at most one path can arrive as well.
Every path ends in a piece, since the directed graph is finite and
acyclic and every vertex of $B$ has two outgoing arcs. Hence there is at least one
piece. Group the starting vertices by their destination piece
to obtain the nodes.

Extend the path representing each tree edge at both ends by the
paths just constructed. This gives a walk joining the two pieces.
Since the ends of the representing paths are all distinct, each
path to a piece is used at most once. Each vertex $w\in W$ lies on at
most two of the paths to the pieces, namely the path starting at $w$
and at most one path arriving at $w$. Thus $w$ lies on at most two of
the walks. Each vertex outside $W$ lies on at most one walk, since the
representing paths are disjoint. Figure~\ref{fig:piece-tree} shows why a vertex can
lie on two walks even when their ends are assigned to different
pieces.

\begin{figure}[!htbp]
\centering
\begin{tikzpicture}[of diagram]
 \draw[of region] (-.45,-1.23) rectangle (1.18,1.23);
 \draw[of region] (8.34,.43) rectangle (9.94,1.23);
 \draw[of region] (8.34,-1.23) rectangle (9.94,-.43);
 \node[of math] at (.36,0) {$X_1$};
 \node[of math] at (9.52,.83) {$X_2$};
 \node[of math] at (9.52,-.83) {$X_3$};
 \draw[of red] (.68,.83)--(2.28,.83)--(3.88,.83);
 \draw[of blue] (.68,-.83)--(3.88,-.83)--(5.96,0);
 \draw[of redarc] (3.88,.83)--(5.96,0);
 \draw[of redarc] (5.96,0)--(8.82,.83);
 \draw[of bluearc] (5.96,0)--(8.82,-.83);
 \foreach \x/\y in {.68/.83,.68/-.83,2.28/.83,3.88/.83,
                     3.88/-.83,5.96/0,8.82/.83,8.82/-.83}
   \node[of vertex] at (\x,\y) {};
 \node[of math,above] at (3.88,.91) {$u$};
 \node[of math,below] at (5.96,-.12) {$v$};
\end{tikzpicture}
\caption{Two edges of a tree, with the three pieces boxed.
The solid path from $X_1$ ends at $u$ and continues along the
arcs through $v$ to $X_2$. The dashed path from $X_1$ ends at $v$
and continues to $X_3$. Thus $u$ belongs to the node of $X_2$,
although its path passes through a vertex of the node of $X_3$.
Only the arcs used for these two extensions are shown.}\label{fig:piece-tree}
\end{figure}
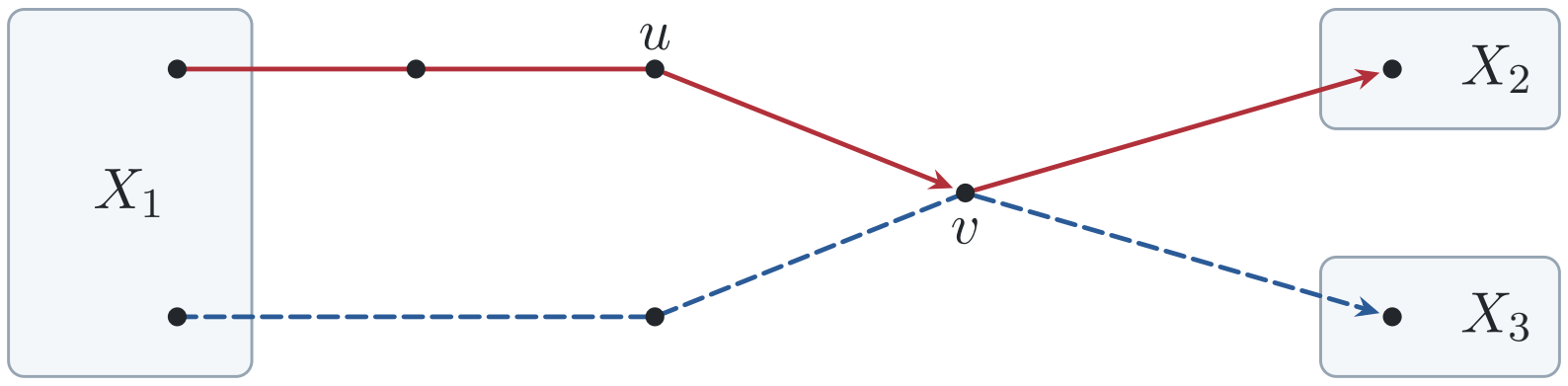

There is one walk for each edge of each of the $j$ trees. Since each
vertex of $S$ lies on at most two walks, at most $2|S|$ walks meet $S$.
Hence some tree $T$ has at most $2|S|/j$ edges whose walks meet $S$. Form a forest $F$
as follows. Its vertices are the components of $G'[X]-S$ for all pieces
$X$, together with one further vertex for each piece $X\subseteq S$. For
each edge of $T$ whose walk avoids $S$, the walk joins vertices of two
pieces $X,X'$ outside $S$. Add to $F$ an edge between the components of
$G'[X]-S$ and $G'[X']-S$ containing these two vertices. Then $F$ is a
forest. Indeed, distinct edges of $F$ come from distinct edges of $T$,
and mapping each vertex of $F$ to its piece turns a cycle of $F$ into a
nonempty closed trail in the tree $T$, which is impossible. If $p$ is
the number of pieces, then $F$ has $p+d$ vertices and at least
$p-1-2|S|/j$ edges, so $c(F)\le1+d+2|S|/j$. The walk of each edge of $F$
avoids $S$, so the two components it joins lie in one component of
$G'[U]-S$. Hence at most $c(F)$ components of $G'[U]-S$ meet the pieces,
proving the lemma.
\end{proof}

\subsubsection{Toughness from trees}

For ordinary toughness we count one vertex in each component.
Later, when we match the roots, we shall need to count up to
$\ell$ vertices in each component. The same proof works for
both counts. We explain first what is needed for $\ell=1$.

\begin{lemma}\label{lem:forest}
Let $G$ be a graph, $m,a$ positive integers and $\rho>0$. Suppose
that $\emptyset\ne W\subseteq V(G)$ satisfies
\begin{equation}\label{eq:access}
 |N_G(I)\cap W|\ge \rho|I|\qquad\text{for every independent set $I$ of $G$}.
\end{equation}
In either case below there is a partition of $W$ into nodes of
order at least $m$ with the following property. Let $G'$ be
obtained from $G$ by adding any edges, possibly none. Suppose
we have $j$ trees on the nodes, their disjoint representing paths
in $G'$ and a set $U$ as in Lemma~\ref{lem:route}. For $S\subseteq U$
let $H=G'[U]-S$.

\smallskip\noindent\textup{(1) Counting components.}
If $\rho\ge3(m+a)$, then every $S\subseteq U$ with $c(H)\ge2$ satisfies
\begin{equation}\label{eq:forest-exact}
 c(H)\le2|S|\left(\frac1a+\frac2j+\frac3{2\rho}\right).
\end{equation}
In particular $G'[U]$ is $(j/8)$-tough if $a\ge j$ and
$(j/4.1)$-tough if $a=m\ge100j$.

\smallskip\noindent\textup{(2) Counting up to $\ell$ vertices per component.}
Let $\ell$ be a positive integer with $a\ge\ell$ and $m\ge2\ell$.
Suppose that every nonempty $X\subseteq V(G)$ of order $b<m$
contains an independent set of order at least
\[
 3\big(b+a\min\{b/\ell,1\}\big)/\rho .
\]
Then
\[
 c_\ell(H)\le \ell+\ell\left(\frac3a+\frac8j\right)|S|\qquad(S\subseteq U).
\]
\end{lemma}

\begin{proof}
We choose the pieces by Lemma~\ref{lem:splitcost}, form the nodes by
Lemma~\ref{lem:route}, and then bound the number of components of $H$
by considering the pieces separately.

In (1) set $\ell=1$. To see why the function in (2) is useful,
notice that $\min\{b/\ell,1\}$ counts a component of order $b$
in units of $\ell$ vertices, counting at most one unit. In both
cases choose the pieces in $W$ by
Lemma~\ref{lem:splitcost} with
\[
          \phi(b)=3\big(b+a\min\{b/\ell,1\}\big)/\rho .
\]
In (1), every nonempty set of order $b<m$ contains an independent set of
order $1\ge3(b+a)/\rho=\phi(b)$, since $\rho\ge3(m+a)$. In (2), the
hypothesis of the lemma is exactly the requirement on sets of order
less than $m$.
Let $B$ be the set of vertices of $W$ in no piece. By
Lemma~\ref{lem:splitcost}, every nonempty $Y\subseteq B$ contains an
independent set $I$ with $|I|\ge\phi(|Y|)\ge3|Y|/\rho$.
By~\eqref{eq:access}, $|N_G(Y)\cap W|\ge|N_G(I)\cap W|\ge\rho|I|\ge3|Y|$.
Thus~\eqref{eq:children} holds, and we take the partition of
Lemma~\ref{lem:route}. Each node contains a piece and so has order at
least $m$.

\smallskip\noindent\emph{Components meeting the pieces.}
In each piece $X$ we keep the components of $G'[X]-S$ of order at least
$\ell$, which we call \defn{kept parts}, and set aside the vertices of
the other components of $G'[X]-S$. Apply~\eqref{eq:splitcost} to $X$
with $X\cap S$ in place of $S$, and multiply by $\rho/3$. The orders of
the components of $G[X]-S$ sum to $|X|-|X\cap S|$, the sum of
$\min\{b/\ell,1\}$ over their orders $b$ is $c_\ell(G[X]-S)/\ell$, and
$\min\{|X|/\ell,1\}=1$ since $|X|\ge m\ge\ell$. Thus~\eqref{eq:splitcost}
says
\[
 |X|-|X\cap S|+\frac a\ell c_\ell(G[X]-S)\le |X|+a.
\]
Cancel $|X|$ and use the fact that adding edges cannot increase
the count. This gives
\[
 c_\ell(G'[X]-S)\le c_\ell(G[X]-S)\le\ell+(\ell/a)|X\cap S| .
\]
Each kept part contributes $\ell$ to $c_\ell(G'[X]-S)$, and each vertex
set aside contributes one. Thus at most
$1+|X\cap S|/a$ components are kept. If we keep at least one, at most
$(\ell/a)|X\cap S|\le |X\cap S|$ vertices are set aside. If we keep none,
then all of $X\setminus S$ is set aside and
$c_\ell(G'[X]-S)=|X|-|X\cap S|$. In (2) we then have
$2\ell-|X\cap S|\le |X|-|X\cap S|\le\ell+|X\cap S|$, since $|X|\ge m\ge2\ell$
and $a\ge\ell$. Hence $\ell\le2|X\cap S|$, and at most
$\ell+|X\cap S|\le3|X\cap S|$ vertices are set aside. In (1) no vertices
are ever set aside.

Let $S'$ consist of $S$ and all vertices set aside. We have
$S'=S$ in (1) and $|S'|\le4|S|$ in (2). Apply Lemma~\ref{lem:route}
with $S'$ in place of $S$. The components of $G'[X]-S'$ are the kept
parts in $X$, so there $d\le\sum_X|X\cap S|/a\le|S|/a$. Hence at most
\[
                   1+|S|/a+2|S'|/j
\]
components of $G'[U]-S'$ meet kept parts. Every component of $H$
meeting a kept part contains such a component of $G'[U]-S'$, and
distinct components of $H$ contain distinct ones. Hence at most this
many components of $H$ meet kept parts.

\smallskip\noindent\emph{The other components.}
Let $Y$ consist of the vertices of $W\setminus S'$ in the components
of $H$ meeting no kept part. Every vertex of a piece outside $S'$ lies
in a kept part, so $Y\subseteq B$. A neighbor in $W$ of a vertex of $Y$
lies in $S$ or in the same component of $H$, and hence lies in $S'$ or
in $Y$. By~\eqref{eq:children}, $3|Y|\le|Y|+|S'|$. From each component
$K$ of $H$ meeting no kept part choose $\min\{|V(K)|,\ell\}$ vertices.
These components are not joined by edges of $G$, so a union of
independent sets of $G$ on the vertices chosen from different components
is independent in $G$. Its neighbors in $W$ also lie in $Y\cup S'$, so
by~\eqref{eq:access} its order is at most
\[
                   (|Y|+|S'|)/\rho\le3|S'|/(2\rho),
\]
since $|Y|\le|S'|/2$.

In (1) we took one vertex per component, and these vertices form an
independent set. Hence at most $3|S|/(2\rho)$ components of $H$ meet no
kept part, and
$c(H)\le1+|S|/a+2|S|/j+3|S|/(2\rho)$. This proves~\eqref{eq:forest-exact},
since $c\le2(c-1)$ for $c\ge2$. For the toughness bounds note that
$3/(2\rho)\le1/(2(m+a))$. If $a\ge j$, the right side
of~\eqref{eq:forest-exact} is at most $2|S|(1/j+2/j+1/(2j))<8|S|/j$. If
$a=m\ge100j$, it is at most $2|S|(0.01+2+0.0025)/j<4.1|S|/j$.

In (2), among the $b'$ vertices taken from one component we can
choose an independent set of order at least $3ab'/(\rho\ell)$, by
the hypothesis applied to these $b'\le\ell<m$ vertices. The union of
these independent sets has order at most $3|S'|/(2\rho)$, so the sum of
the numbers $b'$ is at most $\ell|S'|/(2a)$. Each component of $H$
meeting a kept part contributes at most $\ell$ to $c_\ell(H)$, and each
other component contributes its number $b'$. Since $|S'|\le4|S|$, we
obtain
\[
 c_\ell(H)\le\ell\left(1+\frac{|S|}a+\frac{2|S'|}j
                      +\frac{|S'|}{2a}\right)
 \le \ell+\ell\left(\frac3a+\frac8j\right)|S|.\qedhere
\]
\end{proof}

\subsubsection{Joining the nodes by paths of length at most three}\label{subsec:join}

We now find the trees required in Lemma~\ref{lem:forest}. In one
application we also have to join several disjoint starting sets
using a separate tough subgraph. We explain first the common
reason why paths of length at most three suffice.

\smallskip\noindent\emph{Counting components on the nodes.}
Let a nonempty \defn{starting set} $W\subseteq V(G)$ be partitioned
into nodes. Let $L=V(G)$ or $L\subseteq V(G)\setminus W$.
Form the multigraph on the nodes with one edge for each path
of length at most three joining distinct nodes, with interior
in $L\setminus W$. Let $S\subseteq V(G)$, and let a submultigraph be given
that contains the edges of all such paths avoiding $S$. Suppose also
that every vertex of $(L\setminus W)\setminus S$ has a neighbor in
$W\setminus S$.

\begin{figure}[!htbp]
\centering
\begin{tikzpicture}[of diagram]
\draw[of region] (0,0) rectangle (1.8,1.4);
\draw[of region] (5.4,0) rectangle (7.2,1.4);
\node[of label] at (.9,-.3) {node of label $1$};
\node[of label] at (6.3,-.3) {node of label $2$};
\draw[of gray,dash pattern=on 2pt off 1.5pt] (-.3,-.65) rectangle (7.5,1.75);
\node[of label,anchor=north west] at (-.25,1.72) {$W$};
\coordinate (u) at (1.4,.9); \coordinate (v) at (5.8,.9);
\coordinate (a) at (2.9,2.6); \coordinate (b) at (4.3,2.6);
\draw[of edge] (u)--(a); \draw[of red] (a)--(b); \draw[of edge] (b)--(v);
\foreach \p in {u,v,a,b} \node[of vertex] at (\p) {};
\node[of label,below=2pt] at (u) {$u$};
\node[of label,below=2pt] at (v) {$v$};
\node[of label,above=2pt] at (a) {$y$};
\node[of label,above=2pt] at (b) {$y'$};
\node[of label] at (3.6,3.15) {$L\setminus W$};
\end{tikzpicture}
\caption{Adjacent vertices receive the same label. The adjacent vertices $y,y'$
of $L\setminus S$ outside $W$ have neighbors $u,v\in W\setminus S$. If $u$
and $v$ had different labels, the path $uyy'v$ of length three would
avoid $S$, so its edge would lie in the submultigraph and join two nodes
of different labels, which is impossible.}\label{fig:labels}
\end{figure}
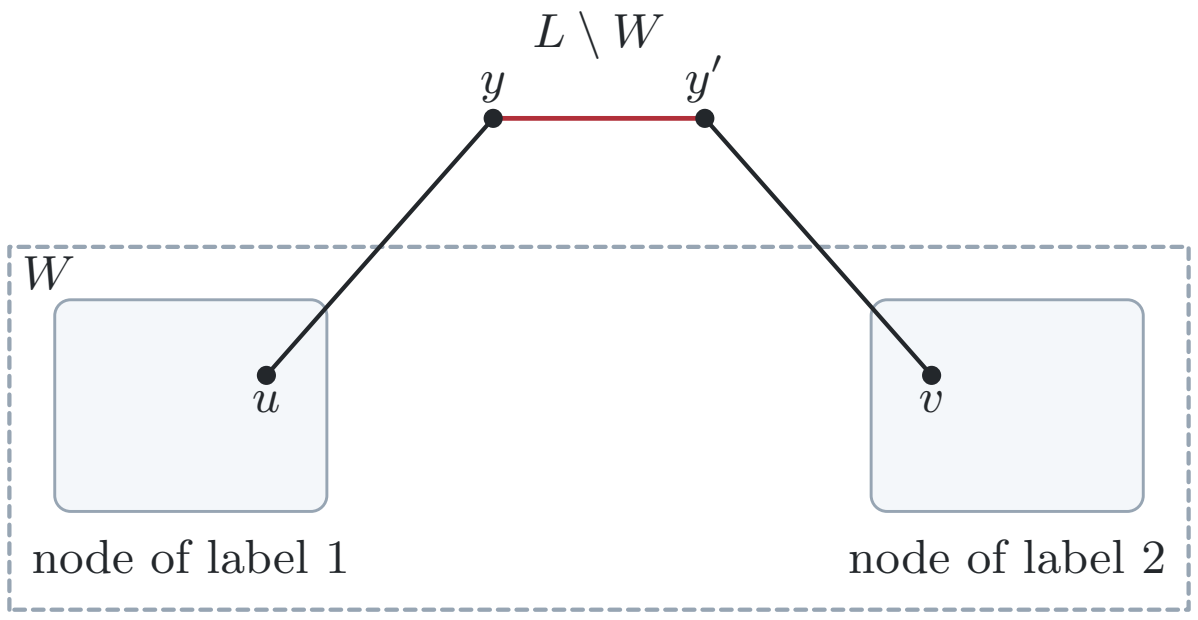

Give the nodes in each component of this submultigraph the same
label, different for different components. Each vertex of
$W$ receives its node's label, even if it lies in $S$. Give each vertex of
$(L\setminus W)\setminus S$ the label of one of its neighbors
in $W\setminus S$. All these neighbors have the same label, since
two neighbors with different labels lie in different nodes and would
give a path of length two avoiding $S$ between these nodes. Adjacent
vertices of $L\setminus S$ have the same label as well
(Figure~\ref{fig:labels}). Indeed, replace
each of them that lies outside $W$ by a neighbor in $W\setminus S$. If
the labels differed, the resulting two vertices of $W$ would be distinct
and joined by a path of length at most three avoiding $S$, with interior
in $L\setminus W$, between nodes of different labels.
Thus every component of $G[L]-S$ has a single label. It remains
to count labels missing from $L\setminus S$.

\begin{lemma}\label{lem:join}
Let $G$ be a graph, $j,m$ positive integers and $t>0$. Let
$L\subseteq V(G)$ be such that $G[L]$ is $t$-tough, and let $j$
partitions of nonempty starting sets into nodes of order at least $m$
be given as in one of the following cases. Then there is a spanning
tree on the nodes of each partition. Each tree edge is represented by a
path of length at most three that joins the two nodes and has its
interior in $L\setminus W$, where $W$ is the starting set of the
partition. All the paths over all the trees are disjoint.

\smallskip\noindent\textup{(1) A common starting set.}
Here $L=V(G)$, and all $j$ partitions are the same partition of one
starting set $W$. Suppose that for each $X\subseteq W$ at most $b|X|$
vertices $v$ outside $W$ satisfy $N_G(v,W)\subseteq X$.
Let a family of test sets be given such that the union of the
test sets through any one vertex has order at most $d$. Assume
$b,d\ge0$ and
\begin{equation}\label{eq:pathcost}
 4j\left(\frac{2+d+b}{t}+\frac1m\right)\le1 .
\end{equation}
Then we can also choose the paths so that at most one of them has its
interior meeting any given test set.

In this case, in place of $t$-toughness of $G$ it suffices to have
\[
        c_m(G-S)\le m+(m/t)|S|\qquad(S\subseteq V(G)).
\]
Indeed this holds for a $t$-tough graph since $c_m\le m c$.
The choices can be made simultaneously in disjoint graphs, even for
test sets meeting several of them, and $j,t,m$ may differ between these
graphs if~\eqref{eq:pathcost} holds with the largest values of $j/t$
and of $j/m$.

\smallskip\noindent\textup{(2) Disjoint starting sets.}
Here $L,W_1,\ldots,W_j$ are nonempty and pairwise disjoint, and the
$i$th partition is a partition of $W_i$. Let $F$ be a $\theta$-factor of $G$,
$\theta\ge1$. Suppose that there are reals $\mu,\lambda>0$ and
$\alpha_1,\ldots,\alpha_j$ such that for $i\in[j]$, $v\in L$ and $w\in W_i$
we have
\[
 0<\mu \theta\le |N_F(v,W_i)|\le\alpha_i \theta,\qquad
 0<\lambda \theta\le |N_F(w,L)| .
\]
We require
\begin{equation}\label{eq:separatecost}
 4\left(\frac{j+1/\mu}{t}
        +\frac{1+\sum_{i=1}^j\alpha_i/\lambda}{m}\right)\le1 .
\end{equation}

\smallskip\noindent\textup{(3) Additional neighbors in (1).}
Suppose each graph in \textup{(1)} has a $\theta$-factor $F$ with
$|N_F(v,W)|\le \theta/4$ at every vertex $v$. Let $\eta$ be a positive
integer with $8\eta\le \theta$. If~\eqref{eq:pathcost} holds with
$d+2+3\eta$ in place of $d$, we can also give each internal vertex
$v$ of the paths a set of $\eta$ neighbors in $N_F(v)\setminus W$,
all these sets disjoint from one another and from all the paths.
\end{lemma}

In \textup{(1)} we may take $b=1/\mu$ if every vertex outside
$W$ has at least $\mu \theta>0$ neighbors in $W$ in a $\theta$-factor.
Indeed, the factor has at most $\theta|X|$ edges at vertices of $X$, and
each vertex $v\notin W$ with $N_G(v,W)\subseteq X$ is an end of at least
$\mu\theta$ of them. Alternatively, we may take for $b$ the largest number
of vertices outside $W$ assigned to one vertex of $W$, when each vertex
outside $W$ is assigned one of its neighbors in $W$.

\begin{proof}[Proof of Lemma~\ref{lem:join}]
For each partition take a separate copy of the multigraph described
above. In their disjoint union declare two edges to conflict if
their paths meet or if their interiors meet a common test set. Given
$h$ conflicts, delete their edges and all edges in conflict with
any of them. We will show that the remaining multigraph has at most
$h$ more components than there are copies. Taking $h=0$ shows that
every copy is connected. Lemma~\ref{lem:conflict} will then
give the desired trees.

\smallskip\noindent\emph{A common starting set.}
The $h$ conflicts involve at most $2h$ paths. Collect their ends
in a set $X$ and their internal vertices in a set $Y$. Add to
$Y$ all vertices outside the starting sets that lie on test sets
through those internal vertices. Each path has two ends and at most two
internal vertices, and the test sets through one vertex have at most
$d$ vertices in all. Hence
\[
 |X|\le4h,\qquad |Y|\le4(1+d)h .
\]
The edge of every path avoiding $X\cup Y$ is not deleted, since such a
path meets none of the $2h$ paths and its interior meets none of their
test sets. In a given graph
write $X_G,Y_G$ for its portions of the sets. Place in $S$ the
vertices of $X_G\cup Y_G$ and also the vertices outside $W$ with
all their neighbors in $W$ in $X_G$. Thus
$|S|\le(1+b)|X_G|+|Y_G|$ and $S\cap W=X_G$. Every path avoiding $S$
avoids $X\cup Y$, so its edge is not deleted, and every vertex of
$V(G)\setminus(W\cup S)$ has a neighbor in $W\setminus S$. Thus the
labeling above applies to the remaining edges of each copy.

Suppose that a copy in the graph $G$ has $r$ components after these
deletions, and label the vertices as above. For each label choose $m$
vertices of $W$ with this label, possibly in $X_G$. This is possible
since each node has order at least $m$. Every component of $G-S$ has a
single label, so it contains at most $m$ chosen vertices. Hence
\[
 rm\le |X_G|+c_m(G-S)\le |X_G|+m+(m/t)|S|.
\]
Thus $r-1\le|X_G|/m+((1+b)|X_G|+|Y_G|)/t$. Summing over the $j$ copies
in each graph and over the graphs, the total number of components in
excess of one per copy is at most
\[
 \left(\max\frac jt\right)\big((1+b)|X|+|Y|\big)
       +\left(\max\frac jm\right)|X|
 \le4h\left((2+d+b)\max\frac jt+\max\frac jm\right)\le h ,
\]
where the maxima are taken separately over the graphs. The last
inequality is~\eqref{eq:pathcost} with the largest values of $j/t$ and of
$j/m$, as assumed.

\smallskip\noindent\emph{Disjoint starting sets.}
There are no test sets here. With $X,Y$ as before, $Y\subseteq L$
and $|Y|\le4h$, so $\sum_i|X\cap W_i|\le4h$.
For the $i$th partition take $S$ to consist of $(X\cap W_i)\cup Y$ and
the vertices $v\in L$ with $N_F(v,W_i)\subseteq X$.
There are at most $|X\cap W_i|/\mu$ such $v$, since each of them has at
least $\mu\theta$ neighbors in $X\cap W_i$ along $F$, while the vertices
of $X\cap W_i$ are incident with at most $\theta|X\cap W_i|$ edges of $F$. The edges of the paths for this
partition avoiding $S$ are not deleted, since these paths cannot meet the
other starting sets and hence avoid $X\cup Y$.

Since $G[L]$ is $t$-tough, $G[L]-S$ has at most
$1+(|Y|+|X\cap W_i|/\mu)/t$ components, so at most this many labels
occur on $L\setminus S$. Suppose that no vertex of $L\setminus S$ has the
label of a vertex $w\in W_i\setminus X$. Then $N_F(w,L)\subseteq S$,
since a vertex of $N_F(w,L)\setminus S$ would receive the label of its
neighbor $w$. In
fact $N_F(w,L)\subseteq Y$, since every $v\in N_F(w,L)$ has the neighbor
$w\notin X$ in $W_i$ along $F$. Counting edges of
$F$ from $Y$ to $W_i$ bounds the number of such $w$ by
$\alpha_i|Y|/\lambda$. Each label missing from $L\setminus S$ belongs to
at least $m$ vertices of $W_i$, each in $X$ or of this kind. Thus the
number of components in this copy, which is the number of labels, is at
most
\[
 1+\frac{|Y|+|X\cap W_i|/\mu}{t}
  +\frac{|X\cap W_i|+\alpha_i|Y|/\lambda}{m}.
\]
Summing over $i$ and using $|Y|\le4h$ and $\sum_i|X\cap W_i|\le4h$
gives at most
\[
 j+4h\left(\frac{j+1/\mu}t+\frac{1+\sum_i\alpha_i/\lambda}m\right)\le j+h
\]
by~\eqref{eq:separatecost}.

\smallskip\noindent\emph{Additional neighbors.}
In (1) make a separate edge for each choice of a path and
sets of $\eta$ neighbors as required at its internal vertices.
The sets must be disjoint and avoid the path. Declare two
edges in conflict also if a set of one meets a set or the path
of the other.

For $h$ conflicts form $X,Y$ as in (1). Let $Z$ be the set
of internal vertices of the at most $2h$ paths and their chosen
neighbors. Then $|Z|\le4h(1+\eta)$ and $Z$ misses the starting
sets. Add to $Y$ all of $Z$ and all vertices $v$ outside the
starting sets with $|N_F(v,Z)|\ge \theta/2$, using the union of the
factors. There are at most $2|Z|$ vertices of the latter kind.
Since the internal vertices are already in $Y$, we now have
\[
 |Y|\le 4h(1+d)+4h\eta+8h(1+\eta)=4h(1+d+2+3\eta).
\]
For every path avoiding $X\cup Y$ there is a choice of neighbor sets whose
edge is not deleted.
Indeed at each internal vertex $v$ there are
$|N_F(v)\setminus(W\cup Z)|>\theta/4\ge2\eta$ choices. Choose $\eta$
neighbors for the first internal vertex, avoiding the second
if present. At the second avoid the first and its chosen
neighbors, which excludes at most $\eta+1$ of at least $2\eta+1$
candidates. All these choices avoid the ends in $X$ since
$X$ lies in the starting sets. Thus the same count as in (1)
applies with $d+2+3\eta$ in place of $d$.
\end{proof}

\subsubsection{Deciding later which paths to use}

In two applications we shall see some test sets only after we have
chosen the joining paths. We can accommodate these test sets by
first finding more trees than we need. The following observation
allows us to choose the trees again without introducing a single
new path.

\begin{lemma}\label{lem:rechoose}
Suppose we have $100j$ spanning trees on the same nodes with
disjoint paths of length at most three representing their edges.
Let disjoint test sets of at most six vertices each be given. Then we
can form $j$ spanning trees on these nodes from the given paths, using
each path at most once. Moreover, each test set meets the interior of
at most one of the paths used.
\end{lemma}

\begin{proof}
Take $j$ copies of the union of the $100j$ trees, keeping parallel
edges distinct. Declare two edges to conflict if they represent
the same path or the interiors of their paths meet a common test set.
A path has at most two internal vertices, each in at most one test set,
and each test set meets at most six of the disjoint paths. Hence an edge
conflicts only with copies of the same path and of at most $2\cdot6$
other paths. The $h$ conflicts involve at most $2h$ paths, so deleting
their edges and all edges conflicting with them deletes only copies of
at most
\[
 2h(1+2\cdot6)=26h
\]
of the given paths. Each path represents an edge of exactly one of the
$100j$ trees, so by averaging some tree has at most $26h/(100j)$ edges
represented by these paths. Its other edges are present in every
copy, so each copy has at most $1+26h/(100j)$ components, and all copies
together have at most $26h/100$ more components than copies.
Lemma~\ref{lem:conflict} gives a spanning tree in each copy with no two
edges in conflict. These $j$ trees use each path at most once, and each
test set meets the interior of at most one of the paths used.
\end{proof}

\subsubsection{The reserve at level one}

Within a module $D$ we shall use the reserve $R_D$ for a matching
and the core $D\setminus R_D$ for a path cover. At level one each
vertex of the reserve will be the center of a star with $\Lambda$
leaves in the core. We give each center $4\Lambda$ leaves now, since later
only a quarter of them will be guaranteed to lie in $W'$.

From now on let $\tau=3\cdot10^{25}=20000\Lambda$, with $\Lambda$ as
in~\eqref{eq:parameters}. We allow additional
test sets of orders between $2\cdot10^6$ and $10^{13}$, with at most
$2\cdot10^{13}$ of them containing any one vertex. They may meet
several modules and contain vertices outside them. We want the reserves
to contain only a small fraction of each such set.

\begin{lemma}\label{lem:firstreserve}
Let $G$ be a graph, and let $\mathcal D$ be a family of disjoint sets $D\subseteq V(G)$ such that
each $G[D]$ is $\tau$-tough and has order at least $\tau+1$. In each $D$ there is a set $R_D$ of positive even
order such that $G[R_D]$ is $2$-tough and every independent set
$I$ of $G[D]$ has at least $4|I|$ neighbors in $R_D$. The vertices
of $R_D$ can be given pairwise disjoint sets of $4\Lambda$ neighbors in
$D\setminus R_D$. The union of the sets $R_D$ meets every additional
test set in at most $0.0015$ times its order.
\end{lemma}

\begin{proof}
The centers will be of two kinds: the vertices of a random sample $W$,
and the internal vertices of short paths joining the nodes of $W$. We
first choose the sample and give its vertices lists of leaves. Next we join the nodes of the sample
by short paths. We give the internal vertices their leaves at the
same time as we choose the paths, by Lemma~\ref{lem:join}(3).

In each $G[D]$ take a $\tau$-factor $F$ by Theorem~\ref{thm:ejks},
since $\tau$ is even. By Lemma~\ref{lem:independent}, every
independent set $I$ of $G[D]$ satisfies $|N_G(I)\cap D|\ge\tau|I|\ge1.04g|I|$
with $g=0.96\tau$, so Lemma~\ref{lem:lists} gives expansion sets of $G[D]$
with parameter $g$. Sample vertices
independently with probability $p=1/(12\Lambda)$, writing $W$ for
the sample in a given module. On the expansion sets and the
neighborhoods in $F$ require counts between a quarter and twice
their means. On each additional test set of size $r$ require at most
$r/2000$ vertices in the union of the samples.

Indeed in Lemma~\ref{lem:sample-rule} relative error $3/4$ suffices
for the first two tests, since $pg=1600$ and $p\tau>1600$: an expansion
set of order $gj$ gives $(3/4)^2\cdot1600j=900j\ge800j$, and a
neighborhood gives more than $900\ge400$. For the
last test use the upper bound $r/4000\ge500$ on the mean and $\varepsilon=1$. The tests
apart from the expansion sets have incidence at most $\tau+2\cdot10^{13}<10^{26}$.
We obtain
\[
 |N_G(I)\cap W|\ge0.98pg|I|/4\ge360|I|
\]
for every independent set $I$ in the module, since $W$ contains at
least a quarter of the mean $p|E|$ of every expansion set $E$. Since
every neighborhood in $F$ contains at most $2p\tau$ vertices of $W$, each
vertex in $W$ has at least $(1-2p)\tau$ neighbors in $D\setminus W$ along
$F$, and each vertex of $D\setminus W$ has at most $2p\tau$ neighbors in
$W$ along $F$. Counting the edges of $F$ between a set $X\subseteq W$ and
$D\setminus W$ gives $|N_F(X)\setminus W|\ge((1-2p)/(2p))|X|$. As
$(1-2p)/(2p)=6\Lambda-1$, Hall's theorem gives the vertices of $W$
disjoint sets of $6\Lambda-1$ neighbors outside $W$.

Apply Lemma~\ref{lem:forest}(1) to $G[D]$ and $W$ with $\rho=360$, $a=48$
and $m=72$, which is possible since $360=3(72+48)$.
Split the sets of $6\Lambda-1$ neighbors and the additional test sets into parts
of orders from $2000$ to $3999$, adding any remainder to the last
part. The parts through any vertex have union of order at most
$d=4000(2\cdot10^{13}+1)<\Lambda$. Apply Lemma~\ref{lem:join}(3) with these
parts, factor $F$, toughness $\tau$, $j=12$, $b=4/p$ and $24\Lambda$ in place of $\eta$.
Every vertex outside $W$ has at least $p\tau/4$ neighbors in $W$ along
$F$, so we may take $b=4/p$ by the remark after Lemma~\ref{lem:join}.
The number of neighbors in $W$ is at most $2p\tau<\tau/4$, we have
$8\cdot24\Lambda\le \tau$, and~\eqref{eq:pathcost} with $d+2+3\eta$ in
place of $d$ holds, since $4/p=48\Lambda$ and
\[
 48\left(\frac{4+d+72\Lambda+4/p}{\tau}+\frac1{72}\right)
 <48\left(\frac{121\Lambda+4}{20000\Lambda}+\frac1{72}\right)<0.96.
\]
Let $Q$ consist of the internal vertices of the paths. Each part meets
the interior of at most one path, and so contains
at most two vertices of $Q$. Hence each additional test set of order $r$ has
at most $(1/2000+2/2000)r=0.0015r$ vertices in the union of the sets
$W\cup Q$.

Each vertex of $W$ has at least $(1-2/2000)(6\Lambda-1)>5\Lambda$ vertices
of its set of $6\Lambda-1$ neighbors outside $W\cup Q$.
Each vertex of $Q$ has its $24\Lambda$ assigned neighbors there.
The two families of sets may overlap. If $X\subseteq W\cup Q$
has $h$ neighbors outside $W\cup Q$ in the module, then
\[
 |X|\le\frac{h}{5\Lambda}+\frac{h}{24\Lambda}\le\frac{h}{4\Lambda}.
\]
Thus Hall's theorem gives the vertices of $W\cup Q$ pairwise disjoint sets
of $4\Lambda$ neighbors outside $W\cup Q$.

Finally $G[W\cup Q]$ is $5/2$-tough by~\eqref{eq:forest-exact}
with $j=12$, since $2(1/48+2/12+3/(2\cdot360))<2/5$. If its order is odd,
discard one vertex $x$ to obtain $R_D$, and otherwise set $R_D=W\cup Q$.
If $S\subseteq R_D$ and $c=c(G[R_D]-S)\ge2$, then $G[W\cup Q]-(S\cup\{x\})$
has the same $c$ components (with $x$ omitted if $R_D=W\cup Q$), so
$|S|+1\ge5c/2$ and $|S|\ge5c/2-1\ge2c$. Every nonempty independent set $I$ of $G[D]$ still
has at least $360|I|-1\ge4|I|$ neighbors in $R_D$. In particular
$R_D$ is nonempty.
\end{proof}

\subsubsection{Reserves above level one}\label{subsec:pass}

Here we want to bound $c_{100s}(G[R_D]-S)$ for every $S\subseteq R_D$.
The reason for this choice will appear in the proof of
Lemma~\ref{lem:col-layer}. Each node there contains at least
$100$ labels and we can count $s$ vertices of each label.

We shall again use Lemmas~\ref{lem:forest} and~\ref{lem:join}.
We first need an independent set bound for small sets to apply
the second part of Lemma~\ref{lem:forest}.

Throughout the rest of this subsection let $s\ge10^{100000}$ be
an integer, and use the parameters in~\eqref{eq:parameters}.

\begin{lemma}\label{lem:smallind}
Let $H$ be a graph in which every subgraph $F'$ of maximum
degree at most $f$ and order at most $s^{100}$ satisfies
$e(F')\le\gamma f|V(F')|$. Then each $X\subseteq V(H)$ of
order at most $s^{100}$ contains an independent set of order
at least $|X|/(4\gamma f)$.
\end{lemma}

\begin{proof}
Take a maximal spanning subgraph of $H[X]$ of maximum degree
at most $f$. It has at most $\gamma f|X|$ edges, so at most
$2\gamma|X|$ of its vertices have degree $f$. Delete these vertices.
Every edge of $H$ between two remaining vertices belongs to the
subgraph, since otherwise it could have been added. Thus each nonempty
induced subgraph of $H$ on the remaining vertices is a subgraph of
maximum degree at most $f$ and has average degree at most $2\gamma f$.
Successively removing a vertex of degree at most $2\gamma f$ and coloring
greedily in reverse order gives a proper coloring with at most
$2\gamma f+1$ colors. Its largest color class is an independent set of
order at least
\[
 \frac{(1-2\gamma)|X|}{2\gamma f+1}\ge\frac{|X|}{4\gamma f}.
\]
\end{proof}

\smallskip\noindent\emph{Leaving neighbors in the core.}

We can now choose the reserve in each higher module. As at level one,
the reserve consists of a random sample and the internal vertices of
paths joining its nodes. Every independent set must still have many
neighbors in the core. The sample leaves many neighbors of every
independent set outside the sample, but the internal vertices of the
paths may lie among them. We first choose disjoint sets of vertices in
which every independent set has the required expansion. We then give
disjoint sets of neighbors to the other vertices that are certain to lie
in the core, and we choose the paths so that each of these sets of
neighbors loses few vertices. The internal vertices of the paths that we
do not keep also lie in the core. They are so few in every neighborhood
that every set of them has many neighbors in the core.

\begin{lemma}\label{lem:upperreserve}
Let $G$ be a graph, let $\mathcal D$ be a family of disjoint sets $D\subseteq V(G)$, and let
additional test sets be given as before Lemma~\ref{lem:firstreserve}.
Suppose that each $G[D]$ is $\tau$-tough, has order at least $\tau+1$,
satisfies the hypothesis of Lemma~\ref{lem:smallind}, and satisfies
\begin{equation}\label{eq:modulecount}
       c_{s^4}(G[D]-S)\le s^4+s|S|\qquad(S\subseteq D),
\end{equation}
where $s$ may vary with $D$. For each $D$ let $F_D$ be an $f$-factor
of $G[D]$.

Then each $D$ contains a set $R_D$ with the following properties.
\begin{enumerate}
\item In $F_D$ every vertex has between $\beta_R f$ and $f/k$ neighbors
in $R_D$.
\item For every $S\subseteq R_D$ we have
$c_{100s}(G[R_D]-S)\le100s+10^{-5}|S|$, and every independent set $I$ of
$G[R_D]$ satisfies $|N_{G[R_D]}(I)|\ge 40f|I|$.
\item The set $V=D\setminus R_D$ has order at least $|D|/2$, and
\[
 |N_G(I)\cap V|\ge 1.04\cdot10^{11}|I|
 \qquad\text{for every independent set $I$ of $G[V]$}.
\]
\end{enumerate}
Moreover, the union of the sets $R_D$ meets every additional test set
in at most $0.001$ times its order.
\end{lemma}

\begin{proof}
In each module we take a small random sample $X_D$ and prepare paths
joining its nodes, as in Lemmas~\ref{lem:forest} and~\ref{lem:join}. The
reserve $R_D$ consists of $X_D$ and the internal vertices of the paths we
finally keep. We decide which paths to keep only at the end. Before
that, we choose disjoint tough sets among the vertices certain to lie in
the core, and we give each of the other such vertices a list of
neighbors, all lists disjoint.

\smallskip\noindent\emph{The sample.}
Place each vertex of each $D$ in $X_D$ independently with
probability $p=10^{-5}$. On the neighborhoods in $F_D$ and the
expansion sets with $g=0.9\tau$ require relative error at most $1/2$.
The expansion sets exist by Lemmas~\ref{lem:independent}
and~\ref{lem:lists}, since $\tau\ge1.04g$. As in
Lemma~\ref{lem:firstreserve}, require at most $r/2000$ vertices
of each additional test set of size $r$ in the union of the samples.
Lemma~\ref{lem:sample-rule} applies. Indeed, with relative error $1/2$ a
neighborhood in $F_D$ gives $\varepsilon^2\mu=pf/4>800$, and an expansion
set of order $gj$ gives $pgj/4>pfj/4>800j$, since $g>f$. The tests apart
from expansion have incidence at most $f+2\cdot10^{13}$.
In particular, since $pg=2.7\cdot10^{20}$, for every independent set $I$
of $G[D]$,
\begin{equation}\label{eq:two-sides}
\begin{aligned}
 |N_G(I)\cap X_D|&\ge0.98pg|I|/2\ge40f|I|,\\
 |N_G(I)\cap(D\setminus X_D)|&\ge0.98(1-1.5p)g|I|\ge0.8\tau|I|.
\end{aligned}
\end{equation}

\smallskip\noindent\emph{The possible internal vertices.}
For each sample $X_D$ use Lemma~\ref{lem:forest}(2) with
\[
  \rho=40f,\quad \ell=100s,\quad a=10^8s,\quad m=s^4,\quad j=s^2 .
\]
Indeed $a\ge\ell$ and $m\ge2\ell$, and the first bound
in~\eqref{eq:two-sides} gives~\eqref{eq:access} for $X_D$. Each nonempty
$Y\subseteq D$ of order $b<m\le s^{100}$ contains an independent set of
order at least $b/(4\gamma f)$ by Lemma~\ref{lem:smallind}. This is at
least $3(b+a\min\{b/\ell,1\})/\rho$, as required, since $a/\ell=10^6$ and
\[
 \frac{40f}{4\gamma f}b=10^{11}b
   \ge3(1+10^6)b\ge3\big(b+a\min\{b/\ell,1\}\big).
\]
Thus we have the partition into nodes. We shall choose paths for
$100j$ trees now and decide later which to keep for $j$ trees.

Split each additional test set into parts of orders from $4000$
to $7999$, and each neighborhood in $F_D$ into parts of order
$10^{12}$. Use these parts as test sets in Lemma~\ref{lem:join}(1). The union
of the parts through a vertex has order at most
$7999\cdot2\cdot10^{13}+10^{12}f<10^{31}$.

If there are no modules there is nothing to prove. Otherwise apply
that lemma to all modules together with $100j$ trees and with
$s^3$, $10^{31}$ and $10^6$ in place of $t$, $d$ and $b$. The bound on $c_m$ is
exactly~\eqref{eq:modulecount}. We may use $10^6$ in place of $b$, since every
vertex has at least $pf/2>10^{-6}f$ neighbors in $X_D$ along
$F_D$. In the notation of Lemma~\ref{lem:join} we have $j/t=100/s$ and
$j/m=100/s^2$, and every $s$ used is at least $10^{100000}$. Hence the
largest values of $j/t$ and $j/m$ satisfy
\[
 4\left((2+10^{31}+10^6)\cdot10^{-99998}+10^{-199998}\right)<1,
\]
as required by~\eqref{eq:pathcost}.
Write $T_D$ for the set of all internal vertices of the paths
obtained in $D$. Each part meets the interior of at most one of all the
paths, so it contains at most two vertices of all the $T_D$ together.
Hence each additional test set of order $r$ has at most
$(1/2000+2/4000)r=0.001r$ vertices in the union of the sets
$X_D\cup T_D$. For
all $v\in D$ we have
\begin{equation}\label{eq:thin-interiors}
 |N_{F_D}(v,T_D)|\le 2f/10^{12},\qquad
 |N_{F_D}(v,X_D\cup T_D)|\le1.5pf+2f/10^{12}<f/k .
\end{equation}
Indeed, the neighborhood of $v$ in $F_D$ consists of $f/10^{12}$ parts,
each with at most two vertices of $T_D$, and it contains at most $1.5pf$
vertices of $X_D$. The first bound is much stronger than the second. We
shall use it for the vertices of $T_D$ returned to the core.

\smallskip\noindent\emph{The vertices certain to be in the core.}
Fix $D$. Whatever final choice $T'_D\subseteq T_D$ we make, the
core will contain $D\setminus(X_D\cup T_D)$.
Apply Lemma~\ref{lem:splitcost} in $D\setminus(X_D\cup T_D)$ with $4\cdot10^{11}+1$ in place
of $m$ and with $\phi(b)=(b+8\cdot10^{11})/(1.2\cdot10^{12})$.
Every nonempty set of order $b\le4\cdot10^{11}$ contains an independent
set of order $1\ge\phi(b)$. By the remark after
Lemma~\ref{lem:splitcost}, each chosen set induces a
$(4\cdot10^{11})$-tough graph.
Write $A$ for their union and $B=D\setminus(X_D\cup T_D\cup A)$. Every
chosen set has order at least $4\cdot10^{11}+1$. Hence every independent
set $I$ in $A$ has at least $4\cdot10^{11}|I|$ neighbors in $A$, by adding
the bounds from Lemma~\ref{lem:independent} within the disjoint chosen
sets. By Lemma~\ref{lem:splitcost}, every nonempty $Y\subseteq B$ contains
an independent set $I$ of order at least $\phi(|Y|)\ge|Y|/(1.2\cdot10^{12})$.
Since $N_G(I)\subseteq N_G(Y)$, the second bound in~\eqref{eq:two-sides}
gives
\[
 |N_G(Y)\cap(D\setminus X_D)|\ge\frac{0.8\tau}{1.2\cdot10^{12}}|Y|>8\cdot10^{11}|Y|
          \qquad(Y\ne\emptyset).
\]

Give each vertex of $B$ a list of $8\cdot10^{11}$ neighbors in
$D\setminus X_D$, all lists disjoint, by Hall's theorem. The
entries may belong to $B$ or even to $T_D$. This is where we
use the freedom to decide which paths to keep.

\smallskip\noindent\emph{The final choice.}
Divide each list into sets of four. Use Lemma~\ref{lem:rechoose}
with these sets to obtain $j$ trees using only paths chosen earlier.
Let $T'_D\subseteq T_D$ consist of their internal vertices and set
$R_D=X_D\cup T'_D$. By Lemma~\ref{lem:forest}(2), applied with these $j$
trees and $U=R_D$, our choice gives
\[
 c_{100s}(G[R_D]-S)\le100s+100s\left(\frac{3}{10^8s}
                +\frac{8}{s^2}\right)|S|\le100s+10^{-5}|S|
\]
for each $S\subseteq R_D$, since $3\cdot10^{-6}+800/s<10^{-5}$. Each set
of four meets the interior of at most one path used, and so contains at
most two vertices of $T'_D$. Hence the list of every vertex of $B$, which
avoids $X_D$, contains at least $4\cdot10^{11}$ vertices of the core
\[
 V=D\setminus R_D=A\cup B\cup(T_D\setminus T'_D).
\]
Every vertex has at least $pf/2>\beta_R f$ neighbors in $X_D\subseteq R_D$
along $F_D$, and at most $f/k$ neighbors in $R_D$
by~\eqref{eq:thin-interiors}. This gives (1). Summing the second bound
over $v\in D$ counts each vertex of $R_D$ exactly $f$ times, so
$f|R_D|\le f|D|/k$ and $|V|\ge(1-1/k)|D|\ge |D|/2$. An independent set of
$G[R_D]$ is independent in $G[D]$, so the first bound
in~\eqref{eq:two-sides} gives the required expansion in $R_D$. This
proves (2).

Finally each vertex of $Y\subseteq T_D\setminus T'_D$ has at least
$(1-1/k)f$ neighbors in $V$ along $F_D$, while each vertex of $V$
has at most $2f/10^{12}$ neighbors in $Y$. Hence
\[
 |N_{F_D}(Y)\cap V|\ge\frac{(1-1/k)f}{2f/10^{12}}|Y|\ge4\cdot10^{11}|Y|.
\]
Let $I$ be an independent set of $G[V]$, and let $I_0$ be a largest of
the sets $I\cap A$, $I\cap B$ and $I\cap(T_D\setminus T'_D)$. Then
$|N_G(I_0)\cap V|\ge4\cdot10^{11}|I_0|$, by the bound within $A$, by the
disjoint lists for $B$, or by the last inequality, respectively. Since
$|I_0|\ge|I|/3$, we obtain
$|N_G(I)\cap V|\ge4\cdot10^{11}|I|/3\ge1.04\cdot10^{11}|I|$, which proves (3).
The assertion on additional test sets was shown above, since
$R_D\subseteq X_D\cup T_D$.
\end{proof}

\subsection{Bounding the ratio of degrees}\label{subsec:prelim-extract}

In the proof of Theorem~\ref{thm:modules} in the next subsection we find
subgraphs with minimum degree at least $10^8$ and maximum degree at most $10^{18}$. If we used
such a subgraph as a patch, its largest degree could be $10^{10}$ times
its smallest degree. In the proof of Theorem~\ref{thm:supply} we delete
some vertices of a patch and bound the number of vertices all of whose
neighbors in $S_1$ were deleted. For this bound we need a much smaller
ratio. The next lemma reduces it to $25$.

\begin{lemma}\label{lem:extract}
Every nonempty graph with degrees between $10^8$ and $10^{18}$
has a nonempty subgraph with degrees between $2\cdot10^6$ and
$5\cdot10^7$.
\end{lemma}

\begin{proof}
We first pass to a bipartite subgraph with sides $X$ and $Y$ in which
every vertex of $X$ has the same degree. We then group the vertices of
$Y$ by their degrees, and for each group sample the vertices of $X$, with
smaller probabilities for groups of larger degree. Finally we delete
vertices of small degree.

Take a maximum cut with sides $X,Y$, where $|X|\ge |Y|$.
Every vertex has at least half its neighbors across the cut, since
moving it cannot increase the size of the cut. Thus every vertex of $X$
has at least $10^8/2$ neighbors in $Y$. At each vertex of
$X$ keep exactly $d=5\cdot10^7$ edges to $Y$. Discard all other edges.
The remaining bipartite graph has $d|X|$ edges, and its degrees on $Y$
are at most $10^{18}$.

To bound the degrees on $Y$ as well, we sample vertices of $X$.
We use a smaller sampling probability for the edges to vertices
of higher degree in $Y$. For $0\le i\le11$ set $b_i=10^id$ and let $Y_i$
consist of the vertices of $Y$ for which $i$ is the least index
such that the degree in the remaining graph is at most $b_i$. These
classes cover $Y$ since $b_{11}\ge10^{18}$. For $i\ge1$ each vertex in
$Y_i$ has degree greater than $b_{i-1}=b_i/10$. Summing the degrees over
$Y\setminus Y_0$ counts at most the $d|X|$ edges, so
\[
  \sum_i b_i|Y_i|\le d|Y|+10d|X|\le11d|X|.
\]

For each $i$ take $Y_i$ and a sample of $X$, choosing each vertex
of $X$ independently with probability $d/b_i$. Include all the
retained edges between them. At each vertex $y$ of $Y_i$, the degree
$d_y$ of $y$ in the sample is a sum of independent indicators with mean
at most $b_i\cdot d/b_i=d$, and hence with variance at most $d$. If
$d_y>d$, delete $d_y-d$ of these edges at $y$. Since $\mathbb Ed_y\le d$,
the expected number of edges deleted at $y$ is at most
\[
 \mathbb E|d_y-\mathbb Ed_y|\le\sqrt{\mathop{\rm Var} d_y}\le\sqrt d .
\]
Call the resulting graph $J_i$.

Multiply the expectations for $J_i$ by $b_i$. Before the deletions, each
of the $d|X|$ edges $xy$, with $y\in Y_i$ say, lies in $J_i$ with
probability $d/b_i$ and so contributes $d$. Since $V(J_i)$ consists of
$Y_i$ and the sampled vertices of $X$, we obtain
\[
 \begin{aligned}
 \sum_i b_i\mathbb E e(J_i)&\ge d^2|X|-\sqrt d\sum_i b_i|Y_i|
                    \ge d(d-11\sqrt d)|X|,\\
 \sum_i b_i\mathbb E |V(J_i)|&=12d|X|+\sum_i b_i|Y_i|\le23d|X| .
 \end{aligned}
\]
Since $(d-11\sqrt d)/23>2\cdot10^6$, these bounds give
$\sum_ib_i\mathbb E\bigl(e(J_i)-2\cdot10^6|V(J_i)|\bigr)>0$. Hence some $i$ and
some outcome give $e(J_i)>2\cdot10^6|V(J_i)|$. In $J_i$ every sampled
vertex of $X$ has degree at most $d$, and after the deletions so does
every vertex of $Y_i$. Repeatedly delete vertices of current
degree below $2\cdot10^6$. Each deletion removes fewer than $2\cdot10^6$
edges and one vertex, and so preserves the strict inequality. Hence a
nonempty graph remains, with degrees between $2\cdot10^6$ and $d$.
\end{proof}

\subsection{Levels, modules and cores}\label{sec:modules}

We now prove Theorem~\ref{thm:modules}. Recall that we need a
path cover outside the cores even though we do not yet know
which vertices the switches and their accesses will use.
There are two questions. How can we extend the paths so that both ends
lie in cores? And how can we make the number of ends in every module
even?

We give each vertex outside the cores three neighbors of its
own, called its \defn{children}. Paths along edges to children lead to
the cores, as the paths along arcs to children led to the pieces in
Lemma~\ref{lem:route}. This answers the first question. For the
second, the same paths to the cores will tell us how to group
vertices into nodes. A single tree on these nodes will let
us make the number of ends in every module even. We can find it at the same time
as the fifteen trees needed for the exits.

\begin{proof}[Proof of Theorem~\ref{thm:modules}]
Recall that $\tau=3\cdot10^{25}$. We first prepare the levels and the set $S_0$ for the trees.
The vertices outside $S_0$ are then available for the modules.
After choosing their reserves we shall know exactly which vertices
need children. We finish by using the child edges twice, first
to form paths between the cores and then to give every vertex
outside the cores degree two.

\Needspace{6\baselineskip}
\begin{center}
\bfseries 1. Where will we join the trees?
\end{center}

\noindent\emph{The levels.} We assign levels so that after step $i$ the
vertices without a level contain no nonempty subgraph of order at most
$h_i$ with minimum degree at least $b$ and maximum degree at most $f$. Initially no vertex has a level.
For $i=1,\ldots,i_0$, step $i$ has two stages. In the first, as long
as some unassigned vertex has $b$ neighbors of levels less than $i$,
each lying in fewer than $10^{13}$ lists so far, give it level $i$ and
record these $b$ neighbors as its list. In the second, as long as the
unassigned vertices contain a nonempty subgraph of order at most $h_i$
with minimum degree at least $b$ and maximum degree at most $f$, choose
such a subgraph. Its degrees lie between $b=10^8$ and $f=10^{18}$, so
Lemma~\ref{lem:extract} gives a patch in it with the degree bounds in
Theorem~\ref{thm:modules}(1). Give level
$i$ only to the vertices of this patch. After step $i_0$,
give every remaining vertex level $i_0+1$. This gives the patches and lists
in Theorem~\ref{thm:modules}(1), apart from the conditions on $S_1$ and
$S_2$, which we verify in the last choice of sets.

Call a vertex
\defn{saturated} if it lies in $10^{13}$ lists. For a saturated vertex $v$, let
$S_v$ be the set of the $10^{13}$ vertices whose lists contain $v$. We have
$S_v\subseteq N_G(v)$, and every vertex lies in at most $b$ such sets. For
every vertex $v$ of level $i$,
\begin{equation}\label{eq:unsat}
 \bigl|\{u\in N_G(v):u\text{ is unsaturated and has level at most }i-2\}\bigr|<b .
\end{equation}
For $i\le2$ the set is empty, since all levels are positive. Let $i\ge3$,
and consider the end of the
first stage of step $i-1$, when no further vertex could be given a list. At that moment $v$
was unassigned, and every vertex counted on the left already had a level
less than $i-1$ and lay in fewer than $10^{13}$ lists, since the number of lists
containing a vertex only grows. If $v$ had $b$ such neighbors, it would
have been given level $i-1$. We shall use~\eqref{eq:unsat}
to combine independent sets of unsaturated vertices over the even levels
or over the odd levels. The saturated vertices are counted separately,
using the sets $S_v$.

For $2\le i\le i_0$ the sparsity bound~\eqref{eq:universalsparse}
holds with the set of all vertices of level $i$ in place of $D$.
Indeed, suppose that a subgraph $F'$ of order at most $m_i^{14}=h_{i-1}$ and
with $\Delta(F')\le f$ of the graph induced by the vertices of level $i$
violates the bound. Successively delete from $F'$ the vertices of degree
less than $b$. Each
deletion removes at most $b-1<\gamma f$ edges, so a nonempty subgraph
remains, with minimum degree at least $b$, maximum degree at most $f$ and
order at most $h_{i-1}$. All its vertices were unassigned at the end of
step $i-1$, so we could still have chosen a patch then, a contradiction.

\smallskip\noindent\emph{The test sets to be protected.}
We shall choose the sets of the theorem in two random rounds. In both
rounds every vertex must keep enough neighbors in the prescribed sets, so
we first list the test sets.
Since $t_0\ge f_0$, $n\ge f_0+1$ and $f_0$ is even,
Theorem~\ref{thm:ejks} gives an $f_0$-factor $F_0$ of $G$. As \defn{ordinary test sets}
we take all neighborhoods $N_{F_0}(v)$, all lists $L(v)$, all sets $S_v$
for saturated vertices $v$, and all sets $N_{G'}(x)$ for patches $G'$ and
$x\in V(G')$. These sets have sizes $f_0=10^{11}$, $b=10^8$, $10^{13}$ and
between $2\cdot10^6$ and $5\cdot10^7$, respectively, so all sizes are in
$[2\cdot10^6,10^{13}]$. A vertex lies in $f_0$ neighborhoods in $F_0$, in
at most $10^{13}$ lists, in at most $b$ sets $S_v$ and in at most
$5\cdot10^7$ sets $N_{G'}(x)$. Hence the incidence at each vertex is at
most $f_0+10^{13}+b+5\cdot10^7<2\cdot10^{13}$.

\smallskip\noindent\emph{The set $S_0$.}
We shall need a tough set $X^+$ in which to join the trees and a
set $A_1$ from which to choose children for vertices left outside
the modules. The set $X^+$ will consist of a sample $X$ disjoint from
$A_1$ and the internal vertices of some short paths. We need these paths
to make $X^+$ tough, but we cannot yet tell which vertices we shall need
as children. We prepare more paths than we need and include \emph{all}
their internal vertices in $S_0$. Thus we can choose the modules now and
finish choosing $X^+$ later.

At the same time we prepare the fifteen starting sets for the
trees. Each will consist of disjoint paths on eight vertices.
To find these paths we use eight colors, each with probability $1.2$
times that of the preceding one.

Independently at every vertex choose one of $X,A_1,U_{i,r}$,
$i\in[15]$, $r\in[8]$, or leave the vertex uncolored. Use
probabilities $0.005$ for $X$, $0.015$ for $A_1$ and $p_r$ for
each $U_{i,r}$, where
\[
 p_1=2\cdot10^{-6},\qquad p_{r+1}=1.2p_r\quad(1\le r<8).
\]
Write $U$ for the union of the $U_{i,r}$, so the probability of
membership in $U$ is $15\sum_r p_r<0.0005$.

Take expansion sets of $G$ with $g=0.94t_0$ by
Lemmas~\ref{lem:independent} and~\ref{lem:lists}. Test $X,A_1$ on these sets and on
the neighborhoods in $F_0$, and each $U_{i,r}$ only on the
neighborhoods in $F_0$, with relative error $1/20$. On the other ordinary
test sets require at least a fraction $0.007$ in $A_1$ and at most
$0.04$ in $X\cup A_1\cup U$. Lemma~\ref{lem:sample-rule} applies.
Indeed, relative error $1/20$ gives $\varepsilon^2\mu=\mu/400$. The
smallest mean on a neighborhood in $F_0$ is $p_1f_0$, and
$p_1f_0/400=500$, while an expansion set of order $gj$ gives
$0.005gj/400>800j$. On the other ordinary test sets of size $r$ use
relative error $1/2$ for $A_1$, whose mean is $0.015r$, and the upper
bound $0.021r$ on the mean, with $\varepsilon=0.8$, for the union. This
gives at least $0.0075r$ vertices in $A_1$ and at most $1.8\cdot0.021r<0.04r$
in the union. Both means used are at least $0.015\cdot2\cdot10^6=30000$. The tests on ordinary test sets have
incidence at most $122\cdot2\cdot10^{13}$. Consequently every independent
set $I$ in $G$ satisfies
\[
 |N_G(I)\cap X|\ge0.004t_0|I|,\qquad
 |N_G(I)\cap A_1|\ge0.013t_0|I|,
\]
since $0.98\cdot0.95\cdot0.94\cdot0.005>0.004$ and
$0.98\cdot0.95\cdot0.94\cdot0.015>0.013$.

Apply Lemma~\ref{lem:forest}(1) to $X$ with $10^{13}$ in place of both
$a$ and $m$ and with $\rho=0.004t_0$, which is possible since
$0.004t_0>6\cdot10^{13}=3(a+m)$. To bound the number of
vertices of each color on the paths, split
each neighborhood in $F_0$ first by color, including the uncolored
vertices, and then into parts of order $4000$, with a possibly
shorter last part of each color. Split the other ordinary test sets
into parts of order $80$ with a possibly shorter last part.
At a vertex the parts through it have union of order at most
$4000f_0+80\cdot2\cdot10^{13}\le2\cdot10^{15}$. Use these parts in
Lemma~\ref{lem:join}(1) with $10^{11}$ copies of the partition
of $X$. Every vertex has at least $0.00475f_0$ neighbors in $X$
along $F_0$, so we may take $b=1/0.004$ by the remark after
Lemma~\ref{lem:join}. With nodes of order at least $10^{13}$, condition~\eqref{eq:pathcost} holds since
\[
 4\cdot10^{11}\left(\frac{2+2\cdot10^{15}+1/0.004}{t_0}+10^{-13}\right)<1.
\]
Let $Q$ consist of all internal vertices of the resulting paths.
Set
\[
 S_0=X\cup A_1\cup U\cup Q\cup\{z_1,z_2\} .
\]
Each part meets the interior of at most one path, and so contains at
most two vertices of $Q$. A neighborhood in $F_0$ is split into at most
$f_0/4000+123$ parts, since there are $123$ classes, namely the $122$
colors and the uncolored vertices, each with at most one shorter part. Thus the fraction of each
neighborhood in $F_0$ lying in $S_0$ is at most
\[
 1.05\cdot0.0205+2/4000+248/f_0<0.023.
\]
In each other ordinary test set of order $r$ it is at most
$0.04+(2\lceil r/80\rceil+2)/r<0.07$.

Remove $Q\cup\{z_1,z_2\}$ from each $U_{i,r}$. If a neighborhood in $F_0$
contained $c$ vertices of $U_{i,r}$, at most $2\lceil c/4000\rceil+2$ of
them lie in $Q\cup\{z_1,z_2\}$. Since $c\ge0.95p_1 f_0=190000$, the remaining number
lies between $0.949p_rf_0$ and $1.05p_rf_0$.
In particular every vertex has at least $1.8\cdot10^{-6}f_0$ neighbors in
each $U_i=U_{i,1}$. Give each vertex of $U_{i,r}$, $r<8$, a
distinct neighbor in $U_{i,r+1}$ along $F_0$. Indeed, every vertex of
$U_{i,r}$ has at least $0.949p_{r+1}f_0$ neighbors in $U_{i,r+1}$ along
$F_0$, and every vertex of $U_{i,r+1}$ has at most $1.05p_rf_0$ neighbors
in $U_{i,r}$. Since $0.949p_{r+1}>1.05p_r$, counting the edges between a
set $Y\subseteq U_{i,r}$ and $U_{i,r+1}$ gives at least $|Y|$ neighbors of
$Y$ in $U_{i,r+1}$, and Hall's theorem applies. Starting at $u\in U_i$ and
following the assigned neighbors gives a path $u_1u_2\cdots u_8$ with
$u_1=u$ and $u_r\in U_{i,r}$. Since the assignments are injective,
different starts give disjoint paths. These paths form the desired
family. The fifteen
families are disjoint and avoid $X\cup A_1\cup Q\cup\{z_1,z_2\}$. Every
vertex has at most $1.05f_0\sum_r p_r$ neighbors along $F_0$ in the
vertex set of each family, and $1.05\cdot15\sum_r p_r<0.0008$.

\Needspace{6\baselineskip}
\begin{center}
\bfseries 2. The cores and the children of the other vertices
\end{center}

\noindent\emph{The modules and the vertices left over.}
For every $i\le i_0$, choose a maximal family of disjoint sets
$D\subseteq V(G)\setminus S_0$ of vertices of level $i$, of order at least
$\tau+1$, such that $G[D]$ is $\tau$-tough and, for $i\ge2$, satisfies~\eqref{eq:modulecount}
with $s_i$ in place of $s$. The latter condition supplies the paths in
Lemma~\ref{lem:upperreserve}.
We call the chosen sets
modules. Since $\tau+1>f$, take an $f$-factor $F_D$ of
each module above level one by Theorem~\ref{thm:ejks}. Let $B_1$ be the set of
vertices outside $S_0$ that lie in no module. It contains all vertices of
level $i_0+1$ outside $S_0$. The vertices of $B_1$ will need children of
their own, and for this we use large independent sets among them. These
exist since no further module could be chosen.

\begin{localclaim}\label{cl:sel-remainder}
We have
\begin{equation}\label{eq:remainder}
 \alpha(G[Y])\ge\frac{|Y|}{3.01\tau}\qquad\text{for every set $Y$ of vertices of level $i$ in $B_1$}
 \text{ and every }i\in[i_0+1].
\end{equation}
\end{localclaim}

\begin{proof}
Fix a nonempty set $Y$ of vertices of one level $i$ in $B_1$.
For $i\le i_0$ apply Lemma~\ref{lem:splitcost} with $Y$ in place of $W$,
with $\tau+1$ in place of $m$ and with the empty family. At level one take $\phi(q)=(q+2\tau)/(3.01\tau)$.
Above level one take
\[
           \phi(q)=\frac{q+2\tau(1+1/s_i)+\min\{q/s_i,s_i^3\}}{3.01\tau}.
\]
In either case $\phi(q)\le1$ for $q\le \tau$, so every nonempty set of
order $q\le\tau$ contains an independent set of order $1\ge\phi(q)$.

We show that every set $X\subseteq Y$ of order $q\ge\tau+1$
satisfying~\eqref{eq:splitcost} could have been chosen as a module, that
is, $G[X]$ is $\tau$-tough and, for $i\ge2$, satisfies~\eqref{eq:modulecount}
with $s_i$ in place of $s$. Such a set would be disjoint from all
modules, contradicting the maximality of the family of modules. Let
$S\subseteq X$, and suppose that $G[X]-S$ has $r\ge1$ components, of
orders $q_1,\ldots,q_r$, so that $\sum_jq_j=q-|S|$. At
level one,~\eqref{eq:splitcost} gives $\sum_j(q_j+2\tau)\le q+2\tau$,
and hence $2\tau(r-1)\le|S|$. Above level one,~\eqref{eq:splitcost},
multiplied by $3.01\tau$, gives
\[
 2\tau(1+1/s_i)(r-1)+\sum_{j=1}^r\min\{q_j/s_i,s_i^3\}
          \le |S|+\min\{q/s_i,s_i^3\}.
\]
Dropping the first term and multiplying by $s_i$ gives
$c_{s_i^4}(G[X]-S)=\sum_j\min\{q_j,s_i^4\}\le s_i|S|+s_i^4$,
which is~\eqref{eq:modulecount}. For toughness, since
$\min\{x,c\}+\min\{y,c\}\ge\min\{x+y,c\}$, the sum is at least
$\min\{(q-|S|)/s_i,s_i^3\}\ge\min\{q/s_i,s_i^3\}-|S|/s_i$. Thus
again $2\tau(r-1)\le|S|$. At every level this gives $\tau$-toughness,
since $2(r-1)\ge r$ for $r\ge2$. Both requirements hold trivially when
$G[X]-S$ has no components.

Hence $Y$ contains no such set, and the empty family is a maximal
family as in Lemma~\ref{lem:splitcost}. The lemma therefore gives
$\alpha(G[Y])\ge\phi(|Y|)\ge|Y|/(3.01\tau)$.

If $i=i_0+1$, then every subgraph $F$ of $G[Y]$ of maximum degree at most
$f$ satisfies $e(F)\le\gamma f|V(F)|$. Indeed, otherwise successively
deleting from $F$ the vertices of degree less than $b$ leaves a nonempty
subgraph with minimum degree at least $b$, maximum degree at most $f$
and order at most $n\le h_{i_0}$, as in the proof of the sparsity bound
above. Its vertices have no level after step $i_0$, contradicting the
second stage of step $i_0$.
Applying Lemma~\ref{lem:smallind} with any integer $s\ge10^{100000}$
such that $s^{100}\ge n$ gives
$\alpha(G[Y])\ge|Y|/(4\gamma f)>|Y|/(3.01\tau)$.
\end{proof}

\smallskip\noindent\emph{Children for the vertices of $B_1$.}
Every vertex of $B_1$ will have three neighbors of its own in $A_1$,
called its children. We must keep them out of the set $X^+$ in
which we join the trees. Since some vertices of $A_1$ may be in $Q$,
we first give each vertex five choices and then decide which paths
to keep.

We claim that $|N_G(Y)\cap(A_1\setminus\{z_1,z_2\})|\ge5|Y|$ for every
$Y\subseteq B_1$. Suppose this fails. Each saturated $v\in Y$ has
at least $0.007\cdot10^{13}-2>0.006\cdot10^{13}$ vertices of $S_v$ in
$A_1\setminus\{z_1,z_2\}$, by the test on $S_v$. All are neighbors of $Y$,
since $S_v\subseteq N_G(v)$, and each vertex lies in at most $b$ sets
$S_v$. Counting pairs $(v,u)$ with $v\in Y$ saturated and
$u\in S_v\cap(A_1\setminus\{z_1,z_2\})$ shows that fewer than
$5b|Y|/(0.006\cdot10^{13})<0.009|Y|$ vertices of $Y$ are saturated.

Among the unsaturated vertices of $Y$ retain those of even levels
or those of odd levels, whichever set is larger. We need one
independent set across the retained levels to use the expansion
into $A_1$. Process these levels in decreasing order. At level $i$,
let $Y_i$ be the set of retained vertices of level $i$ not deleted so
far. Choose an independent set $I_i\subseteq Y_i$ of order at least
$|Y_i|/(3.01\tau)$ by~\eqref{eq:remainder}, and delete all neighbors of
$I_i$ among the retained vertices of lower levels. Since the retained
levels differ by at least two, each vertex of $I_i$ has fewer than $b$
such neighbors by~\eqref{eq:unsat}. Thus $I=\bigcup_i I_i$ is
independent. At least $0.991|Y|/2$ vertices are retained. Every retained
vertex lies in some $Y_i$ or was deleted as a neighbor of some $I_{i'}$,
and $|Y_i|\le3.01\tau|I_i|$, so
\[
 0.991|Y|/2\le\sum_i (|Y_i|+b|I_i|)\le(3.01\tau+b)|I|.
\]
Since $I\subseteq Y$, this gives
\[
 5|Y|<31\tau|I|<0.013t_0|I|-2\le |N_G(I)\cap(A_1\setminus\{z_1,z_2\})|
 \le|N_G(Y)\cap(A_1\setminus\{z_1,z_2\})|,
\]
a contradiction. Hall's theorem therefore gives each vertex of $B_1$ a
set of five choices in $A_1\setminus\{z_1,z_2\}$, all these sets being
disjoint.

Apply Lemma~\ref{lem:rechoose} with these sets as test sets to the
$10^{11}$ trees on the partition of $X$. Let $Q'\subseteq Q$ consist of
the internal vertices of the paths used by the resulting $10^9$ trees,
and set
\[
 X^+=(X\cup Q')\setminus\{z_1,z_2\} .
\]
By~\eqref{eq:forest-exact} with $10^9$ trees, $G[X\cup Q']$ is at least
$(10^9/4.1)$-tough, since $10^{13}\ge100\cdot10^9$ and the expansion into
$X$ is at least $6\cdot10^{13}$. Since $10^9/4.1>2.4\cdot10^8$, deleting $z_1$
and $z_2$ if present leaves $G[X^+]$ $10^8$-tough. Indeed, if $S$ leaves
$c\ge2$ components in $G[X^+]$, then $|S|+2\ge2.4\cdot10^8c\ge10^8c+2$. Every vertex has at
least $0.00475f_0-2>0.004f_0$ neighbors in $X^+$ along $F_0$.
Each set of five choices meets the interior of at most one path used, so
it contains at most two vertices of $Q'$, and it contains no vertex of
$X$ since $A_1\cap X=\emptyset$. Give each vertex of $B_1$ three children from its choices in
$A_1\setminus(X^+\cup\{z_1,z_2\})$. Since the sets of choices are
disjoint, no vertex is a child of two vertices of $B_1$.

\smallskip\noindent\emph{The reserves and cores.}
In each module we now choose a small reserve such that independent sets
of the core still have many neighbors in the core.
Apply Lemma~\ref{lem:firstreserve} to the modules of level one
and Lemma~\ref{lem:upperreserve} to all higher modules, in both
cases with the ordinary test sets as additional test sets. Indeed for
a module of level $i\ge2$ we have~\eqref{eq:modulecount} by the choice of
the module, and~\eqref{eq:universalsparse} gives the hypothesis
of Lemma~\ref{lem:smallind} since $s_i^{100}\le m_i^{14}$.
Use $V=D\setminus R_D$ as the core of each module and let
$R$ be the union of the reserves. At every level $|V|\ge |D|/2>\tau/2>f_0$,
at level one since the vertices of $R_D$ have disjoint sets of
$4\Lambda$ neighbors in $V$.
The reserves together occupy at most a fraction
$0.0015+0.001=0.0025$ of any ordinary test set.

\smallskip\noindent\emph{The last choice of sets.}
It remains to distribute the vertices outside $S_0\cup R$.
Call these vertices \defn{available}. We need many neighbors in
certain colors. For the vertices of $S_0\cup R$ we can use just
one color $A_0$ for all their children, since we have kept
$S_0\cup R$ small on every neighborhood in $F_0$. We set aside a
second color $A'_0$ for starting paths to the cores.

Independently at each available vertex choose a color according to
Table~\ref{tab:probabilities}, leaving it uncolored with the remaining
probability. Above level one we give $C_f$ more than twice the
probability of $B_f$, so that in each core we can later give every
vertex of $B_f$ in the core two neighbors in $C_f$, all these neighbors
being distinct.

\begin{table}[!htbp]
\centering
\begin{tabular}{@{}lcc l@{}}
\toprule
Sets & Level one & Higher levels & Use\\
\midrule
$S_1$ & $0.45$ & $0.10$ & switches and accesses in patches\\
$S_2$ & $0.10$ & $0.10$ & accesses to lower levels\\
$A_0$ & $0.10$ & $0.10$ & children of vertices in $S_0\cup R$\\
$A'_0$ & $0.001$ & $0.001$ & starts for the parity paths\\
$W'$ & $0.31$ & $0.31$ & trees for the matching\\
$Z$ & $0$ & $0.0561$ & connectors for the matching\\
$A,W$ & $0$ & $0.045$ & strands and the trees at their ends\\
$A_f,B_f$ & $0$ & $0.045$ & the final cover and its pivots\\
$C_f$ & $0$ & $0.11$ & ends of the final cover\\
\bottomrule
\end{tabular}
\caption{The probability for each set in a row. The probabilities
sum to $0.961$ at level one and $0.9571$ above it.}\label{tab:probabilities}
\end{table}

We use just two error bounds. In both, $r$ denotes the order of
the entire test set, including any unavailable entries.
\begin{enumerate}[label=\textup{(\roman*)}]
\item Allow error $0.01r$ for $S_1$ on patch neighborhoods and
for $S_2$ on the lists $L(v)$.
\item Allow error $0.0001r$ on the following larger test sets.
Test $A_0,A'_0$ on neighborhoods in $F_0$, and $A'_0$ on a
fixed set of $f_0$ vertices in each core. At level one test
$W'$ on the sets of $4\Lambda$ neighbors. Above level one
test $W',Z,A,W,A_f,B_f,C_f$ on neighborhoods in $F_D$, and
$A,A_f$ on expansion sets of $G[V]$ with $g=10^{11}$. These
exist by Lemma~\ref{lem:upperreserve}(3) and Lemma~\ref{lem:lists}.
\end{enumerate}
Indeed, $S_0$ occupies less than a fraction $0.07$ of every ordinary test
set and less than $0.023$ of every neighborhood in $F_0$, and the reserves
occupy at most $0.0025$. Hence the fraction of available vertices exceeds
$0.92$ on every ordinary test set and $0.97$ in every neighborhood in
$F_0$. In a neighborhood in $F_D$ above level one it is at least $1-1/k$,
since $D$ avoids $S_0$ and by Lemma~\ref{lem:upperreserve}(1), and on the
remaining test sets all entries are available. Thus in both tests the error $d$ is at
most the mean $\mu$. Taking $\varepsilon=d/\mu$ we have
\[
 \varepsilon^2\mu=\frac{d^2}{\mu}\ge
 \begin{cases}
 0.01^2r/0.45>400 &\text{in (i), since }r\ge2\cdot10^6,\\
 10^{-8}r\ge1000 &\text{in (ii), since }r\ge10^{11}.
 \end{cases}
\]
On expansion sets the last bound is at least $1000j$ for
$r=gj$. All other tests have incidence at most $10f+4\cdot10^{13}$.
Lemma~\ref{lem:sample-rule} therefore applies.

We verify the required bounds. On a patch neighborhood the fraction
in $S_1$ is at least $0.92\cdot0.45-0.01>0.4$ at level one
and at least $0.92\cdot0.10-0.01>0.075$ otherwise. On $L(v)$
the fraction in $S_2$ is at least $0.92\cdot0.10-0.01=0.082$. At level one at least a quarter of every set
of $4\Lambda$ neighbors lies in $W'$, proving~\eqref{eq:first-hall}
by disjointness.

Above level one the fraction in any specified color of probability
$p$ tested on a neighborhood in $F_D$ lies in
\[
 [(1-1/k)p-0.0001,\ p+0.0001].
\]
This gives all degree bounds of Theorem~\ref{thm:modules}(2),(3). Indeed
the fraction is at least $0.31\cdot0.9999-0.0001>\beta$ for $W'$ and at
least $0.045\cdot0.9999-0.0001>\beta$ for each of $A,W,A_f,B_f$, at most
$0.0451<1/20$ for $B_f$, at least $0.11\cdot0.9999-0.0001>1/10$ for $C_f$,
and the interval for $Z$ is contained in $[0.05591,0.05631]$. The bounds
for $R_D$ hold by Lemma~\ref{lem:upperreserve}(1). All these colored
neighbors are available and lie in $D$, so they are in the core. The
expansion sets have at least a fraction $\beta$ in each of
$A,A_f$, giving at least $0.98\beta g|I|=3.92\cdot10^9|I|\ge t|I|$
neighbors in each for every independent set $I$ in the core.

Finally $A'_0$ contains at least eight vertices in each core, and
its fraction on each neighborhood in $F_0$ lies between $0.0008$
and $0.0011$. On these neighborhoods we have
\[
 |N_{F_0}(v,A_0)|\ge(0.97\cdot0.10-0.0001)f_0>0.09f_0,\qquad
 |N_{F_0}(v,S_0\cup R)|<0.03f_0.
\]
Thus for nonempty $X\subseteq S_0\cup R$, more than $0.09f_0|X|$ edges
of $F_0$ join $X$ to $A_0$, and each vertex of $A_0$ is an end of fewer
than $0.03f_0$ of them, so $|N_G(X)\cap A_0|\ge3|X|$. By Hall's theorem, give
every vertex of $S_0\cup R$ three children in $A_0$, all distinct. Let
$L_0=A_0\cup A'_0$. Every vertex outside the cores lies in $S_0$, in $R$ or
in $B_1$, and so now has three children. No vertex is a child twice,
since the children of $B_1$ lie in $A_1\setminus(X^+\cup\{z_1,z_2\})\subseteq S_0$,
while the children of $S_0\cup R$ lie in $A_0$, which is disjoint from
$S_0$. This also proves that there is a core, and hence a module. Indeed,
otherwise all $n$ vertices would have three children each, all distinct,
which is impossible.

We summarize what we need from these choices. The fifteen families
of short paths and $\{z_1,z_2\}$ are disjoint from one another and from
$X^+$. Every vertex has many neighbors in $X^+$, in the first vertices
of each family and in $A'_0$. Every vertex outside a core has
three children, all distinct, in $A_0$ or in $A_1\setminus(X^+\cup\{z_1,z_2\})$.
Thus no child lies in $X^+$, on a short path, in $\{z_1,z_2\}$ or in $A'_0$.
A child may itself need children. For instance, a child in $A_0$
may belong to $B_1$.

\Needspace{6\baselineskip}
\begin{center}
\bfseries 3. Paths to the cores and the parity of the ends
\end{center}

\noindent\emph{The trees for the exits and for parity.}
For the exits we need a tree on each of the fifteen families of
paths on eight vertices. For parity we need a tree on the modules,
with each edge represented by a path between the two cores. We shall
find all sixteen trees together. To do so we give the last tree
a starting set too, namely $A'_0$. We first find disjoint paths from
its vertices to the cores, and we place two starts in the same node if
their paths end in the same module.

As in the proof of Lemma~\ref{lem:route}, direct the edges toward
the children. Every vertex has indegree at most one, since no vertex is
a child twice, so directed cycles, including cycles of length two, are
disjoint. Delete one arc from each cycle. Each vertex outside the cores
loses at most one of its three outgoing arcs, and we keep two of the
remaining ones.

From each vertex of $A'_0$ form a directed path by repeatedly following
an outgoing arc, stopping at the first vertex in a core. Such a vertex
exists, since the directed graph is finite and acyclic and every vertex
outside the cores has an outgoing arc.
A start already in a core has a path of length zero. No arc enters
$A'_0$, since all children lie in $A_0$ or in $A_1$, and at most one arc
enters any other vertex. Hence these paths are disjoint. Apart from the starts, all their vertices lie in
$A_0$ or in $A_1\setminus(X^+\cup\{z_1,z_2\})$. Thus the paths avoid $X^+$, both
ends of $e$ and the fifteen families of paths on eight vertices.

For the sixteenth partition, let two starts in $A'_0$ lie in the same
node if their paths end in the same module. Each module gives one node of
order at least eight, since its core already contains at least
eight vertices of $A'_0$. In each of the other fifteen partitions
the nodes are the vertex sets of the paths on eight vertices in
one family.

Apply Lemma~\ref{lem:join}(2) to these sixteen partitions, with
$L=X^+$ and $F=F_0$, with toughness $10^8$ and nodes of order at least
$8$, and with $0.004$ and $1.8\cdot10^{-6}$ in place of $\lambda$ and $\mu$.
The starting sets are disjoint from one another and from $X^+$. Every
vertex has more than $0.004f_0$ neighbors in $X^+$ along $F_0$. Each
vertex has at least $1.8\cdot10^{-6}f_0$ neighbors along $F_0$ in each
starting set, by the bounds for $U_i$ and for $A'_0$. By the upper
bounds on these numbers of neighbors, we may take the numbers $\alpha_i$
of Lemma~\ref{lem:join}(2) with $\sum_{i=1}^{16}\alpha_i\le0.0008+0.0011<0.002$.
Since $1/\mu<5.6\cdot10^5$, the left side of~\eqref{eq:separatecost} is at
most
\[
 4\left(\frac{16+5.6\cdot10^5}{10^8}+
 \frac{1+0.002/0.004}{8}\right)<0.78 .
\]
We obtain sixteen trees with their edges represented by disjoint
paths of length at most three with interiors in $X^+$.

For each of the first fifteen trees, let $T'_i$ be the union of the
paths representing its edges and the paths on eight vertices whose
vertex sets are its nodes. All these paths lie in $S_0$. Contracting each
path on eight vertices gives the tree on the nodes with its edges
subdivided, so $T'_i$ is a tree in $G[S_0]$. Since all joining paths are
disjoint, each vertex of a path on eight vertices is an end of at most
one joining path. Thus $T'_i$ is subcubic, and the first vertex of each
path on eight vertices has degree at most two in $T'_i$. With
$U_i=U_{i,1}$, this gives Theorem~\ref{thm:modules}(4).

For the last tree extend each joining path at both ends by the
paths already found from its two starts to their cores. This gives
a \defn{parity path} for each edge of the tree on the modules, as
in the top row of Figure~\ref{fig:parity-choice}(a).
If there is just one module, there are no such edges. The parity
paths are disjoint, since the extensions are disjoint and avoid
$X^+$. Each has its ends in cores and in $L_0$, since the first vertex
in a core on an extension is a start in $A'_0$ or a child in $A_0$; the
children in $A_1$ lie in $S_0$ and hence in no core. All internal
vertices of a parity path lie outside the cores. They are disjoint from the first fifteen
trees and from both ends of $e$.

\begin{figure}[!htbp]
\centering
\begin{tikzpicture}[of diagram]
  \begin{scope}
    \node[of panel] at (2.76,2.24) {(a) A parity path};
    \foreach \x/\s in {0/A_0,.92/A_1,1.84/A'_0,2.76/X^+,3.68/A'_0,4.60/A_1,5.52/A_0}{
      \node[of math] at (\x,1.72) {$\s$};
      \node[of vertex] at (\x,1.24) {};}
    \draw[of joinpath] (1.84,1.24)--(3.68,1.24);
    \foreach \a/\b in {1.84/.92,.92/0,3.68/4.60,4.60/5.52}
      \draw[of arc] (\a,1.24)--(\b,1.24);
    \draw[of region] (-.37,-.41) rectangle (.37,.74);
    \draw[of region] (5.15,-.41) rectangle (5.89,.74);
    \node[of math] at (0,.43) {$D$};
    \node[of math] at (5.52,.43) {$D'$};
    \foreach \a in {.92,1.84,2.76,3.68,4.60}{
      \draw[of arc] (\a,0)--(\a,-.78);
      \node[of vertex] at (\a,-.78) {};}
    \draw[of red,line width=1.15pt] (0,0)--(.92,0) (1.84,0)--(2.76,0) (3.68,0)--(4.60,0);
    \draw[of blue,line width=1.1pt] (.92,0)--(1.84,0) (2.76,0)--(3.68,0) (4.60,0)--(5.52,0);
    \foreach \a in {0,.92,1.84,2.76,3.68,4.60,5.52}
      \node[of vertex] at (\a,0) {};
  \end{scope}
  \begin{scope}[xshift=7.52cm,yshift=.45cm]
    \node[of panel] at (2.42,1.79) {(b) The tree on the modules};
    \draw[of edge] (1.43,0)--(3.41,0);
    \draw[of blue,line width=1.1pt] (0,.72)--(1.43,0)--(0,-.72)
       (4.84,.72)--(3.41,0)--(4.84,-.72);
    \foreach \a in {1.43,3.41}\node[of vertex] at (\a,0) {};
    \foreach \a in {0,4.84}
      \foreach \h in {-.72,.72}\node[of open] at (\a,\h) {};
    \node[of math,left] at (-.19,.72) {$D$};
    \node[of math,above] at (1.62,.11) {$D'$};
  \end{scope}
\end{tikzpicture}
\caption{In (a) a joining path between two starts in $A'_0$
has one internal vertex in $X^+$. The arrows in the top row extend
it through children in $A_1\setminus(X^+\cup\{z_1,z_2\})$ to the two cores.
Below are the same seven vertices. Exchanging the solid red edges
for the dashed blue edges changes the degrees only at the two ends.
The downward arrows are spare arcs. In (b) the four open
vertices are the odd modules. We reverse the choice on each dashed blue
edge, hence once at each odd module and twice at each even module.
The black edge separates two odd modules from the other two.}\label{fig:parity-choice}
\end{figure}
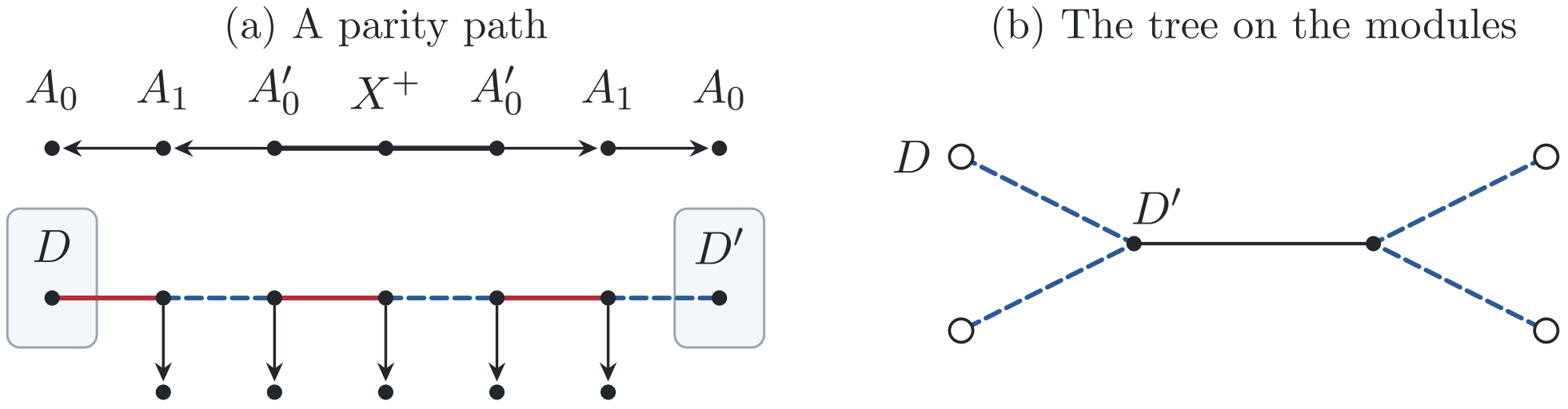

Delete from the directed graph only the arcs of the extensions used in
the parity paths, and call the remaining arcs the \defn{spare arcs}. If
there is just one module, no arc is deleted. No spare arc enters a parity path. Indeed,
none enters $X^+$ or $A'_0$, and at every later vertex of an extension
we have removed its only entering arc. Each internal vertex of a
parity path still has at least one outgoing spare arc, since an
extension uses only one of the two outgoing arcs at each of its vertices
before the last. Every vertex outside the cores and off the parity paths
still has two.

\smallskip\noindent\emph{Covering the vertices outside the cores.}
Let $L_0\cup S_0^*\subseteq Y\subseteq V(G)$ as in
Theorem~\ref{thm:modules}(5). The set $A_1\setminus(X^+\cup\{z_1,z_2\})$
is disjoint from the fifteen trees and lies in $S_0^*$. Hence every child
lies in $Y$. Every parity path also lies in $Y$, since its joining
path has ends in $A'_0$ and interior in $S_0^*$, and its extensions
use only children after their starts.

We choose a set of edges of $G[Y]$. First choose $e$, whose ends lie in
$S_0^*$, and on each parity path choose every second edge, starting with
either the first or the second edge. Each internal vertex of a parity
path is then incident with exactly one chosen edge. Exchanging the two
choices on a parity path changes the number of chosen edges at each of
its ends from zero to one or from one to zero.

Process the vertices of $Y$ outside the cores in topological order
of the spare arcs, with the tail preceding the head whenever both
are outside the cores. When we reach a vertex, choose outgoing spare
arcs at it until it is incident with two chosen edges. Each internal vertex of a parity
path needs one, since no spare arc enters it. Each end of $e$ also
needs one, since neither end of $e$ is a child or lies on a parity path. Every other vertex we process needs one or two, since at most
one arc enters it. These choices can be kept when we exchange the
alternate edges on any parity path.

In the graph of chosen edges, every vertex of $Y$ outside the cores has
degree exactly two. Every vertex of a core has degree at most one, since
it chooses no arcs, no spare arc enters a parity path, and at most one
arc enters any other vertex. Hence every component is a path or a
cycle, and a cycle contains no vertex of a core. From every vertex of $Y$
outside the cores there is a directed path of chosen arcs to a core.
Indeed, every such vertex has at least one chosen outgoing arc, and the
spare arcs form no directed cycle. Thus each component meeting a vertex outside
the cores contains a vertex of a core and is a path. The nontrivial
components are therefore paths, one containing $e$, with internal
vertices exactly the vertices of $Y$ outside the cores. Each end is in $L_0$ in a core, either as the end
of a parity path or as a child in $A_0$.

It remains to make the number of ends in each module even. Call a
module \defn{odd} if it contains an odd number of ends. Every end lies
in a core, and the total number of ends is twice the number of paths.
Hence the number of odd modules is even.
Exchanging the alternate edges on a parity path changes the number
of ends by one in each of the two modules it joins. In the tree on
the modules, make this exchange for every edge whose deletion leaves
an odd number of odd modules on each side.
Figure~\ref{fig:parity-choice} shows the two choices on the path for
the tree edge $DD'$ and the effect of the rule on the tree.

At a fixed module $D$, the exchange is made for an incident edge
precisely when the branch away from $D$ contains an odd number of odd
modules.
The branches partition all modules except $D$. Since the total number
of odd modules is even, the number of exchanges at $D$ is odd
precisely when $D$ was odd. Thus every module now has an even number
of ends. Since no parity path meets either end of $e$, all exchanges
preserve $e$. This proves \textup{(5)}.
\end{proof}

\subsection{Path covers and rotations}\label{subsec:rotations}

We first find a path cover with few ends in each of a prescribed family
of sets (Lemma~\ref{lem:quota}). We construct the sets by tracing short walks back from
balls in an auxiliary bipartite graph. Having few ends in each ball allows us to assign
many distinct neighbors to the vertices near the ends
(Lemma~\ref{lem:pivots}), by a local form of Hall's theorem
(Lemma~\ref{lem:localhall}). In Step~1 these neighbors give the branches
of the trees at the ends of the strands. In Step~3 they serve as
pivots for rotations.

In this subsection and in Sections~\ref{sec:strands} and~\ref{sec:spaced}
we use the parameters in~\eqref{eq:parameters}.

\subsubsection{A cover by short paths}\label{subsec:quota}

Recall the names and positions of Subsection~\ref{subsec:state-strands}.
The next lemma gives a cover in which every set of a prescribed family
contains few ends. It allows us to keep short prescribed paths, in
particular the triples we shall need in Section~\ref{sec:spaced}.

\begin{lemma}\label{lem:quota}
Use~\eqref{eq:parameters}, and let $\mu\ge t^{1000}$. Let the vertices of a
graph $H$ consist of a set $V$ of ordinary vertices and possibly
some pendant vertices, each of degree one with its neighbor in $V$. Let $\mathcal P$ be a
family of disjoint paths of at most two edges in $H$, including
every edge at a pendant vertex. Let $A\subseteq V$ avoid all paths
of $\mathcal P$. Suppose that
\begin{enumerate}[label=\textup{(\alph*)}]
\item $|N_H(I)\cap A|\ge t|I|$ for every independent set $I\subseteq V$,
\item $H[V]$ has a spanning subgraph $F$ with $\Delta(F)\le f$ in
which every vertex has at least $\beta f$ neighbors in $A$, and
$e(F[Y])\le\gamma f|Y|$ for every $Y\subseteq V$ with $|Y|\le \mu^{14}$.
\end{enumerate}
Let $\mathcal W$ be a family of subsets of $V$ of order at most $\mu$
each, with every vertex in at most $\mu$ members. Then $H$ has a
spanning linear forest containing $\mathcal P$ with at most
$\mu^{0.505}$ end incidences positioned in each member of $\mathcal W$
and with all paths of length at most $4\lceil\sqrt \mu\rceil$.
\end{lemma}

\begin{proof}
We first allow cycles of order at
least $\sqrt\mu$ and require at most half the bound on end incidences in
each member of $\mathcal W$. If this fails, we find a set $W_0$ containing
all positions to which certain ends can be moved by rotations avoiding a
small set of vertices. We move one such end at a time by a sequence of
rotations. Two final positions of different sequences are nonadjacent
unless the two sequences have visited positions at small distance in the
original cover, since otherwise we could join the two ends and reduce the
number of paths.

We use this observation to count pairs of sequences ending at
the same position. If few such pairs have visited a common short
interval on the way, \textup{(a)} will give us many choices of
pivots there. For sequences that have visited a particular
interval we use the sparsity in \textup{(b)}. Together the two
estimates give more positions than $W_0$ can contain.
Finally we use the other half of the bound to open the cycles
and shorten the paths.

An \defn{allowed cover} is a spanning subgraph of $H$ containing
$\mathcal P$ in which every component is a path or a cycle and
every cycle has order at least $\sqrt\mu$. A cycle carries no names. We
keep the name at each pendant vertex fixed. All assignments and
moves below concern only the other names, called \defn{ordinary names}.

\Needspace{5\baselineskip}
\begin{center}
\bfseries Stage 1. A list of moves
\end{center}

Set $h=\lceil10\log_t \mu\rceil$. Given an
allowed cover, we may designate some ordinary names as \defn{assigned},
provided that every member of $\mathcal W$ contains the positions of at most $\mu^{0.505}/2$ assigned
names, counted with multiplicity. A member of $\mathcal W$ is \defn{full} if one more
assigned name in it would exceed this bound. Among all allowed covers and designations, choose one
that first minimizes the number of paths and then maximizes the number of
assigned names. The prescribed paths and the remaining vertices
as isolated vertices form an allowed cover. Thus an optimal choice
exists. We shall show that all ordinary names are assigned. If not,
Stage~1 gives a small set $W_0$ of vertices that contains every position
reachable by certain moves, and Stages~2 and~3 show that sequences of
rotations reach more than $|W_0|$ positions. Stage~4 then opens the cycles
and shortens the paths.

Suppose that some ordinary name $u_0$ is unassigned. We shall try to move it to a
vertex in no full member of $\mathcal W$. If a proposed new position lies in a
full member of $\mathcal W$, assigning $u_0$ there would exceed the
bound $\mu^{0.505}/2$. We then try to move an assigned name out of that member. As in the proof of
Lemma~\ref{lem:conflict}, we keep a list of moves such that moving an
assigned name out of a full member containing an earlier new position
gives an improvement.

A \defn{move} of an ordinary name replaces the current cover by
another allowed cover in which all other names keep their positions.
Since the
names are preserved, so is the number of paths. With each move we specify
a set of at most $4h+4$ vertices containing both positions of the moved name and
the ends of all edges added or deleted. A move may change nothing.
Assignments do not restrict moves. Moves are \defn{separated} if they
move distinct names and their specified sets are pairwise at distance
greater than $2\sqrt\mu$ in the cover, the distance between different components
being infinite.

We shall use the following observation also when joining ends.
Let some vertex sets be pairwise at distance greater than $2\sqrt\mu$
in an allowed cover. Change edges within the sets, so that
for each set the changes within it alone create no cycle of
order less than $\sqrt\mu$.
We may also add edges between the sets, provided these edges
give a forest on the sets, with no repeated edges. Then all
the changes together create no cycle of order less than $\sqrt\mu$.

Indeed, such a cycle cannot pass from one set to another along
old edges, by the distance condition. Thus if it uses any of
the added edges between sets, they give a nonempty closed trail
in the forest, a contradiction. Otherwise the cycle is present
in the original cover or after the changes within one set alone.

In particular any subfamily of separated moves can be made
together. The edge changes are disjoint, so the degrees and
names behave as for the individual moves. Moreover, after one
move the remaining moves are still separated, since every new edge has
its ends in the specified set of the move made, which is at distance
greater than $2\sqrt\mu$ from each remaining specified set in the old
cover.

Consider a list of separated moves with new positions $y_1,\ldots,y_\ell$,
where $\ell=0$ is allowed. For each $i$, let $B_i$ be the union
of the sets of assigned names in all full members of $\mathcal W$
containing $y_i$, evaluated before any move. Moving one of these names
out of these members may allow another name to be assigned at $y_i$. We consider
lists with the following properties.
\begin{enumerate}[label=\textup{(\roman*)}]
\item No member of $\mathcal W$ contains the new positions of two moves.
\item The sets $B_i$ are pairwise disjoint, and $B_i\ne\emptyset$ for
$i<\ell$.
\item The name moved by move $i$ is $u_0$ or belongs to some $B_{i'}$ with
$i'<i$.
\end{enumerate}
Over all optimal covers and designations, all choices of $u_0$ and all
lists with properties \textup{(i)}--\textup{(iii)}, minimize $(|B_1|,\ldots,|B_\ell|,\infty)$ lexicographically.
There are only finitely many choices up to renaming, since the moved names are
distinct. Let $\mathcal F$ be the chosen cover.

We claim that every new position on the chosen list belongs to a
full member of $\mathcal W$, that is, $B_i\ne\emptyset$ for every
$i$. Otherwise $B_\ell=\emptyset$ and $\ell\ge1$, by (ii). Starting from
$\mathcal F$, make only the last move, and let $\eta$ be the moved name.
Assign $\eta$ at its new position $y_\ell$. This is allowed, since $y_\ell$
lies in no full member of $\mathcal W$. The number of paths is unchanged.
If $\eta=u_0$, the number of assigned names increases, contradicting the
optimal choice. Otherwise, by (iii) and (ii), $\eta$ belongs to exactly
one set $B_{i'}$, and $i'<\ell$. Then $\eta$ was already assigned, so
the number of assigned names is unchanged, the new cover and designation
are again optimal, and we consider the list of the first $i'$ moves for them. These
moves remain separated after the last move. Let $i\le i'$. By (i), no
member of $\mathcal W$ containing $y_i$ contains $y_\ell$, so no such
member receives an additional assigned name. A full member containing
$y_i$ loses $\eta$ only if it contained the old position of $\eta$, and
then $\eta\in B_i$, so $i=i'$. Hence the sets $B_i$ with $i<i'$ do not
change, and $B_{i'}$ no longer contains $\eta$. The truncated list still
has properties \textup{(i)}--\textup{(iii)}, even if $B_{i'}$ is now
empty, and its sequence is lexicographically smaller, a contradiction.

Let $\mathcal Q=\{u_0\}\cup\bigcup_iB_i$ and $q_0=|\mathcal Q|$.
Let $W_0$ be the union of all members of $\mathcal W$ containing
a new position or the position of a name in $\mathcal Q$. Each
$B_i$ contains more than $\mu^{0.505}/2-1\ge\mu^{0.505}/3$ names, and each position belongs to
at most $\mu$ members of order at most $\mu$ each. The sets $B_i$ are
disjoint and do not contain the unassigned name $u_0$, and there are at
most $q_0+\ell$ positions to consider, where $\ell\le q_0$. Thus
\begin{equation}\label{eq:quota-count}
 q_0\ge1+\mu^{0.505}\ell/3,\qquad |W_0|\le \mu^2(q_0+\ell)\le2\mu^2q_0 .
\end{equation}
If a move from a name of $\mathcal Q$ is separated from all moves of the
list, then its new position lies in $W_0$. Indeed, otherwise every member of
$\mathcal W$ containing the new position $y_{\ell+1}$ contains no earlier
new position and no position of a name in $\mathcal Q$. Hence the
corresponding set $B_{\ell+1}$ is disjoint from $B_1,\ldots,B_\ell$. For
the extended list, \textup{(ii)} also requires $B_\ell\ne\emptyset$ if
$\ell\ge1$, and this holds by the claim. Thus appending the move would
give a list with properties
\textup{(i)}--\textup{(iii)} whose sequence
$(|B_1|,\ldots,|B_\ell|,|B_{\ell+1}|,\infty)$ is lexicographically smaller,
even if $B_{\ell+1}$ were empty.

\Needspace{5\baselineskip}
\begin{center}
\bfseries Stage 2. When can we join two moving ends?
\end{center}

We shall rotate one name at a time, avoiding the vertices near the
specified sets of the listed moves. All distances in this stage are measured in
$\mathcal F$. Let $Z$ be the set of vertices within distance
$2\sqrt\mu+2$ of the specified sets of the listed moves. Since
$\mathcal F$ has maximum degree two, each vertex has at
most $4\sqrt\mu+5$ vertices within this distance, and
$\ell\le3\mu^{-0.505}q_0$ by~\eqref{eq:quota-count}. Hence
\[
 |Z|\le\ell(4h+4)(4\sqrt\mu+5)\le75h\mu^{-0.005}q_0\le q_0/100 .
\]
Indeed, $(4h+4)(4\sqrt\mu+5)\le25h\sqrt\mu$ and $h\le11\log_t \mu$, so
$75h\mu^{-0.005}\le825(\log_t \mu)\mu^{-0.005}<1/100$ since $\log_t \mu\ge1000$.

Discard from $\mathcal Q$ the $\ell$ names moved by listed moves
and all names positioned in $Z$. Each vertex carries at most two names,
so this discards at most
$\ell+2|Z|\le 3q_0/100$ names since $\ell\le3\mu^{-0.505}q_0\le q_0/100$.
Choose one remaining name on each path having one. As there
are only two names on each path, at least $0.97q_0/2\ge q_0/3$ names are
chosen.

\smallskip\noindent\emph{One rotation.}
Orient each original path and cycle arbitrarily. Start afresh
from $\mathcal F$ for each sequence of rotations. A sequence
moves just one chosen name, at most $h$ times. Write
$v_0,\ldots,v_i$ for its successive positions. At $v_i$, where
$i<h$, take any pivot $x\in N_H(v_i)\cap A$ outside $Z$,
excluding the earlier pivots and $v_0,\ldots,v_i$. All edges
at $x$ are still original, since all earlier changes have their
ends among the excluded vertices. We delete an edge $xz$,
insert $xv_i$ and move the name to $z$.

In this proof we allow a rotation to leave a long cycle. This lets us
fix in advance which edge is deleted at a pivot far from the earlier
positions, namely the edge to its original successor. Thus two sequences
that reach the same part of the cover delete edges in the same
direction. We verify inductively that the
following rule always gives an allowed cover.
\begin{itemize}
\item If $x$ is farther than $3\sqrt\mu$ from every position so far,
delete the edge from $x$ to its original successor.
Indeed, all earlier pivots are original neighbors of their
resulting positions. Thus the set of positions and earlier
pivots is at distance greater than $2\sqrt\mu$ from $\{x\}$. If $x$
were an end, we could simply add $xv_i$ after the changes
already made. By the observation in Stage~1 no short cycle
would arise. This would give an allowed cover with fewer paths,
since the number of paths is the number of vertices minus the
number of edges. Thus $x$ has both edges. Delete its successor
edge first and then add $xv_i$. The same observation applies,
using the two ends of the deleted edge as the second set.
\item Otherwise, if $x$ lies on the current path of $v_i$, delete the
edge at $x$ toward $v_i$ on this path. This reverses an end segment and
may simply restore the same edge. If $x$ were an end of a different
path, adding $xv_i$ would reduce the number of paths, contradicting
minimality. If $x$ is an internal vertex of another path or a vertex of
a cycle, delete either edge at $x$. This joins part of the other path, or the opened cycle,
to the moving path. None of these changes creates a cycle.
\end{itemize}
Figure~\ref{fig:rotation} shows a rotation with the pivot on the path
of $v_i$ and one with the pivot on another path.

\begin{figure}[!htbp]
\centering
\begin{tikzpicture}[of diagram]
\foreach \i in {0,...,5} \coordinate (a\i) at (\i*1.1,0);
\draw[of edge] (a0)--(a1)--(a2) (a3)--(a4)--(a5);
\draw[of blue] (a2)--(a3);
\draw[of red] (a2) to[bend left=55] (a5);
\foreach \i in {0,1,2,4,5} \node[of vertex] at (a\i) {};
\node[of open] at (a3) {};
\node[of label,below=3pt] at (a2) {$x$};
\node[of label,below=3pt] at (a3) {$z$};
\node[of label,below=3pt] at (a5) {$v_i$};
\node[of panel] at (2.75,-.9) {(a)};
\begin{scope}[xshift=7.4cm]
\foreach \i in {0,...,3} \coordinate (p\i) at (\i*1.1,0);
\foreach \i in {0,...,4} \coordinate (q\i) at (\i*1.1-.55,1.5);
\draw[of edge] (p0)--(p1)--(p2)--(p3);
\draw[of edge] (q0)--(q1)--(q2) (q3)--(q4);
\draw[of blue] (q2)--(q3);
\draw[of red] (p3)--(q2);
\foreach \i in {0,...,3} \node[of vertex] at (p\i) {};
\foreach \i in {0,1,2,4} \node[of vertex] at (q\i) {};
\node[of open] at (q3) {};
\node[of label,above=3pt] at (q2) {$x$};
\node[of label,above=3pt] at (q3) {$z$};
\node[of label,below=3pt] at (p3) {$v_i$};
\node[of label,above=3pt] at (q0) {$q$};
\node[of label,above=3pt] at (q4) {$q'$};
\node[of panel] at (1.65,-.9) {(b)};
\end{scope}
\end{tikzpicture}
\caption{A rotation of the name at $v_i$ with pivot $x$ in the proof of
Lemma~\ref{lem:quota}. We delete the dashed blue edge $xz$, add the solid red edge
$v_ix$ and move the name to $z$ (open circle). (a)~The pivot lies on the
path of $v_i$, and $xz$ is the edge at $x$ toward $v_i$, so an end segment
is reversed. (b)~The pivot lies on another path $q\cdots q'$, and $z$ is
the successor of $x$. The moving path is joined to the segment from $x$
to $q$, and the name moves to the segment from $z$ to $q'$. On a cycle the
deleted edge opens the cycle, which is joined to the moving path.}\label{fig:rotation}
\end{figure}
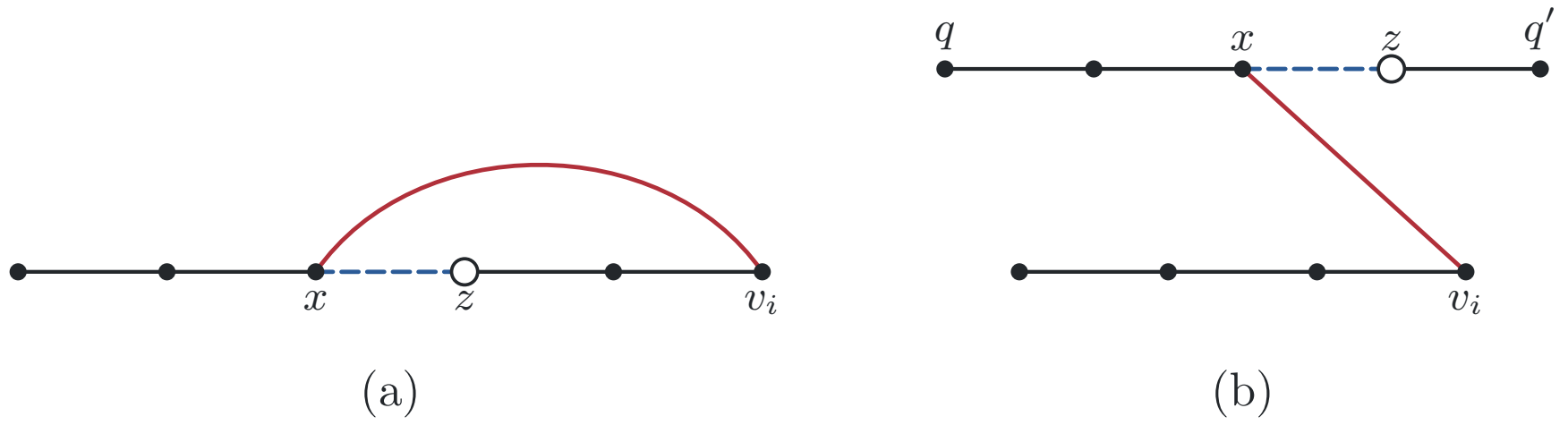

Fix a choice whenever both edges are possible. The deleted
edge is unprescribed since $x\in A$. Hence $z$ is ordinary,
since every edge at a pendant vertex is prescribed. All other
names keep their positions. Each prefix, including the empty
one, gives a move separated from the list. Indeed, the at most
$2h+1$ pivots and positions form a suitable specified set,
since the start and all pivots avoid $Z$ and each later
position is an original neighbor of its pivot. By Stage~1
every position reached belongs to $W_0$.

\begin{localclaim}\label{cl:rot-common}
Suppose two sequences of length $i$ end at adjacent vertices
of $H$. Then some position of one sequence is within distance
$10\sqrt\mu$ in $\mathcal F$ of a position of the other, with at
least one of the two visits occurring before time $i$.
\end{localclaim}

\begin{proof}
At length zero the starting positions are independent, since they lie
on distinct paths and adding an edge between two of them would reduce
the number of paths.
Suppose the sequences have positive length, end at adjacent
vertices $y,y'$ and have no such pair of visits.

If $y,y'$ are farther than $3\sqrt\mu$ apart, the two sets of positions
and pivots are at distance greater than $2\sqrt\mu$, since each pivot
is an original neighbor of its resulting position. We can make
both changes and add $yy'$ by the observation in Stage~1.
This gives an allowed cover with fewer paths.

We may therefore suppose that $y,y'$ are within distance $3\sqrt\mu$
of each other. Each is farther than $10\sqrt\mu$ from every earlier
position of the other sequence, and hence farther than $7\sqrt\mu$
from every earlier position of its own sequence. Both last
pivots $x,x'$ are therefore farther than $3\sqrt\mu$ from the earlier
positions, and their rotations deleted their original successor edges
$xy,x'y'$.

Use three sets in the observation of Stage~1. Take the positions
and pivots of each sequence up to its penultimate position,
say $v,v'$, as two separate sets. Take $\{x,y,x',y'\}$ as
the third. The distances just obtained and the assumption
on earlier visits place these sets pairwise farther than $2\sqrt\mu$
apart. Make the two changes up to $v,v'$ in the first two
sets. In the third, delete $xy,x'y'$ and join $y$ to $y'$,
as in Figure~\ref{fig:last-pivots}.

The successor edges are distinct since $y\ne y'$. Deleting the two edges
entering $y$ and $y'$ in the orientation leaves $y$ and $y'$ on different
segments of the original path or cycle, even when one of these segments
is a single vertex. Thus adding $yy'$ creates no cycle, and it may
restore one of the deleted edges. Now add $vx$ and $v'x'$. These two
edges give a tree on the three sets. The edges $vx,v'x'$ use the end
incidences freed at $x,x'$, and $yy'$ uses those freed at $y,y'$, even if
$y=x'$ or $y'=x$. Again we have an allowed cover with one more
edge, contradicting minimality.
\end{proof}

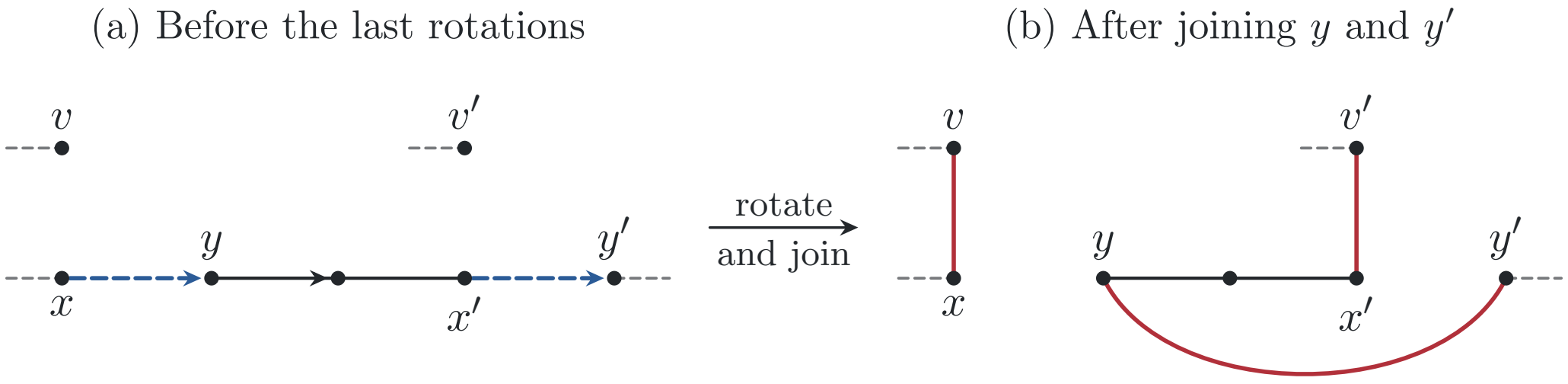
\begin{figure}[!htbp]
\centering
\begin{tikzpicture}[of diagram]
  \foreach \s in {0,7.75}{
    \begin{scope}[xshift=\s cm]
      \draw[of more] (-.48,0)--(0,0) (4.8,0)--(5.28,0)
        (-.48,1.13)--(0,1.13) (3.02,1.13)--(3.50,1.13);
      \draw[of edge] (1.30,0)--(3.50,0);
      \ifdim\s pt=0pt
        \node[of panel] at (2.40,2.17) {(a) Before the last rotations};
        \draw[of bluearc,line width=1.05pt] (0,0)--(1.30,0);
        \draw[of bluearc,line width=1.05pt] (3.50,0)--(4.8,0);
        \draw[of arc] (1.30,0)--(2.40,0);
      \else
        \node[of panel] at (2.40,2.17) {(b) After joining $y$ and $y'$};
        \draw[of red,line width=1.05pt] (0,1.13)--(0,0) (3.50,1.13)--(3.50,0);
        \draw[of red,line width=1.05pt] (1.30,0) .. controls (1.85,-1.11) and
         (4.25,-1.11) .. (4.80,0);
      \fi
      \foreach \a in {0,1.30,3.50,4.80}\node[of vertex] at (\a,0) {};
      \node[of math,below] at (0,-.105) {$x$};
      \node[of math,below] at (3.50,-.105) {$x'$};
      \node[of math,above] at (1.30,.11) {$y$};
      \node[of math,above] at (4.80,.11) {$y'$};
      \node[of vertex] at (2.40,0) {};
      \foreach \a/\lab in {0/{v},3.50/{v'}}{
        \node[of vertex] at (\a,1.13) {};
        \node[of math,above] at (\a,1.245) {$\lab$};}
    \end{scope}}
  \draw[of arrow] (5.63,.44)--(6.92,.44);
  \node[of label,above] at (6.275,.51) {rotate};
  \node[of label,below] at (6.275,.37) {and join};
\end{tikzpicture}
\caption{Two nearby last positions in Claim~\ref{cl:rot-common}.
We delete the dashed blue edges to the successors and add
the three solid red edges. The black segment from $y$ to $x'$
is unchanged. The gray dashes indicate omitted portions of
the paths.}\label{fig:last-pivots}
\end{figure}

\Needspace{5\baselineskip}
\begin{center}
\bfseries Stage 3. How many positions can we reach?
\end{center}

Start one sequence at each chosen name. At each step we shall
try $t$ pivots for every current sequence, and each permitted pivot
extends it. We want many sequences, and few pairs of sequences with the
same final position. Indeed,
let $n_i(y)$ count the sequences at $y$ after $i$ steps and set
\[
 n_i=\sum_y n_i(y),\qquad p_i=\sum_y n_i(y)^2 .
\]
Thus $p_i$ counts ordered pairs of sequences ending at the same
position, including pairs of equal sequences. Initially
$p_0=n_0\ge q_0/3$ since the starting positions are distinct.
All positions reached lie in $W_0$, so by Cauchy--Schwarz
$n_i^2\le |W_0|p_i$. Our aim is to show that
\begin{equation}\label{eq:rot-growth}
 n_i\ge(0.9t)^in_0,\qquad p_i\le(t/8)^{2i}n_0
 \qquad(0\le i\le h).
\end{equation}

At step $i+1$ we give each occupied position $y$ a list of $t$
arcs from $y$ to neighbors in $A$. All sequences now at $y$ use
the same list. Each sequence makes one \defn{offer} for each arc of the
list, to the head of that arc. Repeated arcs give separate offers, even
though they give the same rotation. If the head is forbidden as a pivot
for the sequence by Stage~2, discard the offer.
Otherwise extend the sequence by the corresponding rotation.
We choose the lists afresh at every step.

\smallskip\noindent\emph{Which positions can have disjoint lists?}
By Claim~\ref{cl:rot-common}, adjacent final positions force two visits
within distance $10\sqrt\mu$ with at least one of them \emph{earlier}.
The two final positions alone may be close even if all earlier visits
are far apart.
We shall use this to find an independent set of occupied positions.

Divide each path or cycle of $\mathcal F$ into consecutive
intervals of $10\lceil\sqrt\mu\rceil$ vertices, adding any remainder to the last.
On a shorter component take just one interval. Thus each interval
has at most $20\lceil\sqrt\mu\rceil$ vertices. Call intervals neighbors if they
are equal or consecutive, cyclically on a cycle. Each interval
has at most three neighbors. Positions within distance $10\sqrt\mu$
belong to neighboring intervals.

For each interval $I$ let $n_i(I,y)$ count the sequences now at
$y$ with one earlier visit to $I$ marked, that is, the pairs consisting
of a sequence at $y$ after $i$ steps and a time in $\{0,\ldots,i-1\}$ at
which it was in $I$. For example, a sequence whose first
three positions lie in $I,I,I'$ with $I\ne I'$ contributes twice
to the count for $I$ at time two and nothing to that for $I'$.
At time three each of its extensions contributes twice for
$I$ and once for $I'$. Set
\[
 r_i(y)=\sum_I n_i(I,y)^2,\qquad r_i=\sum_y r_i(y).
\]
Thus $r_i$ counts pairs ending together with one earlier visit
marked on each sequence, both to the same interval. The marked
visits may occur at different times. Initially $r_0=0$. We shall show
that $p_i$ stays small, which by $n_i^2\le|W_0|p_i$ will contradict the
bound on $|W_0|$ in~\eqref{eq:quota-count} at $i=h$.

Call an occupied position $y$ \defn{good} if
$16r_i(y)\le n_i(y)^2$, and \defn{bad} otherwise. By the definition of
bad positions, the part of $p_i$ at bad positions satisfies
\begin{equation}\label{eq:rot-bad}
 p_i^{\rm bad}=\sum_{y\text{ bad}} n_i(y)^2\le16r_i .
\end{equation}
We claim that the good positions are independent. Consider
two distinct good positions $y,z$. Fewer than half the sequences
at $y$ have an earlier visit to an interval neighboring the one
containing $z$. Indeed, summing $n_i(I,y)$ over these at most
three intervals gives at most $\sqrt{3r_i(y)}<n_i(y)/2$ by
Cauchy--Schwarz. The same holds with $y,z$ interchanged. Thus for more
than a quarter of the $n_i(y)n_i(z)$ pairs of a sequence at $y$ and a
sequence at $z$, neither sequence has an earlier visit to an interval
neighboring the interval of the final position of the other.

The number of pairs having earlier visits to neighboring intervals is
at most the sum of $n_i(I,y)n_i(I',z)$ over all ordered pairs $(I,I')$ of
neighboring intervals. Hence it is at most
\[
 3\sqrt{r_i(y)r_i(z)}\le \frac{3}{16}n_i(y)n_i(z).
\]
Here we used Cauchy--Schwarz on ordered pairs of neighboring
intervals, with each interval occurring at most three times
on each side. Since $3/16<1/4$, some pair has no two visits within
distance $10\sqrt\mu$ with at least one of them earlier. Hence $y$ and
$z$ are nonadjacent by Claim~\ref{cl:rot-common}.

By \textup{(a)} and Hall's theorem with $t$ copies of each good
position, give the good positions $t$ neighbors in $A$ each,
all distinct. Take the arcs to them as their lists. For the
bad positions use the lists of $t$ arcs into $A$ given by
Lemma~\ref{lem:thin} applied to $F$ with the integer size bound
$\lfloor\mu^{14}\rfloor$. Its hypotheses hold by \textup{(b)}, since a
set of vertices has order at most $\lfloor\mu^{14}\rfloor$ exactly when
it has order at most $\mu^{14}$. In the bipartite multigraph of the combined
lists, on separate copies of tails and heads, each head has
degree at most $26t+1\le27t$. Every set of order at most $\mu^{14}$
spans at most 19 times its order in edges, since each head is the head
of at most one arc from the good positions.

\smallskip\noindent\emph{The effect of one step.}
It will help to keep in mind two uses of the last row of
Table~\ref{tab:walk-factors}. First, we can count sequences with
a visit to a given interval marked, keeping one copy for every
possible choice of the marked visit. A visit at time $i$ already qualifies for the
step from $i$ to $i+1$. Second, we can fix a prefix and count
all its extensions. They have all visited the interval of the
last position of the prefix. This remains true at every later
step, even though we choose the lists anew each time.

\begin{table}[!htbp]
\centering
\caption{Upper bounds on the factor by which the pair count can
grow in one step.}\label{tab:walk-factors}
\begin{tabular}{@{}ll@{}}
\toprule
Sequences in the multiset & Factor\\
\midrule
Only those now at good positions & $2t$\\
Any sequences & $60t^2$\\
Only those visiting one fixed interval at some time $0,\ldots,i$
 & $t^{3/2}$\\
\bottomrule
\end{tabular}
\end{table}

\begin{localclaim}\label{cl:rot-pairs}
Fix the lists at time $i<h$. Take any multiset of the current
sequences and count ordered pairs ending together. After one
step the new count is at most the old count times the factor
in Table~\ref{tab:walk-factors}. The same bounds hold for
pairs of offers to the same pivot before any are discarded.
\end{localclaim}

\begin{proof}
For arcs with maximum outdegree $\Delta^+$ and maximum indegree
$\Delta^-$, the factor at the pivots is at most $\Delta^+\Delta^-$.
Indeed, if there are $n(y)$ sequences at $y$, each arc from $y$ carries
$n(y)$ offers. On squaring the sum at each pivot use Cauchy--Schwarz
with at most $\Delta^-$ terms, and then count each $n(y)^2$ at most
$\Delta^+$ times.

Passing from pivots to positions costs at most another factor
two. The sequences extended at a pivot $x$ move to original neighbors
of $x$, so the squares of the numbers of these sequences arriving at
the various new positions sum to at most the square of the number of
offers to $x$. Each new position receives sequences from at most two
pivots, its original neighbors in $\mathcal F$, and the square of a sum
of two numbers is at most twice the sum of their squares. The lists of
the good positions have distinct heads, so for them $\Delta^+=t$ and
$\Delta^-=1$, and the factor is at most $2t$. In general $\Delta^+=t$ and
$\Delta^-\le27t$, and the factor is at most $2t\cdot27t<60t^2$.

Fix an interval $I$. If a sequence was in $I$ at time $i-j$,
its position at time $i$ has at most $20\lceil\sqrt\mu\rceil(2t)^j$ possibilities.
Indeed, each position has one list at each step and each pivot
has at most two original neighbors. Hence the current positions
of all sequences visiting $I$ by time $i$, together with the
heads of their present lists, give a bipartite multigraph of order
at most
\[
 20\lceil\sqrt\mu\rceil(1+t)\sum_{j=0}^{h-1}(2t)^j\le40\lceil\sqrt\mu\rceil(2t)^h<\mu^{14},
\]
since $\lceil\sqrt\mu\rceil\le2\sqrt \mu$, $2t<t^{1.038}$, $h\le10\log_t \mu+1$
and $\log_t \mu\ge1000$.

Every subgraph has average degree at most 38. Repeatedly remove
a vertex of degree at most 38, assigning its remaining edges to
it. On the arcs assigned to their tails we may take
$\Delta^+=38$ and $\Delta^-=27t$, and on those assigned to their heads we
may take $\Delta^+=t$ and $\Delta^-=38$. Squaring the sum of the two contributions
costs at most twice the sum of their squares. Thus the factor
is at most
\[
 4(38\cdot27t+38t)<t^{3/2},
\]
since $\sqrt t=10^4$. This proves the claim.
\end{proof}

\smallskip\noindent\emph{Counting the two kinds of pairs together.}
For $p_{i+1}$ split the sequences according to whether they
left good or bad positions. At each new position the square
of the sum of the two counts is at most twice the sum of
their squares. By Claim~\ref{cl:rot-pairs},
\[
 p_{i+1}\le 2\bigl(2tp_i+60t^2 p_i^{\rm bad}\bigr).
\]

For $r_{i+1}$ consider a sequence with an earlier visit to
$I$ marked. There are three possibilities.
\begin{itemize}
\item The marked visit was already available at time $i$. Use the
last row of Table~\ref{tab:walk-factors} for each $I$. The
initial pair counts for these marked visits sum to $r_i$.
\item The marked visit is new, at time $i$, and the departure position
is good. Use the first row. The initial pair counts sum to at
most $p_i$, since each departure position belongs to just one
interval.
\item The marked visit is new and the departure position is bad.
Use the last row again, since every sequence in this count
has just visited $I$. The initial pair counts sum to
$p_i^{\rm bad}$.
\end{itemize}
For each $I$ and new position the square of the sum of these
three counts is at most three times the sum of their squares.
Thus
\[
 r_{i+1}\le 3\bigl(t^{3/2}r_i+2tp_i+t^{3/2}p_i^{\rm bad}\bigr).
\]
Both estimates also hold for pairs of offers before exclusions,
counting the departure visits in the same way.

By~\eqref{eq:rot-bad}, the bad positions contribute at most
$120t^2\cdot16r_i$ in the first estimate. In the other direction
the second estimate costs only $6tp_i$ for the new marked visits at
good positions. We balance these two terms by giving each marked
pair weight $20\sqrt t$. Using~\eqref{eq:rot-bad} in both estimates gives
\[
 p_{i+1}\le4tp_i+1920t^2r_i,\qquad
 20\sqrt t\,r_{i+1}\le120t^{3/2}p_i+1020t^2r_i .
\]
Adding these two bounds, we obtain
\[
 \begin{aligned}
 p_{i+1}+20\sqrt t\,r_{i+1}
 &\le t^{3/2}\bigl((4/\sqrt t+120)p_i+(96+51)20\sqrt t\,r_i\bigr)\\
 &\le 150t^{3/2}(p_i+20\sqrt t\,r_i)
 \le (t/8)^2(p_i+20\sqrt t\,r_i),
 \end{aligned}
\]
where the last step uses $150\cdot64\le10^4=\sqrt t$. Since $p_0=n_0$ and
$r_0=0$, induction on $i$ proves the pair bound
in~\eqref{eq:rot-growth}. At step $i+1$ the number of pairs
of offers to the same pivot is also at most $(t/8)^{2i+2}n_0$.

\smallskip\noindent\emph{How many offers are discarded?}
We show that $n_{i+1}\ge0.9tn_i$ for $0\le i<h$. Suppose this
holds through step $i$, that is, $n_{k+1}\ge0.9tn_k$ for $k<i$. Of the
$tn_i$ offers, the number of offers to vertices of $Z$ is at most
\[
 \sqrt{|Z|n_0}(t/8)^{i+1}<0.03tn_i
\]
by Cauchy--Schwarz applied to the numbers of offers to the vertices of $Z$.
Here we used $|Z|\le q_0/100\le0.03n_0$, $n_i\ge(0.9t)^i n_0$,
$\sqrt{0.03}/8<0.03$ and $8\cdot0.9>1$.

To count the offers to an earlier position or pivot of the same
sequence, fix a prefix
of length $i+1-j$, where $1\le j\le i+1$. It ends with a
position and, if nonempty, a pivot. Follow just its extensions
for the next $j$ steps, stopping at the offers of the last
step. At each step all these sequences have visited the interval
of the last position of the prefix. Starting with the single
pair of the prefix with itself, the last row of
Table~\ref{tab:walk-factors} gives at most $t^{3j/2}$ pairs
of offers to the same pivot. The square of the number of these offers to
one vertex is at most this number of pairs. Thus at most
$t^{3j/4}=(t/100)^j$ of these offers go to any one vertex, in particular
to the last position or to the last pivot of the prefix.

Summing over the prefixes and then over $j$ counts all forbidden
repetitions, including an offer to the current position. There are
$n_{i+1-j}$ prefixes of length $i+1-j$, and
$n_{i+1-j}\le n_i/(0.9t)^{j-1}$. Hence the total number of these offers
is at most
\[
 2\sum_{j=1}^{i+1}(t/100)^j n_{i+1-j}
 \le 2tn_i\sum_{j\ge1}\frac{100^{-j}}{0.9^{j-1}}<0.03tn_i .
\]
Thus more than $0.9tn_i$ offers are not discarded, and each of them
gives a sequence after $i+1$ steps. This proves~\eqref{eq:rot-growth}.
Since all positions belong to $W_0$ we obtain
\[
 |W_0|\ge n_h^2/p_h\ge(8\cdot0.9)^{2h}n_0=51.84^hn_0>2\mu^2q_0 .
\]
Indeed, $51.84^{10}>10t^2$ and $h\ge10\log_t\mu$, so
$51.84^h>(10t^2)^{\log_t\mu}\ge10^{1000}\mu^2$, and $n_0\ge q_0/3$.
This contradicts~\eqref{eq:quota-count}. Thus all ordinary
names are assigned.

\Needspace{5\baselineskip}
\begin{center}
\bfseries Stage 4. Opening the cycles and shortening the paths
\end{center}

Return to the optimal cover $\mathcal F$. On each cycle form
consecutive blocks of $\lceil\sqrt\mu\rceil$ edges, adding any remainder to the
last block. Thus each block contains between $\lceil\sqrt\mu\rceil$ and $2\lceil\sqrt\mu\rceil$
edges. On each path take blocks of $\lceil\sqrt\mu\rceil$ edges from one end,
leaving a shorter remainder. In every block independently delete
one uniformly chosen unprescribed edge. Every three consecutive
edges include an unprescribed one, since two prescribed edges with a
common vertex lie in the same prescribed path and prescribed paths have
at most two edges. Thus there are at least
$\lfloor\lceil\sqrt\mu\rceil/3\rfloor\ge\sqrt\mu/4$ choices. Every cycle
contains a block, so the result is a linear forest.
Each resulting path has length at most $4\lceil\sqrt\mu\rceil$, since it lies
in at most two successive blocks or in one block and a remainder.

For $W\in\mathcal W$, the number of new end incidences in $W$
is a sum of independent variables $X_b\in\{0,1,2\}$, one per
block. At any vertex of $W$ at most two edges can be deleted,
each with probability at most $4/\sqrt\mu$. Hence the expected sum is
at most $2\mu\cdot4/\sqrt\mu=8\sqrt \mu$. By convexity of $x\mapsto\mathrm
e^{x/2}$ on $[0,2]$,
$\mathbb E\exp(X_b/2)\le1+(\mathrm e-1)\mathbb EX_b/2\le\exp((\mathrm
e-1)\mathbb EX_b/2)$. By Markov's inequality applied to
$\exp(\sum_bX_b/2)$ and independence,
the probability of more than $\mu^{0.505}/2$ new end incidences
in $W$ is at most
\[
 \exp\bigl(-\mu^{0.505}/4+4(\mathrm e-1)\sqrt \mu\bigr)
 \le\exp(-\mu^{0.505}/8)<1/(100\mu^3),
\]
since $\mu\ge t^{1000}$. Each event depends on at most $2\mu$
blocks, and the vertices of each block lie in at most
$(2\lceil\sqrt\mu\rceil+1)\mu$ members of $\mathcal W$. Thus the number
of events sharing a variable with a given event, the event itself
included, is at most $2\mu\cdot(2\lceil\sqrt\mu\rceil+1)\mu<10\mu^3$. Since
$\mathrm e\cdot10\mu^3/(100\mu^3)<1$,
Lemma~\ref{lem:lll} shows that we can avoid all the
events. No member of $\mathcal W$ contains a pendant vertex. Since all
ordinary names are assigned, each member of
$\mathcal W$ contains the positions of at most $\mu^{0.505}/2$ names before
the deletions. Together with the new end incidences, this gives the
required bound.
\end{proof}

\subsubsection{A local form of Hall's theorem}\label{subsec:prelim-localhall}

We shall need many different neighbors for vertices near the ends of a path
cover, and later near the vertices to be matched. Hall's condition might
fail on a set that is too large for our sparsity bounds. The next lemma
shows that such a failure would force many of the vertices into one ball.

\begin{lemma}\label{lem:localhall}
Let $G$ be a multigraph, let $r\ge2$ and $p\ge1$ be integers, and let
$d,\lambda>0$. Suppose that $e(G[Z])\le \lambda|Z|$ for every set $Z$ contained in a
ball of radius $r$ in $G$. Let
$Y\subseteq V(G)$, and let each $y\in Y$ have a list of at least $d$ edges
of $G$ at $y$, with no loops and no edge on two lists. Set
$b=d/(2.001\lambda\sqrt p)$. If $d\ge10000\lambda p$, $b\ge2$ and every ball of radius $r$ in $G$ contains
fewer than $b^{r-1}$ vertices of $Y$, then we can assign to each $y\in Y$
a set of $p$ distinct neighbors joined to $y$ by edges on its list, with no vertex
assigned twice.
\end{lemma}

\begin{proof}
Suppose to the contrary that no such assignment exists. By Hall's
theorem, applied with $p$ copies of each vertex of
$Y$, there is a nonempty $S\subseteq Y$ such that fewer than $p|S|$ vertices
are joined to $S$ by listed edges. Let $H$ be the bipartite multigraph of
these listed edges, with $S$ on the left and these neighbors on the right,
using separate copies of a vertex that lies on both sides. It has at least
$d|S|$ edges. Delete left vertices of current degree less than $d/2$
and right vertices of current degree less than $d/(2p)$ until neither
is possible. Fewer than $(d/2)|S|+(d/(2p))p|S|=d|S|$ edges are
deleted, so the remaining graph $H'$ has an edge.

We count two steps at a time because the lower degree bounds on
the two sides differ by a factor of $p$. Starting with one left
vertex of $H'$, let $X_i$ be the set of left
vertices reachable from it by a walk of length $2i$ in $H'$, and let
$Z_i$ be their neighbors in $H'$. Then $X_{i+1}$ is the set of neighbors
of $Z_i$. Every edge of $H'$ comes from an edge of $G$, so for
$2i+2\le r$ all the original vertices of $X_i$, $Z_i$ and $X_{i+1}$ lie in
the ball of radius $r$ in $G$ about the starting vertex. Every left vertex
of $H'$ has at least $d/2$ edges of $H'$, all going to its neighbors, and
every right vertex has at least $d/(2p)$. Since different edges in $H'$
come from different edges in $G$, and no listed edge is a loop, we have
\[
 \frac d2|X_i|\le\lambda(|X_i|+|Z_i|),\qquad
 \frac d{2p}|Z_i|\le\lambda(|Z_i|+|X_{i+1}|).
\]
Since $d\ge10000\lambda p$, we have $d/(2\lambda)-1\ge d/(2.001\lambda)$ and
$d/(2\lambda p)-1\ge d/(2.001\lambda p)$. Hence
$|Z_i|\ge d|X_i|/(2.001\lambda)$ and
$|X_{i+1}|\ge d|Z_i|/(2.001\lambda p)$. Hence
$|X_{i+1}|\ge b^2|X_i|$ whenever $2i+2\le r$. Since $|X_0|=1$, taking
$i=\lfloor r/2\rfloor$ gives $|X_i|\ge b^{2i}\ge b^{r-1}$. These left
vertices are distinct vertices of $S\subseteq Y$ in one ball of radius $r$,
contradicting the hypothesis on balls.
\end{proof}

\subsubsection{Distinct pivots near the ends}\label{subsec:pivots}

For the last rotations we must assign distinct pivots to all
the vertices we may reach from the ends. For growing trees
from the roots we have the same problem. The only difference
is where a step ends. In a tree, a step goes from a vertex to the head
of one of its arcs. In a rotation, it goes further to a neighbor of the
head on the current path. In both applications we specify the sets
in which we need few names before we know the starting positions.
In the next lemma a step follows an arc into the set of possible pivots
and then goes to a successor of its head.

\begin{lemma}\label{lem:pivots}
Use~\eqref{eq:parameters}, let $\mu\ge t^{1000}$, and set
$\ell=\lfloor0.05\log_t \mu\rfloor$. Let $X$ and $A$ be vertex
sets, and suppose that the following hold.
\begin{enumerate}[label=\textup{(\alph*)}]
\item Every $v\in X$ is the tail of $t$ arcs with heads in $A$, allowing
repetitions. Every vertex of $A$ is the head of at most $26t$ of these
arcs, and the bipartite multigraph $J'$ of the arcs, with a left copy of $X$
and a right copy of $A$, satisfies $e(J'[Y])\le18|Y|$ whenever
$|Y|\le\mu$.
\item Each $x\in A$ has one or two \defn{successors} in $X$, and different
vertices of $A$ have disjoint sets of successors.
\end{enumerate}
A \defn{step} from $v\in X$ follows one of the $t$ arcs at $v$ and
then goes to a successor of its head. Then there is a family
$\mathcal W$ of subsets of $X$, of order at most $\mu$ each and with every
vertex in at most $\mu$ members, with the following property. Suppose
names are placed in $X$, at most $\mu^{0.505}$ in each member of
$\mathcal W$. Then each vertex reachable in at most $\ell$ steps from the
names can be assigned $200$ distinct heads of its arcs, with no head
assigned twice. This remains true if each of these vertices excludes
one prescribed head from its assignment.
\end{lemma}

\begin{proof}
Each member of $\mathcal W$ consists of the vertices from which a fixed
ball of $J'$ can be reached in at most $\ell$ steps. If each member
contains few names, then each ball contains few vertices that need
heads, and Lemma~\ref{lem:localhall} gives the assignment.

Balls are taken in $J'$. Let $r=\lfloor0.85\log_t \mu\rfloor$. For each
vertex of $J'$, the \emph{center}, take as a member of $\mathcal W$ all
vertices of $X$ from which some left vertex in the ball of radius
$r$ about the center is reachable in at most $\ell$ steps, including
zero steps. The left degrees are $t$ and the right degrees are at
most $26t$. Thus the ball contains at most $2\sqrt{26}(\sqrt{26}\,t)^r$
vertices by counting walks on alternating sides. Each step has
at most $2t$ outcomes. Each vertex has at most $26t$ possible
predecessors, since it is a successor of at most one vertex of $A$ by
\textup{(b)}, and that vertex is the head of at most $26t$ arcs. Thus at
most $2(26t)^\ell$ vertices reach a given left vertex in at most $\ell$
steps. Since a ball contains at most $2\sqrt{26}(\sqrt{26}\,t)^r$ left
vertices, each member of $\mathcal W$ has order at most
$4\sqrt{26}(\sqrt{26}\,t)^r(26t)^\ell$. A vertex reaches at most
$2(2t)^\ell$ vertices in at most $\ell$ steps, and each of these lies in
at most $2\sqrt{26}(\sqrt{26}\,t)^r$ balls of radius $r$. Hence each
vertex lies in at most $4\sqrt{26}(\sqrt{26}\,t)^r(2t)^\ell$ members. Both
bounds are at most
\[
 4\sqrt{26}\,(\sqrt{26}\,t)^r(26t)^\ell<\mu .
\]
Indeed, $\sqrt{26}\,t<t^{1.089}$, $26t<t^{1.177}$ and
$0.85\cdot1.089+0.05\cdot1.177<0.985$.

Let $Y$ be the set of left vertices reachable from the names in
at most $\ell$ steps. Consider a ball of radius $r$ in $J'$. Every
vertex of $Y$ in this ball is reachable in at most $\ell$ steps from a
name in the member of $\mathcal W$ for its center. This member contains
at most $\mu^{0.505}$ names. Hence the ball contains at most
\[
 2\mu^{0.505}(2t)^\ell<\mu^{0.558}
\]
vertices of $Y$, since $2t<t^{1.038}$ and $0.505+0.05\cdot1.038<0.557$. The ball has order below
$\mu$, so every subset spans at most 18 times its order
in edges. For each vertex of $Y$ list the edges to all heads
except the excluded one, if any. This removes at most 36 edges,
by the sparsity bound in~\textup{(a)} applied to the two vertices concerned. The lists are disjoint
and each has at least $t-36\ge0.999t$ edges; set $d=0.999t$. Now
$d>10000\cdot18\cdot200$ and $d/(2.001\cdot18\sqrt{200})>1.96\cdot10^5>t^{0.661}$,
so
\[
 \left(\frac d{2.001\cdot18\sqrt{200}}\right)^{r-1}
 \ge t^{0.661(r-1)}>\mu^{0.558},
\]
since $r-1\ge0.85\log_t \mu-2$, $\log_t \mu\ge1000$ and
$0.661(0.85-0.002)>0.558$. Hence
Lemma~\ref{lem:localhall}, applied to $J'$ with $\lambda=18$ and $p=200$,
gives the assignment.
\end{proof}

\section{Step 1. Proof of Theorem~\ref{thm:strands} and trees for additional roots}\label{sec:strands}

At level one the stars in Subsection~\ref{subsec:state-strands}
give all the required trees. Above level one we use the same
construction twice. First we grow trees from the ends of the
strands, using $W$. Next we grow trees from the additional
roots, using $W'$. The first roots are chosen by a path cover
in this section and the others by a matching argument in
Section~\ref{sec:collector}.

\smallskip\noindent\emph{Growing the trees.}
In both applications set
\[
 \mu=s^{0.12},\qquad \ell=\lfloor0.05\log_t \mu\rfloor .
\]
Thus $\mu\ge t^{1000}$. Take the family $\mathcal W$ of
Lemma~\ref{lem:pivots} with each pivot its own successor, so that a
step follows an arc. Suppose that the roots are not pivots and that
each member of $\mathcal W$ contains at most $\mu^{0.505}$ roots.
Use the lemma to assign $200$ distinct heads of its arcs to each
vertex reachable in at most $\ell$ steps from a root, no vertex
being assigned twice.

From each root build a tree of depth $\ell$ in which every vertex of
depth less than $\ell$ has $100$ of its assigned heads as children. Every
vertex of depth less than $\ell$ is reachable in at most $\ell-1$ steps
from the root, so it has assigned heads. No root can be a child, since
the children are pivots. Every child has only one possible
parent, namely the vertex to which it is assigned, so the trees are
disjoint. Since $\ell\ge0.05\log_t\mu-1$ and $\log_t100=1/4$, each tree has
\[
 100^\ell\ge \mu^{0.0125}/100=s^{0.0015}/100>s^{0.0014}
\]
leaves. We can also choose for a root one further assigned head $w$, not one of
its $100$ children, and build a separate tree of depth $\ell$ rooted at $w$
in the same way, without the edge from the root to $w$.
Indeed, even the parents at the last step are reachable within
$\ell$ steps from the original roots. This tree is disjoint from the
other trees, since $w$ is not a child in the tree of its root. We shall do this when an
isolated vertex needs two distinct ends.

\subsection{Strands and the trees at their ends}\label{subsec:rootstrands}

We prove Theorem~\ref{thm:strands}. Suppose that a vertex $v\in C_f$ is
later chosen as an end of a path of the final cover. We then wish to add
an edge $vx$ to a strand.
Deleting a strand edge $xy$ frees an end incidence at $x$ for this purpose,
but it also creates a new end at $y$. We keep the new end at $x$ fixed and
rotate the new end at $y$, so that we can choose where to join it to the
vertices set aside for the matching. Throughout, the two new names stay on
different paths. Each of them then leads along its path to an old name,
even if the path is trivial. This is how we ensure that both new ends are
eventually joined to switches.

\begin{proof}[Proof of Theorem~\ref{thm:strands}]
We first construct the strands and the trees at their ends. Then, for
each $x\in A$ separately, we find many positions for the second new
end. The scales $s,m$ from~\eqref{eq:scales} correspond in the
application to $s_i,m_i$ at level $i\ge2$.

\Needspace{5\baselineskip}
\begin{center}
\bfseries Stage 1. The strands and the trees
\end{center}

Apply Lemma~\ref{lem:thin} to $F_V$ with targets $A,W$ and size
bound $m^{14}$, obtaining $J$. Take $\mu=s^{0.12}$ as above.
Use Lemma~\ref{lem:pivots} with $V$ and $W$ in place of $X$ and $A$,
with the arcs of $J$ into $W$, and with each pivot as its own successor.
Thus a step follows an arc into $W$.
Intersect the members of $\mathcal W$ given there with $A$.

Apply Lemma~\ref{lem:quota} to $H=G[A]$ with this family and
parameter $\mu$. Use no prescribed paths or pendant vertices, and take
$A$ for the set $A$ of the lemma and $F_V[A]$ in place of $F$. Every independent
set of $G[A]$ is independent in $G[V]$, so it has the required
neighbors in $A$. The degrees into $A$ are unchanged and
$\mu^{14}\le m^{14}$. We obtain a spanning linear forest of
$G[A]$ with paths of length at most $4\lceil\sqrt \mu\rceil\le s$
and at most $\mu^{0.505}$ end incidences in each member of $\mathcal W$.

Take the distinct end vertices as roots and build the trees in $W$
as above. For each isolated vertex $u$, choose a further assigned head
$w$ and its separate tree as above, and add the edge $uw$ to the linear
forest. Then $uw$ is a strand of length one. Thus every strand has two
distinct ends, with a tree at each. Write $L$ for this linear
forest and $U=V(L)$. Then $A\subseteq U\subseteq A\cup W$,
and all vertices of the trees except their roots lie in
$W\setminus U$. This proves~(1).

\Needspace{5\baselineskip}
\begin{center}
\bfseries Stage 2. The possible positions at $x$
\end{center}

For each $v\in C_f$ let $x(v)$ be the head of one of its arcs of $J$
into $A$. By Lemma~\ref{lem:thin}, every vertex of $A$ is chosen
for at most $26t$ vertices $v$.

Fix $x\in A$ and delete any strand edge $xy$ at $x$. Keep the
new name at $x$ fixed and move the new name at $y$. Our aim is
to find many possible positions of the moving name while keeping
the two new names on different paths.

\smallskip\noindent\emph{Which edge do we delete?}
Suppose the moving name is at $z$. Temporarily join the two
paths by a marked edge $z\to x$ and orient the resulting path
accordingly. This edge need not be in $G$. At the start it just
restores the edge $xy$.

Take a pivot $u\in N_G(z)\cap U$ different from $x$ and incident
with at least one edge of the current linear forest. Exclude the
last vertex of the marked path, that is, the old end on the
side of $x$. If $u$ lies on another path, orient that path so
that $u$ has an outgoing edge. We can now use the same rule
wherever $u$ lies. Let $u\to w$ be its outgoing edge. Replace
\[
  z\to x,\quad u\to w
  \qquad\text{by}\qquad
  zu,\quad w\to x ,
\]
where $w\to x$ is the new marked edge.

If the two edges were on the same path, we have reversed the
segment between them. For instance, if $u$ follows $x$, the
segment from $x$ to $u$ now runs from $u$ to $x$. We can
reorient the path to agree with the new marked edge. When $w=z$ both
edges are simply restored. On different paths the change joins
the two initial portions at $z,u$ and the two terminal portions
at $x,w$. In either case we again have paths with all old ends
unchanged. Removing the marked edge puts $x$ and $w$ on different paths,
each with one old name, even if a path is trivial. Thus replacing
$uw$ by $zu$ is a rotation of the moving name, as required.
Figure~\ref{fig:three-pivots} illustrates the rule.

\begin{figure}[!htbp]
\centering
\begin{tikzpicture}[of diagram]
  \foreach \s/\case/\lab in {0/1/{(i) On the path of $z$},
      4.81/2/{(ii) On the path of $x$},9.62/3/{(iii) On a third path}}{
    \begin{scope}[xshift=\s cm]
      \node[of panel] at (1.81,2.06) {\lab};
      \draw[of arc,densely dotted,line width=.95pt] (0,0)--(0,1.02);
      \ifnum\case=2
        \draw[of edge] (0,1.02)--(1.20,1.02) (2.42,1.02)--(3.62,1.02);
        \draw[of bluearc,line width=1.05pt] (1.20,1.02)--(2.42,1.02);
        \draw[of red,line width=1.05pt] (0,0)--(1.20,1.02);
        \node[of vertex] at (1.20,1.02) {};
        \node[of open] at (2.42,1.02) {};
        \node[of math,above] at (1.20,1.16) {$u$};
        \node[of math,above] at (2.42,1.18) {$w$};
      \else
        \draw[of edge] (0,1.02)--(3.62,1.02);
      \fi
      \ifnum\case=1
        \draw[of edge] (0,0)--(1.20,0) (2.42,0)--(3.62,0);
        \draw[of bluearc,line width=1.05pt] (2.42,0)--(1.20,0);
        \draw[of red,line width=1.05pt] (0,0) .. controls (.40,-1.08) and (2.02,-1.08) .. (2.42,0);
        \node[of vertex] at (.60,0) {};
        \node[of vertex] at (2.42,0) {};
        \node[of open] at (1.20,0) {};
        \node[of math,above] at (1.20,.16) {$w$};
        \node[of math,above] at (2.42,.14) {$u$};
      \else
        \draw[of edge] (0,0)--(3.62,0);
      \fi
      \ifnum\case=3
        \draw[of edge] (0,-1.02)--(1.20,-1.02) (2.42,-1.02)--(3.62,-1.02);
        \draw[of bluearc,line width=1.05pt] (1.20,-1.02)--(2.42,-1.02);
        \draw[of red,line width=1.05pt] (0,0)--(1.20,-1.02);
        \foreach \a in {0,1.20,3.62}\node[of vertex] at (\a,-1.02) {};
        \node[of open] at (2.42,-1.02) {};
        \node[of math,below] at (1.20,-1.16) {$u$};
        \node[of math,below] at (2.42,-1.18) {$w$};
      \fi
      \foreach \h/\labx in {1.02/x,0/z}{
        \node[of open] at (0,\h) {};
        \node[of math,left] at (-.18,\h) {$\labx$};
        \node[of vertex] at (3.62,\h) {};}
    \end{scope}}
\end{tikzpicture}
\caption{The dotted arrow $z\to x$ orients the joined path.
We delete the dashed blue arrow $u\to w$ and add the solid red edge
$zu$. The open circles show $x$ and the two successive positions
$z,w$ of the moving name. Both temporary marked edges are omitted from
the resulting forest.}\label{fig:three-pivots}
\end{figure}
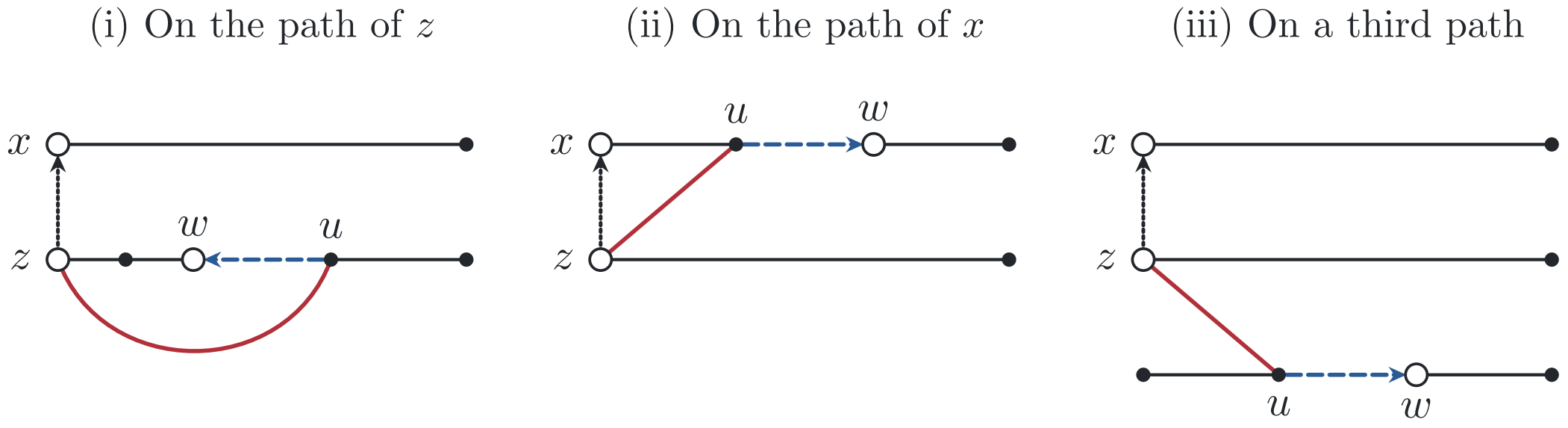

\smallskip\noindent\emph{How many positions can we reach?}
Starting with $Y_0=\{y\}$, we construct pairwise disjoint sets
$Y_0,\ldots,Y_j$ of positions. For each $z\in Y_i$ we retain
one sequence of $i$ rotations reaching $z$, extending a retained
sequence at every step. We shall have
\begin{equation}\label{eq:act-growth}
 |Y_{i+1}|\ge(t/40)|Y_i|\qquad(0\le i<j).
\end{equation}
For each head we retain at most one extended sequence, so
$|Y_i|\le t^i$ throughout.

Suppose we have reached $Y_i$, where $i<j$. At each $z\in Y_i$
offer its $t$ arcs of $J$ into $A$, omitting the arcs to the old
end on the side of $x$ in its own sequence. By the bound on $e(J'[Y])$ in
Lemma~\ref{lem:thin}, applied to the set $Y$ consisting of the left copy
of $z$ and the right copy of this old end, at most $36$ arcs at $z$ are
omitted.
Let $A_i\subseteq A$ be the set of heads of the remaining arcs. The number of
tails and heads, counted on separate sides, is at most
$(1+t)t^i\le 2t^j\le 2ts^2\le m^{14}$, since
$t^j\le t^{2\log_ts+1}=ts^2$.
Thus the same lemma gives
\[
 (t-36)|Y_i|\le18(|Y_i|+|A_i|),\qquad
 |A_i|\ge(t/18-3)|Y_i|.
\]

From $A_i$ exclude $x$, all positions in $Y_0\cup\cdots\cup Y_i$
and every pivot used in the retained sequences so far. The
positions number at most $2|Y_i|$, since $|Y_k|\le(40/t)^{i-k}|Y_i|$ for
$k\le i$ by~\eqref{eq:act-growth}. There are at most as many pivots, since
every prefix was retained and each retained position other
than $y$ accounts for just one last pivot. Thus at most $1+4|Y_i|$ heads
are excluded.

For each remaining head $u$ choose one $z\in Y_i$ that offers an arc to
$u$, that is, whose arc to $u$ was not omitted for the retained sequence
of $z$. Such a $z$ exists by the definition of $A_i$. Perform the rotation
with pivot $u$ on the forest given by the retained sequence of $z$. Then
$u$ is not the old end on the side of $x$ in this sequence.
All earlier changes have their ends among the excluded vertices,
so $u$ still has its original strand edges. In particular it has
at least one such edge. The new position is an original strand
neighbor of $u$ and hence arises from at most two different heads.
Hence we obtain at least $((t/18-3)|Y_i|-1-4|Y_i|)/2$ distinct new
positions. At most $2|Y_i|$ of them are earlier positions. Discarding
these leaves at least
\[
 \frac{(t/18-3)|Y_i|-1-4|Y_i|}{2}-2|Y_i|
 \ge (t/40)|Y_i|
\]
distinct positions since $t=10^8$. Take them as $Y_{i+1}$ and
retain one sequence for each. This proves~\eqref{eq:act-growth}.
Every position differs from $x$, since the only edge entering $x$ is the marked edge.
Setting $Y(x)=Y_j$, we obtain
\[
 |Y(x)|\ge(t/40)^j\ge t^{0.78j}\ge s^{1.56}>s^{1.55}
\]
since $j\ge2\log_t s$. This proves~(2).

\smallskip\noindent\emph{Which strands are touched?}
The marked edge only specifies the rotation. The initial deletion
and the $j$ rotations change edges of $G[U]$ with at most $2+4j$
ends in all, counted with multiplicity. Hence each activation
touches at most $4j+2$ strands. To count the choices of $x$ for
a given vertex, we trace the activations constructed above backwards.
Each of them consists of the initial deletion and at most $j$
rotations, and each rotation follows an arc of $J$ to its pivot and then
an original strand edge to the new position. A pivot is the head of at
most $26t$ arcs, so it has at most $26t$ preceding positions. A position
is an original strand neighbor of at most two pivots, so it has at most
$2\cdot26t$ possible predecessors. The initial position has at most two
choices of $x$ across the deleted edge. Counting the vertex itself as $x$, then its occurrences
as a position and as a pivot, gives at most
\[
 1+2\sum_{i=0}^j(52t)^i+52t\sum_{i=0}^{j-1}(52t)^i
 \le10(52t)^j\le s^{5/2}
\]
possible $x$. Indeed, $52t<t^{1.215}$ and $j\le2\log_ts+1$, so
$10(52t)^j\le10t^{1.215}s^{2.43}\le s^{5/2}$. Each final position is incident
with the edge deleted in the last rotation, which moves the name to
a new position. This proves~(3).

Finally, every change of an activation, including the temporary
joining of two paths, takes place within the union of the strands
it touches. No path in this union meets a strand outside it.
Thus activations with disjoint families of touched strands can
be performed simultaneously. All old names keep their positions.
Each activation creates two new names on different paths, each
paired with an old name. Different activations have disjoint
sets of positions, and the remaining paths pair the other old
names. This proves the last assertion of the theorem.
\end{proof}
\subsection{Disjoint trees for a sparse set of roots}\label{subsec:col-trees}

We now show that the trees required in Theorem~\ref{thm:collector}(1)
exist for every set of additional roots that meets each member of a
suitable family $\mathcal B$ in few vertices.
Assume the hypotheses of Theorem~\ref{thm:collector}. We use
only \textup{(a)} and \textup{(b)} to construct the trees. The set
$Q$ of additional roots will be chosen later. We specify a family of
sets and an upper bound on the number of roots in each set.

Apply Lemma~\ref{lem:thin} to $F_D$ with target $W'$ and
size bound $s^{100}$. This is possible by~(a) and~(b).
Use Lemma~\ref{lem:pivots} with $D$ and $W'$ in place of $X$ and $A$,
with $\mu=s^{0.12}$, taking each pivot as its own successor. Denote the resulting
family by $\mathcal B$. Each member has order at most $s^{0.12}$,
and each vertex lies in at most $s^{0.12}$ members.
\begin{lemma}\label{lem:col-trees}
Every set $Q\subseteq R\cup Z$ with
\begin{equation}\label{eq:col-ballgoal}
 |Q\cap B|\le s^{0.06}\qquad (B\in\mathcal B)
\end{equation}
has disjoint trees as in Theorem~\ref{thm:collector}\textup{(1)}.
\end{lemma}

\begin{proof}
The roots lie outside $W'$ and $s^{0.06}=\sqrt \mu<\mu^{0.505}$.
Thus the construction at the beginning of Section~\ref{sec:strands}
gives the required disjoint trees with at least $s^{0.0014}$
leaves each.
\end{proof}

\section{Step 2. Proofs of Theorems~\ref{thm:supply} and~\ref{thm:exittrees}}\label{sec:switches}

In this section we prove Theorems~\ref{thm:supply} and~\ref{thm:exittrees}.
Each rooted tree needs a path to a switch, and we must attach the
three exits of each switch to each of the fifteen trees in $S_0$.
A path from a high level may end in the same patch as a path from
level one. We therefore choose the paths, switches and attachments
together, using Lemma~\ref{lem:conflict}. Lemma~\ref{lem:extract} bounds
the ratio of the degrees in a patch, and we need one more estimate,
on the number of vertices needed for one switch. Finally we pair the exits so that the pairs
connect all the switches.

\subsection{Reducing an even cycle to four terminals}\label{subsec:oneswitch}

We shall find a switch by starting with an even cycle. Its two perfect
matchings give two ways of pairing its vertices. If the cycle has more
than four vertices, we join two of them by the same path for both
matchings, thereby reducing the number of ends by two.

\begin{lemma}\label{lem:reduce}
Let $C_0$ be a cycle of even length $g$, and let $y\in V(C_0)$.
There are $(g-4)/2$ disjoint pairs of vertices of $C_0-y$ with
the following property. If we join the vertices in each pair by
a path so that the paths are disjoint and meet $C_0$ only in
their ends, then the union of $C_0$ and these paths is a switch
with $y$ as one of its terminals.
\end{lemma}

\begin{proof}
Start with the two perfect matchings of $C_0$, viewing each edge
as a path. We keep $y$ and its two neighbors on $C_0$ as
ends throughout. Thus the two pairings will still differ at $y$.

Suppose we have more than four ends. On the set of ends the two
pairings form a union of even cycles, allowing a pair occurring
twice to form a cycle of length two. The number of ends is even, so
there are at least six ends and at least three ends other than the three
we keep. Since the union is bipartite, two of these three ends lie in the
same class of a bipartition. They are paired in neither pairing, since
paired ends are adjacent in the union. Hence they are on different paths
in both pairings.
Record this pair. In each pairing, joining its two vertices by a path
merges the two paths containing them into one path, whose ends are
their partners. The partners of $y$ are unchanged.
The new pairings depend only on the chosen pair. Thus we can
decide all the pairs before finding any of the joining paths.
Continue until just four ends remain.
Figure~\ref{fig:switch-pairs} shows one such step with $y=5$.

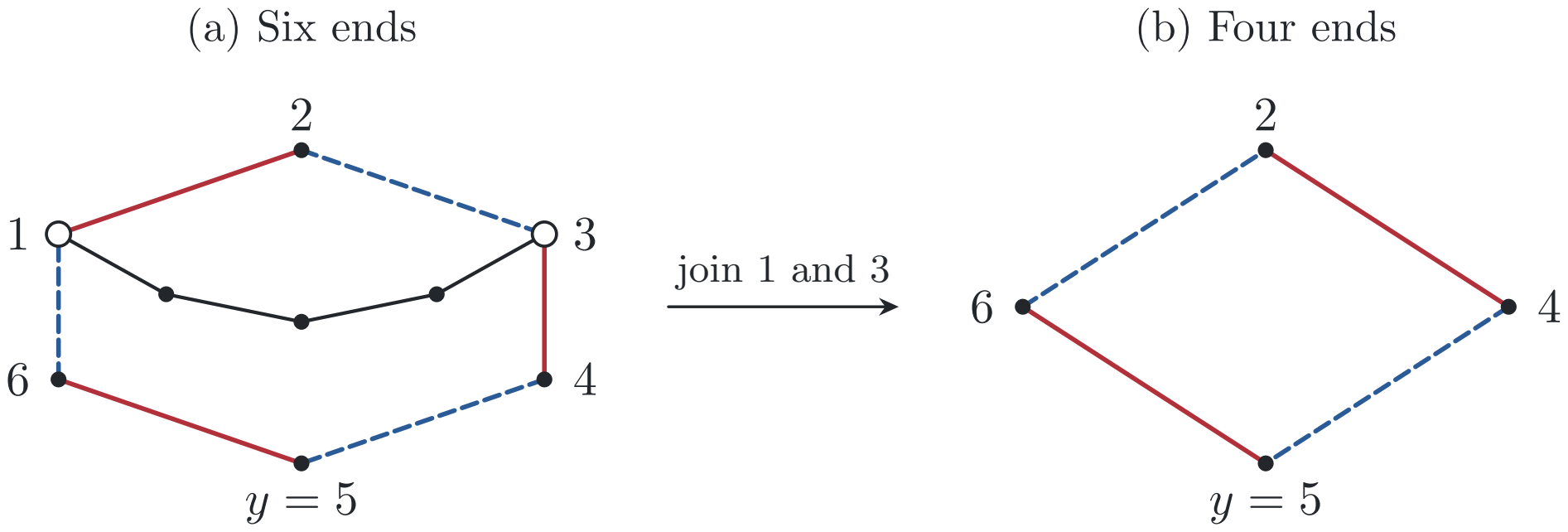
\begin{figure}[!htbp]
\centering
\begin{tikzpicture}[of diagram]
  \node[of panel] at (1.94,2.21) {(a) Six ends};
  \node[of panel] at (9.64,2.21) {(b) Four ends};
  \coordinate (a1) at (0,.58);
  \coordinate (a2) at (1.94,1.25);
  \coordinate (a3) at (3.88,.58);
  \coordinate (a4) at (3.88,-.58);
  \coordinate (a5) at (1.94,-1.25);
  \coordinate (a6) at (0,-.58);
  \draw[of red,line width=1.05pt] (a1)--(a2) (a3)--(a4) (a5)--(a6);
  \draw[of blue,line width=1.05pt] (a2)--(a3) (a4)--(a5) (a6)--(a1);
  \draw[of edge] (a1)--(.86,.10)--(1.94,-.12)--(3.02,.10)--(a3);
  \foreach \p in {(.86,.10),(1.94,-.12),(3.02,.10)}
    \node[of vertex] at \p {};
  \foreach \a in {1,3}\node[of open] at (a\a) {};
  \foreach \a in {2,4,5,6}\node[of vertex] at (a\a) {};
  \node[of math,left=5pt] at (a1) {$1$};
  \node[of math,right=5pt] at (a3) {$3$};
  \coordinate (b2) at (9.64,1.25);
  \coordinate (b4) at (11.58,0);
  \coordinate (b5) at (9.64,-1.25);
  \coordinate (b6) at (7.70,0);
  \draw[of red,line width=1.05pt] (b2)--(b4) (b5)--(b6);
  \draw[of blue,line width=1.05pt] (b6)--(b2) (b4)--(b5);
  \foreach \a in {2,4,5,6}\node[of vertex] at (b\a) {};
  \foreach \p in {a,b}{
    \node[of math,above=3pt] at (\p2) {$2$};
    \node[of math,right=5pt] at (\p4) {$4$};
    \node[of math,below=3pt] at (\p5) {$y=5$};
    \node[of math,left=5pt] at (\p6) {$6$};}
  \draw[of arrow] (4.87,0)--(6.71,0);
  \node[of label,above] at (5.79,.10) {join $1$ and $3$};
\end{tikzpicture}
\caption{Reducing the alternating cycle from six ends to four. The solid red
and dashed blue edges give the two pairings. Joining $1$ and $3$ by the
same path (black) in both cases pairs $2$ with $4$ in the first
pairing and $2$ with $6$ in the second. The edges in (b) represent pairs of ends.}\label{fig:switch-pairs}
\end{figure}
The four ends left are the terminals. Adding the joining paths
to either perfect matching gives two paths covering all the vertices
of the union. As $y$ has a different partner in each case,
the two pairings are distinct.
\end{proof}

\subsection{Finding a switch in a patch}

We now show that every graph of order at most $h_i$ and large minimum
degree, such as what remains of a patch of level $i$, contains a switch
and an access from any given vertex using few vertices. The bound
depends only on $i$. We shall join each pair of Lemma~\ref{lem:reduce} by a walk. Our
aim is to choose the walks independently so that two of them are
unlikely to meet. How should we measure a visit to a vertex? Near
either end of a walk, a vertex visited with large probability may still
be far from all the other walks. We shall give such visits a smaller
charge.

\begin{lemma}\label{lem:oneswitch}
Let $i\ge1$ be an integer and let $G$ have order $n\le h_i$, with
$h_i$ as in~\eqref{eq:thresholds}, and minimum degree at least $70000$.
For any $v\in V(G)$ there is a switch and an access from $v$ to it
using in all at most
\begin{equation}\label{eq:switch-order}
 \sigma_i=6.2\cdot10^{18}\cdot100^{3(i-1)}
\end{equation}
vertices.
\end{lemma}

\begin{proof}
We first find a bipartite graph near $v$ in which small sets expand.
Take a shortest cycle in it. The longer this cycle is, the more
pairs we must join in Lemma~\ref{lem:reduce}. But then we can also
grow deeper trees from the vertices of the cycle. This gives many
possible starts for each joining path. Moreover, branches from
different vertices of the cycle cannot meet until their combined length is at least
half the length of the cycle. This is why we can charge very little
for the first steps away from the cycle.

\smallskip\noindent\emph{The expanding subgraph.}
Set
\[
 \ell=1.30\cdot10^9\cdot100^{i-1}>\log n.
\]
The inequality holds since $\log h_i<1.29\cdot10^9\cdot100^{i-1}$.
Some ball about $v$ of radius between $1$ and $100\ell$ has order at
most $1.02$ times the order of the preceding ball, since
$1.02^{100\ell}>n$. It contains every edge incident with a vertex
of the preceding ball. Each vertex of the preceding ball has at least
$70000$ incident edges, so the subgraph induced by the ball has at least
$70000/(2\cdot1.02)$ edges per vertex. A maximum cut keeps at least
half the edges, giving a bipartite graph with at least $70000/4.08$
edges per vertex.

We want sets to grow quickly enough to keep the joining paths short
even when we exclude vertices of large weight. We shall measure
the growth of a set of order $a$ both by its logarithm and by its
eighth root. For $1\le a\le n$ set
\[
 \omega(a)=\max\{1,(a/600^2)^{1/8}\},\qquad
 \phi(a)=\exp\big(2.2\log(a/n)/\ell-1/\omega(a)\big).
\]
Choose a nonempty induced subgraph $H$ of this bipartite graph
maximizing $e(H)/(|V(H)|\phi(|V(H)|))$, and set $\rho=e(H)/|V(H)|$.
Since $\phi$ increases and lies between $\exp(-3.2)$ and $1$, the
maximum ratio is at least the ratio for the whole bipartite graph, which
is at least $70000/4.08$. Hence
\[
 \rho\ge 70000/(4.08\exp(3.2))>699.
\]
By maximality and monotonicity of $\phi$, every induced subgraph
of $H$ has at most $\rho$ edges per vertex. Deleting any one vertex
shows that $\delta(H)\ge\rho$.

We record the growth estimate we shall use. Let $U\subset V(H)$ have
order $a$ with $600^2\le a\le|V(H)|/2$, and let $B=U\cup N_H(U)$.
Every edge of $H$ with an end in $U$ lies in $H[B]$, and
$e(H-U)\le\rho(|V(H)|-a)$. Thus, by the choice of $H$,
\[
  \rho a\le e(H)-e(H-U)\le e(H[B])
       \le \rho |B|\phi(|B|)/\phi(|V(H)|).
\]
Taking logarithms gives
\[
 \log\frac{|B|}a\ge\frac{2.2}\ell\log\frac{|V(H)|}{|B|}
   +\frac1{\omega(|B|)}-\frac1{\omega(|V(H)|)}.
\]
Here $1/\omega(|V(H)|)\le2^{-1/8}/\omega(a)$, since $|V(H)|\ge2a$ and
$a\ge600^2$. Moreover, since $|B|\ge a$ and $\mathrm e^{-x}\ge1-x$,
\[
 \frac1{\omega(|B|)}=\Big(\frac a{|B|}\Big)^{1/8}\frac1{\omega(a)}
 \ge\Big(1-\frac18\log\frac{|B|}a\Big)\frac1{\omega(a)} .
\]
Substituting these bounds and writing
$\log(|V(H)|/|B|)=\log(|V(H)|/a)-\log(|B|/a)$, we
obtain, since $\omega(a)\ge1$,
\[
 \Big(1+\frac{2.2}\ell+\frac18\Big)\log\frac{|B|}a
 \ge\frac{2.2}\ell\log\frac{|V(H)|}a+\frac{1-2^{-1/8}}{\omega(a)} .
\]
Since $\ell$ is large and $(1-2^{-1/8})/1.126>0.073$, in particular
$\log(|B|/a)\ge1.9\log(|V(H)|/a)/\ell+0.073/\omega(a)$. If we exclude
at most $(1/49+0.003)a/\omega(a)$ external neighbors from $B$, the set
$B'$ left satisfies
\begin{equation}\label{eq:switch-growth}
 \log\frac{|B'|}a\ge \frac{1.9}\ell\log\frac{|V(H)|}a+\frac{0.048}{\omega(a)}.
\end{equation}
Indeed, since $|B|\ge a$ and $1/49+0.003<0.0235$, the exclusions
remove at most a fraction $0.0235/\omega(a)$ of $B$. They lower
$\log(|B|/a)$ by at most $-\log\big(1-0.0235/\omega(a)\big)<0.025/\omega(a)$.

The first term of~\eqref{eq:switch-growth} bounds the number
of steps. Since $\log(|V(H)|/|B'|)=\log(|V(H)|/a)-\log(|B'|/a)$,
replacing $U$ by $B'$ multiplies $\log(|V(H)|/a)$ by at most
$1-1.9/\ell$. Since $\log(|V(H)|/a)\le\log n\le \ell$ at the start, and
a set has order more than $|V(H)|/2$ once this logarithm is below
$\log2$, repeated replacement gives such a set after at
most
\[
 r=\lfloor \ell(1+\log \ell)/1.9\rfloor
\]
steps, since $\ell\exp(-1.9r/\ell)\le\exp(-1+1.9/\ell)<\log2$.
The second term will control the weight collected in these steps.
Indeed, we have
\begin{equation}\label{eq:switch-root}
 \omega(|B'|)=\omega(a)(|B'|/a)^{1/8}
 \ge \omega(a)\exp\big(0.006/\omega(a)\big)\ge \omega(a)+0.006.
\end{equation}

\smallskip\noindent\emph{The cycle and the walks.}
Take a shortest cycle $C$ in $H$. Its length $g$ is even. Take
a shortest path in $G$ from $v$ to $C$, ending at $z$, and let $S$
be its vertex set apart from $z$. We have $|S|\le100\ell$. If $g=4$,
the two perfect matchings give the switch with access ending at $z$,
using at most $100\ell+4\le \sigma_i$ vertices. Otherwise write
$g=2d+2$ with $d\ge2$. Lemma~\ref{lem:reduce} specifies $d-1$
pairs on $C$ to join, keeping $z$ as a terminal. Call the two
vertices of each pair its anchors.

In $H-S-E(C)$ we have at least $690$ choices for each step of
a nonbacktracking walk. Indeed, every vertex $x$ of $H-S$ has at least
$\rho>699$ neighbors in $H$. At most three of them lie in $S$, since any
two such neighbors are at distance at most two along the shortest path
from $v$ to $z$. At most two edges of $C$ are at $x$, and one neighbor
is the preceding vertex of the walk. A nonbacktracking walk of length
less than $g$ is a path, since a repeated vertex would give a cycle of
length less than $g$. From any one anchor on $C$, two distinct such
walks of length at most $d$ have distinct ends, since otherwise their
union would contain a cycle of length at most $2d<g$. In particular,
there are at least $690^d$ walks of length $d$ from an anchor with
distinct ends, and $600^d\le|V(H)|$.
A path in $H-E(C)$ between distinct vertices of $C$,
internally disjoint from $C$, has length at least $g/2=d+1$.
Otherwise adjoining a shorter arc of $C$ gives a shorter cycle.
Thus none of these walks from an anchor contains a vertex of $C$ other
than its first vertex.

For each pair consider all walks between its anchors of the following
form. From each anchor we have a \defn{branch}, a nonbacktracking walk
of length $d$ in $H-S-E(C)$. The middle part joins the two tips
by a walk of length at most $2r$ in $H-S-V(C)$, allowing length zero
when the tips coincide. We shall show that each pair has such a walk;
Figure~\ref{fig:switch-walk} shows one.

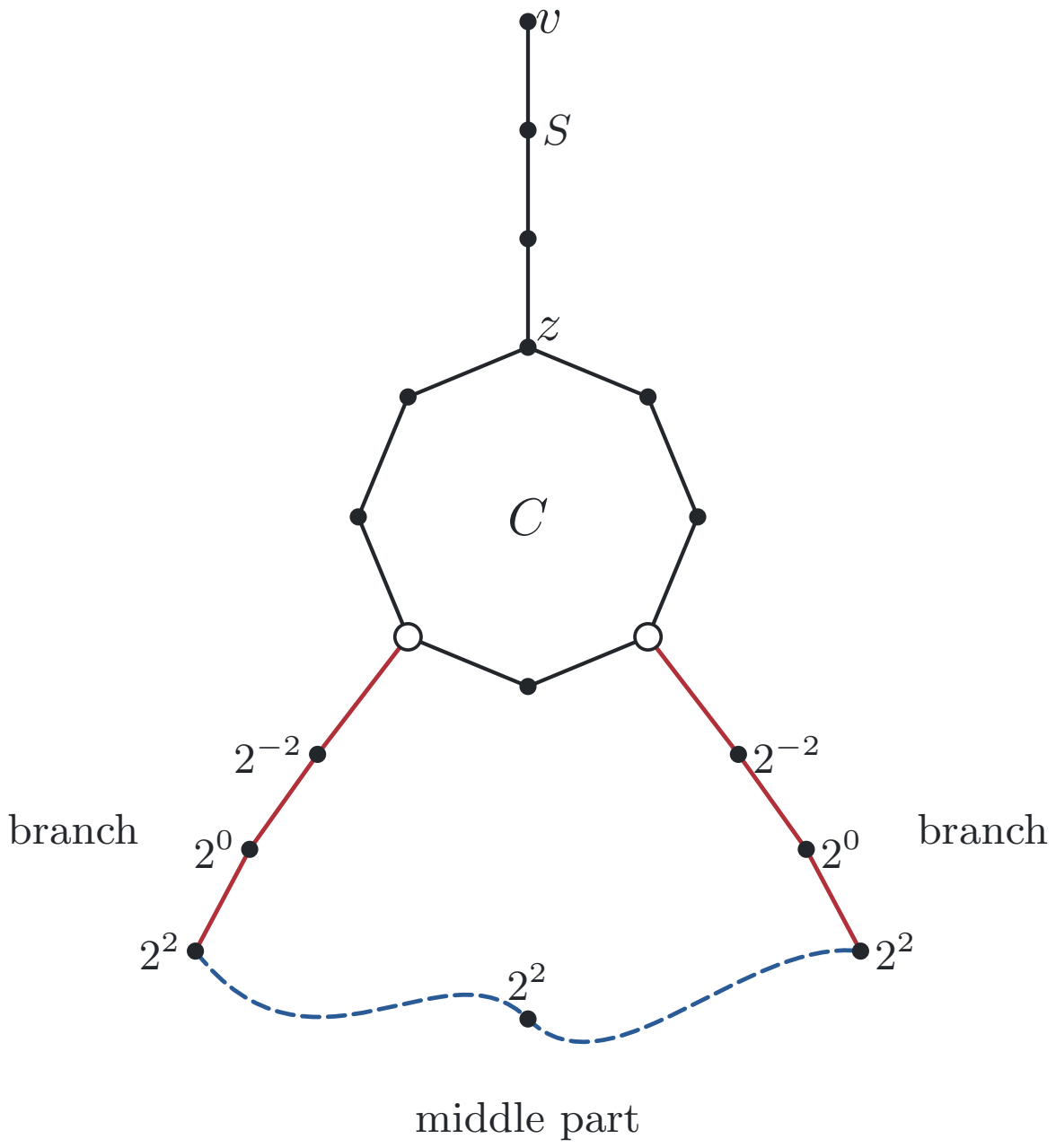
\begin{figure}[!htbp]
\centering
\begin{tikzpicture}[of diagram]
\foreach \k in {0,...,7} \coordinate (c\k) at ({90+45*\k}:1.25);
\draw[of edge] (c0)--(c1)--(c2)--(c3)--(c4)--(c5)--(c6)--(c7)--cycle;
\coordinate (s1) at (0,2.05); \coordinate (s2) at (0,2.85); \coordinate (v) at (0,3.65);
\draw[of edge] (c0)--(s1)--(s2)--(v);
\foreach \p in {s1,s2,v} \node[of vertex] at (\p) {};
\node[of math,right] at (v) {$v$};
\node[of label,right=2pt] at (s2) {$S$};
\node[of math,above right] at (c0) {$z$};
\coordinate (a1) at (-1.55,-1.75); \coordinate (a2) at (-2.05,-2.45); \coordinate (a3) at (-2.45,-3.2);
\coordinate (b1) at (1.55,-1.75); \coordinate (b2) at (2.05,-2.45); \coordinate (b3) at (2.45,-3.2);
\draw[of red] (c3)--(a1)--(a2)--(a3);
\draw[of red] (c5)--(b1)--(b2)--(b3);
\draw[of blue] (a3) .. controls (-1.6,-4.3) and (-0.6,-3.1) .. (0,-3.7)
                    .. controls (0.6,-4.3) and (1.6,-3.1) .. (b3);
\foreach \p in {a1,a2,a3,b1,b2,b3} \node[of vertex] at (\p) {};
\node[of vertex] at (0,-3.7) {};
\foreach \k in {0,...,7} \node[of vertex] at (c\k) {};
\node[of open] at (c3) {}; \node[of open] at (c5) {};
\node[of label,left=2pt] at (a1) {$2^{-2}$};
\node[of label,left=2pt] at (a2) {$2^{0}$};
\node[of label,left=2pt] at (a3) {$2^{2}$};
\node[of label,right=2pt] at (b1) {$2^{-2}$};
\node[of label,right=2pt] at (b2) {$2^{0}$};
\node[of label,right=2pt] at (b3) {$2^{2}$};
\node[of label,above=3pt] at (0,-3.7) {$2^{2}$};
\node[of math] at (0,0) {$C$};
\node[of label] at (-3.35,-2.3) {branch};
\node[of label] at (3.35,-2.3) {branch};
\node[of label] at (0,-4.45) {middle part};
\end{tikzpicture}
\caption{A walk joining a pair of anchors (open circles) in the proof of
Lemma~\ref{lem:oneswitch}, here with $g=8$ and $d=3$. The shortest
cycle $C$ is black, and the access from $v$ ends at $z$. Each branch
(solid red) is a nonbacktracking walk of length $d$ from an anchor. The
middle part (dashed blue) joins the two tips and avoids $S\cup V(C)$. The
labels give the charges $2^{2k-d-1}$ at depth $k$ on the branches and
$2^{d-1}$ in the middle part. Two branches from different anchors can
meet only at depths $k,k'$ with $k+k'\ge d+1$, where the product of the
charges is at least one.}\label{fig:switch-walk}
\end{figure}

\smallskip\noindent\emph{Counting intersections.}
We choose charges increasing geometrically with depth, with product
one at any two depths summing to $d+1$. At depth $k$ on a branch,
measured from its own anchor, the charge for a visit is
\[
                        2^{2k-d-1}\qquad(1\le k\le d).
\]
Charge each internal visit of the middle part by $2^{d-1}$, the
charge at a tip. Give the anchors no charge. Add the charges at each
vertex, counting both tips even if they coincide. Write $c_P(x)$
for the total charge at $x$ on a walk $P$.

If walks $P,P'$ for different pairs meet, then
\[
             \sum_x c_P(x)c_{P'}(x)\ge1.
\]
Indeed, the anchors are distinct and no other vertex of
either walk lies on $C$. An internal visit of the middle part has
charge $2^{d-1}$, the reciprocal of the smallest positive charge. If two
branches meet at depths $k,k'$, their initial portions give a walk
between distinct anchors off the cycle. Erasing loops gives a path,
so $k+k'\ge d+1$. The product of the two charges is then
$2^{2(k+k'-d-1)}\ge1$.

\smallskip\noindent\emph{Joining one pair.}
Fix a pair and give the vertices of $H$ arbitrary nonnegative
weights whose squares sum to one. The cost of a walk is the sum over its
visits of the charge times the weight of the vertex visited. We
shall find a walk for the pair and, when $d\ge3$, bound its cost by
\[
                     \eta_d=0.98\cdot2^{3-d}.
\]

For each anchor separately we choose nonbacktracking walks in
$H-S-E(C)$ starting at it. For $k=1,\ldots,d$ we keep $600^k$ walks of
length $k$, each extending a kept walk of length $k-1$. Indeed, the
$600^{k-1}$ kept walks of length $k-1$ have at least $690\cdot600^{k-1}$
extensions by one step, and these have distinct last vertices. Discard
the extensions ending at a vertex of weight above $4\cdot600^{-k/2}$.
Such a vertex contributes more than $16\cdot600^{-k}$ to the sum of the
squares of the weights, which is one, so this excludes at
most $600^k/16$ vertices. We can keep $600^k$ extensions since
$690-600/16>600$. Whichever two kept walks of length $d$ we use as
branches, their visits at depth $k$ have charge $2^{2k-d-1}$ and weight at
most $4\cdot600^{-k/2}$. Summing the geometric series with ratio
$4/\sqrt{600}$, the two branches cost at most
\[
 8\sum_{k=1}^d 2^{2k-d-1}600^{-k/2}
 \le \frac{8}{\sqrt{600}-4}\,2^{1-d}<0.1\cdot2^{3-d}.
\]

For each anchor separately, let $U$ be the set of the last vertices of
its $600^d$ kept walks of length $d$. Repeat the following step until
$|U|>|V(H)|/2$. If $|U|=a$, then $a=600^2\omega(a)^8$ since
$a\ge600^d\ge600^2$. Add to $U$ all vertices of $N_H(U)\setminus U$
except those in $S\cup V(C)$ and those of weight above
$7\sqrt{\omega(a)/a}$. The weight condition excludes at
most $a/(49\,\omega(a))$ vertices, again since the squares of the weights
sum to one. We check the other exclusions
inductively.

At the start $\omega(a)=\omega(600^d)$, and we write
$\omega_0=\omega(600^d)=600^{(d-2)/8}$. Thus $\omega_0\ge2^{d-2}\ge d-1$.
After $j$ steps we have $\omega(a)\ge\omega_0+0.006j$
by~\eqref{eq:switch-root} for the preceding steps. Every neighbor considered now is within
distance $d+j+1$ of the anchor. Since the access is a shortest
path to $C$, the distance to $C$ of each of its vertices is
its distance along the path to $z$. Thus at most $d+j+1$ vertices
of $S$ can be excluded. We have $d\le\omega_0+1\le2\omega(a)$ and
$j\le(\omega(a)-\omega_0)/0.006<167\omega(a)$. Together with the vertices
of $C$, at most
\[
 d+j+1+2d+2\le 9\omega(a)+167\omega(a)\le0.001\cdot600^2\omega(a)^7
   =0.001a/\omega(a)
\]
vertices of $S\cup V(C)$ are excluded. In all at most
$(1/49+0.001)a/\omega(a)$ external neighbors are excluded. This allows us
to apply \eqref{eq:switch-growth} and~\eqref{eq:switch-root} at the next
step, as long as $|U|\le|V(H)|/2$.

The two final sets have more than $|V(H)|/2$ vertices each, so they
share a vertex. Starting from a common vertex, on each side repeatedly go
from a vertex added in some step to a neighbor that was in the set
before that step, until a vertex of the initial set, a tip, is reached.
Such a neighbor exists since each added vertex is a neighbor of the
set before that step. This
gives the middle part of the walk, of length at most $2r$. On each side
it contains at most one vertex added in each step. Since
$7\sqrt{\omega(a)/a}=7/(600\,\omega(a)^{7/2})$, their total weight on
one side is at most
\[
 \frac7{600}\sum_{j\ge0}(\omega_0+0.006j)^{-7/2}
 \le\frac7{600}\left(\omega_0^{-7/2}+\frac{2\omega_0^{-5/2}}{5\cdot0.006}\right)
 \le\frac{7\cdot68}{600}\,\omega_0^{-5/2}.
\]
Here we bounded the sum after its first term by the integral
from zero to infinity. This gives a walk, which suffices for $d=2$
since there is just one pair. For $d\ge3$ the two sums count all
internal visits of the middle part, including repetitions. Thus
these visits together cost at most
\[
 2^{d-1}\frac{952}{600}\,\omega_0^{-5/2}
 \le 2^{d-1}\cdot0.22\cdot600^{-5(d-3)/16}
 \le 0.88\cdot3^{3-d},
\]
since $952\cdot600^{-21/16}<0.22$ and $600^{5/16}>6$. Adding the cost of
the branches gives at most $\eta_d$.

\smallskip\noindent\emph{Disjoint choices.}
Suppose $d\ge3$. Fix one pair of anchors. We want a distribution
on its walks for which the vector of mean charges is small.
The possible means form the convex hull of the vectors $c_P$
of all walks of the prescribed form. There are only finitely many
such walks by the length bound. Hence this hull is compact.
Choose a point $p$ of minimum Euclidean norm in it.

For each walk $P$ the segment from $p$ to $c_P$ lies in the hull.
Thus for $0<\varepsilon\le1$,
\[
  0\le \|p+\varepsilon(c_P-p)\|^2-\|p\|^2
  =2\varepsilon\langle p,c_P-p\rangle+\varepsilon^2\|c_P-p\|^2 .
\]
Dividing by $\varepsilon$ and letting $\varepsilon$ tend to zero gives
$\|p\|^2\le\langle p,c_P\rangle$. If $p\ne0$, use the nonnegative
weights $p/\|p\|$ in the preceding argument. For the resulting
walk $P$ we have
\[
             \|p\|^2\le\langle p,c_P\rangle\le\eta_d\|p\|.
\]
Consequently $\|p\|\le\eta_d$, also when $p=0$.

For each pair choose a walk independently according to a distribution
with this mean. If two pairs have means $p,p'$, the probability
that their walks $P,P'$ meet is at most
\[
 \mathbb E\sum_x c_P(x)c_{P'}(x)
    =\sum_x p(x)p'(x)=\langle p,p'\rangle\le\eta_d^2
\]
by the intersection bound, independence and Cauchy--Schwarz.
Summing over the pairs of walks, the probability of any meeting
is at most
\[
 \binom{d-1}{2}\eta_d^2
 =0.98^2\binom{d-1}{2}4^{3-d}<1.
\]
Indeed the factor after $0.98^2$ is one at $d=3$ and decreases,
since its ratio at the next step is $d/(4(d-2))<1$.

We may therefore take disjoint walks, also when $d=2$.
Erase loops in each walk. The resulting paths are disjoint and avoid
$S$. They meet $C$ only in their ends, since the branches meet $C$ only in
their anchors and the middle parts avoid $V(C)$. Lemma~\ref{lem:reduce} gives a switch
with terminal $z$, and the original path to $z$ gives the access.

Finally $d\le \ell/\log 600$ since $600^d\le|V(H)|\le n<\mathrm e^\ell$. The cycle and access use
at most $100\ell+2d+2\le110\ell$ vertices, and each joining path uses at most
$2d+2r+1$ vertices. The total is at most
\[
 110\ell+\frac \ell{\log 600}
 \left(\frac{2\ell}{\log 600}+\frac{2\ell(1+\log \ell)}{1.9}+1\right)
 \le \sigma_i .
\]
At $i=1$ the expression is below $6.197\cdot10^{18}$. On multiplying
$\ell$ by $100$, the factor $1+\log \ell$ grows by less than a factor
of two, so the expression grows by a factor less than $100^3$.
\end{proof}

\subsection{Choosing the switches together}\label{subsec:proof-supply}

A leaf either lies in a patch or has a list of vertices of lower levels.
In the second case we allow every member of the list in $S_2$ as the
next vertex of the access. Such a leaf fails to lead to a switch only
if every one of these choices fails.

\begin{proof}[Proof of Theorem~\ref{thm:supply}]
We choose all accesses and switches at once by Lemma~\ref{lem:conflict},
in an auxiliary multigraph in which each tree is represented by a pair
of vertices and each possible choice for the tree by an edge joining
the pair.

For each $T\in\mathcal T$ form a pair of vertices of an auxiliary
multigraph, using different vertices for different trees. Each
\defn{option} for $T$ consists of the following three choices
together and gives one edge joining the pair.

\begin{enumerate}[label=\textup{(\alph*)}]
\item Take the path in $T$ from the root to a leaf $x_0$, followed by
a path $x_0x_1\cdots x_q$ such that $x_{p+1}\in L(x_p)\cap S_2$ for
$0\le p<q$ and $x_q$ is the first of these vertices lying in a patch.
The levels strictly decrease, and at level one every vertex lies
in a patch.
\item In the patch $G'$ reached, say of level $i$, take an edge
to $S_1$ and continue with an access and a switch in $G'[S_1\cap V(G')]$.
Allow at most $\sigma_i$ vertices of $S_1$ in all,
with $\sigma_i$ as in~\eqref{eq:switch-order}.
\item For every $j\in[15]$, choose for the three exits three
distinct neighbors in $U_j$ along $F_0$, one for each exit.
\end{enumerate}
Figure~\ref{fig:option} shows an option.

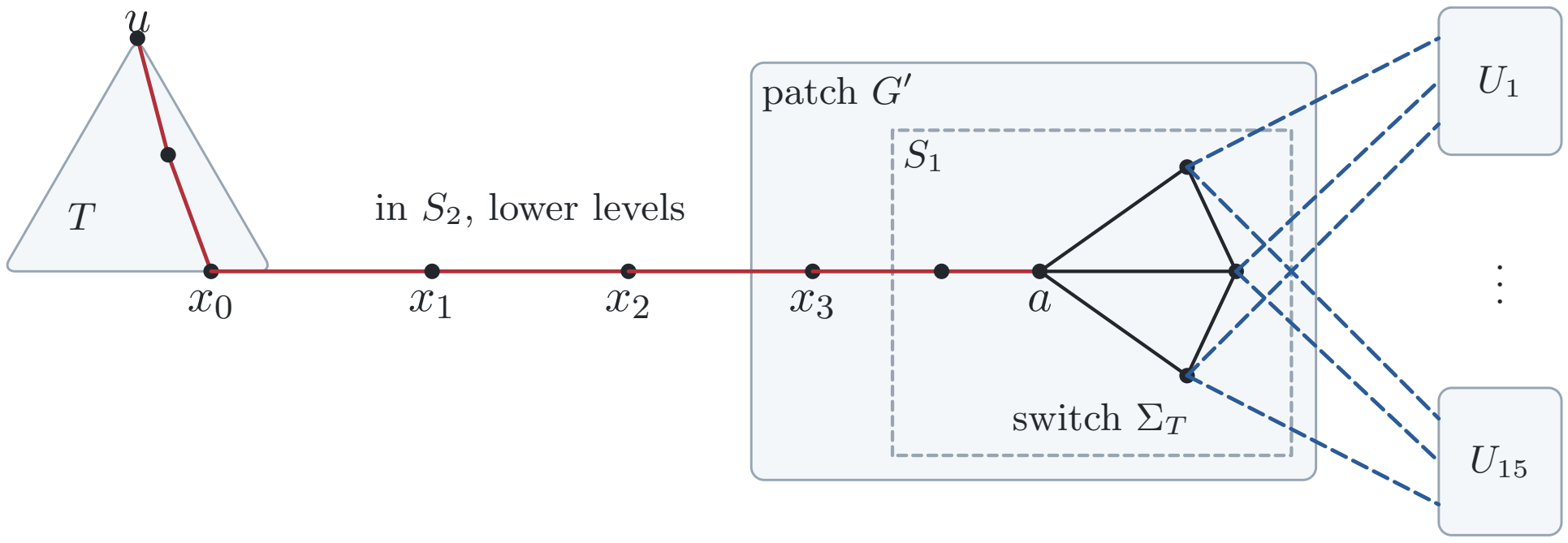
\begin{figure}[!htbp]
\centering
\begin{tikzpicture}[of diagram]
\draw[of region] (0,0)--(-1.1,-1.9)--(1.1,-1.9)--cycle;
\coordinate (r) at (0,0); \coordinate (m) at (0.25,-0.95); \coordinate (x0) at (0.6,-1.9);
\draw[of red] (r)--(m)--(x0);
\node[of vertex] at (r) {}; \node[of vertex] at (m) {}; \node[of vertex] at (x0) {};
\node[of math,above] at (r) {$u$};
\node[of math,below=3pt] at (x0) {$x_0$};
\node[of label] at (-0.45,-1.45) {$T$};
\coordinate (x1) at (2.4,-1.9); \coordinate (x2) at (4.0,-1.9);
\draw[of red] (x0)--(x1)--(x2);
\node[of vertex] at (x1) {}; \node[of vertex] at (x2) {};
\node[of math,below=3pt] at (x1) {$x_1$};
\node[of math,below=3pt] at (x2) {$x_2$};
\node[of label] at (3.2,-1.4) {in $S_2$, lower levels};
\draw[of region] (5.0,-3.6) rectangle (9.6,-0.2);
\node[of label,anchor=north west] at (5.05,-0.25) {patch $G'$};
\draw[of gray,dash pattern=on 2pt off 1.5pt] (6.15,-3.4) rectangle (9.4,-0.75);
\node[of label,anchor=north west] at (6.2,-0.8) {$S_1$};
\coordinate (x3) at (5.5,-1.9);
\draw[of red] (x2)--(x3);
\node[of vertex] at (x3) {};
\node[of math,below=3pt] at (x3) {$x_3$};
\coordinate (p1) at (6.55,-1.9); \coordinate (a) at (7.35,-1.9);
\draw[of red] (x3)--(p1)--(a);
\node[of vertex] at (p1) {};
\coordinate (e1) at (8.55,-1.05); \coordinate (e2) at (8.95,-1.9); \coordinate (e3) at (8.55,-2.75);
\draw[of edge] (a)--(e1)--(e2)--(e3)--(a)--(e2);
\foreach \p in {a,e1,e2,e3} \node[of vertex] at (\p) {};
\node[of math,below=3pt] at (a) {$a$};
\node[of label] at (7.85,-3.1) {switch $\Sigma_T$};
\draw[of region] (10.6,-0.95) rectangle (11.6,0.25);
\draw[of region] (10.6,-4.05) rectangle (11.6,-2.85);
\node[of label] at (11.1,-0.35) {$U_1$};
\node[of label] at (11.1,-3.45) {$U_{15}$};
\node[of label] at (11.1,-1.9) {$\vdots$};
\draw[of blue] (e1)--(10.6,0.0) (e2)--(10.6,-0.35) (e3)--(10.6,-0.7);
\draw[of blue] (e1)--(10.6,-3.1) (e2)--(10.6,-3.45) (e3)--(10.6,-3.8);
\end{tikzpicture}
\caption{An option for a tree $T$ with root $u$ in the proof of
Theorem~\ref{thm:supply}, choices (a)--(c). The access (solid red) runs
in $T$ from $u$ to a leaf $x_0$, follows lists through vertices of $S_2$
of decreasing levels until it reaches a patch, and continues in
$S_1$ to the terminal $a$ of a switch. The three exits of the switch
receive three distinct neighbors along $F_0$ in each of $U_1,\ldots,U_{15}$
(dashed blue). Two options conflict if they share a vertex of $S_1$,
$S_2$ or some $U_j$.}\label{fig:option}
\end{figure}

Let two edges conflict if their options use a common vertex of
$S_1$, $S_2$ or any $U_j$. Options for different trees have their
initial paths in disjoint trees, and these paths avoid all these sets.
Two options for the same tree share at least the root, but they are
parallel edges, which a forest never contains together. Thus a spanning
forest as in
Lemma~\ref{lem:conflict} will suffice, provided each pair has an
edge. Each edge of the auxiliary multigraph joins the two vertices of a
pair, so the number of components is the number of trees plus the number
of pairs with no edge. We therefore verify the hypothesis of that lemma
and that each pair has an edge by showing that for every $r\ge0$, after the
deletion in that lemma at most $r$ pairs have no edge.

\smallskip\noindent\emph{Forbidden vertices.}
Fix $r$ conflicts. Call the vertices in $S_1$, $S_2$ and the
sets $U_j$ used by their at most $2r$ options \defn{used}.
An option \defn{survives} if its edge is not deleted. Every option
avoiding all used vertices survives. Call a vertex of $S_1$
\defn{forbidden} if it is used or has fewer than three unused neighbors
in some $U_j$ along $F_0$.

For $1\le i\le i_0$, at most $2r\sigma_i$ vertices of $S_1$ at levels
through $i$ are used. Indeed an option uses $S_1$ in just one
patch, regardless of the level of its tree. Each $U_j$ has at most
$6r$ used vertices. A vertex with fewer than three unused neighbors in
$U_j$ along $F_0$ has at least $1.8\cdot10^{-6}f_0-2$ edges of $F_0$ to the
used vertices of $U_j$, by Theorem~\ref{thm:modules}\textup{(4)}. Each used vertex has at
most $f_0$ edges of $F_0$. Consequently the number of forbidden vertices of $S_1$ at levels
through $i$ is at most
\begin{equation}\label{eq:switch-forbidden}
  2r\sigma_i+\frac{15\cdot6r f_0}{1.8\cdot10^{-6}f_0-2}\le 2.001r\sigma_i .
\end{equation}

\smallskip\noindent\emph{Starts in one patch.}
Fix a patch $G'$ of level $i$, and let $X$ be the set of forbidden
vertices of $S_1$ in $G'$. Write $d(x)=d_{G'}(x)$. By
Theorem~\ref{thm:modules}\textup{(1)}, for every vertex $x$ of $G'$,
\[
 2\cdot10^6\le d(x)\le5\cdot10^7,\qquad |N_{G'}(x,S_1)|\ge\eta\,d(x),
\]
where $\eta=0.4$ if $i=1$ and $\eta=0.075$ if $i\ge2$.
From the subgraph of $G'$ induced by the vertices of $S_1$ that are not
forbidden, successively remove vertices of current
degree below $70000$, forming a set $Y$ of removed vertices.
From any vertex of the patch outside $S_0\cup S_1$ with a neighbor
in the remaining graph we can complete \textup{(b)} and \textup{(c)}
avoiding all used vertices after this start. Indeed, apply Lemma~\ref{lem:oneswitch}
at such a neighbor. The graph has order at most $h_i$ and minimum
degree at least $70000$. The switch and the access use at most
$\sigma_i$ vertices, none of them used. The exits avoid $X$, so each
exit has at least three unused neighbors in each $U_j$ along $F_0$. Hence
distinct neighbors of the three exits can be chosen successively in
each $U_j$.

To count the other starts, set $d(A)=\sum_{x\in A}d(x)$ for a
vertex set $A$ in the patch. Let $q$ count the edges between $X$
and $Y$. When we removed a vertex of $Y$, it had fewer than $70000$
neighbors among the vertices not yet removed. The neighbors in $S_1$ of
a vertex of $Y$ lie in $X$, in $Y$ or in the remaining graph. Summing the
counts at removal gives each edge within
$Y$ once, and each edge from $Y$ to the remaining graph once.
Doubling the sum allows for both ends of each edge in $Y$. Thus
\[
 \eta d(Y)\le\sum_{x\in Y}|N_{G'}(x,S_1)|\le q+140000|Y|\le q+0.07d(Y),
\]
so $(\eta-0.07)d(Y)\le q$.
Every vertex of the patch outside $S_1$ having no neighbor in the
remaining graph has at least $2\cdot10^6\eta$ neighbors in $S_1$, all in
$X\cup Y$. The number of edges of $G'$ from $Y$ to vertices outside $S_1$
is at most $(1-\eta)d(Y)$, and the number from $X$ to vertices outside
$S_1$ is at most $d(X)-q$.
Since $q\le d(X)$ and $(1-\eta)/(\eta-0.07)>1$, the total number of these
edges is at most
\[
 d(X)-q+(1-\eta)d(Y)
 \le d(X)+\left(\frac{1-\eta}{\eta-0.07}-1\right)q
 \le\frac{1-\eta}{\eta-0.07}\,d(X)\le\frac{1-\eta}{\eta-0.07}\cdot5\cdot10^7|X|.
\]
Dividing by $2\cdot10^6\eta$ gives at most $114|X|$ such starts for
$i=1$ and at most $62000|X|$ for $i\ge2$.

\smallskip\noindent\emph{Trees without surviving options.}
At level one every leaf is in a patch and outside $S_1\cup S_2$.
A tree of level one without a surviving option has all its at least
$\Lambda$ leaves among the starts counted above. The patches are disjoint,
and the trees have disjoint leaf sets.
Hence by~\eqref{eq:switch-forbidden} at most
\[
 \frac{114\cdot2.001r\sigma_1}{\Lambda}\le0.95r
\]
trees of level one have no surviving option.

For the other trees we follow the lists. Let $x_0$ be a vertex outside
$S_0\cup S_1$ at a level at most $i_0$; it need not be a leaf. Consider
the paths $x_0x_1\cdots x_q$ with $x_{p+1}\in L(x_p)\cap S_2$ for
$0\le p<q$ and $x_q$ the first of these vertices in a patch, as in the
part of \textup{(a)} that follows the leaf, each together with choices
as in \textup{(b)} and \textup{(c)}. We call $x_0$ \defn{failed} if it is
used in $S_2$, or if each of these paths with its choices meets a used
vertex other than $x_0$. Let $n_i$ be the number
of failed vertices at levels $1,\ldots,i$, with $n_0=0$.

At level $i$ at most $2r$ vertices of $S_2$ are used, since a
chain of choices in \textup{(a)} visits each level at most once.
Let $x$ be a failed vertex of level $i$ outside the patches that is not
used. Then every vertex of $L(x)\cap S_2$ is failed. Indeed, if such a
vertex $x'$ were not failed, then $x'$ would not be used, and one of its
paths with its choices would meet no used vertex other than $x'$.
Preceding this path by $x$ would show that $x$ is not failed, since the
path contains no vertex of level $i$. There are at least $0.08b$ such vertices, and each
lies in at most $10^{13}$ lists.
Using $10^{13}/(0.08b)=1250000$ and the bound in the patches, we get
\[
 n_i\le(1+1250000)n_{i-1}+2r+62000\cdot2.001r\sigma_i
 \le 10^{24+7(i-1)}r.
\]
We prove the last inequality by induction on $i$. The term in $n_{i-1}$ is
at most $0.126$ times the bound and the last two terms together
at most $0.770$ times it, since $\sigma_i=6.2\cdot10^{18+6(i-1)}$.

Every tree with no surviving option has all its leaves failed. A tree of
level $i\ge2$ has at least $10^{120\cdot100^{i-2}}$ leaves, all of level $i$,
and the trees have disjoint leaf sets.
Thus the number of such trees of levels $i\ge2$ is at most
\[
 r\sum_{i=2}^{i_0}10^{24+7(i-1)-120\cdot100^{i-2}}
 \le 10^{-88}r .
\]
If the sum is nonempty, its first exponent is $-89$ and subsequent
exponents decrease by at least two each time. Hence at most
$0.95r+10^{-88}r\le r$ pairs have no edge after the deletion.
In particular at $r=0$ every pair has an edge. Since each pair losing
all its edges adds just one component, Lemma~\ref{lem:conflict}
gives one option per tree with no two in conflict.

The chosen accesses and switches are disjoint by the definition
of conflict and the assumptions on $\mathcal T$. Adding the edges from
the exits to their chosen neighbors raises the degree of each vertex of
$U_j$ in $T'_j$ by at most one. Since each such degree in $T'_j$ is at most two, the
resulting trees are subcubic. The original trees are disjoint in
$S_0$, and the added leaves are in $S_1$, so the trees now meet
exactly in the exits.
\end{proof}

\subsection{Pairing the exits}\label{subsec:pairing}

In a subcubic tree we can pair any even set $Y$ of leaves by disjoint
paths. Take the edges whose deletion leaves an odd number of members of $Y$
on each side. Every leaf in $Y$ has degree one in the resulting forest. At
any other vertex, the numbers of members of $Y$ in the branches sum to
$|Y|$, so an even number of branches contain an odd number of them. The
degree is even and at most three, hence at most two. The nontrivial
components are the required paths. One tree thus suffices to pair the exits.
To ensure that some of the pairs join all switches, we use several trees.
We shall first group the switches into clusters, leaving at least ten
unused exits in each cluster if there is more than one cluster.
Each cluster can then designate a different unused exit in each of ten
trees.

The next lemma joins the clusters, taking them as labels. It is the
case needed here of a theorem of West and Wu~\cite{WW} on edge-disjoint
paths joining terminals that are separated only by large edge-cuts. We
give a proof of this case, using their induction at edge-cuts of minimum size
and their prescription at one vertex. In the last case we use
Lemma~\ref{lem:conflict}.

\begin{lemma}\label{thm:ww}
Let $X$ be a set of at least two labels, and suppose that in each of ten
subcubic trees a distinct leaf is designated for each label in $X$. Then
we can choose in each tree disjoint paths between designated leaves so that,
over all ten trees, the pairs of labels at the ends of the paths
form a spanning tree on $X$.
\end{lemma}

\begin{proof}
Take disjoint copies of the ten trees and identify the ten leaves
of each label. Call the resulting vertices \emph{terminals} in
this proof. Each terminal has degree ten. Every edge-cut separating
two terminals meets all ten trees, since each tree contains a path
between the leaves designated for the two labels, and hence the edge-cut
has size at least ten.
Every other vertex has degree at most three.

We prove the following stronger assertion for every loopless
multigraph with a set $X$ of at least two terminals and these
degree and edge-cut conditions. Fix a terminal $y$ and prescribe any
nonempty proper subset of the ten edges at $y$. There are
edge-disjoint paths between distinct terminals, internally avoiding
$X$, such that
\begin{enumerate}[label=\textup{(\roman*)}]
\item they use exactly the prescribed edges at $y$ and at most
nine edges at every other terminal,
\item on replacing the paths by edges between their ends we get
a connected multigraph on $X$ that remains connected after deleting $y$.
\end{enumerate}
This suffices. Prescribe any one edge at $y$ and keep the paths
of a spanning tree on $X$. Each path stays in one copy since only
terminals are shared. In a copy no two paths can share a designated
leaf of degree one, and a common internal vertex would have degree
at least four.

\smallskip\noindent\emph{Splitting at an edge-cut.}
We use induction on the sum of the numbers of vertices and edges.
Delete nonterminals of degree at most one and suppress nonterminals
of degree two, discarding a resulting loop. A terminal cannot be
adjacent to a nonterminal of degree one or joined by two edges to a
nonterminal, since the edges leaving the set of these two vertices
would form an edge-cut of size less than ten separating terminals. Thus
terminal degrees are preserved. Each edge-cut of the smaller graph lifts
to an edge-cut of the same size by placing each removed vertex on a
suitable side. A prescribed edge at $y$ on a suppressed path is replaced by the
new edge, and in the solution each new edge is replaced by the
suppressed path.

Suppose two nonterminals are adjacent. Delete their edge if all
edge-cuts separating terminals still have size at least ten. Otherwise
the edge lies in such an edge-cut of size exactly ten. Both sides contain
a terminal and a nonterminal. For each side, contract it to a single new
terminal and delete the resulting loops. Both graphs are smaller,
and both satisfy the conditions since their edge-cuts lift to edge-cuts
of the original graph.

Solve first in the graph retaining the side with $y$. At the new
terminal between one and nine edges of the edge-cut are used, by
connectivity and \textup{(i)}. Prescribe exactly these edges at the new terminal
of the other graph, and solve there with this new terminal in the role
of $y$. This is the reason for allowing a prescription.
Figure~\ref{fig:ww-split} illustrates the two graphs.
After solving there, join paths at corresponding edges of the edge-cut,
using each such edge just once. A path at a new terminal has its other
end on the retained side and has no internal terminal. Thus the
joined paths have the required ends and interiors, are edge-disjoint
and satisfy \textup{(i)}. By \textup{(ii)} the second solution
connects its original terminals even without its new terminal.
It therefore replaces the new terminal of the first solution by
a connected multigraph, also after deleting $y$. This proves \textup{(ii)}.

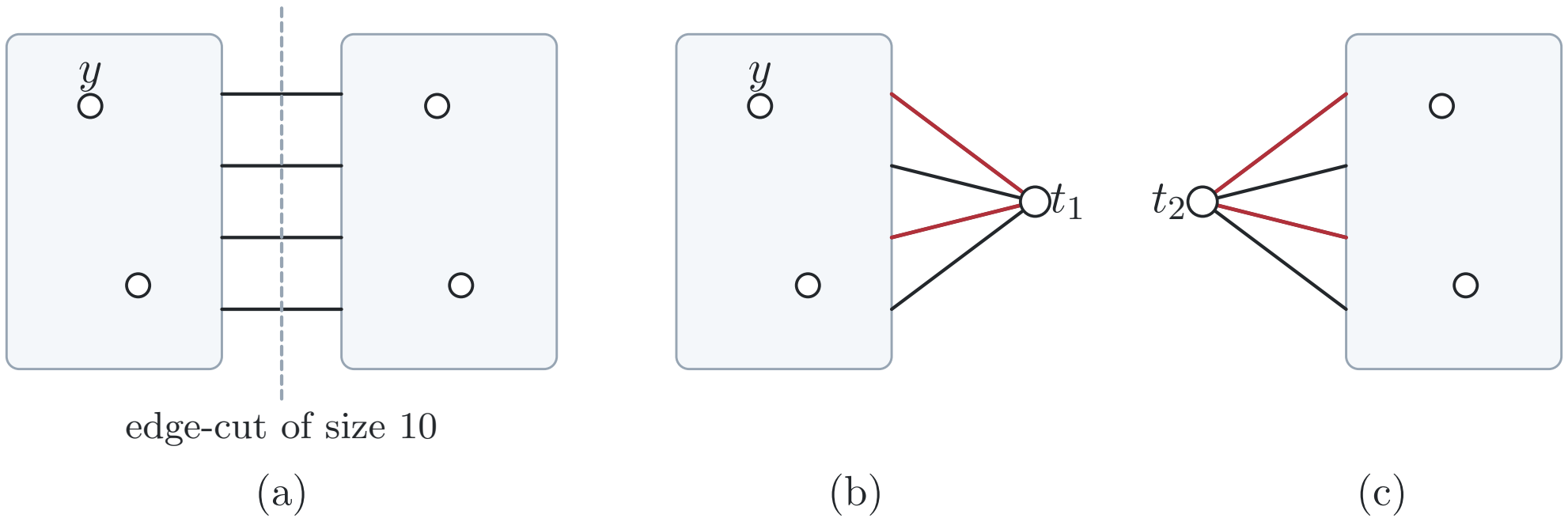
\begin{figure}[!htbp]
\centering
\begin{tikzpicture}[of diagram]
\begin{scope}
\draw[of region] (-0.2,-0.2) rectangle (1.6,2.6);
\draw[of region] (2.6,-0.2) rectangle (4.4,2.6);
\coordinate (y) at (0.5,2.0); \coordinate (p) at (0.9,0.5);
\coordinate (q) at (3.4,2.0); \coordinate (w) at (3.6,0.5);
\foreach \yy in {0.3,0.9,1.5,2.1} \draw[of edge] (1.6,\yy)--(2.6,\yy);
\draw[of gray,dash pattern=on 2pt off 1.5pt] (2.1,-0.45)--(2.1,2.85);
\node[of open] at (y) {}; \node[of open] at (p) {};
\node[of open] at (q) {}; \node[of open] at (w) {};
\node[of math,above=2pt] at (y) {$y$};
\node[of label] at (2.1,-0.7) {edge-cut of size $10$};
\node[of panel] at (2.1,-1.25) {(a)};
\end{scope}
\begin{scope}[xshift=5.6cm]
\draw[of region] (-0.2,-0.2) rectangle (1.6,2.6);
\coordinate (y) at (0.5,2.0); \coordinate (p) at (0.9,0.5); \coordinate (t) at (2.8,1.2);
\foreach \yy in {0.3,0.9,1.5,2.1} \draw[of edge] (1.6,\yy)--(t);
\draw[of red] (1.6,0.9)--(t) (1.6,2.1)--(t);
\node[of open] at (y) {}; \node[of open] at (p) {};
\node[of open,minimum size=7pt] at (t) {};
\node[of math,above=2pt] at (y) {$y$};
\node[of math,right=2pt] at (t) {$t_1$};
\node[of panel] at (1.3,-1.25) {(b)};
\end{scope}
\begin{scope}[xshift=10.0cm]
\coordinate (t) at (-0.2,1.2);
\draw[of region] (1.0,-0.2) rectangle (2.8,2.6);
\coordinate (q) at (1.8,2.0); \coordinate (w) at (2.0,0.5);
\foreach \yy in {0.3,0.9,1.5,2.1} \draw[of edge] (t)--(1.0,\yy);
\draw[of red] (t)--(1.0,0.9) (t)--(1.0,2.1);
\node[of open] at (q) {}; \node[of open] at (w) {};
\node[of open,minimum size=7pt] at (t) {};
\node[of math,left=2pt] at (t) {$t_2$};
\node[of panel] at (1.3,-1.25) {(c)};
\end{scope}
\end{tikzpicture}
\caption{Splitting at an edge-cut in the proof of Lemma~\ref{thm:ww}. Open
circles are terminals; four lines stand for the ten edges of the edge-cut.
(a)~An edge-cut of size ten separating terminals, with nonterminals on both
sides. (b)~The side containing $y$, with the other side contracted to a
new terminal $t_1$. A solution there uses some of the ten edges at $t_1$ (solid
red). (c)~The other side, with the side of $y$ contracted to $t_2$; we
prescribe at $t_2$ exactly the edges used at $t_1$. The paths of the
two solutions are joined at these edges.}\label{fig:ww-split}
\end{figure}

\smallskip\noindent\emph{When the nonterminals are independent.}
After the reductions every nonterminal has degree three. Its neighbors
are terminals, and they are distinct, since no terminal is joined by two
edges to a nonterminal. Thus each nonterminal has three distinct terminal
neighbors. Replace
it by the triple of these neighbors and each edge between terminals
by its pair. Count repeated sets separately. Each set can supply
one edge between two of its members, realized directly or by a path
through the corresponding nonterminal. Every terminal lies in ten
sets. Every partition of $X$ into two nonempty parts is crossed by at
least ten sets, that is, at least ten sets meet both parts. Indeed, putting each nonterminal on the side of
the majority of its neighbors gives exactly one crossing edge per
crossing set.

If $|X|=2$, only direct edges remain and the prescribed edges suffice.
Assume now that $|X|\ge3$. At each $x\ne y$ we wish to leave at
least one of its ten incidences unused. For this purpose assign to $x$
two of the sets containing it, other than the pair $\{x,y\}$.
We can do this with no set assigned to two terminals. Indeed, there are at most
five direct edges $xy$, by the partition of $X$ into $\{x,y\}$ and its
complement. Thus a single $x$
has at least five choices. For $r\ge2$ terminals other than $y$,
at most ten of their $10r$ incidences are excluded, since each
excluded pair uses an edge at $y$. Each set has at most three
members, so the number of choices in their union is at least
\[
 \left\lceil(10r-10)/3\right\rceil\ge 2r ;
\]
for $r=2$ the left side is $4$. Hall's theorem, with two copies of each
terminal other than $y$, gives the assignment.

Each prescribed edge at $y$ specifies one set. Use this set to
join $y$ to one other member, avoiding the member to which it was
assigned, if any. This is possible since a set containing $y$ and
assigned to a member is a triple. Thus neither of the two incidences
we singled out at any $x$ is used so far.

For every unprescribed set form all edges joining two of its
members other than $y$. Each set will supply at most one edge, so the
corresponding paths are edge-disjoint. Give the edges of a set one color, using
the same color for the two sets assigned to any one terminal, and
different colors otherwise. If we find a spanning tree on
$X\setminus\{y\}$ with no repeated color, then at most one of the
two incidences singled out at each $x$ will be used. The tree
together with the prescribed joins will therefore suffice.

Let edges of the same color conflict. Deleting the edges of $h$
conflicts and all edges conflicting with them removes at most $h$
colors, and hence the edges of at most $2h$ sets. Let $r$ be the
number of remaining components. For each component, count the sets of
the original collection of pairs and triples that have a member in the
component and a member outside it, and sum these counts. No component
contains $y$, so each count is at least ten by the bound for partitions
of $X$, and the sum is at least $10r$. We show that the sum is at most
$10+9+6h$. A set contributes to the sum once for each component in which
it has a member, provided that it also has a member outside that
component. An unprescribed set none of whose edges were deleted has all
its members other than $y$ in one component, since its edges join them.
Hence it contributes nothing if it avoids $y$, and one if it contains
$y$. Prescribed sets supply no edges here. Each of them contains $y$, so
it is among the ten sets at $y$, and its at most two members other than
$y$ lie in at most two components, so it contributes at most two.
Consequently the sets at $y$ whose edges were not deleted contribute at
most one each, plus one more for each of the at most nine prescribed
sets. Each set whose edges were deleted contributes at most three, since
it has at most three members. This gives the bound. Since
$10r\le19+6h$ and $r$ is an integer, we get $r\le h+1$, including
connectivity at $h=0$.
Lemma~\ref{lem:conflict} gives the desired tree and completes
the induction.
\end{proof}

\begin{proof}[Proof of Theorem~\ref{thm:exittrees}]
We first construct a family $\mathcal P_0$ of $r-1$ disjoint
exit paths such that $J(\mathcal P_0)$ is a tree on $[r]$. Start with no paths.
At each stage the edges already chosen form a forest on $[r]$.
Call the switches whose indices lie in one component a cluster.
Initially each switch forms a cluster. A cluster of $a$ switches
has $a-1$ edges in the forest, each using two exits. Hence it
has $3a-2(a-1)=a+2$ unused exits.

For $j=1,2,3$, take one unused exit from each cluster, omitting a smallest
cluster if the number of clusters is odd. Pair these exits in $T_j$ as above, and
combine the two clusters of each pair. Each new edge joins
two components of the forest. Since no cluster occurs twice, these
edges preserve the forest. After round $j$ all clusters have order
$2^j$ except possibly one smaller cluster. Indeed, the smaller cluster
after round $j-1$, if any, is either omitted or paired with a cluster of
order $2^{j-1}$.
If at least two clusters remain and one of them has order less than
eight, join it to a cluster of order eight by a path between two unused
exits in $T_4$.

If more than one cluster remains, each cluster now contains at least
eight switches and hence has at least ten unused exits. In each
cluster designate a different one for each of $T_5,\ldots,T_{14}$.
Apply Lemma~\ref{thm:ww}, taking the clusters as labels. This gives
paths joining the clusters in a tree. The paths in different trees
are disjoint since they use distinct exits, no exit is internal to
a path and the trees meet only in exits. For the same reason these
paths avoid all paths chosen earlier.

If there was only one cluster, its edges already formed a tree.
Otherwise contracting each cluster gives the chosen spanning tree,
and the edges within each cluster already form a tree. Consequently
the family $\mathcal P_0$ of paths chosen so far gives a tree
$J(\mathcal P_0)$ on $[r]$.
There remain $3r-2(r-1)=r+2$ unused exits. Since $r$ is even, we
can pair them in $T_{15}$. Adding these paths gives a family
$\mathcal P$ with $J(\mathcal P)$ connected. No exit is internal to
any path, and each path has an internal vertex in $S_0$ since a tree
with at least six leaves cannot have two adjacent leaves. This
proves the theorem.
\end{proof}
\section{Step 3. Proof of Theorem~\ref{thm:spaced}}\label{sec:spaced}\label{subsec:proof-spaced}

Theorem~\ref{thm:modules}\textup{(5)} gives the paths through
the vertices outside the cores, including a path containing $e$.
In Subsection~\ref{subsec:state-spaced} we explained how to complete
the cover at level one. Above level one we must extend the paths
so that their ends lie in $C_f$ and no two of them conflict.
We now prove Theorem~\ref{thm:spaced} using Lemmas~\ref{lem:quota}
and~\ref{lem:pivots} of Subsection~\ref{subsec:rotations}, the latter
resting on Lemma~\ref{lem:localhall}.

\begin{proof}[Proof of Theorem~\ref{thm:spaced}]
We first set aside disjoint triples $y_x,x,z_x$, with middle vertex $x\in B_f$ and
$y_x,z_x\in C_f$, to be used as consecutive vertices of paths. A rotation
with pivot $x$ then moves the name into $C_f$, whichever edge at $x$ is
deleted. We choose the pivots so that both possible new positions are
allowed, even after other rotations have changed the paths.

\smallskip\noindent\emph{The triples.}
For every $Y\subseteq B_f$, at least $f|Y|/10$ edges of $F$ join $Y$ to
$C_f$, and each vertex of $C_f$ is an end of at most $f/20$ of them, by
\textup{(b)}. Hence $|N_F(Y)\cap C_f|\ge2|Y|$.
By Hall's theorem, applied with two copies of each vertex of $B_f$, we
can give every $x\in B_f$ two neighbors
$y_x,z_x\in C_f$, all these neighbors being distinct. Apply
Lemma~\ref{lem:thin} to $F$ with target $B_f$ and size bound
$m^{14}$. Since $m\ge t^{1000}$, we may take the family $\mathcal W$
of Lemma~\ref{lem:pivots} with $m$, $V(G)\setminus B_f$ and $B_f$ in place of $\mu$, $X$
and $A$, the arcs from $V(G)\setminus B_f$ into $B_f$, and $y_x,z_x$ as the two
successors of $x$.

\smallskip\noindent\emph{The cover before the rotations.}
Besides the pairs of $M$ and the edges to the pendant vertices in the
theorem, prescribe both edges of every triple. These prescribed paths
are disjoint, since the pairs of $M$ and the vertices of $X$ lie outside
$A_f\cup B_f\cup C_f$, no vertex of $X$ lies in a pair of $M$, and the
triples lie in $B_f\cup C_f$. They have at most two edges and avoid $A_f$. We shall keep the triples intact until the last
stage, when we rotate at their middle vertices.

Apply Lemma~\ref{lem:quota} with $m$ in place of $\mu$, with $V(G)$ as
the set of ordinary vertices, the pendant vertices as given, $A=A_f$ and the family
$\mathcal W$.
Indeed, adding the pairs of $M$ as edges leaves $F$ as a spanning subgraph
on the ordinary vertices, and every independent set on these vertices
was independent in $G$. Hence \textup{(a)} and~\textup{(b)} of the
theorem give \textup{(a)} and~\textup{(b)} of Lemma~\ref{lem:quota}, the
sparsity coming from~\eqref{eq:rot-sparse}.
Call the names in the resulting linear forest other than those at
the pendant vertices ordinary names, as in Lemma~\ref{lem:quota}. They lie in $V(G)\setminus B_f$ since every
$x\in B_f$ has degree two. Each member of $\mathcal W$ contains
the positions of at most $m^{0.505}$ ordinary names.

\smallskip\noindent\emph{Choosing the rotations.}
For a vertex of $V(G)\setminus B_f$ in a triple, exclude the middle vertex of its
own triple as a pivot. By Lemma~\ref{lem:pivots}, every vertex
reachable in at most $\ell=\lfloor0.05\log_t m\rfloor$ steps from
the ordinary names can be assigned $200$ pivots in $B_f$, no pivot
being assigned twice. For every ordinary name build a rooted tree of
depth $\ell$ with nodes labeled by vertices of $V(G)\setminus B_f$. Label its root
by the position of the name. At a node of depth less than $\ell$
with label $v$, take $100$ unused pivots assigned to $v$ and index
them by $1,\ldots,100$. Each pivot $x$ gives two children with labels
$y_x,z_x$.

Every step is one of those used to define reachability. To see
that the pivots suffice, consider the nodes in order of increasing
depth over all trees. As long as distinct pivots have been used,
each vertex occurs as a child at most once by disjointness of the
triples. Every such vertex already had an edge in the cover and so
occurs as a root at most once. A vertex outside the triples may
occur twice as a root and never as a child. Thus $200$ assignments
suffice for $100$ fresh pivots at each occurrence.

For one name, choose a sequence of $\ell$ indices, one for each level, which
specifies the pivot used at the vertex of the tree reached at that level. Each sequence
allows for $2^\ell$ possible final positions, counting both children
at each step regardless of which one the path permits.
For example, the first index specifies one pivot with two possible
children. The second index specifies one pivot at each of these
children. Which child is reached depends on the current path.
Here the nodes are occurrences of vertices, so a vertex can occur
as a root and as a child. Since $\ell>0$, any possible final
position occurs as a child and determines its unique leaf. Tracing
back to the root gives both the name and the sequence of indices.
In particular, distinct pairs of a name and a sequence have disjoint
sets of possible final positions.

It remains to choose one sequence for each name. We must allow
for either child at every step, since earlier rotations may change
which edge at the pivot is deleted. For each ordinary name take a separate pair
of vertices and join them by $100^\ell$ parallel edges, one for
each sequence. Declare two edges for different names to be in
conflict if some possible final position of one sequence is
related to some possible final position of the other.

Each edge is in conflict with at most $b=2^\ell m^{0.01}$
edges. Indeed, each of its $2^\ell$ possible final positions
is related to at most $m^{0.01}$ vertices, each determining
at most one edge. Moreover,
\[
 50^\ell\ge m^{0.05\log_t50}/50
 \ge10m^{0.01},
\]
since $0.05\log_t50>0.0106$ and $m=s^{400}$ with
$s\ge10^{100000}$. Thus $100^\ell\ge10b$. For any $h$ conflicts,
deleting their edges and all edges in conflict with those edges
removes at most $2h(1+b)\le4hb$ edges. Each pair has $100^\ell\ge10b$
edges, so at most $h$ of the pairs lose all their edges. By
Lemma~\ref{lem:conflict} there is a spanning forest with one
edge on each pair and no two edges in conflict. Use the sequences
given by its edges.

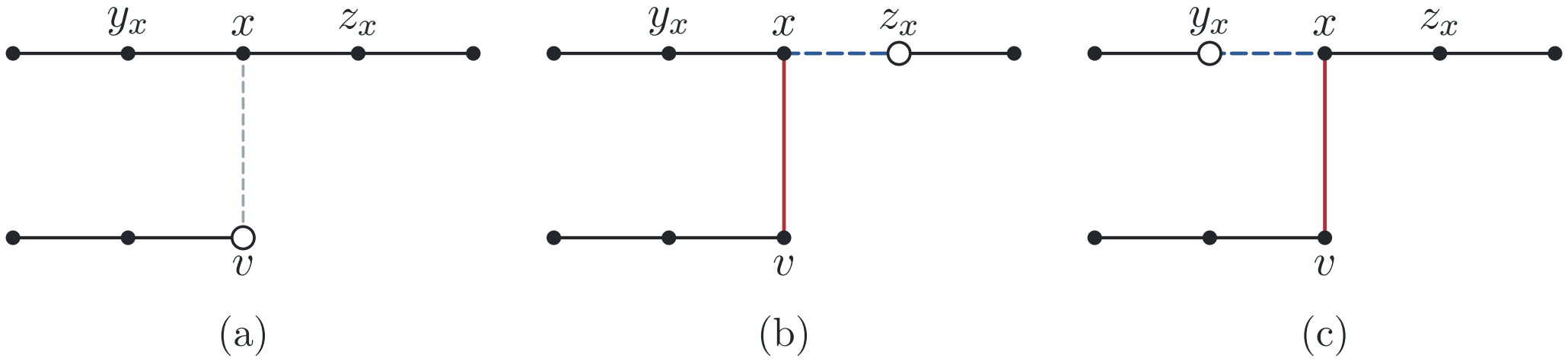
\begin{figure}[!htbp]
\centering
\begin{tikzpicture}[of diagram]
\foreach \dx/\cs/\lab in {0/0/(a),4.7/1/(b),9.4/2/(c)}{
\begin{scope}[xshift=\dx cm]
  \coordinate (w1) at (0,0); \coordinate (w2) at (1,0); \coordinate (v) at (2,0);
  \coordinate (u1) at (0,1.6); \coordinate (y) at (1,1.6); \coordinate (x) at (2,1.6);
  \coordinate (z) at (3,1.6); \coordinate (u2) at (4,1.6);
  \draw[of edge] (w1)--(w2)--(v) (u1)--(y) (z)--(u2);
  \ifnum\cs=0
    \draw[of edge] (y)--(x)--(z);
    \draw[of choice] (v)--(x);
    \node[of open] at (v) {};
  \fi
  \ifnum\cs=1
    \draw[of edge] (y)--(x);
    \draw[of blue] (x)--(z);
    \draw[of red] (v)--(x);
    \node[of vertex] at (v) {};
    \node[of open] at (z) {};
  \fi
  \ifnum\cs=2
    \draw[of edge] (x)--(z);
    \draw[of blue] (y)--(x);
    \draw[of red] (v)--(x);
    \node[of vertex] at (v) {};
    \node[of open] at (y) {};
  \fi
  \foreach \p in {w1,w2,u1,u2,x} \node[of vertex] at (\p) {};
  \ifnum\cs=0 \node[of vertex] at (y) {}; \node[of vertex] at (z) {}; \fi
  \ifnum\cs=1 \node[of vertex] at (y) {}; \fi
  \ifnum\cs=2 \node[of vertex] at (z) {}; \fi
  \node[of math,below=3pt] at (v) {$v$};
  \node[of math,above=3pt] at (y) {$y_x$};
  \node[of math,above=3pt] at (x) {$x$};
  \node[of math,above=3pt] at (z) {$z_x$};
  \node[of panel] at (2,-0.85) {\lab};
\end{scope}}
\end{tikzpicture}
\caption{A rotation at a triple $y_x,x,z_x$ in the proof of
Theorem~\ref{thm:spaced}, with $x\in B_f$ and $y_x,z_x\in C_f$.
(a)~The name at $v$ (open circle) uses the pivot $x$; the new edge $vx$ is
dashed gray. (b),(c)~We add $vx$ (solid red), delete one edge of the
triple (dashed blue) and move the name to its other end. Which edge is
deleted depends on the current paths, but the new position is $y_x$ or
$z_x$, and both lie in $C_f$ and are children in the tree of the
name.}\label{fig:triple-rotation}
\end{figure}

Now move the ordinary names, one at a time, down their trees, using
the index specified at each depth at the node actually reached. Each
rotation deletes an edge at its pivot and adds an edge joining the
current position to the pivot. Hence at
each step the chosen pivot $x$ still has its two original triple edges and
no other edge, since all earlier pivots were different and the moving
positions lie outside $B_f$.
The edge from the current position to $x$ is new, since the middle vertex of the
triple of the position was excluded. If $x$ lies on the path of the
moving name, delete the edge of the triple toward the name. Otherwise delete
either edge of the triple. Add the edge to $x$ and move the name to the
other end of the deleted edge, which is $y_x$ or $z_x$. In the first case
an end segment is reversed. In the second the path of the moving name is
joined to one of the two paths obtained from the other path. The result is again a linear forest, all
other names and all edges required by the theorem are preserved, and both possible
new positions are children in the tree; see
Figure~\ref{fig:triple-rotation}. Hence the final position of each
ordinary name is a possible final position of its chosen sequence. Since
no two chosen edges conflict, the final positions of the
ordinary names are pairwise unrelated vertices of $C_f$. In particular
there is no trivial path, since its two names would be ordinary and
would have the same position.
\end{proof}

\section{Step 4. Proofs of Lemma~\ref{lem:choicesmatch}, Theorem~\ref{thm:collector} and Lemma~\ref{lem:joining}}\label{sec:collector}

We first prove the matching lemma used at level one.
We then prove Theorem~\ref{thm:collector}, which allows us to choose
the additional roots in Step~1 and to match the new ends in Step~4.
Finally we show how to join the cycles while keeping every path between
terminals.

\subsection{Two choices for each end}\label{subsec:twochoices}

At level one, Lemma~\ref{lem:choicesmatch} lets each end choose one of
two neighbors among the roots and pairs the unused roots by a matching.
We prove it with Tutte's theorem.

\begin{proof}[Proof of Lemma~\ref{lem:choicesmatch}]
Delete from $H'$ a set consisting of
$a$ old and $b$ new vertices. At most $\max\{1,a/2\}\le1+a/2$ of the remaining
components meet old vertices, since $H$ is $2$-tough and the new vertices
can only join components. Every other component is a single new vertex
whose two neighbors were deleted. The pairs are disjoint, so there are at
most $a/2$ such components. Hence at most $1+a$ components have odd
order. The number of odd components has the same parity as the number of
remaining vertices, which has the parity of $a+b$, since $H'$ has even
order. If $b\ge1$, the bound $1+a\le a+b$ holds. If $b=0$, the parity
excludes the value $1+a$. In both cases at most $a+b$ components have odd
order, and Theorem~\ref{thm:tutte} gives a perfect matching.
\end{proof}

Above level one, when the final cover
has an end at a contact $v$, we join it to $x(v)$ on a strand, and the
activation leaves a second new end $z$ that must be matched. We keep just
two choices of $z$ for each contact, and a perfect matching tells us which
one to use. This allows us to fix in advance all vertices that will be
joined to switches.

\smallskip\noindent\emph{The setting.}
Until the end of Subsection~\ref{subsec:col-proof}, assume the hypotheses
of Theorem~\ref{thm:collector}, and call the vertices of $R$ \defn{marks}.
Recall that the contacts are the vertices of $C_f$.
The marks will be partitioned into an even number of cells, each with
its own label as in Subsection~\ref{subsec:groups}. In each cell we
choose a tree on its marks, and we replace each edge of this tree by a
path of length two in $F_D$ through a vertex of $Z$, called the
\defn{connector} of the edge. Different edges have distinct connectors.
The trees are chosen in a multigraph that may have parallel edges, and a
tree contains at most one edge joining any two marks. We shall keep only a
nonempty subtree in each cell, together with the connectors on its edges.
The union of the vertex sets of these subdivided subtrees will be $Q$.
We choose each subtree in two steps. We start with a small total
weight on the initial subtrees. Next we extend them to include
enough marks to make the matching possible. Only after both
steps do we have to construct the trees from $Q$ to the leaves
that will lead to switches.

In each cell we can leave any one kept mark unmatched and match
all other kept vertices. Root the kept subtree at that mark. Each
other mark has exactly one parent edge. Match it to the connector
on that edge. Hence it suffices to
match each label exactly once, either to another label, by an edge of $G$
between kept marks of the two cells, or to a contact, by an edge from a
kept mark to one of the possible positions $z$ for that contact. For this
purpose we make the graph on the labels $2$-tough and give every contact
two different labels. Lemma~\ref{lem:choicesmatch} then gives the
required choices.

We also need a disjoint tree at each vertex of $Q$. Recall
the family $\mathcal B$ of Subsection~\ref{subsec:col-trees}. By
Lemma~\ref{lem:col-trees}, it suffices to choose the cells and the
subtrees we keep so that $Q$ satisfies~\eqref{eq:col-ballgoal}.

\subsection{Paths of length two between marks}\label{subsec:col-links}

To keep the degrees of the marks nearly equal, we let each
connector choose both ends of its edge. A connector with more
neighbors in $R$ will be more likely to be used.

\begin{lemma}\label{lem:col-links}
There is a loopless multigraph $L$ on $R$ with degrees between
$600$ and $1700$ such that
\begin{equation}\label{eq:col-linkedges}
 e(L[Y])\le18|Y|\qquad (Y\subseteq R,\ |Y|\le s^{10}).
\end{equation}
Each edge of $L$ is represented by a path of length two in $F_D$
through a connector in $Z$, with distinct edges using distinct connectors.
\end{lemma}

\begin{proof}
Independently for each $w\in Z$, with probability $k|N_{F_D}(w,R)|/f$
choose a uniformly random pair of distinct marks in $N_{F_D}(w,R)$
and add this pair as an edge of $L$. Otherwise add no edge. This
is possible since $f/(25k)\le |N_{F_D}(w,R)|\le f/k$ by (a). Each neighbor in $R$ has
probability $2k/f$ of being chosen. Thus the expected degree of
every mark lies between $2k\cdot0.05591=1118.2$ and
$2k\cdot0.05631=1126.2$.

Let $Y\subseteq R$ with $|Y|\le s^{10}$. A connector $w$ chooses a
pair inside $Y$ with probability
$k|N_{F_D}(w,Y)|(|N_{F_D}(w,Y)|-1)/(f(|N_{F_D}(w,R)|-1))$. Hence
\[
 \mathbb E e(L[Y])=\frac{k}{f}\sum_{w\in Z}|N_{F_D}(w,Y)|
   \frac{|N_{F_D}(w,Y)|-1}{|N_{F_D}(w,R)|-1},
 \qquad \sum_{w\in Z}|N_{F_D}(w,Y)|\le0.05631f|Y|.
\]
We bound separately the contribution of the part of $|N_{F_D}(w,Y)|$
above $\gamma f$. Let
$Z'=\{w\in Z:|N_{F_D}(w,Y)|>\gamma f\}$. Since $|Z'|\le f|Y|$, we have
$|Y\cup Z'|\le (1+f)s^{10}\le s^{100}$. Applying (b) to the subgraph of $F_D$ induced by this
union gives
\[
 \sum_{w\in Z'}\bigl(|N_{F_D}(w,Y)|-\gamma f\bigr)\le\gamma f|Y|.
\]
For each $w$ the fraction in the sum is at most
$|N_{F_D}(w,Y)|/|N_{F_D}(w,R)|\le1$. Use $1$ on the excess of
$|N_{F_D}(w,Y)|$ above $\gamma f$, and
$|N_{F_D}(w,Y)|/|N_{F_D}(w,R)|$ on the rest. Since
$|N_{F_D}(w,R)|\ge\beta_R f$, this gives
\[
 \mathbb E e(L[Y])\le\frac{k}{f}
 \left(\gamma f|Y|+\frac{\gamma}{\beta_R}\sum_{w\in Z}|N_{F_D}(w,Y)|\right)
 \le k\gamma\left(1+\frac{0.05631}{\beta_R}\right)|Y|
 \le0.015|Y|.
\]
Use the second row of Lemma~\ref{lem:trials}, with one variable for each
connector, recording its choice. Condition~(a) holds: the graph of
possible edges has maximum degree at most $f^2$, since each possible edge
comes from a path of length two in $F_D$. To the variable of a
connector associate its at most $f/k\le f$ neighbors in $R$ along $F_D$.
A connector can affect $e(L[Y])$ only if it has a neighbor in $Y$, so~(c)
holds. For~(b), the degree of a mark is determined by the variables of
the at most $f$ connectors adjacent to it along $F_D$, and we fix these
variables for its degree event. Each variable then belongs to the fixed
sets of at most $f/k\le f$ degree events, those of its associated marks.
For~(d), an edge count on $Y$ is determined by at most $f|Y|$ variables.
Both counts are sums of independent indicators. The probability
that a degree is outside $[600,1700]$ is at most
\[
 \exp\left(-\frac{(1118-600)^2}{2\cdot1118}\right)
 +\exp\left(-\frac{(1700-1127)^2}{3\cdot1127}\right)<10^{-41}
\]
by the Chernoff bounds. The lemma now gives $L$.
\end{proof}

Assign each used connector to either end of the edge it represents,
and call this end its \defn{owner}. Each mark owns at most $1700$
connectors. When we count the kept vertices, each kept connector will
be counted together with its owner.

\subsection{The choice of the cells}\label{subsec:col-cells}

We now partition the marks into cells, each with a spanning tree in $L$
and a small initial subtree that will be contained in the kept subtree. The kept
vertices must satisfy~\eqref{eq:col-ballgoal}, and they include both marks
and connectors. We must therefore count both marks and connectors in
$Q\cap B$ to apply Lemma~\ref{lem:col-trees}. For $B\in\mathcal B$, give each mark
$u$ the weight $\omega_B(u)$, the number
of vertices of $B$ among $u$ and the connectors it owns. The weights are
at most $1701$, and for each $B$ they sum to at most $s^{0.12}$, since
every connector has one owner. When an edge of a cell tree is kept, both its
ends are kept, including the owner of its connector. Hence $|Q\cap B|$
is at most the sum of $\omega_B(u)$ over the kept marks $u$.
Set
$V_B=\{u\in R:\omega_B(u)>0\}$. Thus $|V_B|\le s^{0.12}$
and each mark belongs to at most $1701s^{0.12}\le s^{0.121}$
such sets.

We first choose a subgraph $\Gamma$ of $L$ whose components are
large. Each cell will contain part of one of these components.
We shall keep this part and count its weight only once, no
matter how many of the paths we keep pass through it. The
remaining marks will be at distance at most $r$ from $\Gamma$ in $L$. This will bound the
number of times we count the weight of each of them.

\begin{lemma}\label{lem:col-walks}
Set $r=\lceil0.36\log_{1701}s\rceil$. There is a subgraph $\Gamma$
of $L$ such that every component of $\Gamma$ has more than $10000s$
marks, every mark is within distance $r$ of $\Gamma$ in $L$, and
\[
 \sum_{u\in V(\Gamma)}\omega_B(u)\le s^{0.05}
 \qquad(B\in\mathcal B).
\]
\end{lemma}

\begin{proof}
We color a few marks with $20000s$ colors in cyclic order.
From each colored mark we take a walk to a mark of the next color.
The union of the walks will then have all $20000s$ colors in each
component. We need a colored mark within distance $r$ of every
mark, but the walks between colors may be longer. We give them
$2h$ steps, where $h=\lceil8\log_{1701}s\rceil$. Reading the second half
of a walk backwards, each half is a walk of $h$ steps from a colored
mark.

\smallskip\noindent\emph{The distribution after $h$ steps.}
At each step choose an incident edge of $L$ uniformly, distinguishing
parallel edges. Write $p_j(x,y)$ for the probability of reaching $y$
from $x$ in exactly $j$ steps and $p_j(x,Y)=\sum_{y\in Y}p_j(x,y)$.
The probability of any walk from $x$ to $y$ divided by that of
its reverse from $y$ is $d_L(y)/d_L(x)<3$, since the degrees at
the internal positions cancel. We claim that
\begin{equation}\label{eq:col-return}
 p_h(x,y)\le4(2\sqrt{18/600})^h\le s^{-1.13}.
\end{equation}
The ball of radius $h$ about $x$ has at most $1701^h\le s^{8.001}$
marks. Orient its edges with indegrees at most $18$. Indeed, any
set of edges with endpoint set $Y$ has size at most $18|Y|$
by~\eqref{eq:col-linkedges}. Thus Hall's theorem assigns each edge
a head using $18$ copies of each mark. A step goes against the
orientation if it traverses an edge from its head to its tail. At each
vertex of the ball at most $18$ of its at least $600$ edges can be
traversed against the orientation. Fix a mark $u$ of the ball and a set
of $\lceil h/2\rceil$ of the $h$ steps. Conditioning on the earlier steps
one step at a time, we see that the random walk from $u$ stays in the
ball and goes against the orientation at every fixed step with
probability at most $(18/600)^{\lceil h/2\rceil}$. There are at most $2^h$
sets of steps. Hence the walk from $u$ stays in the ball and goes
against the orientation in at least $h/2$ steps with probability at most
$2^h(18/600)^{h/2}$. With $u=x$ this bounds the total probability of the
walks from $x$ to $y$ of this kind. The other walks from $x$ to $y$ have
reverses from $y$ that stay in the ball and go against the orientation
in at least $h/2$ steps, since a step along the orientation goes against
it when reversed. The bound with $u=y$ applies to these reverses. Each of
the other walks has at most three times the probability of its reverse,
so their total probability is at most $3\cdot2^h(18/600)^{h/2}$. This proves
\eqref{eq:col-return}, since $-8\log_{1701}(2\sqrt{18/600})>1.14$.

\smallskip\noindent\emph{Choosing the colors.}
For $B\in\mathcal B$ let
\[
 a_B(x)=\sum_{j=0}^h p_j(x,V_B)
\]
be the expected number of visits to $V_B$ in $h$ steps from $x$,
including time zero. We want this number to be small when summed
over the colored marks, since both ends of each walk will be colored.

Independently at each mark, with
probability $s^{-0.1}$ give it a uniformly chosen color and otherwise leave
it uncolored. Let $A_i$ be the set of marks of color $i$, with
indices taken modulo $20000s$. We require
each ball of radius $r$ to contain a colored mark and
\[
 \frac{s^{-1.1}}{40000}\le p_h(x,A_i)\le\frac{s^{-1.1}}{10000}
 \quad(x\in R,\ i\in[20000s]),\qquad
 \sum_{i=1}^{20000s}\sum_{x\in A_i}a_B(x)\le s^{0.03}\quad(B\in\mathcal B).
\]
Each individual requirement fails with probability at most $s^{-100}$.
Indeed, for $j<r$ the ball of radius $j+1$ about a mark contains all
edges of $L$ at vertices of the ball of radius $j$. These number at
least $300$ times the order of the smaller ball, since every degree is at
least $600$ and each edge has two ends. By~\eqref{eq:col-linkedges}
the larger ball therefore has at least $600/(2\cdot18)>16$ times the
order of the smaller one, or more than $s^{10}>16^r$ vertices. Thus every
ball of radius $r$ has at least $16^r$ marks, and the probability that it
contains no colored mark is at most
$\exp(-s^{-0.1}16^r)\le\exp(-s^{0.03})$.

For a sum $X$ of independent variables in $[0,c]$, $c>0$, of total
mean $\mu$, we use
\begin{equation}\label{eq:col-moments}
 \Pr(X\le\mu/2)\le\exp\left(-\frac{(1/2-1/\mathrm e)\mu}c\right),
 \quad
 \Pr(X>b)\le\exp\left(\frac{(\mathrm e-1)\mu-b}c\right).
\end{equation}
These follow by applying Markov's inequality to $\exp(\pm X/c)$
and bounding the exponential of each summand by its chord.
For $p_h(x,A_i)$ we have $\mu=s^{-1.1}/20000$ and $c=s^{-1.13}$
by~\eqref{eq:col-return}. Hence $\mu/c=s^{0.03}/20000$, and we
take $b=2\mu$. For the sum over the colored marks we have $c=h+1$. Reversal
gives $\sum_x p_j(x,y)\le3\sum_x p_j(y,x)=3$ at every time $j$.
Summing over $y\in V_B$ and $j\le h$ gives
$\sum_xa_B(x)\le3(h+1)|V_B|\le3(h+1)s^{0.12}$. Since $3(h+1)\le s^{0.001}$
by~\eqref{eq:scales}, we obtain
$\mu=s^{-0.1}\sum_x a_B(x)\le3(h+1)s^{0.02}\le s^{0.021}$.
Taking $b=s^{0.03}$ gives the asserted probability bound in this
case as well, since $c\le s^{0.001}$.

Each requirement uses only the colors within distance $h$ of one
mark or of $V_B$. Thus it uses at most $1701^h s^{0.12}<s^9$
variables. Each variable occurs in at most
$1701^h(1+20000s+s^{0.121})<s^{10}$ requirements, since each mark
is in at most $s^{0.121}$ sets $V_B$. Hence each failure event
shares variables with fewer than $s^{19}$ others. We can fix the
colors by the symmetric case of Lemma~\ref{lem:lll}.

\smallskip\noindent\emph{Choosing the walks.}
The bounds on $p_h(x,A_i)$ hold also for $p_{2h}(x,A_i)$,
by conditioning on the position after $h$ steps. Independently
for every $x\in A_i$, over all colors $i$, choose a walk of
$2h$ steps from $x$ conditional on ending in $A_{i+1}$.

We count the two halves of the chosen walks, reading the second
half backwards. Write $\Pr_x(W)$ for the ordinary probability of
a given walk $W$ from $x$. If $W$ has $h$ steps from $x\in A_i$
to $z$, the probability that it is the first half from $x$ is
\[
 \Pr_x(W)\frac{p_h(z,A_{i+1})}{p_{2h}(x,A_{i+1})}\le4\Pr_x(W).
\]
Now let $W$ run from $y\in A_{i+1}$ to $z$ in $h$ steps.
Several chosen walks may have $W$ as their reversed second half.
Their expected number is at most
\[
 40000s^{1.1}\cdot3\Pr_y(W)p_h(z,A_i)\le12\Pr_y(W).
\]
Indeed, conditioning on ending in $A_{i+1}$ multiplies the probability
of each walk from $x\in A_i$ by $1/p_{2h}(x,A_{i+1})\le40000s^{1.1}$. Each
walk of $2h$ steps has at most three times the probability of its
reverse. Summing over the starts $x\in A_i$ and the first halves, the
reverses are exactly the walks that follow $W$ from $y$ and then take
$h$ steps from $z$ ending in $A_i$. Their total probability is
$\Pr_y(W)p_h(z,A_i)$.

Let $X_B$ count the chosen walks meeting $V_B$. Each of them visits
$V_B$ in one of its two halves, and the walks ending in $A_{i+1}$ start
in $A_i$. Summing the two bounds over all halves and all visits to $V_B$
gives
$\mathbb EX_B\le16\sum_{i=1}^{20000s}\sum_{x\in A_i}a_B(x)\le16s^{0.03}$.
Now $X_B$ is a sum of independent indicators, one for each start.
By~\eqref{eq:col-moments} it exceeds $s^{0.04}$ with probability
at most $s^{-100}$. Only walks starting within distance $2h$ of
$V_B$ enter the count. Since $1701^{2h}\le s^{16.002}$, each
count uses at most $1701^{2h}s^{0.12}<s^{17}$ variables and
each variable occurs in at most $1701^{2h}s^{0.121}<s^{17}$
counts. Lemma~\ref{lem:lll} applies again, with fewer than
$s^{34}$ other events sharing variables with any one event.

Let $\Gamma$ be the union of the chosen walks. Every colored mark
starts a walk to the next color, so each component contains all
$20000s$ colors. Every mark is within distance $r$ of a colored mark, and every
colored mark lies on $\Gamma$.
For each $B$ at most $s^{0.04}$ walks meet $V_B$, giving total
weight at most $s^{0.04}1701(2h+1)\le s^{0.05}$, as required.
\end{proof}

Next we divide the marks into cells along the trees grown from $\Gamma$.

\begin{lemma}\label{lem:col-cells}
There is a partition of $R$ into a positive even number of cells
with between $s$ and $5100s$ marks each. Each cell has a spanning
tree in $L$ with a nonempty subtree, called its \defn{initial subtree}.
For each $B\in\mathcal B$ the marks in all initial subtrees have total
weight $\omega_B$ at most $s^{0.05}$. Let $u$ be a mark outside the
initial subtree of its cell. Then the path in the cell tree from $u$ to
the initial subtree has length at most $r$. Moreover, at most
$s^{0.361}$ marks of the cell, called the \defn{descendants} of $u$,
have $u$ on their path to the initial subtree, counting $u$ itself.
\end{lemma}

\begin{proof}
Take a spanning tree in each component of the graph $\Gamma$ of
Lemma~\ref{lem:col-walks}. For every mark $u\notin V(\Gamma)$ choose
as its parent a neighbor of $u$ in $L$ whose distance from $V(\Gamma)$ is
one less, and add the edge between them. Adding these edges in order of
increasing distance creates no cycle. Each component of the resulting
forest minus $V(\Gamma)$ lies in the ball of radius $r$ about the vertex
of $\Gamma$ to which it is attached, and hence has order at most
$1701^r\le s^{0.361}<s$.

Root each resulting tree in $\Gamma$. Remove the subtree of a deepest
vertex with at least $s$ descendants, counting itself. Each child
has fewer than $s$ descendants, so the subtree has order at most
$1+1700(s-1)$. Repeat while at least $s$ marks remain.
Attach any nonempty remainder to a removed subtree adjacent to
it, including the original edge. This divides the tree into
connected parts of orders in $[s,1701s]$. Each original
tree has more than $10000s$ vertices and thus gives at least
two parts. If the total number of parts is odd, merge two adjacent
parts in one tree along their original edge. The resulting parts
are the cells. Their orders are at most $3402s\le5100s$.
There is at least one tree since $R\ne\emptyset$ by (a).

Every cell meets $V(\Gamma)$. Indeed, a cell is connected in its tree,
so a cell disjoint from $V(\Gamma)$ would lie in one component of the
forest minus $V(\Gamma)$, which has order below $s$, whereas a cell has
at least $s$ marks. Hence the tree of
the cell meets the chosen spanning tree of a component of $\Gamma$, and
their intersection is connected by uniqueness of paths in a tree. Take
this intersection as the initial subtree. For a mark $u$ outside it, the path in the cell
tree from $u$ to the initial subtree follows the parents chosen above,
so the descendant and distance bounds hold.
The weight bound follows from Lemma~\ref{lem:col-walks}.
\end{proof}

\subsection{A tough graph on the labels}\label{subsec:col-layer}

Each label will be used once in a matching. If we use an edge
between two labels, we must keep the marks at its two ends
and their paths to the initial subtrees. We first bound the number of
vertices that must be kept together with a mark.
We then choose a sparse sample of the marks and use the edges between
them to give independent sets of labels many neighbors. We can now
join the labels by the same tree argument we used for the reserves,
keeping just a few more marks.
For a mark $u$ let $S(u)$ consist of the marks on the path from
$u$ to the initial subtree of its cell, excluding the vertices of the
initial subtree, together with all connectors owned by these marks.
By Lemma~\ref{lem:col-cells},
\begin{equation}\label{eq:col-charges}
 |S(u)|\le 1701(r+1)\le s^{0.001},\qquad
 |\{u:v\in S(u)\}|\le s^{0.361}\quad(v\in D).
\end{equation}
For the second bound, a connector has a unique owner, and a mark $v$ lies in
$S(u)$ only for descendants $u$ of $v$. For $B\in\mathcal B$, write $c_B(u)=|S(u)\cap B|$. Counting
by vertices of $B$ gives
\[
 \sum_{u\in R}c_B(u)=\sum_{v\in B}|\{u\in R:v\in S(u)\}|
 \le |B|s^{0.361}\le s^{0.12+0.361}=s^{0.481}.
\]

The \defn{quotient multigraph} is the multigraph on the labels obtained
from $G[R]$ by identifying all marks of each cell with the label of the
cell, deleting the resulting loops and keeping parallel edges. A cell is
connected in $L$, but it need not induce a connected subgraph of $G[R]$. Each of its edges comes
from an edge of $G$ joining two cells, and we call the two ends of this edge
of $G$ the \defn{end marks} of the edge of the quotient multigraph.

\begin{lemma}\label{lem:col-layer}
Let $H_0$ be a simple graph on the labels, using edges of the quotient
multigraph, such that $|N_{H_0}(I)|\ge600|I|$ for each independent
set $I$ in $H_0$. Then adding suitable edges of the quotient multigraph
to $H_0$ gives a $2$-tough graph $H$ such that, for each $B\in\mathcal B$,
at most one added edge has an end mark $u$ with $c_B(u)>0$.
\end{lemma}

\begin{proof}
Apply Lemma~\ref{lem:forest}(1) to $H_0$ with all labels as the
starting set, with $600$ in place of $\rho$ and $100$ in place of both
$a$ and $m$. Since
$600=3(100+100)$, it suffices to join the nodes of the
resulting partition by sixteen trees with distinct end labels
over all tree edges. Indeed, the representing paths are single
edges and the lemma then gives toughness at least $16/8=2$.
We must also record the two end marks of each such edge.

Take sixteen copies of the multigraph on the nodes, using one edge
for every edge of $G[R]$ whose ends lie in different nodes. Keep
track of the end marks and their labels. In the disjoint union of
the copies, let two edges conflict if they have a common end label
or if there is a $B\in\mathcal B$ meeting both $S(u)$ and $S(u')$
for an end mark of each. For one $u$, the number of possible $u'$
in this last condition is at most
\[
 s^{0.001+0.12+0.12+0.361}=s^{0.602}.
\]
Indeed, choose a vertex of $S(u)$, a member $B$ containing it, a
vertex of $B$ and a mark $u'$ whose set contains this vertex,
using~\eqref{eq:col-charges}.

Given $h$ conflicts, delete their edges and all edges conflicting
with them. The edges of the conflicts have at most $4h$ end marks.
Set aside the labels of these end marks. Let $X$
consist of all marks of the cells with labels set aside, together with
the at most $4hs^{0.602}$ marks $u'$ for which some $B\in\mathcal B$
meets $S(u')$ and $S(u)$ for one of these end marks $u$. Then
\[
 |X|\le4h(5100s+s^{0.602})\le21000hs.
\]
Every edge between different nodes with both end marks outside $X$ is
not deleted in any copy. Indeed, a deleted edge belongs to one of the $h$
conflicts, or has a common end label with an edge of one of them, or has
an end mark $u'$ as above; in each case one of its end marks lies in $X$.

We count components just as in Lemma~\ref{lem:join}(1).
Suppose one copy has $q$ components after these deletions.
Each contains at least $100$ labels, since each node contains at
least $100$ labels. In each component choose $100$ labels, and for
each of them choose $s$ marks of its cell, possibly in $X$. The labels of
the marks of a component of $G[R]-X$ lie in one component of the copy,
so each component of $G[R]-X$ contains at most $100s$ chosen marks. At
most $4hs$ chosen marks lie in cells with labels set aside, and at most
$4hs^{0.602}$ in the other part of $X$.
Hence~(c) gives
\[
 \begin{aligned}
 100s q&\le c_{100s}(G[R]-X)+4hs+4hs^{0.602}\\
       &\le100s+10^{-5}|X|+4hs+4hs^{0.602}
         \le100s(1+0.05h).
 \end{aligned}
\]

In particular each copy was connected before deletion. Since
$16\cdot0.05<1$, Lemma~\ref{lem:conflict} gives the sixteen
trees. Include their edges in $H_0$, keeping a single copy of
each edge if necessary. The two conflict conditions give the
distinct ends and the assertion for each $B$.
\end{proof}
\subsection{Proof of Theorem~\ref{thm:collector}}\label{subsec:col-proof}

There are at least two cells, since $R\ne\emptyset$ and the number of cells
is even. We shall sample the marks to obtain a graph $H_0$ as in
Lemma~\ref{lem:col-layer} and two choices at each contact. A choice
consists of a position
$z$ on a strand, an activation reaching $z$ and an edge from $z$ to a
mark. We use the label of the cell containing the mark to record this
choice.

\begin{proof}[Proof of Theorem~\ref{thm:collector}]
For every vertex $z$ on a strand choose any $u(z)\in N_{F_D}(z,R)$. This
is possible by (a). Each mark is chosen at most $f$ times,
since $F_D$ has degree $f$.

For each $x\in A$, take the set $Y(x)$ of at least $s^{1.55}$
positions given by Theorem~\ref{thm:strands}, and fix one activation for each
$z\in Y(x)$. These positions lie on strands, so they avoid $W'$. Every cell
contains at most $f\cdot5100s$ marks of the form $u(z)$, counted with multiplicity.
Since $s^{1.55}/(f\cdot5100s)\ge\sqrt{s}$, we may choose
a set $R(x)$ of $\lfloor\sqrt s\rfloor$ marks $u(z)$,
$z\in Y(x)$, in distinct cells, the \defn{candidates} for $x$, recording for
each of them the position $z$ and its activation. A given position lies in
$Y(x)$ for at most $s^{5/2}$ vertices $x$, by Theorem~\ref{thm:strands}(3),
so every mark lies in at most $f s^{5/2}$ sets $R(x)$.

\Needspace{5\baselineskip}
\begin{center}
\bfseries Stage 1. Sampling the marks
\end{center}

Select each mark independently with probability $p=s^{-0.49}$.
Call an edge between distinct cells \defn{retained} if both its
end marks are selected. Let $H_0$ be the simple graph on the labels
given by the retained edges.

\begin{localclaim}\label{cl:col-sampling}
The selection can be chosen so that the following hold.
\begin{enumerate}[label=\textup{(\roman*)}]
\item Every independent set $I$ in $H_0$ satisfies
$|N_{H_0}(I)|\ge600|I|$.
\item Every set $R(x)$ contains at least two selected marks.
\item For every $B\in\mathcal B$, the sum of $c_B(u)$ over the selected
marks $u$ is at most $s^{0.05}$.
\end{enumerate}
\end{localclaim}

\begin{proof}

For (i) we use Lemma~\ref{lem:groups} in $G[R]$ with the cells of
Lemma~\ref{lem:col-cells}, taking $h=5100s$, $\lambda=10^8$ and
$\rho=10^{12}$. To check~\eqref{eq:outside-expansion}, let
$Y\subseteq R$ induce no edge between different cells. In the
intersection of $Y$ with each cell, take an independent set of
order at least $1/(4\gamma f)$ times the order of the intersection. This is possible by (b) of
Theorem~\ref{thm:collector} and Lemma~\ref{lem:smallind}, since
$5100s\le s^{100}$. Their union is independent, so (c) gives
\[
 |N_{G[R]}(Y)\setminus Y|
 \ge\left(\frac{40f}{4\gamma f}-1\right)|Y|
 =(10^{11}-1)|Y|\ge1.04\lambda|Y|.
\]

Fix the groups and their edges before sampling. For a group $T$ of
$i$ labels write $T'$ for its marks. The multiset $E_T$ has
$|E_T|=\lambda|T'|$ edges, counting repetitions, so
$\lambda si\le|E_T|\le5100\lambda si$ since each cell has between $s$ and $5100s$ marks.
Require that some edge of $E_T$ with both ends in $T'$ be retained, or
that the outside ends of the retained edges in $E_T$ have at least
$2000i$ distinct labels, all of which lie in $S_T$. In the first case two labels of $T$ are
adjacent in $H_0$.

To bound the probability that the test for $T$ fails, fix before
sampling, for every set $S'\subseteq S_T$ of $\min\{2000i,|S_T|\}$
labels, a matching $M(S')$ as follows. Delete from $E_T$ the
edges whose outside ends have labels in $S'$. Since the outside ends
are distinct marks, this deletes at most $2000i\cdot5100s\le|E_T|/2$ edges.
The remaining multiset has maximum degree at most $\rho$, counting
repetitions. Repeatedly choosing an edge and deleting all edges sharing
an end with it removes at most $2\rho$ edges at each step, so we obtain a
matching $M(S')$ of size at least $|E_T|/(4\rho)$.

If the test fails, then the labels of the outside ends of the retained
edges of $E_T$ are fewer than $2000i$, so they lie in some such set
$S'$. No edge of $M(S')$ is then retained. Indeed, an edge with
both ends in $T'$ is not retained since the test fails, and any other
edge of $M(S')$ has its outside end labeled outside $S'$. The
edges of each fixed matching are retained independently, each with
probability $p^2$, since they have disjoint ends.

There are at most $\binom{|E_T|}{2000i}$ sets $S'$,
since $|S_T|\le|E_T|$ and there is only one such set if $|S_T|<2000i$.
A fixed matching $M(S')$ has no retained edge with probability at most
$(1-p^2)^{|E_T|/(4\rho)}\le\exp(-p^2|E_T|/(4\rho))$. By the union bound over
the sets $S'$, the probability that the test for $T$ fails is at most
\[
 \binom{|E_T|}{2000i}\exp\left(-\frac{p^2|E_T|}{4\rho}\right)
 \le\exp\left(\left(4000\log s-\frac{s^{0.02}}{4\cdot10^4}\right)i\right)
 \le\exp(-s^{0.01}i).
\]
Here $\mathrm e|E_T|/(2000i)\le s^2$ and
$4000\log s\le s^{0.01}\le s^{0.02}/(8\cdot10^4)$ for $s\ge10^{100000}$.

Each group test uses at most $2|E_T|\le s^2i$ marks. In
Lemma~\ref{lem:groups} we have $\sigma=\rho h\le s^2$ and
$\theta=10^5\sigma^2\le s^5$. Thus each mark occurs in at most
$(1+\rho)\theta^{i-1}\le s^{11i}$ tests for groups of order $i$,
counting the groups containing its label and those using it as
an outside end.

For (ii), each set $R(x)$ has $\lfloor\sqrt s\rfloor\ge\sqrt s-1$ marks.
Thus the probability that it contains fewer than two selected marks is
at most
\[
 (1+\sqrt s)\exp\bigl(-p(\sqrt s-2)\bigr)\le\exp(-s^{0.009}).
\]
For (iii), fix $B$. The sum of the selected values
$c_B(u)$ has expectation at most $ps^{0.481}=s^{-0.009}$,
and each summand is at most $1701(r+1)$ by~\eqref{eq:col-charges}.
By~\eqref{eq:col-moments}, the failure probability is at most
\[
 \exp\Bigl(\frac{-s^{0.05}+(\mathrm e-1)s^{-0.009}}{1701(r+1)}\Bigr)
 \le\exp(-s^{0.048}).
\]

Give each test the square root of its failure bound as its value.
A mark lies in at most $f s^{5/2}$ sets $R(x)$ and occurs
in at most $1701(r+1)s^{0.12}$ tests in (iii), by counting members of
$\mathcal B$ through the vertices of $S(u)$. Each test in (ii)
or (iii) uses at most $s$ marks, since $\lfloor\sqrt s\rfloor\le s$ and the
positive $c_B(u)$ are integers of sum at most $s^{0.481}$.
Hence the sum of the values at one mark is at most
\[
 s^3\exp(-s^{0.009}/2)+
 \sum_{i\ge1}s^{11i}\exp(-s^{0.01}i/2)<s^{-4}.
\]
The product in~\eqref{eq:lll-product} for a test on $b$ marks is at
least $\exp(-2s^{-4}b)$. This is at least the assigned value in each
case, using $b\le s^2i$ for the group tests. Lemma~\ref{lem:lll}
therefore gives a choice passing all tests.

For an independent set $I$ in $H_0$, take the groups in $I$ given
by Lemma~\ref{lem:groups}(3). No such group $T$ has a retained
edge with both ends in $T'$, since the edges of $E_T$ join different
cells and $I$ is independent in $H_0$. By the
test for $T$, at least $2000|T|$ labels in $S_T$ are adjacent in $H_0$ to
labels of $T$. None belongs to $I$, and the sets $S_T$ are
pairwise disjoint. Thus $|N_{H_0}(I)|\ge0.98\cdot2000|I|\ge600|I|$,
proving (i).
\end{proof}

\Needspace{5\baselineskip}
\begin{center}
\bfseries Stage 2. The fixed vertices
\end{center}

By (i) we can apply Lemma~\ref{lem:col-layer} to obtain a
$2$-tough graph $H$. For each edge added to $H_0$ record its two
end marks. In each cell extend the initial subtree by adding the
path to it in the cell tree from every selected or recorded mark.
Keep exactly this enlarged subtree and the connector on each of
its edges. Let $Q$ be the set of kept marks and connectors. Each cell has a positive
number $n'$ of kept marks. Its kept subtree has $n'-1$ edges, each with
its own connector, so the cell contributes $2n'-1$ vertices to
$Q$. Since the number of cells is even, $|Q|$ is positive and even.

Let $B\in\mathcal B$. Count each kept connector with its owner.
The marks in the initial subtrees and all connectors they own
contribute at most $s^{0.05}$ vertices to $Q\cap B$ by
Lemma~\ref{lem:col-cells}. Every other kept mark, together
with the connectors it owns, belongs to $S(u)$ for some selected
or recorded mark $u$. In particular, on an edge entering an initial
subtree the connector is counted with the initial subtree if the
owner is inside it, and with the added path otherwise. By
Claim~\ref{cl:col-sampling}\textup{(iii)}, the selected marks contribute at
most $s^{0.05}$. By Lemma~\ref{lem:col-layer}, at most one added edge has an
end mark $u$ with $c_B(u)>0$, and its two end marks contribute at most
$2\cdot1701(r+1)$ by~\eqref{eq:col-charges}. Thus
\[
 |Q\cap B|\le s^{0.05}+s^{0.05}+2\cdot1701(r+1)\le s^{0.06}.
\]
Since $Q\subseteq R\cup Z$ avoids $W'$, Lemma~\ref{lem:col-trees} gives the
trees in Theorem~\ref{thm:collector}(1).

\Needspace{5\baselineskip}
\begin{center}
\bfseries Stage 3. Conflicts
\end{center}

For each $x\in A$ keep two selected candidates for $x$ with
their positions and activations. For a contact $v$, let $I(v)$
be the set of the two cell labels of the candidates kept for $x(v)$.
Let $\mathcal S(v)$ be the family of original strands touched by at
least one of these two activations. Define
\[
 v\sim w\quad\Longleftrightarrow\quad
 I(v)\cap I(w)\ne\emptyset
 \quad\text{or}\quad
 \mathcal S(v)\cap\mathcal S(w)\ne\emptyset.
\]
In particular, $v\sim v$ for every contact $v$. For two contacts $v,w$
with $v\not\sim w$, the sets $I(v)$ and $I(w)$ are disjoint, and each
activation kept for $x(v)$ touches a family of strands disjoint from
that of each activation kept for $x(w)$. Hence if no two contacts of a
set are in conflict and we choose one of the two kept activations for
each of them, then the chosen activations touch pairwise disjoint
families of strands, so they can be performed simultaneously by
Theorem~\ref{thm:strands}.

Each activation touches at most $4j+2$ strands, with
$j=\lceil2\log_t s\rceil$ as in Theorem~\ref{thm:strands}(3), and each
touched strand contains an end of a changed edge. A vertex is
such an end for at most $s^{5/2}$ different $x$, by
Theorem~\ref{thm:strands}(3). Thus a strand is touched for at
most $(s+1)s^{5/2}$ different $x$. Each label has at most
$5100s$ marks, each in at most $f\,s^{5/2}$ sets $R(x)$.
Since at most $26t$ contacts use the same $x$, and the two activations of
a contact touch at most $2(4j+2)$ strands and give two labels, the number
of contacts in conflict with a given contact is at most
\[
 26t\,s^{5/2}
 \bigl[2(4j+2)(s+1)+2\cdot5100s\cdot f\bigr]\le s^4 .
\]
Indeed, $j\le2\log_ts+1$ and $s\ge10^{100000}$, so the
factor multiplying $s^{5/2}$ is at most $s^{3/2}$.

\Needspace{5\baselineskip}
\begin{center}
\bfseries Stage 4. Matching before changing the strands
\end{center}

Let $X$ be as in Theorem~\ref{thm:collector}(2). Add to $H$ one new
vertex for each $v\in X$, adjacent to the two labels of $v$. The labels are distinct because the candidates for $x(v)$ lie
in distinct cells. The pairs belonging to different contacts of
$X$ are disjoint by the choice of $X$. Both $|X|$ and the number of labels are even,
and $H$ is $2$-tough by Stage~2. Lemma~\ref{lem:choicesmatch} gives a perfect
matching of the extended graph.

The new vertex for $v$ is matched to one of its two labels. Exactly
one of the two candidates kept for $x(v)$ lies in the cell with
this label. Let $z(v)$ be the position recorded for this candidate,
so the candidate is the mark $u(z(v))$. Perform the corresponding
activation for each $v\in X$. These activations touch disjoint
families of strands. Thus by Theorem~\ref{thm:strands} all the new
positions are distinct and each new name lies on a path whose other
name is old. Match $z(v)$ to $u(z(v))$ for every $v\in X$.

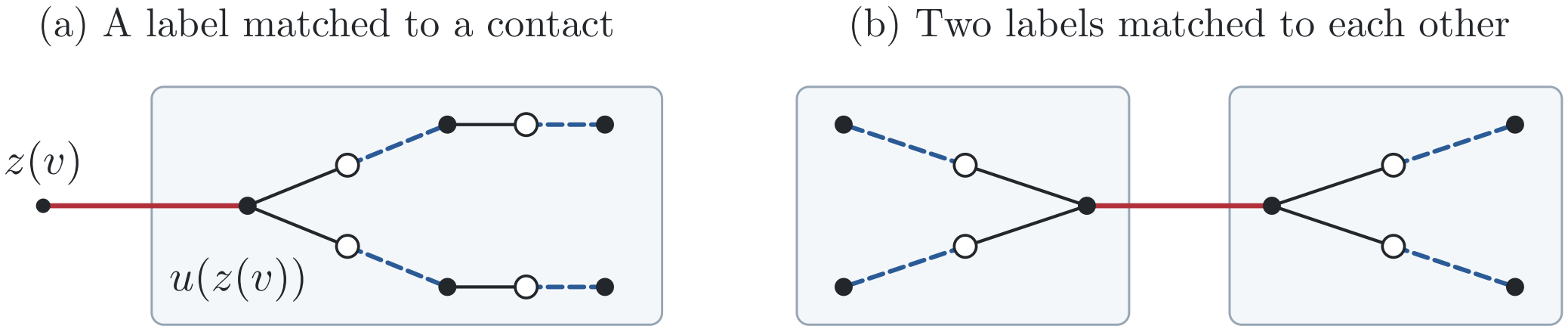
\begin{figure}[!htbp]
\centering
\begin{tikzpicture}[of diagram]
  \node[of panel] at (2.36,1.57) {(a) A label matched to a contact};
  \node[of panel] at (9.83,1.57) {(b) Two labels matched to each other};
  \draw[of region] (.83,-1.04) rectangle (5.30,1.04);
  \draw[of region] (6.48,-1.04) rectangle (9.39,1.04);
  \draw[of region] (10.27,-1.04) rectangle (13.18,1.04);
  \coordinate (z) at (-.12,0);
  \coordinate (a) at (1.67,0);
  \coordinate (b) at (3.42,.71);
  \coordinate (c) at (3.42,-.71);
  \coordinate (d) at (4.80,.71);
  \coordinate (e) at (4.80,-.71);
  \coordinate (f) at (9.02,0);
  \coordinate (g) at (6.89,.71);
  \coordinate (h) at (6.89,-.71);
  \coordinate (j) at (10.64,0);
  \coordinate (k) at (12.77,.71);
  \coordinate (l) at (12.77,-.71);
  \draw[of red,line width=1.25pt] (z)--(a) (f)--(j);
  \foreach \p/\q in {a/b,a/c,b/d,c/e,f/g,f/h,j/k,j/l}{
    \coordinate (mid) at ($(\p)!.5!(\q)$);
    \draw[of edge] (\p)--(mid);
    \draw[of blue,line width=1.12pt] (mid)--(\q);
    \node[of open] at (mid) {};}
  \foreach \p in {a,b,c,d,e,f,g,h,j,k,l}\node[of vertex,minimum size=4.5pt] at (\p) {};
  \node[of vertex] at (z) {};
  \node[of math,above] at (-.12,.13) {$z(v)$};
  \node[of math,below] at (1.59,-.40) {$u(z(v))$};
\end{tikzpicture}
\caption{Matching the remaining vertices of $Q$. Each box shows the
contribution of one cell to $Q$. The solid red edge matches the root
of each tree shown. Each connector (open circle) is matched to the
child mark by the dashed blue edge. The black edge to the parent is
unused.}\label{fig:cell-matching}
\end{figure}

If two labels are matched, use the edge of $G$ recorded when
we added the edge between the labels, or a retained edge if the
labels were already adjacent in $H_0$. In both cases its end
marks were kept. Each label is matched exactly once, either to a contact or to
another label. Thus exactly one kept mark of each cell has been
matched.
As explained in Subsection~\ref{subsec:twochoices}, we root the kept
subtree of each cell at this mark and match every other kept mark to
the connector on its parent edge (Figure~\ref{fig:cell-matching}). This
matches all remaining vertices of $Q$ and proves
Theorem~\ref{thm:collector}(2).
\end{proof}

\subsection{Joining the cycles and the running time}\label{subsec:joining}

Finally we prove Lemma~\ref{lem:joining}. Changing the state of one switch
joins two cycles through it, and we repeat this until one cycle remains.

\begin{proof}[Proof of Lemma~\ref{lem:joining}]
For each $i\in[r]$ choose one state $F(i)$ of $\Sigma_i$. Then
\[
 F=\bigcup_{i=1}^r F(i)\ \cup\!\!\bigcup_{P\in\mathcal P}P
\]
is a $2$-factor of $G$. Each terminal of $\Sigma_i$ is incident with one
edge of $F(i)$ and one edge of its path in $\mathcal P$. Every other
vertex has degree two in one of these subgraphs. Every cycle meets a
switch, since every path in $\mathcal P$ has its ends in switches.

Suppose we use $F_1$ at a switch and its paths lie on different cycles of $F$.
The rest of one cycle is an $x_1x_2$-path and the rest of the other
is an $x_3x_4$-path. Replacing $F_1$ by $F_2$ joins these paths into
one cycle on the same vertices and leaves every other cycle unchanged
(Figure~\ref{fig:switch}). The argument is symmetric in $F_1$ and $F_2$.

To choose where to make these exchanges, form a second multigraph $H$.
Its vertices are the cycles of $F$. For each $i\in[r]$ whose two
paths in $F(i)$ lie on distinct cycles $C,C'$, add one edge $CC'$
to $H$ and label it $i$. Thus all cycles meeting $\Sigma_i$ lie in a
single component of $H$. For each $ij\in E(J(\mathcal P))$, the
corresponding path $P$ lies on a cycle meeting both $\Sigma_i$ and $\Sigma_j$.
Hence the components of $H$ associated with $i$ and $j$ coincide.
Since $J(\mathcal P)$ is connected and every cycle meets a switch,
$H$ is connected.

Take a spanning tree of $H$. At the switch labeling each tree edge
use the other state. To see that the order of these exchanges does not
matter, add the tree edges one at a time to the spanning subgraph of $H$
with no edges. Initially each
vertex represents one cycle. Each new edge joins two components.
At the switch labeling this edge we still use the original pair of
paths. They lie on the two cycles represented by these components.
Exchanging the two states joins these cycles.
Thus each component represents one cycle on the union of the vertex sets of its
original cycles. At the end we have a Hamilton cycle containing
every path in $\mathcal P$.

Let $n=|V(G)|$. Suppose that for each switch we are given both
states and that all paths, including those in
$\mathcal P$, are given as lists of vertices in order. Each terminal
occurs three times, once in each pair of paths in its switch and once
in $\mathcal P$. Every other vertex occurs at most twice. We label
the cycles once, construct
$H$, find a spanning tree by depth-first search and mark its switches.
We use the other state at each marked switch.
We then trace the Hamilton cycle. The total time is $O(n)$.
\end{proof}

\smallskip\noindent\emph{Exhaustive search.}
For a noncomplete graph $G$ of order $n$ and a prescribed edge $e$, we may enumerate all families of
nonempty lists of vertices with at most $3n$ entries in total, grouping
the four lists for each switch into two pairs, one for each
state. For any fixed total length there are at most
$n^{3n}$ choices of entries. Marking the ends of paths, pairs and
groups of four lists takes a bounded number of symbols per entry.
Thus there are $n^{O(n)}$ choices in all.
For each choice we can check in polynomial time that the conditions of Lemma~\ref{lem:joining}
hold and that the prescribed edge lies on a path of $\mathcal P$.
For the tree condition we need only check that $J(\mathcal P)$ is connected.

\section{Proof of Theorem~\ref{thm:lengths} and sharpness}\label{sec:cycles}

In this section $t$ denotes a toughness bound, and the parameters
in~\eqref{eq:parameters} and~\eqref{eq:scales} are not used. We first prove
Theorem~\ref{thm:lengths}. Let $x$ and $y$ be distinct vertices. How can
we use Theorem~\ref{thm:main} to obtain a path on $\ell$ vertices from
$x$ to $y$? It suffices to find $\ell$ vertices including $x$ and $y$
that induce a sufficiently tough graph. We shall find one small set $Y$
that we can enlarge arbitrarily. This will allow us to choose $x$, $y$
and $\ell$ after we find $Y$.

\begin{theorem}\label{thm:smallset}
Let $q\ge1$ be an integer. If $G$ is a noncomplete $t$-tough graph on
$n$ vertices and $t\ge(432q)^2$, then there is a set $Y$ of at most
$2(432q)^2n/t$ vertices such that $G[U]$ is $q$-tough whenever
$Y\subseteq U\subseteq V(G)$.
\end{theorem}

\begin{proof}
Let $s=8q$ and $r=54s=432q$, so that $t\ge r^2$ and the bound to be
proved is $|Y|\le2r^2n/t$. We apply Lemma~\ref{lem:forest}(1) with $s$,
$8s$ and $27s$ in place of $a$, $m$ and $\rho$. To do so we need a small set $W_0$
with $|N_G(I)\cap W_0|\ge27s|I|$ for every independent set $I$ of $G$.
After finding such a set $W_0$ we enlarge it to a set $W$ so
that every vertex outside $W$ can be assigned a neighbor in $W$,
and no neighbor is assigned too often. This will allow us to join
the nodes of the partition by Lemma~\ref{lem:join}.

Since $G$ is noncomplete, deleting all vertices except two nonadjacent
ones leaves two components, so $n\ge2t+2$. By Lemma~\ref{lem:independent},
$|N_G(I)|\ge t|I|$ for every independent set $I$, and hence
$\alpha(G)\le n/(t+1)$. Take a maximum independent set $A_1$ of $G$,
then a maximum independent set $A_2$ of $G-A_1$, and continue in this
way to obtain $A_1,\ldots,A_r$, using empty sets if necessary. Let
$A=\bigcup_{i=1}^r A_i$. If $I$ is an independent set disjoint
from $A$, then $|N_G(I)\cap A_i|\ge |I|$ for every $i\in[r]$. Otherwise
$(A_i\setminus N_G(I))\cup I$ would be an independent set of
$G-(A_1\cup\cdots\cup A_{i-1})$ larger than $A_i$.

On the other hand, for each $X\subseteq A$ some $A_i$ satisfies
$|X\cap A_i|\ge|X|/r$. Applying Lemma~\ref{lem:independent} to the
independent set $X\cap A_i$ gives $|N_G(X)|\ge t|X|/r\ge r|X|$, since
$t\ge r^2$.
By Hall's theorem, applied with $r$ copies of each vertex of $A$ on one
side and $V(G)$ on the other, we may assign $r$ neighbors to each vertex
of $A$, all the assigned neighbors being distinct. Let $W_0$ consist of $A$
and these neighbors. Then $|W_0|\le(r+r^2)\alpha(G)$ and
\[
 |N_G(I)\cap W_0|\ge r\max\{|I\cap A|,|I\setminus A|\}\ge 27s|I|
\]
for each independent set $I$. Indeed, the $r|I\cap A|$ neighbors assigned
to the vertices of $I\cap A$ are distinct neighbors of $I$, and the sets
$N_G(I\setminus A)\cap A_i$, $i\in[r]$, are disjoint and each has at
least $|I\setminus A|$ vertices.

Let $b=\lfloor t/(64s)\rfloor$. Take a maximal family of disjoint
subgraphs of $G-W_0$, each isomorphic to $K_{1,b}$, and let $G'$ be
obtained from $G-W_0$ by deleting their vertices. By maximality,
$\Delta(G')<b$. Let $I'$ be a maximal independent set of $G'$, and let
$W$ consist of $W_0$, $I'$ and the centers of the stars. We assign to each
vertex outside $W$ a neighbor in $W$ as follows. A leaf of a star is
assigned its center. Every other vertex outside $W$ lies in $G'-I'$ and
has a neighbor in $I'$ by the maximality of $I'$; it is assigned such a
neighbor. Each vertex of $W$ is assigned at most $b$ times, since each
vertex of $I'$ has fewer than $b$ neighbors in $G'$. The stars are
disjoint and have $b+1$ vertices each, so
\[
 |W|\le(r^2+r+1)\alpha(G)+\frac n{b+1}
 \le (r^2+r+1+64s)\frac nt .
\]

Apply Lemma~\ref{lem:forest}(1) to $W$. For $X\subseteq W$, every
vertex $v\notin W$ with $N_G(v,W)\subseteq X$ has its assigned neighbor
in $X$, so there are at most $b|X|$ such vertices. We may therefore apply Lemma~\ref{lem:join} with
$j=s$, $d=0$ and this $b$. Indeed the left side of~\eqref{eq:pathcost}
is at most
\[
 4s\left(\frac{2+b}{t}+\frac1{8s}\right)
 \le\frac{8s}{t}+\frac1{16}+\frac12\le1 .
\]
Let $Y$ consist of $W$ and the internal vertices of the paths
representing the edges of the $s$ trees. By Lemma~\ref{lem:forest}(1),
$G[U]$ is $(s/8)$-tough, that is, $q$-tough, whenever
$Y\subseteq U\subseteq V(G)$. Each node has at least $8s$ vertices, so
each tree has at most $|W|/(8s)$ edges. Each edge is represented by a
path with at most two internal vertices, so
\[
 |Y|\le (1+2s/(8s))|W|\le\tfrac54(r^2+r+1+64s)n/t\le2r^2n/t ,
\]
where the last inequality follows from $r=54s$ and $s\ge8$.
\end{proof}

\begin{proof}[Proof of Theorem~\ref{thm:lengths}]
Let $t=10^{64}/\varepsilon$ and $q=10^{29}$, the bound in
Theorem~\ref{thm:main}. Then
$4(432q)^2=7.46496\cdot10^{63}<10^{64}=\varepsilon t$. In particular
$t\ge(432q)^2$.
The assertion is immediate for complete graphs. Otherwise $G$ has two
nonadjacent vertices, and deleting all other vertices leaves two
components, so $n-2\ge2t$. Hence $\varepsilon n\ge2\cdot10^{64}$. Since $G$
is noncomplete, Theorem~\ref{thm:smallset} applies and gives a set $Y$ with
$|Y|\le2(432q)^2n/t\le\varepsilon n/2$.
Let $x,y$ be distinct vertices of $G$, and let $\ell$ be an integer with
$\max\{3,\lceil\varepsilon n\rceil\}\le\ell\le n$. Since
$|Y\cup\{x,y\}|\le|Y|+2\le\varepsilon n\le\ell$, there is a set $U$ with
$Y\cup\{x,y\}\subseteq U\subseteq V(G)$ and $|U|=\ell$. Then $G[U]$ is
$10^{29}$-tough and has $\ell\ge3$ vertices, so by Theorem~\ref{thm:main}
it has a Hamilton path from $x$ to $y$. This is a path on $\ell$
vertices in $G$. If $xy\in E(G)$, adding $xy$ to it gives a cycle of
length $\ell$ through $xy$.
\end{proof}

How much toughness is needed in Theorem~\ref{thm:lengths}? By
Theorem~\ref{thm:sharp}(2) below, the toughness must depend on
$\varepsilon$, even for Hamiltonian graphs and without a prescribed edge.
By Theorem~\ref{thm:sharp}(1), when the edge is prescribed, the order of
magnitude $1/\varepsilon$ is best possible. For the construction in
Theorem~\ref{thm:sharp}(2) we need regular graphs of large girth and
large edge-connectivity. Their existence follows from results of
Wormald~\cite{Wormald1,Wormald2}, as observed
in~\cite[following Lemma~2.7]{BFG}.

\begin{lemma}[Wormald~\cite{Wormald1,Wormald2}]\label{lem:regular-girth}
For all integers $d\ge3$ and $g\ge3$, there is a $d$-regular
$d$-edge-connected graph of girth at least $g$.
\end{lemma}

Indeed, for fixed $d\ge3$, a random $d$-regular graph on $n$ vertices,
with $dn$ even, is $d$-connected with probability tending to $1$ as
$n\to\infty$~\cite{Wormald1}, and its girth is at least $g$ with
probability bounded away from $0$~\cite{Wormald2}. A $d$-connected graph
is $d$-edge-connected.

\begin{theorem}\label{thm:sharp}
\begin{enumerate}
\item For every $0<\varepsilon<1/2$ there are $(1/(4\varepsilon))$-tough
graphs of arbitrarily large order $n$ with an edge on no cycle of
length $\lceil\varepsilon n\rceil$.
\item For every positive integer $t$ there is an integer $h>2$ such that
for arbitrarily large $n$ there is a Hamiltonian $t$-tough graph on $n$
vertices with a cycle of length $n/h$ and no cycle of length $\ell$
with $n/h<\ell\le2n/h$.
\end{enumerate}
\end{theorem}

\begin{proof}
Both constructions are built from chains of cliques. We first define
chains and prove the three properties of them that we use.

For integers $a\ge2$ and $k\ge3$, a \defn{chain} of $k$ copies of $K_a$
is a graph consisting of disjoint copies $K^1,\ldots,K^k$ of $K_a$,
called its \defn{layers}, together with all edges joining a vertex of
$K^i$ to a vertex of $K^{i+1}$ for $i\in[k-1]$. Thus two distinct
vertices of a chain are adjacent if and only if they lie in the same
layer or in consecutive layers.

\begin{localclaim}\label{cl:chain}
Let $J$ be a chain of $k$ copies of $K_a$ with layers
$K^1,\ldots,K^k$, where $a\ge2$ and $k\ge3$.
\begin{enumerate}[label=\textup{(\roman*)}]
\item If $S\subseteq V(J)$ and exactly $j$ layers $K^i$ satisfy
$V(K^i)\subseteq S$, then $c(J-S)\le j+1$.
\item For $i,i'\in[k]$, every path in $J$ from $V(K^i)$ to $V(K^{i'})$
has a vertex in every layer $K^p$ with $\min\{i,i'\}\le p\le\max\{i,i'\}$,
and hence has length at least $|i-i'|$.
\item $J$ has a Hamilton cycle.
\end{enumerate}
\end{localclaim}

\begin{proof}
For (i), let $I\subseteq[k]$ be a maximal set of consecutive integers
such that $V(K^i)\not\subseteq S$ for every $i\in I$. Each layer $K^i$
with $i\in I$ has a vertex outside $S$, and all vertices of consecutive
layers are adjacent. Hence the vertices of $J-S$ in the layers $K^i$
with $i\in I$ induce a connected subgraph of $J-S$. The $j$ indices $i$
with $V(K^i)\subseteq S$ leave at most $j+1$ such sets $I$, and every
vertex of $J-S$ lies in a layer indexed by one of them. Thus
$c(J-S)\le j+1$.

For (ii), the ends of every edge of $J$ lie in the same layer or in
consecutive layers. Hence the layer indices of consecutive vertices of
a path differ by at most one. A path from $V(K^i)$ to $V(K^{i'})$
therefore has a vertex in each of the $|i-i'|+1$ layers $K^p$ with
$\min\{i,i'\}\le p\le\max\{i,i'\}$, and so it has at least $|i-i'|$
edges.

For (iii), choose distinct $u_i,w_i\in V(K^i)$ for $i\in[k]$. Then
$u_1u_2\cdots u_kw_kw_{k-1}\cdots w_1u_1$ is a cycle of $J$. For
$2\le i\le k$, insert the vertices of $V(K^i)\setminus\{u_i,w_i\}$
consecutively between $w_i$ and $w_{i-1}$, and insert the vertices of
$V(K^1)\setminus\{u_1,w_1\}$ consecutively between $w_1$ and $u_1$. Each
inserted vertex of $K^i$ is adjacent to all other vertices of $K^i$ and,
when $i\ge2$, to $w_{i-1}$. Hence the result is a Hamilton cycle of $J$.
\end{proof}

\smallskip\noindent\emph{Part \textup{(1)}.}
We join the two end layers of a long chain by one edge. A cycle through
this edge passes through all layers, and so it is long. Let
$a=\lceil1/\varepsilon\rceil-1$. Then $a<1/\varepsilon$, so
$\varepsilon a<1$. Moreover, $a\ge1/\varepsilon-1>1/(2\varepsilon)>1$
since $\varepsilon<1/2$, and hence $a\ge2$. For an integer $k\ge3$, let
$G_k$ be the graph obtained from a chain of $k$ copies of $K_a$, with
layers $K^1,\ldots,K^k$, by adding an edge $xy$ with $x\in V(K^1)$ and
$y\in V(K^k)$. The vertices $x$ and $y$ are nonadjacent in the chain
since $k\ge3$. The graph $G_k$ has order $n=ka$.

We show that $G_k$ is $(1/(4\varepsilon))$-tough. Let
$S\subseteq V(G_k)$ with $c(G_k-S)\ge2$, and let $j$ be the number of
layers $K^i$ with $V(K^i)\subseteq S$. The graph $G_k-S$ is obtained
from the chain minus $S$ by adding at most one edge, which cannot
increase the number of components. Hence Claim~\ref{cl:chain}\textup{(i)}
gives $2\le c(G_k-S)\le j+1$, and so $j\ge1$. Since the layers are
disjoint and have $a$ vertices each,
\[
 |S|\ge ja\ge\frac a2(j+1)\ge\frac a2\,c(G_k-S)
 \ge\frac1{4\varepsilon}\,c(G_k-S).
\]

Now let $C$ be a cycle of $G_k$ through $xy$. Then $C-xy$ is a path in
the chain from $x\in V(K^1)$ to $y\in V(K^k)$. By
Claim~\ref{cl:chain}\textup{(ii)} it has a vertex in each of the $k$
layers, so $C$ has length at least $k$. Since $\varepsilon a<1$, for all
sufficiently large $k$ we have
$3\le\lceil\varepsilon n\rceil=\lceil\varepsilon ka\rceil<k$. For these
$k$, the edge $xy$ lies on no cycle of length $\lceil\varepsilon n\rceil$
in $G_k$. Since $n=ka$ is arbitrarily large, this proves~(1).

\smallskip\noindent\emph{Part \textup{(2)}.}
Brandt's construction~\cite[Lemma~2.7]{BFG} uses the line graph of a
graph $H'$ of large girth. A cycle of this line graph either consists of
edges of $H'$ at one vertex, and so has length at most $\Delta(H')$, or
has length at least the girth of $H'$. We keep a graph of large girth
but replace each of its vertices by a long chain of cliques, whose order
plays the role of $\Delta(H')$. We construct the graph, and then show
that it is $t$-tough, that each of its cycles lies in one chain or is
longer than twice the order of a chain, and that it has a Hamilton
cycle.

By Lemma~\ref{lem:regular-girth} with $d=4t$ and $g=16t^2$, there is a
$4t$-regular $4t$-edge-connected graph $H$ of girth at least $16t^2$.
Let $h=|V(H)|$. Since $H$ contains a
cycle, $h\ge16t^2>2$. The graph $H$ is connected and all its degrees are
even, so it has an Euler circuit. Fix one, and write it as a closed trail
$v_0e_1v_1e_2\cdots e_mv_m$ with $v_m=v_0$, where $m=|E(H)|$ and
$e_i=v_{i-1}v_i$ for $i\in[m]$. Set $e_{m+1}=e_1$. For $i\in[m]$ we call
$\{e_i,e_{i+1}\}$ a \defn{pair} at $v_i$. Since $v_{i-1}\ne v_i$, an
edge $e_i$ at a vertex $v$ belongs to exactly one pair at $v$, namely
$\{e_i,e_{i+1}\}$ if $v=v_i$ and $\{e_{i-1},e_i\}$ if $v=v_{i-1}$, where
$e_0=e_m$. Thus the $4t$ edges at $v$ are partitioned into $2t$ pairs
at $v$.

Fix a positive integer $L$. For each $v\in V(H)$, take a chain $J_v$ of
$4tL$ copies of $K_{2t}$, with layers $K_v^1,\ldots,K_v^{4tL}$, the
chains being disjoint. Let
\[
  A=\{1+qL:q\in\{0,1,\ldots,4t-2\}\}\cup\{4tL\}.
\]
This set has $4t$ elements. Consecutive elements of $A$ differ by $L$,
except the last two, which differ by $2L-1\ge L$. In each layer $K_v^i$
with $i\in A$ choose one vertex. These $4t$ vertices are the
\defn{chosen vertices} of $J_v$. Assign the $4t$ edges of $H$ at $v$
bijectively to the chosen vertices of $J_v$ so that the two edges of one
pair at $v$ are assigned to the chosen vertices in $K_v^1$ and
$K_v^{4tL}$. For each edge $uw$ of $H$, join the vertex of $J_u$
assigned to $uw$ and the vertex of $J_w$ assigned to $uw$ by an edge,
called the \defn{external edge} of $uw$. Let $G$ be the union of the
chains $J_v$, $v\in V(H)$, and all external edges. Every chosen vertex
is assigned exactly one edge of $H$, so the external edges form a
matching of $G$. Each chain has order $8t^2L$, so $G$ has order
$n=8t^2Lh$ and $n/h=8t^2L$. Figure~\ref{fig:chains} shows two chains and an
external edge.

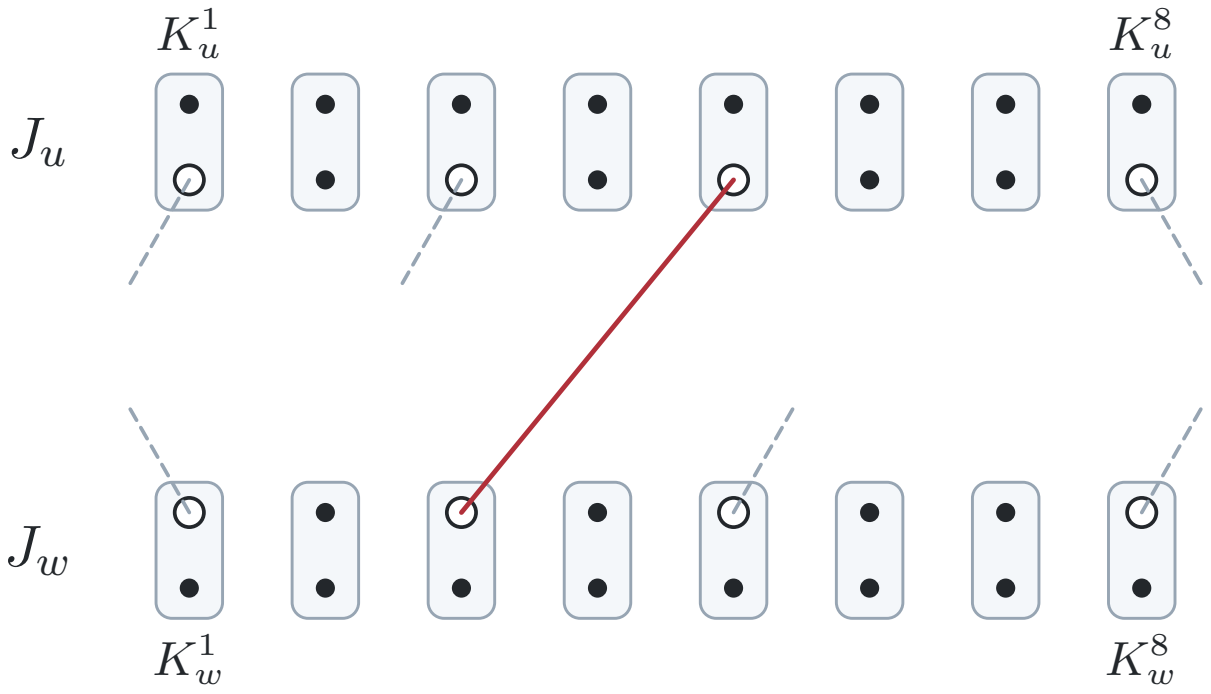
\begin{figure}[!htbp]
\centering
\begin{tikzpicture}[of diagram]
\foreach \yb/\nm/\dir in {2.7/u/1,0/w/-1}{
  \foreach \i in {1,...,8}{
    \draw[of region,rounded corners=3pt] ({0.9*\i-0.22},{\yb-0.2}) rectangle ({0.9*\i+0.22},{\yb+0.7});
    \node[of vertex] at ({0.9*\i},\yb) {};
    \node[of vertex] at ({0.9*\i},{\yb+0.5}) {};
  }
  \node[of math] at (-0.1,{\yb+0.25}) {$J_\nm$};
}
\foreach \i in {1,3,5,8}{
  \node[of open] at ({0.9*\i},2.7) {};
  \node[of open] at ({0.9*\i},0.5) {};
}
\draw[of red] (4.5,2.7)--(2.7,0.5);
\draw[of choice] (0.9,2.7) -- (0.5,2.0);
\draw[of choice] (2.7,2.7) -- (2.3,2.0);
\draw[of choice] (7.2,2.7) -- (7.6,2.0);
\draw[of choice] (0.9,0.5) -- (0.5,1.2);
\draw[of choice] (4.5,0.5) -- (4.9,1.2);
\draw[of choice] (7.2,0.5) -- (7.6,1.2);
\node[of label,above=2pt] at (0.9,3.4) {$K_u^1$};
\node[of label,above=2pt] at (7.2,3.4) {$K_u^8$};
\node[of label,below=2pt] at (0.9,-0.2) {$K_w^1$};
\node[of label,below=2pt] at (7.2,-0.2) {$K_w^8$};
\end{tikzpicture}
\caption{Two chains in the proof of Theorem~\ref{thm:sharp}(2), drawn
for $t=1$ and $L=2$. Each chain has $4tL=8$ layers, each a copy of
$K_{2t}$; all edges inside a layer and between consecutive layers are
omitted. The chosen vertices (open circles) lie in the layers with
indices in $A=\{1,3,5,8\}$. The solid red edge is the external edge of
the edge $uw$ of $H$, and the dashed gray lines start the other external
edges. The two edges of one pair at $u$ are assigned to the chosen
vertices in $K_u^1$ and $K_u^8$.}\label{fig:chains}
\end{figure}

\begin{localclaim}\label{cl:sharp-tough}
The graph $G$ is $t$-tough.
\end{localclaim}

\begin{proof}
Let $S\subseteq V(G)$ with $c(G-S)\ge2$. We show that
$|S|\ge t\,c(G-S)$. For $v\in V(H)$ let $j_v$ be the number of layers
$K_v^i$ with $V(K_v^i)\subseteq S$, and let $j=\sum_{v\in V(H)}j_v$. Let
$E_S$ be the set of edges of $H$ whose external edges have an end in
$S$. Since the layers are disjoint and have $2t$ vertices each,
$|S|\ge2tj$. Since the external edges form a matching, each vertex of
$S$ is an end of at most one external edge, so $|E_S|\le|S|$.

We first show that
\begin{equation}\label{eq:sharp-components}
 c(G-S)\le c(H-E_S)+j .
\end{equation}
Let $X$ be the set of vertices $v\in V(H)$ with $V(J_v)\subseteq S$. For
$v\in X$, every edge of $H$ at $v$ lies in $E_S$, since its external
edge has an end in $V(J_v)$. Thus every vertex of $X$ is an isolated
vertex of $H-E_S$, and $c\bigl((H-E_S)-X\bigr)=c(H-E_S)-|X|$. Let $G'$
be the graph obtained from $G-S$ by identifying, for each
$v\in V(H)\setminus X$, the vertices of $V(J_v)\setminus S$ into a single
vertex, called $v$, and deleting the resulting loops. The external edge
of an edge $uw$ of $H$ lies in $G-S$ if and only if $uw\notin E_S$, and
then $u,w\notin X$. Hence $G'=(H-E_S)-X$. For $v\in V(H)\setminus X$,
Claim~\ref{cl:chain}\textup{(i)} shows that $J_v-S$ has at most $j_v+1$
components. Thus the vertices of $V(J_v)\setminus S$ lie in at most
$j_v+1$ components of $G-S$, and identifying them decreases the number
of components by at most $j_v$. Therefore
\[
 c(G-S)\le c(G')+\sum_{v\in V(H)\setminus X}j_v
 \le c(H-E_S)+j .
\]

If $H-E_S$ is connected, then~\eqref{eq:sharp-components} gives
$2\le c(G-S)\le1+j$. Hence $j\ge1$ and $c(G-S)\le2j\le|S|/t$.

Suppose that $H-E_S$ is disconnected, and let $Z$ be the vertex set of a
component of $H-E_S$. Since $H$ is $4t$-edge-connected and
$\emptyset\ne Z\ne V(H)$, at least $4t$ edges of $H$ have exactly one
end in $Z$, and all of them lie in $E_S$. An edge of $E_S$ has exactly
one end in $Z$ for at most two components of $H-E_S$, namely those
containing its ends. Summing over all components of $H-E_S$ gives
$4t\,c(H-E_S)\le2|E_S|\le2|S|$. By~\eqref{eq:sharp-components},
\[
 c(G-S)\le\frac{|S|}{2t}+j\le\frac{|S|}{2t}+\frac{|S|}{2t}=\frac{|S|}t .
\qedhere
\]
\end{proof}

We next show that every cycle $C$ of $G$ has length at most $n/h$ or
more than $2n/h$. The graph obtained from $G$ by deleting all external
edges has the chains $J_v$ as its components. Thus if $C$ contains no
external edge, then $C$ lies in one chain $J_v$ and has length at most
$|V(J_v)|=n/h$. Suppose that $C$ contains an external edge. Between two
consecutive external edges of $C$, the cycle $C$ follows a path in one
chain $J_v$ whose ends are chosen vertices of $J_v$. These ends are
distinct, since the external edges form a matching, and the edges of $H$
assigned to them both contain $v$. Hence the edges of $H$ whose external
edges lie on $C$, taken in the order in which $C$ traverses their
external edges, form a closed trail in $H$ of positive length. Every
vertex of $H$ is incident with an even number of edges of this trail, so
the trail contains a cycle of $H$. Therefore $C$ has at least $16t^2$
external edges. The ends of each of the paths above lie in layers
$K_v^i$ and $K_v^{i'}$ with distinct $i,i'\in A$, so $|i-i'|\ge L$. By
Claim~\ref{cl:chain}\textup{(ii)}, each of these paths has length at
least $L$. The cycle $C$ consists of its external edges and these paths,
one path following each external edge, so $C$ has length at least
$16t^2(L+1)>16t^2L=2n/h$. Finally, by Claim~\ref{cl:chain}\textup{(iii)},
each chain $J_v$ has a Hamilton cycle, which is a cycle of $G$ of length
$n/h$.

\begin{localclaim}\label{cl:sharp-ham}
The graph $G$ has a Hamilton cycle.
\end{localclaim}

\begin{proof}
We first show that for each $v\in V(H)$ there are $2t$ disjoint paths in
$J_v$ that cover $V(J_v)$ and, for each pair at $v$, one of them joins
the two chosen vertices assigned to the edges of the pair. Fix $v$. For
a pair at $v$ whose chosen vertices lie in $K_v^i$ and $K_v^{i'}$ with
$i<i'$, we take a path between these two vertices with exactly one
vertex in each layer $K_v^p$, $i\le p\le i'$. Any such sequence of
vertices, ordered by layer, is a path, since all vertices of
consecutive layers are adjacent. We choose the vertices layer by layer.
In a layer $K_v^p$, the chosen vertex, if there is one, is used by the
path of its own pair. The other paths needing a vertex in $K_v^p$
receive distinct vertices of $K_v^p$ that are not chosen. This is
possible since at most $2t$ paths, at most one for each pair, need a
vertex in $K_v^p$, and $K_v^p$ has $2t$ vertices, at most one of them
chosen. The resulting $2t$ paths are disjoint, and each chosen vertex is
an end of the path of its own pair.

Let $P_v$ be the path between the chosen vertices in $K_v^1$ and
$K_v^{4tL}$. It has exactly one vertex in every layer of $J_v$. For each
$p\in[4tL]$, insert the vertices of $K_v^p$ that lie on none of the $2t$
paths consecutively into $P_v$, immediately after the vertex of $P_v$ in
$K_v^p$ when $p<4tL$, and immediately before it when $p=4tL$. The result
is again a path with the same ends, since every vertex of $K_v^p$ is
adjacent to all other vertices of $K_v^p$ and of the layers next to it,
namely $K_v^{p-1}$ if $p>1$ and $K_v^{p+1}$ if $p<4tL$.
Now the $2t$ paths partition $V(J_v)$, and for each pair at $v$ one of
them joins the two chosen vertices assigned to the edges of the pair.

Now follow the Euler circuit $v_0e_1v_1\cdots e_mv_m$. For each $i\in[m]$
take the external edge of $e_i$, and join the external edges of $e_i$
and $e_{i+1}$ by the path in $J_{v_i}$ chosen for the pair
$\{e_i,e_{i+1}\}$ at $v_i$. This path joins the vertices of $J_{v_i}$
assigned to $e_i$ and $e_{i+1}$, which are ends of these two external
edges. We obtain a closed walk in $G$. The pairs at a vertex $v$ are
exactly the sets $\{e_i,e_{i+1}\}$ with $v_i=v$, and their paths
partition $V(J_v)$. Hence the closed walk passes through every vertex of
$G$ exactly once, and it is a Hamilton cycle of $G$.
\end{proof}

Thus $G$ is a Hamiltonian $t$-tough graph on $n=8t^2Lh$ vertices with a
cycle of length $n/h$ and no cycle of length $\ell$ with
$n/h<\ell\le2n/h$. Here $h$ depends only on $t$, and $n$ is arbitrarily
large since $L$ is. This proves~(2).
\end{proof}

By Theorem~\ref{thm:sharp}(2), for any fixed toughness we cannot replace
$\lceil\varepsilon n\rceil$ in Theorem~\ref{thm:lengths} by a function of
$n$ that is $o(n)$, even for Hamiltonian graphs. It would be interesting to determine
the order of the least sufficient toughness as a function of
$\varepsilon$ when no edge is prescribed.

\begin{remark}
The bound in Theorem~\ref{thm:main} can be reduced to $5\cdot10^{10}$.
However, this requires reworking several of the arguments completely,
which makes the proof about $45$ pages longer. To keep the paper
readable, we prove Theorem~\ref{thm:main} with the larger bound
$10^{29}$ instead. We indicate where the changes are needed.
In the proof of Theorem~\ref{thm:supply}, we give each root of
level one enough leaves to allow for all the vertices used by
two conflicting switches. We can save many of these leaves by
first finding disjoint sets in which we can make switches. We
then choose disjoint paths from the roots to these sets and make
the switches with the ends of the paths as terminals. Moreover,
in that proof the three exits together need only $16$ attachments
to the trees, since an exit used early in the pairing need never be
used again.

At the higher levels we use different bounds on how often a
rotation reaches any given vertex. We also use a separate set of
vertices for each of several successive rotations in the final cover and
choose the sets in Theorem~\ref{thm:modules} so that deleting
their vertices preserves the required neighborhood inequalities.
\end{remark}

\section*{AI statement}
The authors used ChatGPT Astra 6.2 to help develop the proofs and polish
the manuscript. They later used Claude Opus 5.5 to assist with revisions.
The authors provided input and direction at every stage and take full
responsibility for the content of the manuscript.


\begin{thebibliography}{99}
\raggedright
\setlength{\itemsep}{2pt plus 1pt minus 1pt}
\setlength{\parsep}{0pt}
\setlength{\parskip}{0pt}
\interlinepenalty=10000
\addcontentsline{toc}{section}{\refname}

\bibitem{AB} R. Aharoni and E. Berger,
The intersection of a matroid and a simplicial complex,
\emph{Trans. Amer. Math. Soc.} \textbf{358} (2006), 4895--4917.
\href{https://doi.org/10.1090/S0002-9947-06-03833-5}{DOI}.

\bibitem{BBHV} D. Bauer, H. J. Broersma, J. van den Heuvel and H. J. Veldman,
Long cycles in graphs with prescribed toughness and minimum degree,
\emph{Discrete Math.} \textbf{141} (1995), 1--10.
\href{https://doi.org/10.1016/0012-365X(93)E0204-H}{DOI}.

\bibitem{BBsurvey} D. Bauer, H. J. Broersma and E. Schmeichel,
Toughness in graphs---a survey,
\emph{Graphs Combin.} \textbf{22} (2006), 1--35.
\href{https://doi.org/10.1007/s00373-006-0649-0}{DOI}.

\bibitem{BBV} D. Bauer, H. J. Broersma and H. J. Veldman,
Not every $2$-tough graph is Hamiltonian,
\emph{Discrete Appl. Math.} \textbf{99} (2000), 317--321.
\href{https://doi.org/10.1016/S0166-218X(99)00141-9}{DOI}.

\bibitem{BHT} T. B\"ohme, J. Harant and M. Tk\'a\v{c},
More than one tough chordal planar graphs are Hamiltonian,
\emph{J. Graph Theory} \textbf{32} (1999), 405--410.
\href{https://doi.org/10.1002/(SICI)1097-0118(199912)32:4\%3C405::AID-JGT8\%3E3.0.CO;2-Z}{DOI}.

\bibitem{Bondy} J. A. Bondy, Pancyclic graphs,
in \emph{Proceedings of the Second Louisiana Conference on
Combinatorics, Graph Theory and Computing}, 1971, 167--172.

\bibitem{BFG} S. Brandt, R. Faudree and W. Goddard,
Weakly pancyclic graphs,
\emph{J. Graph Theory} \textbf{27} (1998), 141--176.
See Corollary~2.8 and the paragraph immediately following it in the
\href{https://people.computing.clemson.edu/~goddard/papers/weakpanFinal.pdf}{authors' manuscript},
pp.~8--9.

\bibitem{BPP} H. Broersma, V. Patel and A. Pyatkin,
On toughness and Hamiltonicity of $2K_2$-free graphs,
\emph{J. Graph Theory} \textbf{75} (2014), 244--255.
\href{https://doi.org/10.1002/jgt.21734}{DOI}.

\bibitem{CJKL} G. Chen, M. S. Jacobson, A. E. K\'ezdy and J. Lehel,
Tough enough chordal graphs are Hamiltonian,
\emph{Networks} \textbf{31} (1998), 29--38.
\href{https://doi.org/10.1002/(SICI)1097-0037(199801)31:1\%3C29::AID-NET4\%3E3.0.CO;2-M}{DOI}.

\bibitem{CT} N. Chen and Y. Tang,
Hamiltonicity of $2$-tough chordal graphs, preprint, 2026.
\href{https://arxiv.org/abs/2612.16583}{arXiv:2612.16583}.

\bibitem{CHS} M. Christoph, Z. Hunter and B. Sudakov,
Thinning and sprinkling: from robust sampling to almost Hamiltonicity,
preprint, 2026.
\href{https://arxiv.org/abs/2609.30165}{arXiv:2609.30165}.

\bibitem{chvatal} V. Chv\'atal,
Tough graphs and Hamiltonian circuits,
\emph{Discrete Math.} \textbf{5} (1973), 215--228.
\href{https://doi.org/10.1016/0012-365X(73)90138-6}{DOI}.

\bibitem{DKS} J. S. Deogun, D. Kratsch and G. Steiner,
$1$-tough cocomparability graphs are Hamiltonian,
\emph{Discrete Math.} \textbf{170} (1997), 99--106.
\href{https://doi.org/10.1016/0012-365X(95)00359-5}{DOI}.

\bibitem{EJKS} H. Enomoto, B. Jackson, P. Katerinis and A. Saito,
Toughness and the existence of $k$-factors,
\emph{J. Graph Theory} \textbf{9} (1985), 87--95.
\href{https://doi.org/10.1002/jgt.3190090106}{DOI}.

\bibitem{FL} X. Chen, A. Fan and R. Liu,
A proof of the Ota--Sanka conjecture on Hamilton cycles, preprint, 2026.
\href{https://arxiv.org/abs/2612.05315}{arXiv:2612.05315}.

\bibitem{GS} Y. Gao and S. Shan,
Hamiltonian cycles in $7$-tough $(P_3\cup 2P_1)$-free graphs,
\emph{Discrete Math.} \textbf{345} (2022), Art.~113069.
\href{https://doi.org/10.1016/j.disc.2022.113069}{DOI}.

\bibitem{Hall1935} P. Hall,
On representatives of subsets,
\emph{J. London Math. Soc.} \textbf{10} (1935), 26--30.
\href{https://doi.org/10.1112/jlms/s1-10.37.26}{DOI}.

\bibitem{JLR} S. Janson, T. {\L}uczak and A. Ruci\'nski,
\emph{Random Graphs},
Wiley, New York, 2000.

\bibitem{Jung} H. A. Jung,
On a class of posets and the corresponding comparability graphs,
\emph{J. Combin. Theory Ser. B} \textbf{24} (1978), 125--133.
\href{https://doi.org/10.1016/0095-8956(78)90013-8}{DOI}.

\bibitem{KK} A. Kabela and T. Kaiser,
$10$-tough chordal graphs are Hamiltonian,
\emph{J. Combin. Theory Ser. B} \textbf{122} (2017), 417--427.
\href{https://doi.org/10.1016/j.jctb.2016.07.002}{DOI}.

\bibitem{KMR} T. Kaiser, M. Montassier and A. Raspaud,
Covering a graph by forests and a matching,
\emph{SIAM J. Discrete Math.} \textbf{25} (2011), 1804--1811.
\href{https://doi.org/10.1137/100818340}{DOI}.

\bibitem{KV} T. Kaiser and P. Vr\'ana,
Hamilton cycles in $5$-connected line graphs,
\emph{European J. Combin.} \textbf{33} (2012), 924--947.
\href{https://doi.org/10.1016/j.ejc.2011.09.015}{DOI}.

\bibitem{Keil} J. M. Keil,
Finding Hamiltonian circuits in interval graphs,
\emph{Inform. Process. Lett.} \textbf{20} (1985), 201--206.
\href{https://doi.org/10.1016/0020-0190(85)90050-X}{DOI}.

\bibitem{KLM} D. Kratsch, J. Lehel and H. M\"uller,
Toughness, Hamiltonicity and split graphs,
\emph{Discrete Math.} \textbf{150} (1996), 231--245.
\href{https://doi.org/10.1016/0012-365X(95)00190-8}{DOI}.

\bibitem{LS} L. Lesniak and E. Schmeichel,
The circumference of $2$-tough graphs,
\emph{Discrete Appl. Math.} \textbf{389} (2026), 280--284.
\href{https://doi.org/10.1016/j.dam.2026.03.052}{DOI}.

\bibitem{LT} H. Liu and Y. Tian,
Hamiltonian cycles and Hamiltonian paths in $2k$-connected, $1$-tough and
$(P_3\cup kP_1)$-free graphs, preprint, 2026.
\href{https://arxiv.org/abs/2608.13963}{arXiv:2608.13963}.

\bibitem{LWZ} Y. Lu, Q. Wu and Q. Zhou,
Hamiltonian cycles in $7$-tough $(P_4\cup P_1)$-free graphs, preprint, 2026.
\href{https://arxiv.org/abs/2607.19862}{arXiv:2607.19862}.

\bibitem{MT} R. A. Moser and G. Tardos,
A constructive proof of the general Lov\'asz local lemma,
\emph{J. ACM} \textbf{57} (2010), no.~2, Art.~11.
\href{https://doi.org/10.1145/1667053.1667060}{DOI}.

\bibitem{OS2} K. Ota and M. Sanka,
Hamiltonian cycles in $2$-tough $2K_2$-free graphs,
\emph{J. Graph Theory} \textbf{101} (2022), 769--781.
\href{https://doi.org/10.1002/jgt.22852}{DOI}.

\bibitem{OSk} K. Ota and M. Sanka,
Some conditions for Hamiltonian cycles in $1$-tough $(K_2\cup kK_1)$-free graphs,
\emph{Discrete Math.} \textbf{347} (2024), Art.~113841.
\href{https://doi.org/10.1016/j.disc.2023.113841}{DOI}.

\bibitem{Posa} L. P\'osa,
Hamiltonian circuits in random graphs,
\emph{Discrete Math.} \textbf{14} (1976), 359--364.
\href{https://doi.org/10.1016/0012-365X(76)90068-6}{DOI}.

\bibitem{Sankak} M. Sanka,
On Hamiltonian cycles of $1$-tough $(P_2\cup kP_1)$-free graphs, preprint, 2026.
\href{https://arxiv.org/abs/2605.19508}{arXiv:2605.19508}.

\bibitem{SSOre} M. Sanka and S. Shan,
An Ore-type condition for Hamiltonicity in tough graphs and the extremal examples,
\emph{Electron. J. Combin.} \textbf{31} (2024), \#P1.60.
\href{https://doi.org/10.37236/12483}{DOI}.

\bibitem{SV} L. Segal and J. Verstra\"ete,
Polynomial length cycles in tough graphs, preprint, 2026.
\href{https://arxiv.org/abs/2609.16398v2}{arXiv:2609.16398v2}.

\bibitem{Shan2K2} S. Shan,
Hamiltonian cycles in $3$-tough $2K_2$-free graphs,
\emph{J. Graph Theory} \textbf{94} (2020), 349--363.
\href{https://doi.org/10.1002/jgt.22526}{DOI}.

\bibitem{Shan23} S. Shan,
Hamiltonian cycles in tough $(P_2\cup P_3)$-free graphs,
\emph{Electron. J. Combin.} \textbf{28} (2021), \#P1.36.
\href{https://doi.org/10.37236/8657}{DOI}.

\bibitem{ShanOre} S. Shan,
An Ore-type condition for Hamiltonicity in tough graphs,
\emph{Electron. J. Combin.} \textbf{29} (2022), \#P1.5.
\href{https://doi.org/10.37236/10389}{DOI}.

\bibitem{Shan41} S. Shan,
Hamiltonian cycles in tough $(P_4\cup P_1)$-free graphs,
\emph{J. Graph Theory} \textbf{113} (2026), 703--721.
\href{https://doi.org/10.1002/jgt.70090}{DOI}.

\bibitem{Shan} S. Shan,
Chv\'atal's toughness conjecture for dense almost regular graphs,
preprint, 2026.
\href{https://arxiv.org/abs/2611.12519}{arXiv:2611.12519}.

\bibitem{ST} S. Shan and A. Tanyel,
Hamilton cycles in tough $(2P_2\cup P_1)$-free graphs,
\emph{Discrete Math.} \textbf{349} (2026), Art.~115364.
\href{https://doi.org/10.1016/j.disc.2026.115364}{DOI}.

\bibitem{ShiShan} L. Shi and S. Shan,
A note on Hamiltonian cycles in $4$-tough $(P_2\cup kP_1)$-free graphs,
\emph{Discrete Math.} \textbf{345} (2022), Art.~113081.
\href{https://doi.org/10.1016/j.disc.2022.113081}{DOI}.

\bibitem{Tutte} W. T. Tutte,
The factorization of linear graphs,
\emph{J. London Math. Soc.} \textbf{22} (1947), 107--111.
\href{https://doi.org/10.1112/jlms/s1-22.2.107}{DOI}.

\bibitem{TuttePlanar} W. T. Tutte,
A theorem on planar graphs,
\emph{Trans. Amer. Math. Soc.} \textbf{82} (1956), 99--116.
\href{https://doi.org/10.1090/S0002-9947-1956-0081471-8}{DOI}.

\bibitem{WW} D. B. West and H. Wu,
Packing of Steiner trees and $S$-connectors in graphs,
\emph{J. Combin. Theory Ser. B} \textbf{102} (2012), 186--205.
\href{https://doi.org/10.1016/j.jctb.2011.06.003}{DOI}.

\bibitem{Wormald1} N. C. Wormald,
The asymptotic connectivity of labelled regular graphs,
\emph{J. Combin. Theory Ser. B} \textbf{31} (1981), 156--167.

\bibitem{Wormald2} N. C. Wormald,
The asymptotic distribution of short cycles in random regular graphs,
\emph{J. Combin. Theory Ser. B} \textbf{31} (1981), 168--182.

\bibitem{XLZ} L. Xu, C. Li and B. Zhou,
Hamiltonicity of $1$-tough $(P_2\cup kP_1)$-free graphs,
\emph{Discrete Math.} \textbf{347} (2024), Art.~113755.
\href{https://doi.org/10.1016/j.disc.2023.113755}{DOI}.

\end{thebibliography}
\end{document}